\documentclass[12pt]{article}
\usepackage{amsmath}
\usepackage{amssymb}
\usepackage{quiver}
\usepackage{hyperref} 
\usepackage{xurl}
\usepackage{nicefrac}

\usepackage{amsthm,mathrsfs}
\usepackage{xcolor}
\usepackage{ulem}
\usepackage{amsfonts}
\usepackage{diagbox}
\usepackage{comment}
\usepackage{full page, amscd, amsmath, graphicx}
\usepackage{tikz-cd}
\usetikzlibrary{decorations.markings}
\usepackage{enumerate}
\usepackage{xcolor}
\usepackage{graphicx} 
\usepackage{float} 
\usepackage{subfigure}
\usepackage{extpfeil}

\usetikzlibrary{arrows.meta,calc,decorations.pathreplacing}

\newtheorem{thm}{Theorem}[section]

\newtheorem{prop}[thm]{Proposition}
\newtheorem{cor}[thm]{Corollary}
\newtheorem{lemma}[thm]{Lemma}
\newtheorem{rema}[thm]{Remark}

\newcommand{\nn}{\nonumber \\}
\newcommand{\dist}{\operatorname{dist}}

 \newcommand{\res}{\mbox{\rm Res}}

\newcommand{\Y}{\mathcal{Y}}
\newcommand{\C}{\mathbb{C}}
\newcommand{\Chat}{\widehat{\mathbb{C}}}
\newcommand{\D}{\mathbb{D}}
\newcommand{\Z}{\mathbb{Z}}
\newcommand{\R}{\mathbb{R}}

\newcommand{\N}{\mathbb{N}}

 \makeatletter
\newlength{\@pxlwd} \newlength{\@rulewd} \newlength{\@pxlht}
\catcode`.=\active \catcode`B=\active \catcode`:=\active \catcode`|=\active
\def\sprite#1(#2,#3)[#4,#5]{
   \edef\@sprbox{\expandafter\@cdr\string#1\@nil @box}
   \expandafter\newsavebox\csname\@sprbox\endcsname
   \edef#1{\expandafter\usebox\csname\@sprbox\endcsname}
   \expandafter\setbox\csname\@sprbox\endcsname =\hbox\bgroup
   \vbox\bgroup
  \catcode`.=\active\catcode`B=\active\catcode`:=\active\catcode`|=\active
      \@pxlwd=#4 \divide\@pxlwd by #3 \@rulewd=\@pxlwd
      \@pxlht=#5 \divide\@pxlht by #2
      \def .{\hskip \@pxlwd \ignorespaces}
      \def B{\@ifnextchar B{\advance\@rulewd by \@pxlwd}{\vrule
         height \@pxlht width \@rulewd depth 0 pt \@rulewd=\@pxlwd}}
      \def :{\hbox\bgroup\vrule height \@pxlht width 0pt depth
0pt\ignorespaces}
      \def |{\vrule height \@pxlht width 0pt depth 0pt\egroup
         \prevdepth= -1000 pt}
   }
\def\endsprite{\egroup\egroup}
\catcode`.=12 \catcode`B=11 \catcode`:=12 \catcode`|=12\relax
\makeatother

\makeatletter
\newcommand{\raisemath}[1]{\mathpalette{\raisem@th{#1}}}
\newcommand{\raisem@th}[3]{\raisebox{#1}{$#2#3$}}
\makeatother

\makeatletter
\providecommand{\leftsquigarrow}{%
  \mathrel{\mathpalette\reflect@squig\relax}%
}
\newcommand{\reflect@squig}[2]{%
  \reflectbox{$\m@th#1\rightsquigarrow$}%
}
\makeatother

\makeatletter
\newcommand{\subalign}[1]{%
	\vcenter{%
		\Let@ \restore@math@cr \default@tag
		\baselineskip\fontdimen10 \scriptfont\tw@
		\advance\baselineskip\fontdimen12 \scriptfont\tw@
		\lineskip\thr@@\fontdimen8 \scriptfont\thr@@
		\lineskiplimit\lineskip
		\ialign{\hfil$\m@th\scriptstyle##$&$\m@th\scriptstyle{}##$\hfil\crcr
			#1\crcr
		}%
	}%
}
\makeatother

\sprite{\FormOfHboxtr}(25,25)[0.5 em, 1.2 ex] 

:BBBBBBBBBBBBBBBBBBBBBBBBB |
:BB......................B |
:B.B.....................B |
:B..B....................B |
:B...B...................B |
:B....B..................B |
:B.....B.................B |
:B......B................B |
:B.......B...............B |
:B........B..............B |
:B.........B.............B |
:B..........B............B |
:B...........B...........B |
:B............B..........B |
:B.............B.........B |
:B..............B........B |
:B...............B.......B |
:B................B......B |
:B.................B.....B |
:B..................B....B |
:B...................B...B |
:B....................B..B |
:B.....................B.B |
:B......................BB |
:BBBBBBBBBBBBBBBBBBBBBBBBB |

\endsprite

\sprite{\FormOfShboxtr}(25,25)[0.3 em, 0.72 ex] 

:BBBBBBBBBBBBBBBBBBBBBBBBB |
:BB......................B |
:B.B.....................B |
:B..B....................B |
:B...B...................B |
:B....B..................B |
:B.....B.................B |
:B......B................B |
:B.......B...............B |
:B........B..............B |
:B.........B.............B |
:B..........B............B |
:B...........B...........B |
:B............B..........B |
:B.............B.........B |
:B..............B........B |
:B...............B.......B |
:B................B......B |
:B.................B.....B |
:B..................B....B |
:B...................B...B |
:B....................B..B |
:B.....................B.B |
:B......................BB |
:BBBBBBBBBBBBBBBBBBBBBBBBB |

\endsprite

\title{ {\bf  Branched covers of Riemann sphere and some identities for twisted intertwining operators in nonabelian orbifold CFT} }
\date{}
\author{Jishen Du}

\begin{document}

\bibliographystyle{alpha}
\maketitle
\allowdisplaybreaks
\begin{abstract}
We construct analytic families of finite branched covers of the Riemann sphere with prescribed monodromy as the marked points vary. These analytic families are defined over finite-sheeted covers of the configuration space. We describe how to sew these branched covers along annuli. We use this geometry to prove two results for twisted intertwining operators of a vertex operator algebra when the twisting automorphisms generate a finite, possibly nonabelian group. First, using the cover of the three-pointed sphere, we obtain a Jacobi-type identity for a single twisted intertwining operator, recovering Xu’s Jacobi identity for twisted intertwining operator in the abelian case. Second, we obtain four families of linear relations among matrix coefficients of products of two twisted intertwining operators with vertex operator mode insertions. By using algebraic-geometric method, we prove that the coefficients of these relations lie in a common Noetherian ring, which is a finite extension of the coordinate ring of $F_2(\C^\times)$, and admit absolutely convergent fractional-power expansions. The second result is expected to be useful in proving the convergence and extension property for twisted intertwining operator among modules twisted by non-commuting automorphisms.
\end{abstract}

\renewcommand{\theequation}{\thesection.\arabic{equation}}
\renewcommand{\thethm}{\thesection.\arabic{thm}}
\setcounter{equation}{0}
\setcounter{thm}{0}
\tableofcontents

\renewcommand{\theequation}{\thesection.\arabic{equation}}
\renewcommand{\thethm}{\thesection.\arabic{thm}}
\setcounter{equation}{0}
\setcounter{thm}{0}
\section{Introduction}
\subsection{Main result 1: a `Jacobi identity' for twisted intertwining operators}\label{APP111}

Let $V$ be a vertex operator algrbra. Let $g_1, g_2\in\operatorname{Aut}(V)$ such that the group $\langle g_1,g_2\rangle$ generated by $g_1$ and $g_2$ is a finite subgroup of $\operatorname{Aut}(V)$. Let $W_1$, $W_2$, $W_3$ be a $g_1$-, $g_2$-, $g_1g_2$-twisted generalized $V$-module, respectively. Let $\Y$ be a twisted intertwining operator of type ${W_3\choose W_1 W_2}$ satisfying the definition in \cite{DH} and \cite{D}.

Let $T_1=o(g_1)$, $T_2=\operatorname{lcm}(o(g_2),o(g_1g_2))$, and $T_3=\operatorname{lcm}(o(g_1),o(g_2),o(g_1g_2))$, where $o(g)$ is the order of a group element $g$.

\begin{thm}\label{main_result}
	Let $G$ be the subgroup of $\langle g_1,g_2\rangle\times\left(\Z/T_1\Z\oplus\Z/T_2\Z\right)$ generated by $(g_1,-1,0)$ and $(g_2,0,-1)$.  Then for any $k\in\frac{1}{T_1}\Z$, $l\in\frac{1}{T_2}\Z$, and $z_2\in\C^\times$, we have
\begin{align}
	&\sum_{(g,p_1,p_2)\in G}e^{(kp_1+lp_2)\cdot2\pi i}\cdot\sum_{n\in\N}{k\choose n}(-1)^nz_2^{n}\left\langle w_3', (Y_{W_3}^{g_1g_2})_{-n+l+k}(gu)\Y(w_1,z_2)w_2\right\rangle\nonumber\\
	&-\sum_{(g,p_1,p_2)\in G}e^{\left(kp_1+lp_2-\tfrac{k}{2}\right)\cdot2\pi i}e^{kl_0(z_2)}\cdot\sum_{n\in\N}{k\choose n}(-1)^nz_2^{-n}\langle w'_{3}, \mathcal{Y}(w_{1}, z_{2})(Y_{W_{2}}^{g_{2}})_{l+n}(gu)w_{2}\rangle\nonumber\\
	&-\sum_{(g,p_1,p_2)\in G}e^{(kp_1+lp_2)\cdot2\pi i}e^{l\cdot l_0(z_2)}\cdot\sum_{n\in\N}{l\choose n}z_2^{-n}\langle w'_{3}, \mathcal{Y}((Y_{W_{1}}^{g_{1}})_{n+k}(gu)w_{1}, z_{2})w_{2}\rangle=0.\nonumber
\end{align}
\end{thm}
\subsection{Main result 2: some vanished elements}\label{APP2222}
	Let $V$ be a vertex operator algrbra. Suppose that $W_i$ are $g_i$-twisted $V$-modules for $i=1,2,3,4$, respectively, where $g_i\in\operatorname{Aut}(V)$ and $g_4=g_1g_2g_3$. Suppose that $\Y_1$, $\Y_2$ are twisted intertwining operators (see this notion in \cite{DH}) of the types ${W_4\choose W_1 U_1}$, ${U_1\choose W_2 W_3}$, respectively, where $U_1$ is a $g_2g_3$-twisted $V$-module. Let $G=\langle g_1,g_2,g_3\rangle\leq\operatorname{Aut}(V)$. 
	
	Suppose that $G$ is a finite group. Then, we have the following theorem:
\begin{thm}
	There exist \begin{enumerate}
		\item a commutative $\C$-algebra $R_{\mathcal{B}^{\circ},2}$, and a finite ring extension $$R_{0,2}:=\C[\zeta_1^{\pm1},\zeta_2^{\pm1},(\zeta_1-\zeta_2)^{-1}]\subset R_{\mathcal{B}^{\circ},2},$$ (i.e., $R_{\mathcal{B}^{\circ},2}$ is finitely generated as $R_{0,2}$-module),
		\item a positive integer $N$, and an injective $\C$-algebra homomorphism\begin{align}
			\iota_{1,2}:\ \ R_{\mathcal{B}^{\circ},2}\rightarrow \C\left[X_1^{\nicefrac{\pm1}{N}}\right]\left(\left(X_2^{\nicefrac{1}{N}}\right)\right)\cap \C\left(\left(X_1^{-\nicefrac{1}{N}},X_2^{\nicefrac{1}{N}}\right)\right),\nonumber
		\end{align}satisfying (a) $\iota_{1,2}(\zeta_1^{\pm1})=X_1^{\pm1}$, $\iota_{1,2}(\zeta_2^{\pm1})=X_2^{\pm1}$, and $\iota_{1,2}((\zeta_1-\zeta_2)^{-1})=\sum_{n\in\N}X_1^{-n-1}X_2^n$, (b) for any $f\in R_{\mathcal{B}^{\circ},2}$, the series $\iota_{1,2}(f)|_{X_1^a=e^{al_0(z_1)},\ X_2^b=e^{bl_0(z_2)},\ a,b\in\tfrac{1}{N}\Z}$ is absolutely convergent in the region given by $|z_1|>|z_2|>0$,
	\end{enumerate} such that for any $K\in\N$ with\begin{align}
		K\geq2+2|G|-|G|\cdot\sum_{n=1}^4\frac{1}{o(g_n)},\nonumber
	\end{align} there exists $a_{k,K,l;j,g}\in R_{\mathcal{B}^{\circ},2}$, for $k,j\in\{0,1,2,\infty\}$, $l\in\Z$, and $g\in G$, satisfying\begin{enumerate}[(1)]
		\item if $k\neq j$, then $a_{k,K,l;j,g}=0$ for any $g\in G$, and $l<0$;\\
		 if $k=j$ and $g\notin G_k$, then $a_{k,K,l;j,g}=0$ for $l<0$;\\
		  if $k=j$ and $g\in G_k$, then $a_{k,K,l;j,g}=0$ for $l<-K$, where $G_k$ are cyclic subgroups of $G$ defined in \eqref{DEfgkgh} and copied here:\begin{align}
			G_0=\langle g_1g_2g_3(g_1g_2)^{-1}\rangle,\ G_1=\langle g_1\rangle,\ G_2=\langle g_1g_2g_1^{-1}\rangle,\ G_{\infty}=\langle g_4\rangle, \nonumber
		\end{align}
		\item $a_{k,K,-K;k,e}=1$,
		\item for any $u\in V$, $w_1\in W_1$, $w_2\in W_2$, $w_3\in W_3$, and $w_4\in W_4'$, the following equations hold:\begin{align}
			&o(g_1)\sum_{l\geq -K}\iota_{1,2}\left(a_{1,K,l;1,e}\right)\left\langle w_4',\Y_1(Y_{\frac{l}{o(g_1)},0}(u)w_1,X_1)\Y_2(w_2,X_2)w_3\right\rangle\nn
			&+\sum_{g\notin\langle g_1\rangle}\sum_{l\geq 0}\iota_{1,2}\left(a_{1,K,l;1,g}\right)\left\langle w_4',\Y_1(Y_{\frac{l}{o(g_1)},0}(gu)w_1,X_1)\Y_2(w_2,X_2)w_3\right\rangle\nn
			&+\sum_{g\in G}\sum_{l\geq 0}\iota_{1,2}(a_{1,K,l;2,g})\left\langle w_4',\Y_1(w_1,X_1)\Y_2\left(Y_{\frac{l}{o(g_2)},0}(g_1^{-1}gu)w_2,X_2\right)w_3\right\rangle\nn
			&+\sum_{g\in G}\sum_{l\geq 0}\iota_{1,2}(a_{1,K,l;0,g})\left\langle w_4',\Y_1(w_1,X_1)\Y_2(w_2,X_2)Y_{\frac{l}{o(g_3)},0}((g_1g_2)^{-1}gu)w_3\right\rangle\nonumber\\
			&-\sum_{g\in G}\sum_{l\geq 0}\iota_{1,2}\left(a_{1,K,l;\infty,g}\right)\left\langle w_4',Y_{-\frac{l}{o(g_4)},0}(g_4^{-1}gu)\Y_1(w_1,X_1)\Y_2(w_2,X_2)w_3\right\rangle\nn
			=&0,\nonumber\\
			&o(g_2)\sum_{l\geq -K}\iota_{1,2}\left(a_{2,K,l;2,e}\right)\left\langle w_4',\Y_1(w_1,X_1)\Y_2(Y_{\frac{l}{o(g_2)},0}(u)w_2,X_2)w_3\right\rangle\nn
			&+\sum_{g\notin\langle g_1g_2g_1^{-1}\rangle}\sum_{l\geq 0}\iota_{1,2}\left(a_{2,K,l;2,g}\right)\left\langle w_4',\Y_1(w_1,X_1)\Y_2(Y_{\frac{l}{o(g_2)},0}(g_1^{-1}gg_1u)w_2,X_2)w_3\right\rangle\nn
			&+\sum_{g\in G}\sum_{l\geq 0}\iota_{1,2}(a_{2,K,l;1,g})\left\langle w_4',\Y_1(Y_{\frac{l}{o(g_1)},0}(gg_1u)w_1,X_1)\Y_2\left(w_2,X_2\right)w_3\right\rangle\nn
			&+\sum_{g\in G}\sum_{l\geq 0}\iota_{1,2}(a_{2,K,l;0,g})\left\langle w_4',\Y_1(w_1,X_1)\Y_2(w_2,X_2)Y_{\frac{l}{o(g_3)},0}((g_1g_2)^{-1}gg_1u)w_3\right\rangle\nonumber\\
			&-\sum_{g\in G}\sum_{l\geq 0}\iota_{1,2}\left(a_{2,K,l;\infty,g}\right)\left\langle w_4',Y_{-\frac{l}{o(g_4)},0}(g_4^{-1}gg_1u)\Y_1(w_1,X_1)\Y_2(w_2,X_2)w_3\right\rangle\nn
			=&0,\nonumber\\
			&o(g_3)\sum_{l\geq -K}\iota_{1,2}\left(a_{0,K,l;0,e}\right)\left\langle w_4',\Y_1(w_1,X_1)\Y_2(w_2,X_2)Y_{\frac{l}{o(g_3)},0}(u)w_3\right\rangle\nn
			&+\sum_{g\notin\langle g_1g_2g_3(g_1g_2)^{-1}\rangle}\sum_{l\geq 0}\iota_{1,2}\left(a_{0,K,l;0,g}\right)\left\langle w_4',\Y_1(w_1,X_1)\Y_2(w_2,X_2)Y_{\frac{l}{o(g_3)},0}((g_1g_2)^{-1}gg_1g_2u)w_3\right\rangle\nn
			&+\sum_{g\in G}\sum_{l\geq 0}\iota_{1,2}(a_{0,K,l;1,g})\left\langle w_4',\Y_1(Y_{\frac{l}{o(g_1)},0}(gg_1g_2u)w_1,X_1)\Y_2(w_2,X_2)w_3\right\rangle\nonumber\\
			&+\sum_{g\in G}\sum_{l\geq 0}\iota_{1,2}(a_{0,K,l;2,g})\left\langle w_4',\Y_1(w_1,X_1)\Y_2\left(Y_{\frac{l}{o(g_2)},0}(g_1^{-1}gg_1g_2u)w_2,X_2\right)w_3\right\rangle\nn
			&-\sum_{g\in G}\sum_{l\geq 0}\iota_{1,2}\left(a_{0,K,l;\infty,g}\right)\left\langle w_4',Y_{-\frac{l}{o(g_4)},0}(g_4^{-1}gg_1g_2u)\Y_1(w_1,X_1)\Y_2(w_2,X_2)w_3\right\rangle\nn
			=&0,\nonumber\\
			&-o(g_4)\sum_{l\geq -K}\iota_{1,2}\left(a_{\infty,K,l;\infty,e}\right)\left\langle w_4',Y_{-\frac{l}{o(g_4)},0}(u)\Y_1(w_1,X_1)\Y_2(w_2,X_2)w_3\right\rangle\nn
			&-\sum_{g\notin\langle g_4\rangle}\sum_{l\geq 0}\iota_{1,2}\left(a_{\infty,K,l;\infty,g}\right)\left\langle w_4',Y_{-\frac{l}{o(g_4)},0}(g_4^{-1}gg_4u)\Y_1(w_1,X_1)\Y_2(w_2,X_2)w_3\right\rangle\nn
			&+\sum_{g\in G}\sum_{l\geq 0}\iota_{1,2}\left(a_{\infty,K,l;1,g}\right)\left\langle w_4',\Y_1(Y_{\frac{l}{o(g_1)},0}(gg_4u)w_1,X_1)\Y_2(w_2,X_2)w_3\right\rangle\nn
			&+\sum_{g\in G}\sum_{l\geq 0}\iota_{1,2}(a_{\infty,K,l;2,g})\left\langle w_4',\Y_1(w_1,X_1)\Y_2\left(Y_{\frac{l}{o(g_2)},0}(g_1^{-1}gg_4u)w_2,X_2\right)w_3\right\rangle\nn
			&+\sum_{g\in G}\sum_{l\geq 0}\iota_{1,2}(a_{\infty,K,l;0,g})\left\langle w_4',\Y_1(w_1,X_1)\Y_2(w_2,X_2)Y_{\frac{l}{o(g_3)},0}((g_1g_2)^{-1}gg_4u)w_3\right\rangle\nonumber\\
			=&0.\nonumber
		\end{align}
	\end{enumerate}
\end{thm}
\subsection{Background}
The notion of intertwining operator is crucial in the tenser category theory of representation theory of VOAs and therefore in the two-dimensional conformal field theory. Intertwining operator among triples of modules for a VOA is defined by Frenkel, Huang, and Lepowsky in \cite{FHL} using the following Jacobi identity: \begin{align}
				&x_0^{-1}\delta\left(\frac{x_1-x_2}{x_0}\right)Y_{W_3}\left(u,x_1\right)\Y\left(v,x_2\right)-x_0^{-1}\delta\left(\frac{-x_2+x_1}{x_0}\right)\Y\left(v,x_2\right)Y_{W_2}\left(u,x_1\right)\nonumber\\
				&\qquad\qquad=x_2^{-1}\delta\left(\frac{x_1-x_0}{x_2}\right)\Y\left(Y_{W_1}\left(u,x_0\right)v,x_2\right),\label{1.1}
\end{align}where $W_1$, $W_2$, $W_3$ are modules for a VOA, and $\Y$ is an intertwining operator of type ${W_3\choose W_1W_2}$. The Jacobi identity \eqref{1.1} can be viewed as a generalization of the Jacobi identity axiom for VOAs and modules for a VOA (introduced in \cite{FLM} and \cite{FHL}), in the sense that a VOA can be viewed as a module for itself. In a series of works \cite{HLZ1}-\cite{HLZ8} by Huang, Lepowsky, and Zhang, the notion of intertwining operator among triples of generalized (i.e. logarithmic) modules for a conformal (or Möbius) vertex algebra was also defined using \eqref{1.1} in a more general setting.

In orbifold conformal field theory, people have been studying twisted modules for VOAs. To develop the tensor category theory for twisted modules and to eventually construct orbifold conformal field theories, it is natual to generalize the notion of intertwining operator among triples of (untwisted) modules for a VOA to the twisted case. In other words, developing the notion of intertwining operators among triples of twisted modules for a VOA\textemdash what we call \textbf{twisted intertwining operators} throughout this paper\textemdash is natural and important.

Twisted intertwining operators among twisted modules associated to commuting finite-order automorphisms appeared implicitly in the work \cite{FFR} of Feingold, Frenkel and Ries and were introduced explicitly by Xu in \cite{Xu} in terms of a generalization of the Jacobi identity for twisted modules. Xu’s Jacobi identity was formulated in the setting of modules twisted by automorphisms in a {\it finite abelian group}, which cannot naturally extend to the case where the twisted modules are twisted by \textit{non-commuting automorphisms}.

In \cite{DH}, Huang and the author have introduced the most general notion of twisted intertwining operator. This definition is general enough for studying the nonabelian orbifold conformal field theory, i.e., the case where twisted modules are twisted by not necessarily commuting automorphisms. However, the definition of twisted intertwining operator in \cite{DH} does not involve a Jacobi identity or any variation of it. Instead, a `duality axiom' is used. The duality axiom is a complex-analytic statement. Roughly speaking, it says that the three series \eqref{int-prod}, \eqref{int-rev-prod}, and \eqref{int-iter} are absolutely convergent in certain different regions, respectively, to a common multivalued analytic function on $F_2(\C^\times)$ (see \eqref{config}), in an explict way.

Using the definition of twisted intertwining operator in \cite{DH}, properties have been proved and important tools have been developed in \cite{DH}. Using the results in \cite{DH} and other results proved in \cite{D}, the author has proved the associativity of twisted intertwining operator in \cite{D} under certain complex-analytic assumptions. The major assumption is \textit{the convergence and extension property of product of twisted intertwining operators}.

The absence of a Jacobi identity for twisted intertwining operators brings certain difficulties for further development of orbifold conformal field theory. In the untwisted case, using the regular singular differential equation theory, Huang proved that the convergence and extension property of product of twisted intertwining operators hold for intertwining operator among three $C_1$-cofinite modules in \cite{H-diff-eqn}. Using Jacobi identity, Huang proved that the $C_1$-cofiniteness condition leads to a finitely-generated module over a commuting Noetherian ring, which is a key step of Huang's proof. To generalize Huang's proof to the twisted case, one would naturally think that a Jacobi identity for twisted intertwining operator is needed. This thought is the original motivation of this work and leads to the result in Section \ref{APP111}. 

However, once the result in Section \ref{APP111} is obtained, it is clear that this identity is not as strong as expected. First, although when the group $\langle g_1,g_2\rangle$ in Theorem \ref{main_result} is finite and abelian, this identity reduces to the Jacobi identity that is used in Xu's definition of twisted intertwining operator in \cite{Xu}, and therefore should be strong enough to study twisted intertwining operators, when the group $\langle g_1,g_2\rangle$ is not abelian, this identity is \textbf{strictly weaker} that the duality of a twisted intertwining operator. This fact is essencially because certain families of rational functions on a finite-sheeted branched covering space of $\Chat$ are much more than functions that have a closed form (an easy algrbric expression). In general, these rational functions on a finite-sheeted branched covering space of $\Chat$ forms a finite ring extention of a (Noetherian) ring of certain rational functions on the base space $\Chat$. Second, Theorem \ref{main_result} also cannot derive the result in Section \ref{APP2222}, which is needed to generalize the result in \cite{H-diff-eqn}, i.e. the convergence and extension property of product of intertwining operators, to the twisted case.

In \cite{H-diff-eqn}, Huang proved that under certain natural condition, products of intertwining operators among $C_1$-cofinite modules satisfy the convergence and extension property. As a result, a natural structure of braided tensor category can be obtained on the category of $V$-modules.

Conjectured by Huang in \cite{H-problems}, when $G\leq\operatorname{Aut}(V)$ is finite, the category of $g$-twisted $V$-modules for all $g\in G$ forms a $G$-crossed braided tensor category in the sense of Turaev \cite{Yura}. If one can prove the convergence and extension property of product of twisted intertwining operators under certain natural condition, one can use the result in \cite{D}, i.e. the associativity of twisted intertwining operators, to prove (not freely) Huang's conjecture about the structure of $G$-crossed braided tensor category on the category of $g$-twisted $V$-modules for all $g\in G$.

In \cite{DanTan1}, by generalizing the regular singular differential equation methodology to the twisted case, Tan proved the convergence and extension property of product of twisted intertwining operators when the group $G$ is finite and abelian. To do such a generalization in the case where $G$ is finite but \textbf{nonabelian}, the result in Section \ref{APP2222} in this work is the first thing that is needed.

\section{Riemann sphere with $N+2$ punctures}\label{213ffjhChapter}
Throughout this section, let $N\in\Z_+$, and $\zeta_1,\ldots,\zeta_N\in\C$ such that $\zeta_i\neq\zeta_j$ if $i\neq j$. Let $\zeta=(\zeta_1,\ldots,\zeta_N)\in\C^N$. For any $t=(t_1,\ldots,t_N)\in\Chat^N$, let\begin{align}&X_t=\{0,t_1,\ldots,t_N,\infty\}\subset\Chat.\nonumber
\end{align}  
\subsection{Fundamental Group(oid)}
\subsubsection{Isomorphisms between $\pi_1(\Chat\setminus X_\zeta,z_1)$}
We know that for different choices of $\zeta$ and the base point $z_1\in\Chat\setminus X_\zeta$, the fundamental group $\pi_1\left(\Chat\setminus X_\zeta,z_1\right)$ is always isomorphic to the free group generated by $N+1$ free generators. Now we fix a choice of isomorphisms of these fundamental groups so that we can work on them consistantly and compare elements in different fundamental groups.

 Consider the configuration space\begin{align}
&F_{N+1}(\C^\times)\!=\!\{(a_1,\ldots,a_{N+1})\in(\C^\times)^{N+1}\ |\nn
&\qquad\qquad\qquad\qquad a_i\neq a_j, \text{ for }i,j=1,\ldots,N+1, \text{ with }i\neq j\}.\label{config}
\end{align}For $M\in\N$, let $F_{M,N}^0(\C^\times)$ to be the topological space which set-theoretically is equal to $F_{M+N}(\C^\times)$. But the topology is given by cutting $F_{M+N}(\C^\times)$ along the lines cutting the space along \begin{itemize}
	\item $a_m\in\R_+$, for $m=1,\ldots,N+M$;
	\item $a_i\in a_j+\R_+$, for $i,j=1,\ldots,N$ with $i<j$,
	\item $a_k\in a_l+\R_+$, for $k=N+1,\ldots,N+M$, $l=1,\ldots,N$,
\end{itemize} These lines are attached to the upper half $a_i$-, $(a_j-a_i)$-, $(a_l-a_k)$-planes for $m=1,\ldots,N+M$, $i,j=1,\ldots,N+1$ with $i<j$, $k=N+1,\ldots,N+M$, and $l=1,\ldots,N$. More explictly, the collection of open sets of $F_{M,N}^0(\C^\times)$ is the minimal collection which satisfies the open sets axioms and contains\begin{itemize}
	\item open sets of $F_{N+M}(\C^\times)$ in the standard metric space topology,
	\item the sets $\{(a_1,\ldots,a_{N+M})\in F_{N+M}(\C^\times)|\Re(a_m)>0,\ \Im(a_m)\geq0\}$, for $m=1,\ldots,N+M$;
	\item the sets $\{(a_1,\ldots,a_{N+1})\in F_{N+1}(\C^\times)|\Re(a_j-a_i)>0,\ \Im(a_1-a_2)\geq0\}$, for $i,j=1,\ldots,N$ with $i<j$,
	\item the sets $\{(a_1,\ldots,a_{N+1})\in F_{N+1}(\C^\times)|\Re(a_l-a_k)>0,\ \Im(a_l-a_k)\geq0\}$, for $k=N+1,\ldots,N+M$, and $l=1,\ldots,N$.
\end{itemize}These cuttings make the space $F_{M,N}^0(\C^\times)$ simply connected. 

For the rest of this section, let $M=1$.

 Let $\gamma:[0,1]:\rightarrow F_{N+1}(\C^\times)$ be a continuous path. Write $$
 \gamma(0)=(\alpha_0,w_0),\ \gamma(1)=(\alpha_1,w_1),\text{ where }\alpha_0,\alpha_1\in F_N(\C^\times),\ w_0,w_1\in\C.
 $$

 For $j=1,\ldots,N+1$, let $\operatorname{proj}_j(a_1,\ldots,a_{N+1})=a_j$ be the projection map. We claim that there exist $k\in\Z_+$, $u_1',\ldots,u_k'\in F_{N+1}(\C^\times)$, and continuous paths $\xi_0,\ldots,\xi_k: [0,1]\rightarrow F_{N+1}(\C^\times)$, such that \begin{itemize}
	\item $\xi_j$ is the line segment from $u_j'$ to $u_{j+1}'$ for $j=0,\ldots,k$ (here for simplicity, we write $u_0'=\gamma(0)$ and $u_{k+1}'=\gamma(1)$),
	\item $\operatorname{proj}_{m}\circ \xi_j$ is constant for any $j=0,\ldots,k$, $m=1,\ldots,N+1$, with $j\not\equiv m$ (mod $N+1$),
	\item The path $\gamma$ is end-points-fixing homotopic to the path $\xi_0\cdot\xi_1\cdot\cdots\cdot\xi_k$, that is,\begin{align}
		[0,1]\ni t\mapsto \xi_j\big((k+1)t\big),\ \ \text{where j satisfies }t\in\left[\nicefrac{j}{k+1},\nicefrac{j+1}{k+1}\right].\label{connectingpath}
	\end{align}
 \end{itemize}

 Write $u_j=(u_{j,1},\ldots,u_{j,N})$ for $j=1,\ldots,k$.  Let $$
 B_j:\ \ \pi_1(F_{N+1}(\C^\times),u_{j,N+1}')\rightarrow \pi_1(F_{N+1}(\C^\times),u_{j+1,N+1}')$$ be the group isomorphism induced by the path $\xi_j$ for $j=0,\ldots,k$.

For $j=0,\ldots,k$ with $j\equiv 0$ (mod $N+1$), since $\operatorname{proj}_{i}\circ\xi_j$ is constant for $i=1,\ldots,N$, we know that $u_{j,i}=u_{j+1,i}$ for $i=1,\ldots,N$. Thus, $\operatorname{proj}_{N+1}\circ \xi_j$ is the line segment connecting $u_{j,N+1}$ and $u_{j+1,N+1}$. The whole line segment is contained in $\Chat\setminus X_{u_j}$. This line segment, as a continuous path, induces a group isomorphism $$
 f_j:\ \ \pi_1(\Chat\setminus X_{u_j},u_{j,N+1})\rightarrow \pi_1(M\setminus X_{u_j},u_{j+1,N+1})=\pi_1(M\setminus X_{u_{j+1}},u_{j+1,N+1}).$$

Let $m\in\{1,\ldots,N\}$. For $j=0,\ldots,k$ with $j\equiv m$ (mod $N+1$), since $\operatorname{proj}_{i}\circ\xi_j$ is conatant for any $i=1,\ldots,N+1$ with $i\neq m$, we know that $u_{j,i}=u_{j+1,i}$ for any $i=1,\ldots,N+1$ with $i\neq m$. Consider the commutative diagram 
\begin{equation}
\begin{tikzcd}\label{pipi1}
	{\pi_1(\Chat\setminus X_{u_j},u_{j,N+1})} & {\pi_1(\Chat\setminus X_{u_{j+1}},u_{j+1,N+1})} \\
	{\pi_1(F_{N+1}(\C^\times), u_j')} & {\pi_1(F_{N+1}(\C^\times), u'_{j+1})}
	\arrow["{\exists!\ f_j}"', dashed, from=1-1, to=1-2]
	\arrow["A_j",  hook, from=1-1, to=2-1]
	\arrow["A_{j+1}"',  hook, from=1-2, to=2-2]
	\arrow["\substack{B_j\vspace{-0.3em}\\\ \\\vspace{-0.8em}\cong}", from=2-1, to=2-2]
\end{tikzcd}
 \end{equation}
where $A_j$ and $A_{j+1}$ are the group homomorphisms induced by the embeddings $a\mapsto(u_j,a)$ and $a\mapsto(u_{j+1},a)$. By using the perspective that $\pi_1(F_{N+1}(\C^\times))\cong PB_{N+2}$ (the $(N+2)$-th pure braid group), it can be seen that the maps $A_j$ and $A_{j+1}$ are injective. Since $\operatorname{proj}_m\circ\xi_j$ is the line segment $L_j$ connecting $u_{j,m}$ and $u_{j+1,m}$, we know that the space $M\setminus X_{u_j}$ is homotopic to the space $M\setminus(L_j\cup\{0,u_{j,1},\ldots,u_{j,m-1},u_{j,m+1},\ldots,u_{j,N},\infty\})$. Also, $u_{j,N+1}=u_{j+1,N+1}\notin L_j$ because $\operatorname{im}(\xi_j)$ is contained in $F_{N+1}(\C^\times)$. Therefore, for any element in $\pi_1(M\setminus X_{u_j},u_{j,N+1})$, we can always find a representative loop $\alpha$ whose image does not intersect with $L_j$. It is clear that for such a loop $\alpha$, we have $B_jA_j([\alpha])\in\operatorname{im}(A_{j+1})$. Therefore, there uniquely exists a map $f_j$ such that diagram \eqref{pipi1} commutes. Moreover, by consider the opposite path of $\xi_j$, we know that $f_j$ is an isomorphism.

Finally, we have the following chain of isomorphisms:\[\begin{tikzcd}
	{\pi_1(\Chat\setminus X_{\alpha_0},w_0)} & {\pi_1(\Chat\setminus X_{u_1},u_1')} & \cdots & {\pi_1(\Chat\setminus X_{\alpha_1},w_1)}
	\arrow["{f_0}", from=1-1, to=1-2]
	\arrow["{f_1}", from=1-2, to=1-3]
	\arrow["{f_k}", from=1-3, to=1-4]
\end{tikzcd}\]
Define $$\Phi_{\gamma(1),\gamma(0),\gamma}=f_k\circ\cdots\circ f_0.$$

For $j=0,\ldots,k$ with $j\equiv 0$ (mod $N+1$), the diagram \ref{pipi1} also commutes. Therefore, we have \begin{equation}
	\begin{tikzcd}
	{\pi_1(M\setminus X_{\alpha_0},w_0)} & \bullet & \cdots & \bullet & {\pi_1(M\setminus X_{\alpha_1},w_1)} \\
	{{\pi_1(F_{N+1}(\C^\times),\gamma(0))}} & \bullet & \cdots & \bullet & {{\pi_1(F_{N+1}(\C^\times), \gamma(1))}}
	\arrow["{f_0}", from=1-1, to=1-2]
	\arrow["{A_{\gamma(0)}}"', from=1-1, to=2-1]
	\arrow["\circlearrowleft"{pos=0.4}, shift right=3, draw=none, from=1-1, to=2-2]
	\arrow["{f_1}", from=1-2, to=1-3]
	\arrow["{A_1}"', from=1-2, to=2-2]
	\arrow["\circlearrowleft", shift right=3, draw=none, from=1-2, to=2-3]
	\arrow["{f_k}", from=1-4, to=1-5]
	\arrow["{A_k}"', from=1-4, to=2-4]
	\arrow["\circlearrowleft"{description}, draw=none, from=1-4, to=2-5]
	\arrow["{A_{\gamma(1)}}", from=1-5, to=2-5]
	\arrow["{B_0}"', from=2-1, to=2-2]
	\arrow["{B_1}"', from=2-2, to=2-3]
	\arrow["{B_k}"', from=2-4, to=2-5]
\end{tikzcd}
\end{equation}
The map $B=B_k\circ\cdots \circ B_0$ is only dependent on the end-points-fixing homotopy class of $\xi_0\cdot\xi_1\cdots\xi_k$ (recall \eqref{connectingpath}), which is equal to $[\gamma]$. Therefore, the map $\Phi_{\gamma(1),\gamma(0),\gamma}$ is independent on the choice of $u_i'$, and $\xi_j$ for $i=1,\ldots,k$, and $j=0,\ldots,k$, and depends only on the end-points-fixing homotopy class of $\gamma$.

Suppose $\gamma,\gamma':[0,1]\rightarrow F_{N+1}(\C^\times)$ are two continuous paths such that $\gamma(1)=\gamma'(0)$. We have$$
\Phi_{\gamma'(1),\gamma'(0),\gamma'}\circ\Phi_{\gamma(1),\gamma(0),\gamma}=\Phi_{\gamma'(1),\gamma(0),\gamma\cdot\gamma'},
$$and\begin{align}
	\Phi_{\gamma(1),\gamma(0),\gamma}^{-1}=\Phi_{\gamma(0),\gamma(1),\gamma^{-1}}.\nonumber
\end{align}

Let $q_0=(-2N-1,-2N+1\ldots,-3,-1)$ and $X'=\{0,-2N-1,-2N+1\ldots,-3,\infty\}$. Write $q=(\zeta,z_1)\in F_{N+1}(\C^\times)$. Choose a path $\theta_{q,q_0}$ starting at $q$ and ending at $q_0$ which is continuous in $F_{1,N}^0(\C^\times)$. By the simple connectivity of $F_{1,N}^0(\C^\times)$, such a path is homotopically unique. Define\begin{align}
	\Phi_{q_0,q}=\Phi_{q_0,q,\theta_{q,q_0}}.\nonumber
\end{align}

For any $q, q'\in F_{N+1}(\C^\times)$, we define $$\Phi_{q',q}=\Phi_{q_0,q'}^{-1}\circ\Phi_{q_0,q}.$$ It is clearly that \begin{itemize}
	\item $\Phi_{q,q}=\operatorname{id}$, for $q\in F_{N+1}(\C^\times)$,
	\item $\Phi_{p,q}=\Phi_{q,p}^{-1}$, for $p,q\in F_{N+1}(\C^\times)$,
	\item $\Phi_{r,q}\Phi_{q,p}=\Phi_{r,p}$, for $p,q,r\in F_{N+1}(\C^\times)$.
\end{itemize}

For $k=1,\ldots,N$, we define $\gamma_k'$ to be the element in $\pi_1(\Chat\setminus X', -1)$ represented by the loop
\[
[0,3]\ni t\mapsto
\begin{cases}
-k-N-\frac{3}{2}+\left(k+N+\frac{1}{2}\right)e^{\pi it}, & 0\leq t\leq 1,\\
-2k-2N-3+e^{-\pi i(t-1)}, & 1\leq t\leq 2,\\
-k-N-\frac{5}{2}+\left(k+N+\frac{3}{2}\right)e^{\pi i-\pi i(t-2)}, & 2\leq t\leq 3.
\end{cases}
\]
We define $\gamma_{N+1}'$ to be the element in $\pi_1(\Chat\setminus X, -1)$ represented by the loop $$[0,1]\ni t\mapsto e^{\pi i-2\pi it}.$$ Define\begin{align}
	[\gamma_j]=\Phi_{(\zeta,z_1),q_0}([\gamma_j'])\in\pi_1(\Chat\setminus X_\zeta,z_1),\ \text{ for }j=1,\ldots,N+1.\label{GammaKdef}
\end{align}We know that $\gamma_j$ is implicitly dependent on $(\zeta,z_1)\in F_{N+1}(\C^\times)$.
\subsubsection{A semi-direct product structure on $\pi_1(F_{N+1}(\C^\times),\zeta)$}
For $t=(t_1,\ldots,t_N)\in\C^N$, Let \begin{align}
	M(t)=1+\sum_{k=1}^N|t_k|.\nonumber
\end{align}
Consider the projection $\pi_N: F_{N+1}(\C^\times)\rightarrow F_N(\C^\times)$, $(a_1,\ldots,a_{N+1})\mapsto(a_1,\ldots,a_{N})$, and the injection $I_\zeta:\ \Chat\setminus X_\zeta\rightarrow F_{N+1}(\C^\times)$, $z_1\rightarrow(\zeta,z_1)$, which induces two homomorphism of fundamental groups\begin{align}
	&(\pi_N)_\#: \pi_1\left(F_{N+1}(\C^\times),(\zeta,-M(\zeta))\right)\rightarrow \pi_1\left(F_N(\C^\times),\zeta\right),\\
	&(I_\zeta)_\#: \pi_1\left(\Chat\setminus X_\zeta,-M(\zeta)\right)\rightarrow \pi_1\left(F_{N+1}(\C^\times),(\zeta,-M(\zeta))\right).
\end{align}We have the following short exact sequence:\begin{align}
	1\rightarrow \pi_1\left(\Chat\setminus X_\zeta,-M(\zeta)\right) \overset{(I_\zeta)_\#}{\rightarrow} \pi_1\left(F_{N+1}(\C^\times),(\zeta,-M(\zeta))\right) \overset{(\pi_N)_\#}{\rightarrow} \pi_1\left(F_N(\C^\times),\zeta\right) \rightarrow 1.\label{shortexact}
\end{align}It is exact because $\Chat\setminus X_\zeta\rightarrow F_{N+1}(\C^\times)\overset{\pi_N}{\rightarrow} F_N(\C^\times)$ is a fiber bundle. By taking the long exact sequence of homotopy groups, we get
\begin{align}
	&\cdots\rightarrow\pi_2(F_N(\C^\times),\zeta)\rightarrow\pi_1(X_\zeta,-M(\zeta))\rightarrow\pi_1\left(F_{N+1}(\C^\times),(\zeta,-M(\zeta))\right)\nn
	&\qquad \rightarrow\pi_1\left(F_N(\C^\times),\zeta\right)\rightarrow\pi_0(X_\zeta).
\end{align}Since $\pi_0(X_\zeta)$ and $\pi_2(F_N(\C^\times),\zeta)$ are both trivial, we know that \eqref{shortexact} is exact. By considering the global section \begin{eqnarray}
	e:\ F_{N}(\C^\times)&\rightarrow& F_{N+1}(\C^\times)\nn
	\zeta&\mapsto&(\zeta,-M(\zeta)),\nonumber
\end{eqnarray}we know that the short exact squence \eqref{shortexact} splits. Namely, we have\begin{align}
	\pi_1\left(F_{N+1}(\C^\times),(\zeta,-M(\zeta))\right)\cong\pi_1\left(\Chat\setminus X_\zeta,-M(\zeta)\right)\rtimes_{\varphi_\zeta}\pi_1\left(F_N(\C^\times),\zeta\right),
\end{align}where\begin{eqnarray}
	\varphi_\zeta:\ \pi_1\left(F_N(\C^\times),\zeta\right)&\rightarrow&\operatorname{Aut}\left(\pi_1\left(\Chat\setminus X_\zeta,-M(\zeta)\right)\right)\nn
	{[\alpha]}&\mapsto&\Big[[\gamma]\mapsto(I_\zeta)_{\#}^{-1}\big([e\circ\alpha]^{-1}\cdot(I_\zeta)_{\#}([\gamma])\cdot[e\circ\alpha]\big)\Big]\label{griou3panyti}
\end{eqnarray}is a group anti-homomorphism, where $e\circ\alpha$ is the path $[0,1]\ni t\mapsto\big(\alpha(t),-M(\alpha(t))\big)$. We know that \begin{align}
	\varphi_\zeta([\alpha])=\Phi_{(\zeta,-M(\zeta)),(\zeta,-M(\zeta)),e\circ\alpha}.\label{bh00975}
\end{align}

There is another perspective about this action. Let $[\alpha]\in\pi_1\left(F_N(\C^\times),\zeta\right)$, and $[\gamma]\in\pi_1\left(\Chat\setminus X_\zeta,-M(\zeta)\right)$, where $\alpha:[0,1]\rightarrow F_N(\C^\times)$, and $\gamma:[0,1]\rightarrow\Chat\setminus X_\zeta$ are continuous paths. Consider the pull back of $\pi_N: F_{N+1}(\C^\times)\rightarrow F_{N}(\C^\times)$, $(a_1,\ldots,a_{N+1})\mapsto(a_1,\ldots,a_N)$ along the path $\alpha: [0,1]\rightarrow F_{N}(\C^\times)$. What we got is a fiber bundle over $[0,1]$, which is trivial. Taking a trivialization map $H$ as the following:\begin{eqnarray}\label{cvghjnbvfghnbvfg2}
\begin{tikzcd}
	{[0,1]\times(\Chat\setminus X_\zeta)} & {\alpha^*(F_{N+1}(\C^\times))} & {F_{N+1}(\C^\times)} \\
	& {[0,1]} & {F_{N}(\C^\times)}
	\arrow["H"', from=1-1, to=1-2]
	\arrow[from=1-1, to=2-2]
	\arrow[from=1-2, to=1-3]
	\arrow["{\alpha^*\pi_N}"', from=1-2, to=2-2]
	\arrow["{\pi_N}", from=1-3, to=2-3]
	\arrow["\alpha"', from=2-2, to=2-3]
\end{tikzcd}
\end{eqnarray}where $H$ satisfies $H(0,z)=(\zeta,z)\in F_{N+1}(\C^\times)$, and $H(t,-M(\zeta))=-M(\alpha(t))$, $t\in[0,1]$. For $t\in[0,1]$, define $h_t:\Chat\setminus X_\zeta\rightarrow\Chat\setminus X_{\alpha(t)}$, $z\mapsto H(t,z)$. The map $h_t$ smoothly extends to map $\Chat\rightarrow\Chat$ satisfying $(h_t(\zeta_1),\ldots,h_t(\zeta_N))=\alpha(t)\in\C^N$. We shall prove that \begin{align}
	&\varphi_\zeta([\alpha])([\gamma])=[h_1\circ\gamma],\nn
	&\varphi_\zeta([\alpha]^{-1})([\gamma])=[h_1^{-1}\circ\gamma]\label{18dhjv}
\end{align}It is equivalent to prove \begin{align}
	(I_\zeta)_{\#}([\gamma])\cdot[e\circ\alpha]\cdot(I_\zeta)_{\#}([h_1\circ\gamma])^{-1}\cdot[e\circ\alpha]^{-1}.\label{cvghjbkio1}
\end{align}is null homotopic. Using $h_t$, we can construct the map\begin{eqnarray}
	K:\ \ [0,1]\times[0,1]&\rightarrow& F_{N+1}(\C^\times)\nn
	(s,t)&\mapsto&(\alpha(t),h_t(\gamma(s))),\nonumber
\end{eqnarray}which is schetched by the following picture:
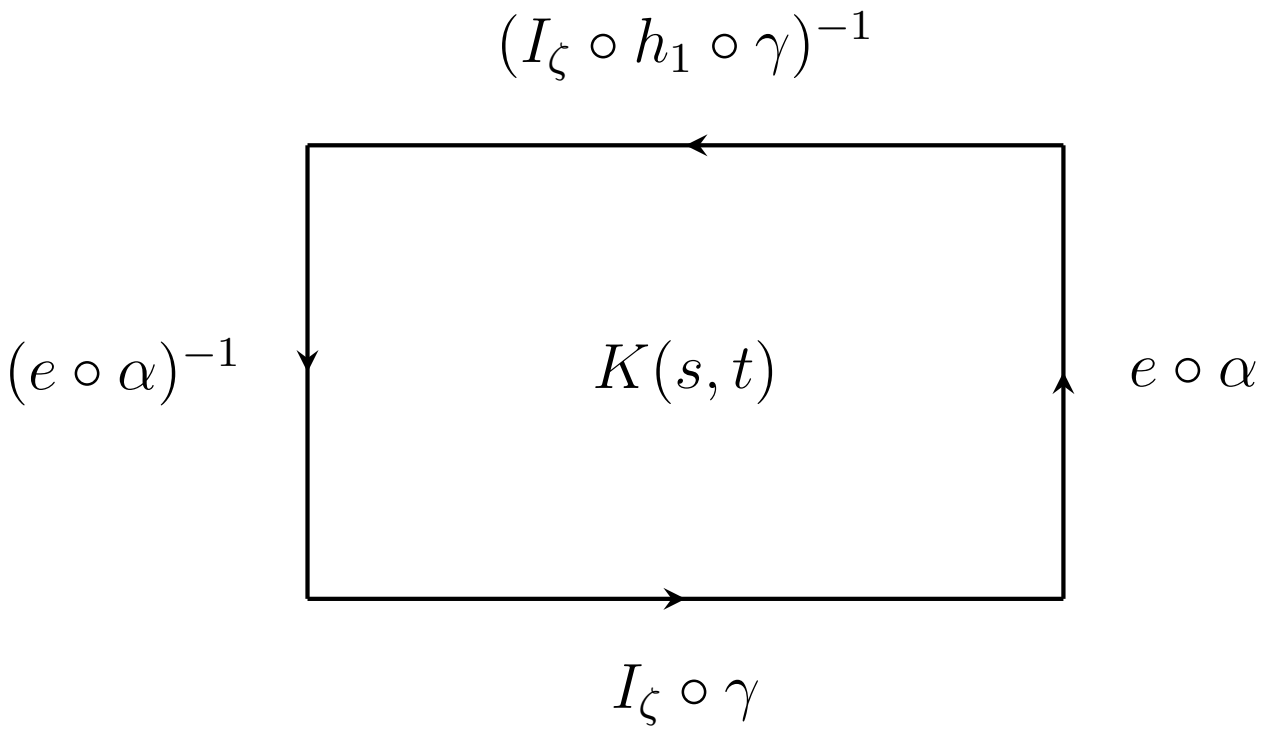
\usetikzlibrary{decorations.markings}

\begin{center}
\begin{tikzpicture}[
    thick,
    mid arrow/.style={
        postaction={decorate},
        decoration={
            markings,
            mark=at position 0.5 with {\arrow{stealth}}
        }
    }
]
    \draw[mid arrow] (0,0) -- (5,0)
        node[midway, below=8pt] {$I_\zeta\circ\gamma$};

    \draw[mid arrow] (5,0) -- (5,3)
        node[midway, right=8pt] {$e\circ\alpha$};

    \draw[mid arrow] (5,3) -- (0,3)
        node[midway, above=8pt]
        {$(I_\zeta\circ h_1\circ\gamma)^{-1}$};

    \draw[mid arrow] (0,3) -- (0,0)
        node[midway, left=8pt] {$(e\circ\alpha)^{-1}$};

    \node at (2.5,1.5) {$K(s,t)$};
\end{tikzpicture}
\end{center}
Therefore, we know that \eqref{cvghjbkio1} is indeed null homotopic.

\subsection{Covering spaces}
In this section, we are going to construct a covering space of $\widehat{\C}\setminus X$ associated to the data $(X,G,\psi_{q})$, where:\begin{itemize}
	\item $G$ is a finite group;
	\item $\psi_{q}$ is a family of group anti-homomorphism parameterized by $q=(\xi_1,\ldots,\xi_N,z_1)\in F_{N+1}(\C^\times)$ (recall \eqref{config}):\begin{align}
		\psi_{q}: \pi_1\left(\widehat{\C}\setminus X_{(\xi_1,\ldots,\xi_N)},z_1\right)\longrightarrow G,\label{dadadadada}
	\end{align}
	satisfying that for any $q,q'\in F_{N+1}(\C^\times)$, we have \begin{align}
	\psi_{q}\circ\Phi_{q,q'}=\psi_{q'}.\label{qandq'}
	\end{align}
\end{itemize}The group anti-homomorphism $\psi_{q}$ induces a right $\pi_1\left(\widehat{\C}\setminus X_{(\xi_1,\ldots,\xi_N)},z_1\right)$-action on $G$ defined by\begin{align}
	\gamma.g=\psi_{q}(\gamma)g,\ \text{ for any } \gamma\in \pi_1\left(\widehat{\C}\setminus X_{(\xi_1,\ldots,\xi_N)},z_1\right), g\in G.\label{actionoffundamentalgroup}
\end{align}

For $k=1,\ldots,N+1$, we define the group element $g_k\in G$ as the following:
\begin{align}
	g_k=\psi_{(\zeta,z_1)}(\gamma_k).\label{GKdef}
\end{align}By \eqref{qandq'}, we know that $g_k$ is independent on the choice of $(\zeta,z_1)$ one uses in \eqref{GKdef}.

From the theory of covering spaces, We have a functor parameterized by $q=(\zeta,z_1)$ contained in the space \eqref{config}:
\begin{align}
	\mathcal{F}_{(\zeta,z_1)}:\operatorname{Cov}(\widehat{\C}\setminus X_{\zeta})\longrightarrow \underline{\text{Right }\pi_1(\widehat{\C}\setminus X_{\zeta},z_1)\text{-Set}},\label{equivalence1}
\end{align}
which is an equivalence from the category of covering spaces of $\widehat{\C}\setminus X_{\zeta}$, denoted by $\operatorname{Cov}(\widehat{\C}\setminus X_{\zeta})$, to the category of right $\pi_1(\widehat{\C}\setminus X_{\zeta},z_1)$-Sets, denoted by $\underline{\text{Right }\pi_1(\widehat{\C}\setminus X_{\zeta},z_1)\text{-Set}}$.

There is a more subtle version of \eqref{equivalence1}. Let $G$ be a topological group and $B$ be a topological space (equipped with the trivial $G$-action). Recall that a principal $G$-bundle over $B$ is a pair $(P,\pi)$, where $P$ is a topological space with a continuous right $G$-action, and $\pi:P\rightarrow B$ is a continuous $G$-map satisfying the local triviality condition (More correctly, the open cover of $B$ and the trivialization isomorphisms in the statement of the local triviality condition should be a part of the data). We also have the notion of a \textit{pointed} principal $G$-bundle over a pointed topogical space, where $P$ and $B$ are pointed spaces, and $\pi$ should be base-point-preserving.

Suppose $G$ that is discrete. Then, a principal $G$-bundle over $B$ must be a (not-necessarily-connected) covering space of $B$. Also, a connected principal $G$-bundle over $B$ is the same thing as a connected regular covering space of $B$ with $G^{op}$ as the group of deck transformations.

We denote the category of the principal $G$-bundles over $B$ by $\mathcal{P}_G(B)$ and the isomorphism class of the principal $G$-bundles over $B$ by $P_G(B)$. We also denote the category of the pointed principal $G$-bundles over $(B,b_0)$ by $\mathcal{P}_{G,*}(B,b_0)$ and the isomorphism class of the principal $G$-bundles over $B$ by $P_{G,*}(B,b_0)$. 

\begin{thm}\label{Gbundlethm}
	Let $G$ be a discrete group. Suppose that $B$ is a topological space whose universal cover $\widetilde{B}$ exists. Let $b_0\in B$. Then there is a bijection:\begin{align}
		\mathcal{F}_{G,B,b_0}:\ \ P_{G,*}(B,b_0)\rightarrow\operatorname{Hom}\left(\pi_1(B,b_0),G^{\operatorname{op}}\right)
	\end{align}Moreover, this map is functorial in $B$ in the following sense: if $(B_1,x)$ and $(B_2,y)$ are two pointed topological spaces that both admit a universal cover, and $f:(B_1,x)\rightarrow (B_2,y)$ is a base-point-preserving continuous map, then\begin{align}
	\operatorname{Hom}\left(f_\#,G^{\operatorname{op}}\right)\circ \mathcal{F}_{G,B_2,y}=\mathcal{F}_{G,B_1,x}\circ f^*,\label{sajhvbc}
	\end{align}	where $f_\#:\pi_1(B_1,x)\rightarrow\pi_1(B_2,y)$ is naturally induced by $f$, and $f^*$ is the operation obtaining a principal $G$-bundle over $B_1$ by taking the pullback of a principal $G$-bundle over $B_2$ along $f$.
\end{thm}
\begin{proof}
	Suppose we have a pointed principal $G$-bundle $p:(P,p_0)\rightarrow(B,b_0)$. Since $G$ is discrete, $p$ is a covering map. Therefore, $p^{-1}(b_0)$ can be naturally viewed as a right $\pi_1(B,b_0)$-set: for $\gamma\in \pi_1(B,b_0)$ and $u\in p^{-1}(b_0)$, define $u.\gamma=\widetilde{\gamma}_u(1)$ where $\widetilde{\gamma}_u$ is the lifting of $\gamma$ on $P$ starting at $u$. We have an open neighborhood $V\subset B$ of $b_0$ and the local trivialization $p^{-1}(V)\rightarrow V\times G$, which is a fiber-perserving $G$-space isomorphism. Restricting the trivialization map on the fiber $p^{-1}(b_0)$, we get a right $G$-set isomorphism $\phi: p^{-1}(b_0)\rightarrow G$ with $\phi(p_0)=e$. Note that such a $\phi$ is independent on the choice of the local trivialization. Define $f:\pi_1(B,b_0)\rightarrow G$ as the following: for any $\gamma\in \pi_1(B,b_0)$, $f(\gamma)=\phi(p_0.\gamma)=\phi(D_\gamma(p_0))$, where $D_\gamma\in\operatorname{Deck}(P/B)$ is the deck transformation induced by $\gamma$. We know that for any $x\in p^{-1}(b_0)$ and $\gamma\in\pi_1(B,b_0)$, $\phi(D_\gamma(x))=x.f(\gamma)$.

	Notice that $f$ is an anti-homomorphism because the group of deck transformation contains the group consist with the right action by $G$, namely $G^{op}$, and the deck transformations commute with the monodromy action. We define\begin{align}
		\mathcal{F}_{G,B,b_0}\left((P,p_0)\right)=f ,\text{ for any }\gamma\in \pi_1(B,b_0).
	\end{align}

	Conversely, suppose that $f\in \operatorname{Hom}\left(\pi_1(B,b_0),G^{\operatorname{op}}\right)$. We need to construct a pointed principal $G$-bundle $p:(P,p_0)\rightarrow(B,b_0)$. Suppose $\widetilde{p}:\widetilde{B}\rightarrow B$ is the the universal cover of $B$, $\widetilde{b_0}\in\widetilde{p}^{-1}(b_0)$. Then, we know that $\operatorname{Deck}(\widetilde{B}/B)\cong\pi_1(B,b_0)$. Namely, the group $\pi_1(B,b_0)$ naturally acts on $\widetilde{B}$ as deck transformations. Consider $$P=G\times\widetilde{B}/\sim,$$where $\sim$ is the equivalent relation generated by \begin{align}
		(g,x)\sim(gf(\gamma)^{-1},\gamma.x),\ \ g\in G, \gamma\in\pi_1(B,b_0), x\in \widetilde{B}.\label{uni56789}
	\end{align}Denote elements in $P$ by $[g,x]$ for $g\in G, x\in\widetilde{B}$. We define the right action of $G$ on $P$ by $[g,x].h=[gh,x]$. We claim that $(P,[e,\widetilde{b_0}])\rightarrow (B,b_0), [g,x]\mapsto \widetilde{p}(x)$ is a pointed principal $G$-bundle.

	It can be checked that the above two constructions are inverse to each other. The equation \eqref{sajhvbc} can be checked straightford.
\end{proof}

Therefore, we know that there exists (uniquely up to a covering space isomorphism) a covering map \begin{align}
p_{\zeta}:M_{\zeta}\rightarrow\widehat{\C}\setminus X_\zeta\label{cfgzx0hjk}
\end{align}such that $\mathcal{F}_{z_1}\left((M_{\zeta},p_{\zeta})\right)$ is equal to the right $\pi_1(\widehat{\C}\setminus X_{\zeta},z_1)$-set defined by \eqref{actionoffundamentalgroup}. Equivalently speaking, using the notation in Theorem \ref{Gbundlethm}, $M_{\zeta}\cong\mathcal{F}_{G,\Chat\setminus X_{\zeta}, z_1}^{-1}(\psi_{(\zeta,z_1)})$ for any $z_1\in\Chat\setminus X_\zeta$.

We equip $M_{\zeta}$ with the Riemann surface structure naturally induced from the standard Riemann surface structure on $\widehat{\C}\setminus X_{\zeta}$, so that $p_{\zeta}$ is a holomorphic map. Furthermore, We can extend the map $p_{\zeta}$ holomorphically as the following:
\begin{equation}
\begin{tikzcd}
	{M_{\zeta}} & {\widehat{M_{\zeta}}} \\
	{\widehat{\C}\setminus X_{\zeta}} & {\widehat{\C}}
	\arrow[hook, from=1-1, to=1-2]
	\arrow["{p_{\zeta}}:\ \text{a covering}", from=1-1, to=2-1]
	\arrow["{\widehat{p_{\zeta}}:\ \text{a branched covering}}", from=1-2, to=2-2]
	\arrow[hook, from=2-1, to=2-2]
\end{tikzcd}\label{exten1}
\end{equation}
where $\widehat{M_{\zeta}}$ is a compact Riemann surface, and $\widehat{p_{\zeta}}$ is a branched covering map. The set of branch points of $\widehat{p_{\zeta}}$ is contained in $\widehat{p_{\zeta}}^{-1}(X_{\zeta})$.

We define the following left $G^{\operatorname{op}}$-action on $\operatorname{Hom}(\pi_1(B,b_0),G^{\operatorname{op}})$:\begin{eqnarray}
	G^{\operatorname{op}}\times\operatorname{Hom}(\pi_1(B,b_0),G^{\operatorname{op}})&\rightarrow&\operatorname{Hom}(\pi_1(B,b_0),G^{\operatorname{op}})\label{GopactiononHom}\\
	(g,\psi)&\mapsto&[\pi_1(B,b_0)\ni\gamma\mapsto g^{-1}\cdot \psi(\gamma)\cdot g]\nonumber
\end{eqnarray}where the dots $\cdot$ in $g^{-1}\cdot f(\gamma)\cdot g$ means the multiplication in the group $G$. Denote the orbit space of this action by $$\operatorname{Hom}(\pi_1(B,b_0),G^{\operatorname{op}})/G^{\operatorname{op}}.$$

We also define the following left $G^{\operatorname{op}}$-action on $P_{G,*}(B,b_0)$:\begin{eqnarray}
	G^{\operatorname{op}}\times P_{G,*}(B,b_0)&\rightarrow&P_{G,*}(B,b_0)\nn
	\big(g,[p:(P,p_0)\rightarrow (B,b_0)]\big)&\mapsto&\left[(P,p_0.g)\rightarrow (B,b_0): a\in P\mapsto p\left(a.(g^{-1})\right)\right]\nonumber
\end{eqnarray}where $p_0.g$ and $a.(g^{-1})$ mean the right $G$-action on the principal $G$-bundle $P$. It is clear that the orbit space of this action can be regarded as $P_G(B)$. 

Based on the proof of Theorem \ref{Gbundlethm}, one can prove the following theorem:

\begin{thm}\label{Gbundlethm2}
	The bijection $\mathcal{F}_{G,B,b_0}$ in Theorem \ref{Gbundlethm} is an isomorphism of left $G^{\operatorname{op}}$-sets. In particular, there exists a bijection $\mathcal{F}_{G,B}: P_{G}(B)\rightarrow\operatorname{Hom}\left(\pi_1(B,b_0),G^{\operatorname{op}}\right)/G^{\operatorname{op}}$ such that the following diagram commutes: \[\begin{tikzcd}
	{P_{G,*}(B,b_0)} & {\operatorname{Hom}\left(\pi_1(B,b_0),G^{\operatorname{op}}\right)} \\
	{P_{G}(B)} & {\operatorname{Hom}\left(\pi_1(B,b_0),G^{\operatorname{op}}\right)/G^{\operatorname{op}}}
	\arrow["{\mathcal{F}_{G,B,b_0}}", from=1-1, to=1-2]
	\arrow["{\text{forget the base points}}", from=1-1, to=2-1]
	\arrow["{f\mapsto[f]}", from=1-2, to=2-2]
	\arrow["{\mathcal{F}_{G,B}}"', from=2-1, to=2-2]
\end{tikzcd}\]
\end{thm}


\subsection{Dependence on $\zeta\in F_N(\C^\times)$}
So far, $\zeta$ is regarded as a fixed constant. In this section, we study the analyticity of the dependence on $\zeta$. 

Let $\tilde{u}: \widetilde{\mathcal{B}}\rightarrow F_N(\C^\times)$ be a holomorphic universal covering map of $F_N(\C^\times)$, where $\widetilde{\mathcal{B}}$ is a universal cover of $F_N(\C^\times)$. Here, we can use the standard construction of universal cover, that is, \begin{align}
	&\widetilde{\mathcal{B}}=\big\{[\gamma]\ \big|\ \gamma:[0,1]\rightarrow F_N(\C^\times), \gamma(0)=t_0\big\},\label{universalBB}\\
	&\tilde{u}\left([\gamma]\right)=\gamma(1).\nonumber
\end{align}where $[\gamma]$ is the end-points-fixing homotopy class for a continuous path $\gamma:[0,1]\rightarrow F_N(\C^\times)$, and \begin{align}
t_0=(-2N-1,-2N+1,\ldots,-3)\in F_N(\C^\times).\label{T0TT0}
\end{align} For any $t\in F_N(\C^\times)$, let $U\subset F_N(\C^\times)$ be an open neighborhood of $t$. We say $U$ is a \textit{good neighborhood} of $t$ if the homomorphism $\pi_1(U,t)\rightarrow\pi_1(F_N(\C^\times),t)$ induced by the embedding $U\hookrightarrow F_N(\C^\times)$ is a trivial map. For a good neighborhood $U$ of $t$, and a continuous path $\gamma:[0,1]\rightarrow F_N(\C^\times)$ with $\gamma(0)=t_0$, $\gamma(1)=t$, we define\begin{align}
	U[\gamma]=\big\{[\gamma\cdot\alpha]\big|\alpha:[0,1]\rightarrow U,\ \alpha(0)=t\big\}\subset\widetilde{\mathcal{B}}.\nonumber
\end{align}We know that $U[\gamma]$ is an open subset of $\widetilde{\mathcal{B}}$. Moreover, we know that $$
\tilde{u}^{-1}\left(U\right)=\bigsqcup_{[\gamma]\in\widetilde{\mathcal{B}},\ \gamma(1)=t}U[\gamma].
$$In other words, the open set $U$ satisfies the condition on the open set occuring in the definition of $\tilde{u}$ being a covering map.

Let \begin{align}
	&\widetilde{\mathcal{M}}=\bigsqcup_{\widetilde{\zeta}\in \widetilde{\mathcal{B}}}M_{\tilde{u}(\widetilde{\zeta})}=\left\{(\widetilde{\zeta},a)\middle|\widetilde{\zeta}\in \widetilde{\mathcal{B}}, a\in M_{\tilde{u}(\widetilde{\zeta})}\right\},\text{ and }\nn
	&\widetilde{\widehat{\mathcal{M}}}=\bigsqcup_{\widetilde{\zeta}\in \widetilde{\mathcal{B}}}\widehat{M_{\tilde{u}(\widetilde{\zeta})}}=\left\{(\widetilde{\zeta},a)\middle|\widetilde{\zeta}\in \widetilde{\mathcal{B}}, a\in \widehat{M_{\tilde{u}(\widetilde{\zeta})}}\right\}.\label{858sdhgvbvj}
\end{align}

We define the following maps:\[
\begin{array}{@{}l@{\;}l@{\quad}l@{\;}l@{}}
\pi_{\widetilde{\mathcal{M}},\widetilde{\mathcal{B}}}: & \widetilde{\mathcal{M}}\longrightarrow \widetilde{\mathcal{B}}, &
\qquad (\widetilde{\zeta},a) & \longmapsto \widetilde{\zeta},\\
\pi_{\widetilde{\widehat{\mathcal{M}}},\widetilde{\mathcal{B}}}: & \widetilde{\widehat{\mathcal{M}}}\longrightarrow \widetilde{\mathcal{B}}, &
\qquad (\widetilde{\zeta},a) & \longmapsto \widetilde{\zeta},\\
\pi_N: &F_{N+1}(\C^\times)\longrightarrow F_{N}(\C^\times), &
\ \ (a_1,\ldots,a_{N+1}) & \longmapsto (a_1,\ldots,a_{N})\\
\widehat{\pi_N}: &F_{N}(\C^\times)\times\Chat\longrightarrow F_{N}(\C^\times), &
\ \ (a_1,\ldots,a_{N+1}) & \longmapsto (a_1,\ldots,a_{N}).
\end{array}
\]For any covering map $u:C\rightarrow F_N(\C^\times)$, let $\pi_{N,C}$, $\widehat{\pi_{N,C}}$ denote the following pullback of $\pi_N$ and $\widehat{\pi_N}$ along $u$:\[\begin{tikzcd}
	{u^*F_{N+1}(\C^\times)} & {F_{N+1}(\C^\times)} & {u^*(F_N(\C^\times)\times\Chat)} & {F_N(\C^\times)\times\Chat} \\
	C & {F_N(\C^\times)} & C & {F_N(\C^\times)}
	\arrow[from=1-1, to=1-2]
	\arrow["{\pi_{N,C}=u^*\pi_N}"', from=1-1, to=2-1]
	\arrow["{\pi_N}"', from=1-2, to=2-2]
	\arrow[from=1-3, to=1-4]
	\arrow["{\widehat{\pi_{N,C}}=u^*\widehat{\pi_{N}}}", from=1-3, to=2-3]
	\arrow["{\widehat{\pi_N}}"', from=1-4, to=2-4]
	\arrow["u", from=2-1, to=2-2]
	\arrow["u", from=2-3, to=2-4]
\end{tikzcd}\]where \begin{align}
&u^*F_{N+1}(\C^\times)=\{(c,a)\in C\times F_{N+1}(\C^\times)|u(c)=\pi_N(a)\},\nn
&u^*\left(F_{N}(\C^\times)\times\Chat\right)=C\times\Chat.\nonumber
\end{align} In particular, we consider the universal covering map $\tilde{u}$. Let \begin{align}
&\widetilde{\mathcal{S}}=(\tilde{u})^*F_{N+1}(\C^\times)\nn
&\qquad=\left\{\left([\gamma],z\right)\middle|[\gamma]\in\widetilde{\mathcal{B}}, z\in\Chat\setminus X_{\gamma(1)}\right\}\nn
&\qquad\subset\widetilde{\mathcal{B}}\times\Chat=(\tilde{u})^*(F_{N}(\C^\times)\times\Chat).\label{tutaSSS}
\end{align} In other words, we have the following pull back diagram:
\[\begin{tikzcd}
	{\widetilde{\mathcal{S}}} & {F_{N+1}(\C^\times)} \\
	{\widetilde{\mathcal{B}}} & {F_{N}(\C^\times)}
	\arrow[from=1-1, to=1-2]
	\arrow["{\pi_{N,\widetilde{\mathcal{B}}}=(\tilde{u})^*\pi_N}"', from=1-1, to=2-1]
	\arrow["\lrcorner"{anchor=center, pos=0.125}, draw=none, from=1-1, to=2-2]
	\arrow["{\pi_N}"', from=1-2, to=2-2]
	\arrow["{\tilde{u}}", from=2-1, to=2-2]
\end{tikzcd}\]
Our goal is to equip both $\widetilde{\mathcal{M}}$ and $\widetilde{\widehat{\mathcal{M}}}$ with topologies and then structures of complex manifold with boundary such that $\pi_{\widetilde{\mathcal{M}},\widetilde{\mathcal{B}}}$, $\pi_{\widetilde{\widehat{\mathcal{M}}},\widetilde{\mathcal{B}}}$, and therefore $(\tilde{u}\circ\pi_{\widetilde{\mathcal{M}},\widetilde{\mathcal{B}}})^*\pi_N$ and $(\tilde{u}\circ\pi_{\widetilde{\widehat{\mathcal{M}}},\widetilde{\mathcal{B}}})^*\pi_N$ are holomorphic.

\subsubsection{The fiber on a given point in $\widetilde{\mathcal{B}}$}
Let $[\alpha]\in\pi_1(F_N(\C^\times),\zeta)$. Recall the map $H$ and $h_t$ defined in \eqref{cvghjnbvfghnbvfg2}. Let $-M(\zeta)\in\Chat\setminus X_\zeta$ and $a\in p_\zeta^{-1}(-M(\zeta))\subset M_\zeta$ be the base points of the base space and the total space of the pointed principal $G$-bundle $(M_\zeta,p_\zeta)$. Consider the map\begin{eqnarray}
	p_{\zeta,[\alpha]}=h_1\circ p_\zeta:\ \ (M_\zeta,a)&\rightarrow& (\Chat\setminus X_\zeta,-M)\nn
	x&\mapsto&h_1(p_\zeta(x)).
\end{eqnarray} It can be smoothly extended to\begin{eqnarray}
	\widehat{p_{\zeta,[\alpha]}}:\ \ \widehat{M_\zeta}&\rightarrow& \Chat.\nonumber
\end{eqnarray} As a composition of a homeomorphism and a principal $G$-bundle map, $p_{\zeta,[\alpha]}$ is a principal $G$-bundle. We shall prove that \begin{align}
	\mathcal{F}_{G,\Chat\setminus X_\zeta,-M(\zeta)}(M_\zeta, p_{\zeta,[\alpha]})=\psi_{(\zeta,-M(\zeta))}\circ\varphi_\zeta([\alpha]^{-1}).\label{bnj009}
\end{align} 

Note that $p_{\zeta,[\alpha]}^{-1}(-M(\zeta))=p_\zeta^{-1}(-M(\zeta))$. Let $\phi':p_{\zeta,[\alpha]}^{-1}(-M(\zeta))\rightarrow G$, $\phi:p_\zeta^{-1}(-M(\zeta))\rightarrow G$ be the right $G$-set isomorphisms induced by the pointed principal $G$-bundles $(M_\zeta, p_{\zeta,[\alpha]})$ and $(M_\zeta, p_\zeta)$, respectively. For any $[\xi]\in\pi_1(\Chat\setminus X_\zeta, -M)$, by \eqref{18dhjv}, we have\begin{align}
	&\mathcal{F}_{G,\Chat\setminus X_\zeta,-M}(M_\zeta, p_{\zeta,[\alpha]})([\xi])\nn
	=&\phi'(a.[\xi])=\phi(a.[h_1^{-1}\circ\xi])=\mathcal{F}_{G,\Chat\setminus X_\zeta,-M}(M_\zeta, p_\zeta)(a.[h_1^{-1}\circ\xi])\nn
	=&\psi_{(\zeta,-M)}([h_1^{-1}\circ\xi])\overset{\eqref{18dhjv}}{=}\psi_{(\zeta,-M)}\left(\varphi_\zeta([\alpha]^{-1})([\xi])\right)\nn
	=&\left(\psi_{(\zeta,-M)}\circ\varphi_\zeta([\alpha]^{-1})\right)([\xi]).
\end{align}Therefore, we have proven \eqref{bnj009}.

Let $\gamma_\zeta:[0,1]\rightarrow F_N(\C^\times)$ be a path from $t_0$ to $\zeta$, which is continuous in the cutted space $F_{0,N}^0(\C^\times)$ (such a path is homotopically unique). Recall the notation \eqref{universalBB}. For any $$[\alpha]\in(\tilde{u})^{-1}(\zeta)=\{[\gamma]\in\widetilde{\mathcal{B}}|\gamma(1)=\zeta\},$$there uniquely exist $[\alpha']\in\pi_1\left(F_N(\C^\times),\zeta\right)$ such that \begin{align}
[\alpha]=[\gamma_\zeta\cdot\alpha'].\label{bghjvbh234jhg}
\end{align}Namely, $[\alpha]\mapsto[\alpha']$ is a bijection from $(\tilde{u})^{-1}(\zeta)$ to $\pi_1\left(F_N(\C^\times),\zeta\right)$. Also, write \begin{align}
	[(\alpha')']=[\alpha'']=[\alpha].\label{vhjivghjui2}
\end{align}We know that \begin{align}
	&[\alpha]=[\beta]\in\widetilde{\mathcal{B}}\iff[\alpha']=[\beta']\in\pi_1\left(F_N(\C^\times),\alpha(1)\right),\ \text{and}\nn
	&[\alpha]=[\beta]\in\pi_1\left(F_N(\C^\times),\zeta\right)\iff[\alpha']=[\beta']\in\widetilde{\mathcal{B}}.\nonumber
\end{align}

Recall the notations given in \eqref{858sdhgvbvj} and \eqref{tutaSSS}. 

Define\begin{eqnarray}
	p_{\widetilde{\mathcal{M}}}:\qquad\widetilde{\mathcal{M}}&\rightarrow&\widetilde{\mathcal{S}}\nn
	([\alpha],a)\text{ with }[\alpha]\in\widetilde{\mathcal{B}},\ a\in M_{\alpha(1)}&\mapsto& \left([\alpha],p_{\alpha(1),[\alpha']}(a)\right)\nonumber
\end{eqnarray}and its extention\begin{eqnarray}
	p_{\widetilde{\widehat{\mathcal{M}}}}:\qquad\widetilde{\widehat{\mathcal{M}}}&\rightarrow&\widetilde{\mathcal{B}}\times\Chat\nn
	([\alpha],a)\text{ with }[\alpha]\in\widetilde{\mathcal{B}},\ a\in \widehat{M_{\alpha(1)}}&\mapsto& \left([\alpha],\widehat{p_{\alpha(1),[\alpha']}}(a)\right)\nonumber
\end{eqnarray} Clearly, We have $\pi_{N,\widetilde{\mathcal{B}}}\circ p_{\widetilde{\mathcal{M}}}=\pi_{\widetilde{\mathcal{M}},\widetilde{\mathcal{B}}}$ and $\widehat{\pi_{N,\widetilde{\mathcal{B}}}}\circ p_{\widetilde{\widehat{\mathcal{M}}}}=\pi_{\widetilde{\widehat{\mathcal{M}}},\widetilde{\mathcal{B}}}$. That is the following commutative diagram:	
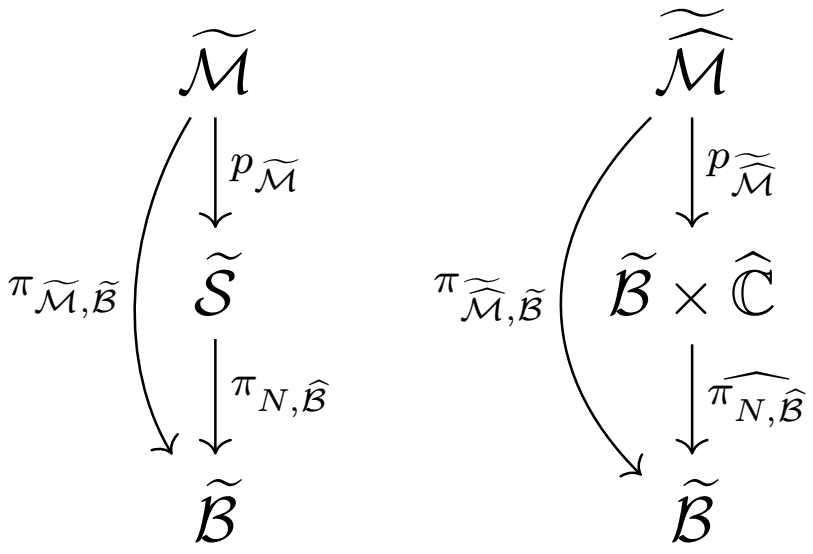
\[\begin{tikzcd}
	{\widetilde{\mathcal{M}}} && {\widetilde{\widehat{\mathcal{M}}}} \\
	{\widetilde{\mathcal{S}}} && {\widetilde{\mathcal{B}}\times\Chat} \\
	{\widetilde{\mathcal{B}}} && {\widetilde{\mathcal{B}}}
	\arrow["{p_{\widetilde{\mathcal{M}}}}", from=1-1, to=2-1]
	\arrow["{\pi_{\widetilde{\mathcal{M}},\widetilde{\mathcal{B}}}}"', curve={height=18pt}, from=1-1, to=3-1]
	\arrow["{p_{\widetilde{\widehat{\mathcal{M}}}}}", from=1-3, to=2-3]
	\arrow["{\pi_{\widetilde{\widehat{\mathcal{M}}},\widetilde{\mathcal{B}}}}"', curve={height=30pt}, from=1-3, to=3-3]
	\arrow["{\pi_{N,\widehat{\mathcal{B}}}}", from=2-1, to=3-1]
	\arrow["{\widehat{\pi_{N,\widehat{\mathcal{B}}}}}", from=2-3, to=3-3]
\end{tikzcd}\]

\subsubsection{Gluing Fibers}

For $(\zeta,z_1)\in F_{N+1}(\C^\times)$ (where $z_1\in\Chat\setminus X_\zeta$), let \begin{align}
&r(\zeta,z_1)=\min_{\subalign{x,y\in &X_\zeta\cup\{z_1\}\\x&\neq y}}\dist_{S^2}(x,y),\text{   and }r'(\zeta)=\min_{\subalign{x,y&\in X_\zeta\\x&\neq y}}\dist_{S^2}(x,y),\label{c9c9}
\end{align} where $\dist_{S^2}$ is the distance function on the unit sphere $S^2=\Chat$. Let $U_{\zeta,z_1}$ be any contractible open subset of  \begin{align}
	\left\{(a_1,\ldots,a_N)\in F_{N}(\C^\times)\middle|\dist_{S^2}(a_i,\zeta_i)<\tfrac{r(\zeta,z_1)}{3},\ i=1,\ldots,N\ \right\}(\subset F_{N}(\C^\times))\nonumber
\end{align}containing $\zeta$. We know that $U_{\zeta,z_1}$ is a good neighborhood of $\zeta$. We have\begin{align}
(\tilde{u}\circ\pi_{N,\widetilde{\mathcal{B}}})^{-1}&\left(U_{\zeta,z_1}\right)=\pi_{N,\widetilde{\mathcal{B}}}^{-1}\left(\bigsqcup_{[\gamma]\in\widetilde{\mathcal{B}},\gamma(1)=\zeta}U_{\zeta,z_1}[\gamma]\right)\nn
=&\bigsqcup_{[\gamma]\in\widetilde{\mathcal{B}},\gamma(1)=\zeta}\pi_{N,\widetilde{\mathcal{B}}}^{-1}\big(U_{\zeta,z_1}[\gamma]\big)\nn
=&\bigsqcup_{[\gamma]\in\widetilde{\mathcal{B}},\gamma(1)=\zeta}\left\{\left([\gamma\cdot\alpha],z\right)\middle|\alpha:[0,1]\rightarrow U_{\zeta,z_1},\ \alpha(0)=\zeta,\ z\in\Chat\setminus X_{\alpha(1)}\right\}.\nonumber
\end{align}

Let $[\gamma]\in\widetilde{\mathcal{B}}$ with $\gamma(1)=\zeta$. Let $[\gamma\cdot\alpha]\in U_{\zeta,-M(\zeta)}[\gamma]$ where $\alpha:[0,1]\rightarrow U_{\zeta,-M(\zeta)}$ is a path with $\alpha(0)=\zeta$. For any $t\in U_{\zeta,-M(\zeta)}[\gamma]$, by using \eqref{bh00975}, one can directly check that the following diagram commutes:
\begin{equation}\label{862862.862}
	\begin{tikzcd}
	{\pi_1(\Chat\setminus X_\zeta,-M(\zeta))} & {\pi_1(\Chat\setminus X_\zeta,-M(\zeta))} \\
	{\pi_1(\Chat\setminus X_{\alpha(1)},-M(\alpha(1)))} & {\pi_1(\Chat\setminus X_{\alpha(1)},-M(\alpha(1)))}
	\arrow["{\varphi_\zeta([\gamma_\zeta^{-1}\cdot\gamma])}", from=1-1, to=1-2]
	\arrow["{\Phi_{({\alpha(1)},-M(\alpha(1))),(\zeta,-M(\zeta))}}"', from=1-1, to=2-1]
	\arrow["{\Phi_{(\alpha(1),-M(\alpha(1))),(\zeta,-M(\zeta)),e\circ\alpha}}", from=1-2, to=2-2]
	\arrow["{\varphi_{\zeta}([\gamma_{\alpha(1)}^{-1}\cdot\gamma\cdot\alpha])}", from=2-1, to=2-2]
\end{tikzcd}
\end{equation}

Take a smooth map (no need to be holomorphic)\begin{align}
	L:\ U_{\zeta,-M}[\gamma]\times\Chat \rightarrow \Chat,\label{smoothLLLL98}
\end{align}such that the followings are satisfied:\begin{itemize}
\item For any $[t]\in U_{\zeta,-M}[\gamma]$, the map\begin{eqnarray}
	l_{[t]}:\ \ \Chat&\rightarrow& \Chat\nn
	z&\mapsto&L([t],z)\nonumber
\end{eqnarray}is a diffeomorphism,
\item For any $[t]\in U_{\zeta,-M}[\gamma]$ with $\tilde{u}([t])=t(1)=(t_1,\ldots,t_N)$ and $i=1,\ldots,N$, $$l_{[t]}(0)\!=0,\ l_{[t]}(\infty)\!=\infty,\ l_{[t]}(\zeta_i)=t_i,\ l_{[t]}(-M(t(1)))=-M(t(1)),$$
\item $l_{[\gamma]}=\operatorname{id}_{\Chat}$.
\end{itemize} Since $U_{\zeta,-M(\zeta)}[\gamma]$ is contractible, we know that such a map exists. Recall the notation \eqref{vhjivghjui2}. For any $[t]\in U_{\zeta,-M(\zeta)}[\gamma]$, since $\Chat\setminus X_\zeta\rightarrow\Chat\setminus X_{\tilde{u}([t])}:\ z\mapsto l_{[t]}(z)$ is a diffeomorphism, we know that the map \begin{eqnarray}
	p'_{[t],[\gamma']}:\ M_\zeta&\rightarrow& \Chat\setminus X_{\tilde{u}([t])}\label{defppiezetagammapie}\\
	a&\mapsto&l_{[t]}\left(p_{\zeta,[\gamma']}(a)\right)\nonumber
\end{eqnarray}is obtained by composing the covering map $p_{\zeta,[\gamma']}$ and a diffeomorphism, and therefore is still a covering map. Now, we shall prove that for any $[t]=[\gamma\cdot\alpha]\in U_{\zeta,z_1}[\gamma]$, as covering spaces of $\Chat\setminus X_{[t]}$, we have $(M_\zeta,p'_{[t],[\gamma']})\cong(M_{t(1)},p_{t(1),[t']})$.

 By Theorem \ref{Gbundlethm}, we need to prove that $\left(M_{\zeta},p'_{[t],[\gamma']}\right)$ is naturally a pointed principal $G$-bundle over the pointed topological space $(\Chat\setminus X_{\tilde{u}([t])},-M(t(1)))$. Moreover, we need to prove that$$
\mathcal{F}_{G,\Chat\setminus X_{\tilde{u}([t])}, -M(t(1))}\left((M_\zeta,p'_{[t],[\gamma']})\right)=\psi_{(t(1),-M(t(1)))}\circ\varphi_\zeta([t']^{-1}).$$
Since $\left(M_{\zeta},p_{\zeta,[\gamma']}\right)$ has a structure of pointed principal $G$-bundle over $\Chat\setminus X_\zeta$, which naturally induces a structure of pointed principal $G$-bundle over $\Chat\setminus X_{\tilde{u}([t])}$ on $\left(M_{\zeta},p'_{[t],[\gamma']}\right)$. Let $a\in p_{\zeta,[\gamma']}^{-1}(-M(\zeta))\in M_\zeta$ be the base points of the principal $G$-bundle $\left(M_{\zeta},p_{\zeta,[\gamma']}\right)$. We know that $p_{[t],[\gamma']}'^{-1}(-M(t(1)))=p_{\zeta,[\gamma']}^{-1}(-M(\zeta))$. 

Let $\phi_1:p_{\zeta,[\gamma']}^{-1}(-M(\zeta))\rightarrow G$, $\phi_2:p_{[t],[\gamma']}'^{-1}(-M(t(1)))\rightarrow G$ be the right-$G$-action-preserving maps with $\phi_1(a)=\phi_2(a)=e\in G$ occuring in the proof of Theorem \ref{Gbundlethm}, associated to the bundles $(M_\zeta,p_{\zeta,[\gamma']})$ and $(M_\zeta,p_{[t],[\gamma']}')$, respectively. By the properties that $L$ satisfied, we know that $\phi_1=\phi_2$.
Write $[t]=[\alpha\cdot\gamma]$, where $\alpha:[0,1]\rightarrow U_{\zeta,-M(\zeta)}$. We know that $[\gamma']=[\gamma_{\zeta}^{-1}\cdot\gamma]$ and $[t']=[\gamma_{t(1)}^{-1}\cdot t]$. For any $[\xi]\in \pi_1(\Chat\setminus X_{t(1)},-M(t(1)))$, by considering the homotopy of loops\begin{eqnarray}
	[0,1]\times[0,1]&\rightarrow& F_{N+1}(\C^\times)\nn
	(r,s)&\mapsto&\left(\alpha(s),l_{\left(\tilde{u}|_{U_{\zeta,-M(\zeta)}[\gamma]}\right)^{-1}(\alpha(s))}\circ l_{[t]}^{-1}(\xi(r))\right),\nonumber
\end{eqnarray} we know that $$
\Phi_{(t(1),-M(t(1))),(\zeta,-M(\zeta)),e\circ\alpha}([l_t^{-1}\circ\xi])=[\xi].
$$

we have
\begin{align}
	&\mathcal{F}_{G,\Chat\setminus X_{t(1)},-M(t(1))}\left(\left(M_{\zeta},p'_{[t],[\gamma']}\right)\right)([\xi])\nn
	=&\phi_2(a.[\xi])=\phi_1(a.[l_t^{-1}\circ\xi])=\mathcal{F}_{G,\Chat\setminus X_{\zeta}, -M(\zeta)}\left(\left(M_{\zeta},p_{\zeta,[\gamma']}\right)\right)([l_t^{-1}\circ\xi])\nonumber\\
	=&\psi_{(\zeta,-M(\zeta))}\circ\varphi_\zeta([\gamma']^{-1})\Big([l_t^{-1}\circ\xi)\Big)\nn
	=&\psi_{(\zeta,-M(\zeta))}\circ\varphi_\zeta([\gamma']^{-1})\Big(\Phi_{(t(1),-M(t(1))),(\zeta,-M(\zeta)),e\circ\alpha}^{-1}([\xi])\Big)\nn
	\overset{\text{by \eqref{862862.862}}}{=}&\psi_{(\zeta,-M(\zeta))}\circ\Big(\Phi_{(t(1),-M(t(1))),(\zeta,-M(\zeta))}^{-1}\circ\varphi_\zeta([(\gamma\cdot\alpha)']^{-1})\Big)([\xi])\nn
	=&\Big(\psi_{(\zeta,-M(\zeta))}\circ\Phi_{(\zeta,-M(\zeta)),(t(1),-M(t(1)))}\Big)\circ\varphi_\zeta([(\gamma\cdot\alpha)']^{-1})([\xi])\nn
	=&\psi_{(t(1),-M(t(1)))}\circ\varphi_\zeta([(\gamma\cdot\alpha)']^{-1})([\xi])\nn
	=&\mathcal{F}_{G,\Chat\setminus X_{t(1)}, -M(t(1))}\left(\left(M_{t(1)},p_{t(1),[t]}\right)\right)([\xi])
\end{align}
which implies $\left(M_{\zeta},p'_{[t],[\gamma']}\right)\cong \left(M_{t(1)},p_{t(1),[t']}\right)$ as principal $G$-bundles over $\Chat\setminus X_{t(1)}$.  Let \begin{align}
\varphi_{[t]}:M_{t(1)}\rightarrow M_\zeta\label{870vbhsduj}
\end{align} be such an isomorphism (it is also unique). We have \begin{align}
p'_{[t],[\gamma']}\circ\varphi_{[t]}=p_{t(1),[t']}.\label{pppppasvfhb9}
\end{align} Since $M_{t(1)}\hookrightarrow\widehat{M_{t(1)}}$ compactifies $M_{t(1)}$ into a compact Riemann surface by adding finitely many points. Such a compactification is always unique. Therefore, the map $\varphi_{[t]}:M_{t(1)}\rightarrow M_\zeta$ can be extended to a holomorphic map of their compactifications $\widehat{\varphi}_{[t]}:\widehat{M_{t(1)}}\rightarrow \widehat{M_\zeta}$. Putting all these isomorphisms and compactifications together, we get the bijections $\varphi$ and $\widehat{\varphi}$ which are the two horizontal maps in the following commutative diagram:
\[\begin{tikzcd}
	{\bigsqcup_{[t]\in U_{\zeta,-M(\zeta)}[\gamma]}M_{t(1)}} & {M_{\zeta}\times U_{\zeta,-M(\zeta)}[\gamma]} \\
	{\bigsqcup_{[t]\in U_{\zeta,-M(\zeta)}[\gamma]}\widehat{M_{t(1)}}} & {\widehat{M_{\zeta}}\times U_{\zeta,-M(\zeta)}[\gamma]}
	\arrow["\varphi", from=1-1, to=1-2]
	\arrow[hook, from=1-1, to=2-1]
	\arrow[hook, from=1-2, to=2-2]
	\arrow["{\widehat{\varphi}}", from=2-1, to=2-2]
\end{tikzcd}\]The codomains of $\varphi$ and $\widehat{\varphi}$ are naturally smooth manifolds, since they are open subsets of $\widehat{M_{\zeta}}\times \widetilde{\mathcal{B}}$. We equip $\bigsqcup_{[t]\in U_{\zeta,-M(\zeta)}[\gamma]}M_{t(1)}$ and $\bigsqcup_{[t]\in U_{\zeta,-M(\zeta)}[\gamma]}\widehat{M_{t(1)}}$ with the structures of smooth manifold such that $\varphi$ and $\widehat{\varphi}$ are both diffeomorphic. If we have two such constructions, then one can check that\begin{align}
&M_{\zeta}\times (U_{\zeta,-M(\zeta)}[\gamma]\cap U_{\zeta',-M(\zeta')}[\gamma'])\overset{\varphi^{-1}}{\rightarrow}\bigsqcup_{t\in U_{\zeta,-M(\zeta)}[\gamma]\cap U_{\zeta',-M(\zeta')}[\gamma']}M_{t(1)}\nn
&\qquad\overset{\varphi}{\rightarrow} M_{\zeta'}\times (U_{\zeta,-M(\zeta)}[\gamma]\cap U_{\zeta',-M(\zeta')}[\gamma'])
\end{align} is a diffeomorphism. Therefore, we have well-defined structures of smooth manifold on $\widetilde{\mathcal{M}}$ and $\widetilde{\widehat{\mathcal{M}}}$. One can check directly that the maps $\pi_{\widehat{\mathcal{M}},\widetilde{\mathcal{B}}}$ and $\pi_{\widetilde{\widehat{\mathcal{M}}},\widetilde{\mathcal{B}}}$ are smooth. 

In a `local chart', the map $p_{\widetilde{\mathcal{M}}}$ is represented by \begin{eqnarray}
	M_{\zeta}\times U_{\zeta,-M(\zeta)}[\gamma]&\rightarrow&\Big\{([t],z)\Big|[t]\in U_{\zeta,-M(\zeta)}[\gamma],\ z\in\Chat\setminus X_{t(1)}\Big\}\subset\widetilde{\mathcal{S}}\label{vghjuibvhj234}\\
	(a,[t])&\mapsto& ([t],L(t,p_{\zeta,[\gamma']}(a))),\nonumber
\end{eqnarray}which is clearly smooth. Therefore, we know that $p_{\widetilde{\mathcal{M}}}$ and $p_{\widetilde{\widehat{\mathcal{M}}}}$ are smooth maps.

The map \eqref{vghjuibvhj234} is obtained by composing a covering map\begin{eqnarray}
	M_\zeta\times U_{\zeta,-M(\zeta)}[\gamma]&\rightarrow&\left(\Chat\setminus X_\zeta\right)\times U_{\zeta,-M(\zeta)}[\gamma]\nn
	(a,[t])&\mapsto&(p_{\zeta,[\gamma']}(a),[t])\nonumber
\end{eqnarray}and a homeomorphism\begin{eqnarray}
	\left(\Chat\setminus X_\zeta\right)\times U_{\zeta,-M(\zeta)}[\gamma]&\rightarrow&\Big\{([t],z)\Big|[t]\in U_{\zeta,-M(\zeta)}[\gamma],\ z\in\Chat\setminus X_{t(1)}\Big\}\subset\widetilde{\mathcal{S}}\nn
	(z,[t])&\mapsto&([t],l_{[t]}(z)),\nonumber
\end{eqnarray}which makes it a covering map. Therefore, $p_{\widetilde{\mathcal{M}}}$ is a covering map.

As a subspace of $\widetilde{\mathcal{B}}\times\Chat$, the space $\widetilde{\mathcal{S}}$ is naturally a complex manifold. We equip $\widetilde{\mathcal{M}}$ with the unique complex structure such that $p_{\widetilde{\mathcal{M}}}:\widetilde{\mathcal{M}}\rightarrow\widetilde{\mathcal{S}}$ is holomorphic.

For a smooth map whose domain and codomain are complex vector spaces, if it is holomorphic in a open dense subset of its domain, then it is holomorphic on the whole domain. Therefore, we can also equip $\widetilde{\widehat{\mathcal{M}}}$ with the unique complex structure such that $p_{\widetilde{\widehat{\mathcal{M}}}}:\widetilde{\widehat{\mathcal{M}}}\rightarrow\widetilde{\mathcal{B}}\times\Chat$ is holomorphic.

We finish this section by defining some holomorphic sections.  Recall that for $[\gamma]\in\widetilde{\mathcal{B}}$ (namely, $\gamma:[0,1]\rightarrow F_N(\C^\times)$ is a path with $\gamma(0)=t_0$), we have the pointed principal $G$-bundle $p_{\gamma(1),[\gamma']}:M_{\gamma(1)}\rightarrow\Chat\setminus X_{\gamma(1)}$, and its extention $\widehat{p_{\gamma(1),[\gamma']}}:\widehat{M_{\gamma(1)}}\rightarrow\Chat$.  
For $k=1,\ldots,N$, define the map \begin{eqnarray}
	\widetilde{Z_k}:\ \ \widetilde{\mathcal{B}}&\rightarrow& \widetilde{\mathcal{B}}\times\Chat\nn
	\ [\gamma]&\mapsto&([\gamma],\operatorname{proj}_k(\gamma(1))),
\end{eqnarray}where $\operatorname{proj}_k(a_1,\ldots,a_N)=a_k$ is the $k$-th projection map. For $k\in\{0,\infty\}$, define \begin{eqnarray}
	\widetilde{Z_0}:\ \ \widetilde{\mathcal{B}}&\rightarrow& \widetilde{\mathcal{B}}\times\Chat\nn
	\ [\gamma]&\mapsto&([\gamma],0),\nonumber
\end{eqnarray}and\begin{eqnarray}
	\widetilde{Z_\infty}:\ \ \widetilde{\mathcal{B}}&\rightarrow& \widetilde{\mathcal{B}}\times\Chat\nn
	\ [\gamma]&\mapsto&([\gamma],\infty).\nonumber
\end{eqnarray}

Let $[\gamma]\in\widetilde{\mathcal{B}}$, and $a_{[\gamma]}\in p_{\gamma(1),[\gamma']}^{-1}(-M(\gamma(1)))$ be the base point of the total space $M_{\gamma(1)}$ of the pointed principal $G$-bundle $(M_{\gamma(1)},p_{\gamma(1),[\gamma']})$. We know that there exists a unique right $G$-set isomorphism $\phi_{[\gamma]}:$ $p_{\gamma(1),[\gamma']}^{-1}(-M(\gamma(1)))\rightarrow G$ with $\phi(a_{[\gamma]})=e$. Write $\gamma(1)=(\zeta_1,\ldots,\zeta_N)$. For $k\in\{0,1,\ldots,N,\infty\}$, let $\xi_k:[0,1]\rightarrow\Chat$ be a continuous path such that \begin{itemize}
\item for $k\in\{1,\ldots,N\}$, $\xi_k(1)=\zeta_k$, $\xi_0(1)=0$, $\xi_\infty(1)=\infty$, 
\item for $k\in\{0,\ldots,N,\infty\}$, $\xi_k(0)=-M(\gamma(1))$, 
\item for $k\in\{0,\ldots,N\}$, $\xi_k([0,1))$ has no intersection with $\{\infty\}$,\ $\R_{\geq0}$, and $\zeta_j+\R_{\geq0}$, $j=1,\ldots,N$,
\item for $k=\infty$, $\xi_k(t)=(2t-1)M(\gamma(1))-2t\i$, for $t\in[0,\nicefrac{1}{2}]$, $\xi_k(t)=\frac{2t-1}{1-t}+(2t-2)\i$, for $t\in[\nicefrac{1}{2},1)$.
\end{itemize}Let $b_{k,g,[\gamma]}\in \widehat{M_{\gamma(1)}}$ be the end point of the path obtained by lifting the path $\xi_k$ in the covering space $\widehat{p_{\gamma(1),[\gamma']}}:\widehat{M_{\gamma(1)}}\rightarrow\Chat$ with starting point $\phi_{[\gamma]}^{-1}(g)$. For $k\in\{0,1,\ldots,N,\infty\}$, we define\begin{eqnarray}
\widetilde{Z_{k,g}}:\ \ \widetilde{\mathcal{B}}&\rightarrow&\widetilde{\widehat{\mathcal{M}}}\nn
\ [\gamma]&\mapsto&([\gamma],b_{k,g,[\gamma]}).\label{abstractsection5678}
\end{eqnarray}

It can be seen that $[\gamma]\mapsto \phi_{[\gamma]}^{-1}(g)$ is continuous, which implies that $\widetilde{Z_{k,g}}$ is continuous. By this continuity, we know that $\widetilde{Z_{k,g}}$ is holomorphic.

\subsection{Reduce $\widetilde{\mathcal{B}}$ to a cover $\mathcal{B}$ of finite folds}

In this subsection, we want to find an covering $u:\ \mathcal{B}\rightarrow F_N(\C^\times)$ and the unique map $v$ making the following diagram commutes:\[\begin{tikzcd}
	{\widetilde{\mathcal{B}}} && {\mathcal{B}} \\
	& {F_N(\C^\times)}
	\arrow["v", from=1-1, to=1-3]
	\arrow["{\tilde{u}}"', from=1-1, to=2-2]
	\arrow["{u:\text{ finite degree}}", from=1-3, to=2-2]
\end{tikzcd}\]such that \begin{itemize}
	\item $u:\ \mathcal{B}\rightarrow F_N(\C^\times)$ is a covering map of finite degree,
	\item the fiber bundles $p_{\widetilde{\mathcal{M}}}$, $p_{\widetilde{\widehat{\mathcal{M}}}}$, $\pi_{\widetilde{\mathcal{M}},\widetilde{\mathcal{B}}}$ and $\pi_{\widetilde{\widehat{\mathcal{M}}},\widetilde{\mathcal{B}}}$ can be reduced to fiber bundles over $\mathcal{S}$ or $\mathcal{B}$, where $\mathcal{S}$ is defined using the following pull back:\[\begin{tikzcd}
	{\mathcal{S}} & {F_{N+1}(\C^\times)} \\
	{\mathcal{B}} & {F_N(\C^\times)}
	\arrow[from=1-1, to=1-2]
	\arrow["{u^*\pi_N}"', from=1-1, to=2-1]
	\arrow["\lrcorner"{anchor=center, pos=0.125}, draw=none, from=1-1, to=2-2]
	\arrow["{\pi_N}", from=1-2, to=2-2]
	\arrow["u", from=2-1, to=2-2]
\end{tikzcd}\] Namely, all maps in the following left diagram exist and form pull back squares. Also, these maps holomorphically extends to the maps in the following right diagram which make the squares in the following right diagram pull back squares: 
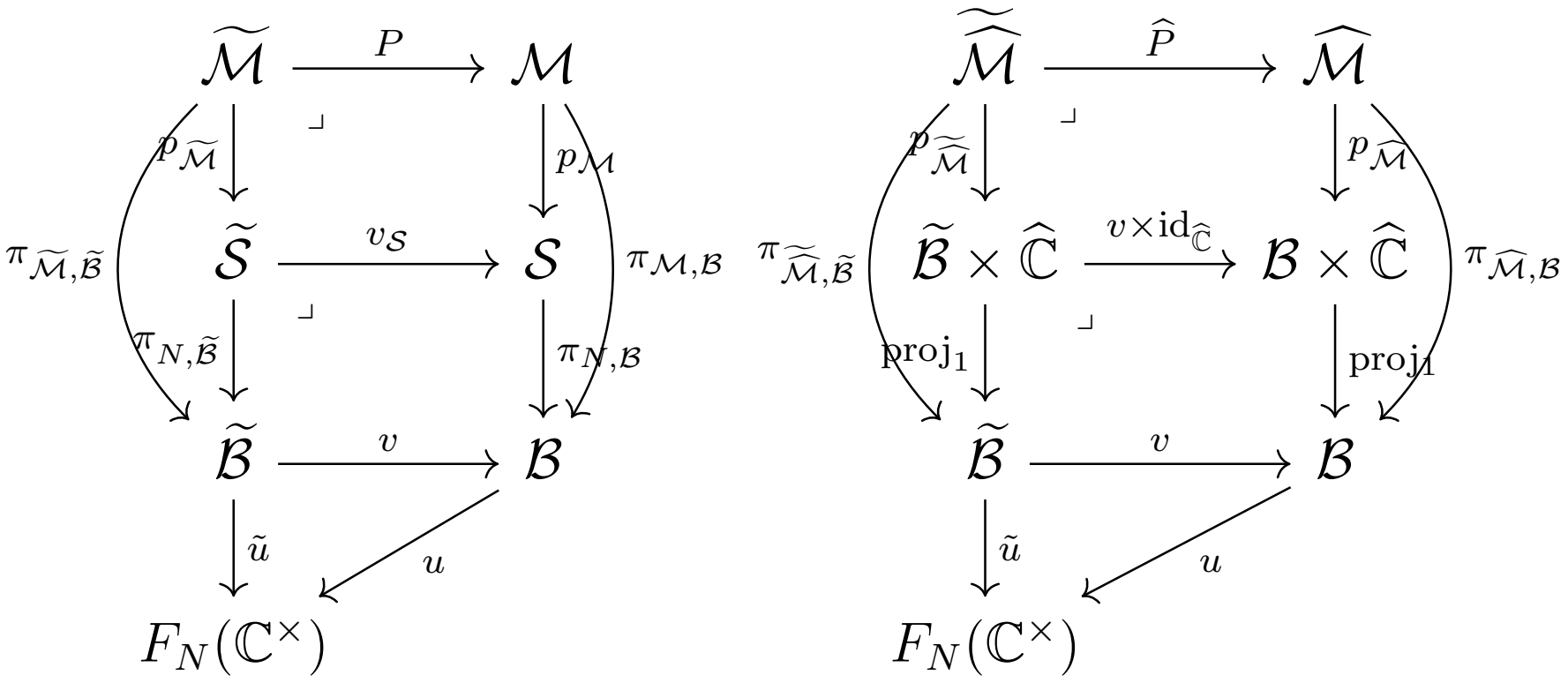
\begin{eqnarray}\begin{tikzcd}
	{\widetilde{\mathcal{M}}} & {\mathcal{M}} && {\widetilde{\widehat{\mathcal{M}}}} & {\widehat{\mathcal{M}}} \\
	{\widetilde{\mathcal{S}}} & {\mathcal{S}} && {\widetilde{\mathcal{B}}\times\Chat} & {\mathcal{B}\times\Chat} \\
	{\widetilde{\mathcal{B}}} & {\mathcal{B}} && {\widetilde{\mathcal{B}}} & {\mathcal{B}} \\
	{F_N(\C^\times)} &&& {F_N(\C^\times)}
	\arrow["P", from=1-1, to=1-2]
	\arrow["{p_{\widetilde{\mathcal{M}}}}"', from=1-1, to=2-1]
	\arrow["\lrcorner"{anchor=center, pos=0.125}, draw=none, from=1-1, to=2-2]
	\arrow["{\pi_{\widetilde{\mathcal{M}},\widetilde{\mathcal{B}}}}"', curve={height=30pt}, from=1-1, to=3-1]
	\arrow["{p_{\mathcal{M}}}", from=1-2, to=2-2]
	\arrow["{\pi_{\mathcal{M},\mathcal{B}}}", curve={height=-18pt}, from=1-2, to=3-2]
	\arrow["{\widehat{P}}", from=1-4, to=1-5]
	\arrow["{p_{\widetilde{\widehat{\mathcal{M}}}}}"', from=1-4, to=2-4]
	\arrow["\lrcorner"{anchor=center, pos=0.125}, draw=none, from=1-4, to=2-5]
	\arrow["{\pi_{\widetilde{\widehat{\mathcal{M}}},\widetilde{\mathcal{B}}}}"', curve={height=30pt}, from=1-4, to=3-4]
	\arrow["{p_{\widehat{\mathcal{M}}}}", from=1-5, to=2-5]
	\arrow["{\pi_{\widehat{\mathcal{M}},\mathcal{B}}}", curve={height=-30pt}, from=1-5, to=3-5]
	\arrow["{v_\mathcal{S}}", from=2-1, to=2-2]
	\arrow["{\pi_{N,\widetilde{\mathcal{B}}}}"', from=2-1, to=3-1]
	\arrow["\lrcorner"{anchor=center, pos=0.125}, draw=none, from=2-1, to=3-2]
	\arrow["{\pi_{N,\mathcal{B}}}", from=2-2, to=3-2]
	\arrow["{v\times\operatorname{id_{\Chat}}}", from=2-4, to=2-5]
	\arrow["{\operatorname{proj}_1}"', from=2-4, to=3-4]
	\arrow["\lrcorner"{anchor=center, pos=0.125}, draw=none, from=2-4, to=3-5]
	\arrow["{\operatorname{proj_1}}", from=2-5, to=3-5]
	\arrow["v", from=3-1, to=3-2]
	\arrow["{\tilde{u}}", from=3-1, to=4-1]
	\arrow["u", from=3-2, to=4-1]
	\arrow["v", from=3-4, to=3-5]
	\arrow["{\tilde{u}}", from=3-4, to=4-4]
	\arrow["u", from=3-5, to=4-4]
\end{tikzcd}\label{9yiduidiagram4}\end{eqnarray}
\end{itemize}
Recall the anti-homomorphism\begin{align}
	\varphi_\zeta:\ \pi_1\left(F_N(\C^\times),\zeta\right)\rightarrow\operatorname{Aut}\left(\pi_1\left(\Chat\setminus X_\zeta,-M(\zeta)\right)\right)\nonumber
\end{align}defined in \eqref{griou3panyti}. It induces the following left $\pi_1\left(F_N(\C^\times),\zeta\right)$-action:\begin{eqnarray}
	\pi_1\left(F_N(\C^\times),\zeta\right)\times\operatorname{Hom}(\pi_1(\Chat\setminus X_\zeta,-M(\zeta)),G^{\operatorname{op}})&\rightarrow&\operatorname{Hom}(\pi_1(\Chat\setminus X_\zeta,-M(\zeta)),G^{\operatorname{op}})\nn
	([\alpha],\psi)&\mapsto&\psi\circ\varphi_\zeta([\alpha])\label{groupactiononononn13}
\end{eqnarray}
Notice that $\pi_1(\Chat\setminus X_\zeta,-M(\zeta))$ is isomorphic to the free group generated by $N+1$ free generators. Therefore, we know that\begin{align}
	\operatorname{Hom}(\pi_1(\Chat\setminus X_\zeta,-M(\zeta)),G^{\operatorname{op}})\cong \operatorname{Hom}_{\underline{Sets}}(\{1,\ldots,N+1\},G^{\operatorname{op}})\cong G^{N+1}.
\end{align}Therefore, we have the following group homomorphism\begin{align}
	\pi_1(F_N(\C^\times),\zeta)\rightarrow\operatorname{Sym}\left(G^{N+1}\right),\label{806860860}
\end{align}where the group $\operatorname{Sym}\left(G^{N+1}\right)$ is of order $\left(|G|^{N+1}\right)!<\infty$. Let \begin{align}
	&K_\zeta=\Big\{[\alpha]\in \pi_1(F_N(\C^\times),\zeta)\Big| \psi_{(\zeta,-M(\zeta))}\circ\varphi_\zeta([\beta])\circ\varphi_\zeta([\alpha])=\psi_{(\zeta,-M(\zeta))}\circ\varphi_\zeta([\beta]),\nn
	&\qquad\qquad\qquad\qquad\qquad\ \text{for all }[\beta]\in \pi_1(F_N(\C^\times),\zeta)\Big\}.\nonumber
\end{align}In other words, $K_\zeta\unlhd\pi_1(F_N(\C^\times),\zeta)$ is the largest normal subgroup of $\pi_1(F_N(\C^\times),\zeta)$ contained in the stabilizer of $\psi_{(\zeta,-M(\zeta))}$ under the group action \eqref{groupactiononononn13}. We know that $K_\zeta$ is a subgroup of $\pi_1(F_N(\C^\times),\zeta)$ with finite index because $$
K_\zeta=\operatorname{ker}\Big(\pi_1(F_N(\C^\times),\zeta)\rightarrow\operatorname{Sym}\left(\big\{\psi_{(\zeta,-M(\zeta))}\circ\varphi_\zeta([\beta])\ \big|\ [\beta]\in \pi_1(F_N(\C^\times),\zeta)\big\}\right)\Big),
$$where the set $$\big\{\psi_{(\zeta,-M(\zeta))}\circ\varphi_\zeta([\beta])\ \big|\ [\beta]\in \pi_1(F_N(\C^\times),\zeta)\big\},$$i.e. the orbit containing $\psi_{(\zeta,-M(\zeta))}$, as a subset of $\operatorname{Hom}(\pi_1(\Chat\setminus X_\zeta,-M(\zeta)),G^{\operatorname{op}})$, is finite. For $\zeta,\zeta'\in F_N(\C^\times)$, let $r:[0,1]\rightarrow F_N(\C^\times)$ from $\zeta$ to $\zeta'$, which is continuous in the cutted space $F_{0,N}^0(\C^\times)$ (such a path is homotopically unique). One can check directly that\begin{align}
	K_{\zeta'}=\{[r^{-1}\cdot\alpha\cdot r]\ |\ [\alpha]\in K_\zeta\}.\nonumber
\end{align}
Since $\pi_1(F_N(\C^\times),\zeta)\cong \operatorname{Deck}\big(\widetilde{\mathcal{B}}/F_N(\C^\times)\big)$, $K_\zeta$ can be regarded as a subgroup of $\operatorname{Deck}\big(\widetilde{\mathcal{B}}/F_N(\C^\times)\big)$. Different values of $\zeta$ give the same subgroup of $\operatorname{Deck}\big(\widetilde{\mathcal{B}}/F_N(\C^\times)\big)$.

Define\begin{align}
	\mathcal{B}=\widetilde{\mathcal{B}}/K_\zeta.
\end{align}It can also be represented as $\mathcal{B}=\widetilde{\mathcal{B}}/K_\zeta$, where $\sim_{\widetilde{\mathcal{B}}}$ is the equivalent relation on $\widetilde{\mathcal{B}}$ generated by \begin{align}
	[\alpha']\sim_{\widetilde{\mathcal{B}}}[(\alpha\cdot\theta)']=[\alpha'\cdot\theta],\ \zeta\in F_N(\C^\times),\ [\alpha]\in\pi_1(F_N(\C^\times),\zeta),\ [\theta]\in K_\zeta.\label{defvandu}
\end{align}We know that $\mathcal{B}$ is a holomorphic cover of $F_N(\C^\times)$. Here, one should recall the notation introduced in \eqref{bghjvbh234jhg} and \eqref{vhjivghjui2}. Let \begin{align}
v:\widetilde{\mathcal{B}}\rightarrow\mathcal{B},\ u:\mathcal{B}\rightarrow F_N(\C^\times)\label{uvde13f}
\end{align} denote the canonical projection and the covering map, respectively. We have $u\circ v=\widetilde{u}$.

We know that $\operatorname{deg}(u:\mathcal{B}\rightarrow F_N(\C^\times))<\infty$.

For any $[\theta]\in K_\zeta$, and any $[\alpha]\in \pi_1(F_N(\C^\times),\zeta)$, we know that \begin{align}
	&\mathcal{F}_{G,\Chat\setminus X_\zeta,-M(\zeta)}(M_{\zeta},p_{\zeta,[\alpha\cdot\theta]})\nn
	=&\psi_{(\zeta,-M(\zeta))}\circ\varphi_\zeta([(\alpha\cdot\theta)^{-1}])=\psi_{(\zeta,-M(\zeta))}\circ\varphi_\zeta([\theta^{-1}\cdot\alpha^{-1}])\nn
	=&\psi_{(\zeta,-M(\zeta))}\circ\varphi_\zeta([\alpha]^{-1})\circ\varphi_\zeta([\theta]^{-1})=\psi_{(\zeta,-M(\zeta))}\circ\varphi_\zeta([\alpha]^{-1})\nn
	=&\mathcal{F}_{G,\Chat\setminus X_\zeta,-M(\zeta)}(M_{\zeta},p_{\zeta,[\alpha]}).\nonumber
\end{align}Therefore, as pointed principal $G$-bundles over $\Chat\setminus X_\zeta$, we have $(M_{\zeta},p_{\zeta,[\alpha]})\cong(M_{\zeta},p_{\zeta,[\alpha\cdot\theta]})$. Let $$Q_{[\alpha\cdot\theta],[\alpha]}: M_{\zeta}\rightarrow M_{\zeta}$$ be a such a isomorphism. We have \begin{align}
p_{\zeta,[\alpha\cdot\theta]}\circ Q_{[\alpha\cdot\theta],[\alpha]}= p_{\zeta,[\alpha]}.\label{QQQsati3602q61968}
\end{align} Since $Q_{[\alpha\cdot\theta],[\alpha]}$ is an isomorphism of holomorphic covers, we know that $Q_{[\alpha\cdot\theta],[\alpha]}$ is holomorphic, and can be holomorphically extended to the map $$\widehat{Q_{[\alpha\cdot\theta],[\alpha]}}: \widehat{M_{\zeta}}\rightarrow \widehat{M_{\zeta}}.$$

Notice that since $G$ is discrete, $Q_{[\alpha\cdot\theta],[\alpha]}$ is the unique isomorphism of pointed principal $G$-bundles (i.e. base-point-preserving principal $G$-bundle isomorphism). Because of this uniqueness, we know that for any $\zeta\in F_N(\C^\times)$, $[\alpha]\in\pi_1(F_N(\C^\times),\zeta)$, $[\theta_1],[\theta_2]\in K_\zeta$,\begin{align}
&Q_{[\alpha\cdot\theta_1\cdot\theta_2],[\alpha\cdot\theta_1]}\circ Q_{[\alpha\cdot\theta_1],[\alpha]}=Q_{[\alpha\cdot\theta_1\cdot\theta_2],[\alpha]},\label{Q_Decentcond1}\\
&Q_{[\alpha],[\alpha]}=\operatorname{id}_{M_{\zeta}}.\label{Q_Decentcond2}
\end{align}

 Consider the pull back\[\begin{tikzcd}
	{\widetilde{\mathcal{B}}\times_{{\mathcal{B}}}\widetilde{\mathcal{B}}} & {\widetilde{\mathcal{B}}} \\
	{\widetilde{\mathcal{B}}} & {\mathcal{B}}
	\arrow["{\operatorname{proj}_2}", from=1-1, to=1-2]
	\arrow["{\operatorname{proj}_1}"', from=1-1, to=2-1]
	\arrow["\lrcorner"{anchor=center, pos=0.125}, draw=none, from=1-1, to=2-2]
	\arrow["u"', from=1-2, to=2-2]
	\arrow["u", from=2-1, to=2-2]
\end{tikzcd}\]We consider the pull back bundles of $\pi_{\widetilde{\mathcal{M}},\widetilde{\mathcal{B}}}$ along $\operatorname{proj}_1$ and $\operatorname{proj}_2$:\[\begin{tikzcd}
	{\operatorname{proj}_1^*(\widetilde{\mathcal{M}})} & {\widetilde{\mathcal{M}}} && {\operatorname{proj}_2^*(\widetilde{\mathcal{M}})} & {\widetilde{\mathcal{M}}} \\
	{\widetilde{\mathcal{B}}\times_{{\mathcal{B}}}\widetilde{\mathcal{B}}} & {\widetilde{\mathcal{B}}} && {\widetilde{\mathcal{B}}\times_{{\mathcal{B}}}\widetilde{\mathcal{B}}} & {\widetilde{\mathcal{B}}}
	\arrow[from=1-1, to=1-2]
	\arrow["{\operatorname{proj}_1^*(\pi_{\widetilde{\mathcal{M}},\widetilde{\mathcal{B}}})}"', from=1-1, to=2-1]
	\arrow["\lrcorner"{anchor=center, pos=0.125}, draw=none, from=1-1, to=2-2]
	\arrow["{\pi_{\widetilde{\mathcal{M}},\widetilde{\mathcal{B}}}}", from=1-2, to=2-2]
	\arrow[from=1-4, to=1-5]
	\arrow["{\operatorname{proj}_2^*(\pi_{\widetilde{\mathcal{M}},\widetilde{\mathcal{B}}})}"', from=1-4, to=2-4]
	\arrow["\lrcorner"{anchor=center, pos=0.125}, draw=none, from=1-4, to=2-5]
	\arrow["{\pi_{\widetilde{\mathcal{M}},\widetilde{\mathcal{B}}}}", from=1-5, to=2-5]
	\arrow["{\operatorname{proj}_1}", from=2-1, to=2-2]
	\arrow["{\operatorname{proj}_2}", from=2-4, to=2-5]
\end{tikzcd}\]Here, we have\begin{align}
	&\widetilde{\mathcal{B}}\times_{{\mathcal{B}}}\widetilde{\mathcal{B}}=\left\{([\alpha],[\beta])\in\widetilde{\mathcal{B}}\times\widetilde{\mathcal{B}}\ \middle|\ \alpha(1)=\beta(1),\ [\alpha]=[\beta\!\cdot\!\theta]\text{ for some }[\theta]\in\pi_1\left(F_N(\C^\times),\beta(1)\right)\right\},\nn
	&\qquad\ \ \ \ =\left\{([\alpha],[\alpha\cdot\theta])\in\widetilde{\mathcal{B}}\times\widetilde{\mathcal{B}}\ \middle|\ [\theta]\in\pi_1\left(F_N(\C^\times),\alpha(1)\right)\right\}\nonumber\\
	&\operatorname{proj}_1^*(\widetilde{\mathcal{M}})=\left\{([\alpha],[\alpha\cdot\theta],a)\ \middle|\ [\alpha]\in\widetilde{\mathcal{B}},\ [\theta]\in\pi_1\left(F_N(\C^\times),\alpha(1)\right),\ a\in M_{\alpha(1)}\right\}\nn
	&\operatorname{proj}_2^*(\widetilde{\mathcal{M}})=\left\{([\alpha],[\alpha\cdot\theta],a)\ \middle|\ [\alpha]\in\widetilde{\mathcal{B}},\ [\theta]\in\pi_1\left(F_N(\C^\times),\alpha(1)\right),\ a\in M_{(\alpha\cdot\theta)(1)}\right\}\nn
	&\qquad\qquad\ \ =\left\{([\alpha],[\alpha\cdot\theta],a)\ \middle|\ [\alpha]\in\widetilde{\mathcal{B}},\ [\theta]\in\pi_1\left(F_N(\C^\times),\alpha(1)\right),\ a\in M_{\alpha(1)}\right\}.\nonumber
\end{align}
Define \begin{eqnarray}
	\Phi:\ \ \operatorname{proj}_1^*(\widetilde{\mathcal{M}})&\rightarrow&\operatorname{proj}_2^*(\widetilde{\mathcal{M}})\nn
	([\alpha],[\alpha\cdot\theta],a)&\mapsto&([\alpha],[\alpha\cdot\theta],Q_{[\alpha'\cdot\theta],[\alpha']}(a))
\end{eqnarray}
Write $\alpha(1)=\zeta$. Recall the isomorphism \eqref{870vbhsduj}. Under the `local chart', the map $\Phi$ can be represented as \begin{eqnarray}
	U_{\zeta,-M(\zeta)}[\alpha]\times M_{\zeta}&\rightarrow& U_{\zeta,-M(\zeta)}[\alpha]\times M_{\zeta}\label{mnhgtvghjui3r5}\\
	([\alpha\cdot\beta],a)&\mapsto&([\alpha\cdot\beta],\varphi_{[\alpha\cdot\theta\cdot\beta]}\circ Q_{[\alpha'\cdot\theta\cdot\beta],[\alpha'\cdot\beta]}\circ \varphi_{[\alpha\cdot\beta]}^{-1}(a)).\nonumber
\end{eqnarray}

Recall that \eqref{vghjuibvhj234} is a covering map. Since for each $[\alpha\cdot\beta]$, the map $a\mapsto\varphi_{[\alpha\cdot\theta\cdot\beta]}\circ Q_{[\alpha'\cdot\theta\cdot\beta],[\alpha'\cdot\beta]}\circ \varphi_{[\alpha\cdot\beta]}^{-1}(a)$ is a isomorphism of principal $G$-bundles (perserving the base points and the $G$-action), we know that \eqref{mnhgtvghjui3r5} is smooth if and only if \begin{eqnarray}
	U_{\alpha(1),-M(\zeta)}[\alpha]\times U_{\zeta,-M(\zeta)}[\alpha\cdot\theta]\times M_{\zeta}&\rightarrow&  \Chat\setminus X_{\beta(1)}\nn
	([\alpha\cdot\beta],a)&\mapsto&p'_{[\alpha\cdot\theta\cdot\beta],[\alpha'\cdot\theta]}\circ\varphi_{[\alpha\cdot\theta\cdot\beta]}\circ Q_{[\alpha'\cdot\theta\cdot\beta],[\alpha'\cdot\beta]}\circ \varphi_{[\alpha\cdot\beta]}^{-1}(a).\nonumber
\end{eqnarray}is smooth. By \eqref{pppppasvfhb9}, \eqref{QQQsati3602q61968}, \eqref{defppiezetagammapie}, and the smoothness of \eqref{smoothLLLL98}, we know that \begin{align}
	&p'_{[\alpha\cdot\theta\cdot\beta],[\alpha'\cdot\theta]}\circ\varphi_{[\alpha\cdot\theta\cdot\beta]}\circ Q_{[\alpha'\cdot\theta\cdot\beta],[\alpha'\cdot\beta]}\circ \varphi_{[\alpha\cdot\beta]}^{-1}(a)\nn
	=&p_{\zeta,[\alpha\cdot\theta]}\circ Q_{[\alpha'\cdot\theta\cdot\beta],[\alpha'\cdot\beta]}\circ \varphi_{[\alpha\cdot\beta]}^{-1}(a)\nn
	=&p_{\zeta,[\alpha'\cdot\beta]}\circ \varphi_{[\alpha\cdot\beta]}^{-1}(a)\nn
	=&p'_{[\alpha\cdot\beta],[\alpha']}(a)=L([\alpha\cdot\beta],p_{\zeta,[\alpha']}(a))
\end{align}is a smooth function in $([\alpha\cdot\beta],a)$. Therefore, we know that $\Phi$ is a smooth function. Replacing $Q_{[\alpha'\cdot\theta],[\alpha']}$ by $Q_{[\alpha'],[\alpha'\cdot\theta]}$, we obtain the inverse of $\Phi$. Therefore, using the same mathod, we can prove that $\Phi^{-1}$ is also a smooth function. Therefore, $\Phi$ is an isomorphism (as fiber bundles over $\widetilde{\mathcal{B}}\times_{\mathcal{B}}\widetilde{\mathcal{B}}$) of $\operatorname{proj}_1^*(\widetilde{\mathcal{M}})$ and $\operatorname{proj}_2^*(\widetilde{\mathcal{M}})$.

Recall the notation \eqref{858sdhgvbvj}. Define$$
\mathcal{M}=\widetilde{\mathcal{M}}/\sim_{\widetilde{\mathcal{M}}}
$$where $\sim_{\widetilde{\mathcal{M}}}$ is the equivalent relation on $\widetilde{\mathcal{M}}$ generated by\begin{align}
	([\alpha'],a)\sim_{\widetilde{\mathcal{M}}}\big([\alpha'\cdot\theta],Q_{[\alpha\cdot\theta],[\alpha]}(a)\big),\ \ \zeta\in F_N(\C^\times),\ [\alpha]\in \pi_1(F_N(\C^\times),\zeta),\ a\in M_\zeta,\ [\theta]\in K_\zeta.\nonumber
\end{align}

By the bundle isomorphism $\Phi: \operatorname{proj}_1^*(\widetilde{\mathcal{M}})\cong\operatorname{proj}_2^*(\widetilde{\mathcal{M}})$ and also \eqref{Q_Decentcond1}, \eqref{Q_Decentcond2}, we know that $\mathcal{M}$ is naturally a complex manifold, and the canonical projection $P:\ \widetilde{\mathcal{M}}\rightarrow \mathcal{M}$ is holomorphic. It is not hard to argue that every map in the diagram \eqref{9yiduidiagram4} is well-defined and holomorphic. For $([\gamma],a)\in\widetilde{\mathcal{M}}$, we denote the $\sim_{\widetilde{\mathcal{M}}}$-equivalent class containing $([\gamma],a)$ by \begin{align}
\{[\gamma],a\}_{\mathcal{M}}.
\end{align}Therefore,\begin{align}
	&\mathcal{M}=\left\{\{[\gamma],x\}_{\mathcal{M}}\middle|[\gamma]\in\widetilde{\mathcal{B}},x\in M_{\gamma(1)}\right\},\nn
	&\mathcal{S}=\left\{(v([\gamma]),a)\middle|[\gamma]\in\widetilde{\mathcal{B}},a\in \Chat\setminus X_{\gamma(1)}\right\},\nonumber
\end{align}and\begin{eqnarray}
	P:\widetilde{\mathcal{M}}&\rightarrow&\mathcal{M}\nn
	([\gamma], x),\text{ where }[\gamma]\in\widetilde{\mathcal{B}}, x\in M_{\gamma(1)}&\mapsto&\{[\gamma],x\}_{\mathcal{M}}.
\end{eqnarray}We also write\begin{align}
	\widehat{\mathcal{M}}=\left\{\{[\gamma],x\}_{\widehat{\mathcal{M}}}\middle|[\gamma]\in\widetilde{\mathcal{B}},x\in \widehat{M_{\gamma(1)}}\right\}.
\end{align}
We have\begin{eqnarray}
	p_{\mathcal{M}}:\ \ \mathcal{M}&\rightarrow&\mathcal{S}\nn
	\{[\gamma], x\}_\mathcal{M}&\mapsto&\big(v([\gamma]),p_{\gamma(1),[\gamma']}(x)\big).
\end{eqnarray}and \begin{eqnarray}
	\pi_{\mathcal{M},\mathcal{B}}:\ \ \mathcal{M}&\rightarrow&\mathcal{B}\nn
	\{[\gamma], a\}_\mathcal{M}&\mapsto&v([\gamma]).
\end{eqnarray}

We would finish this section by reduce the sections $\widetilde{Z_{k}}$ and $\widetilde{Z_{k,g}}$ to sections of the maps $\mathcal{B}\times\Chat\rightarrow\mathcal{B}$ and $\mathcal{M}\rightarrow\mathcal{B}$. Namely, for $k\in\{0,\ldots,N,\infty\}$ and $g\in G$, we want holomorphic sections\begin{align}
	Z_k:\ \ \mathcal{B}\rightarrow\mathcal{B}\times\Chat
\end{align}and 
\begin{align}
	Z_{k,g}:\ \ \mathcal{B}\rightarrow\mathcal{M}
\end{align}such that the following diagrams commute:\begin{eqnarray}
\begin{tikzcd}
	{\widetilde{\mathcal{B}}\times\Chat} & {\mathcal{B}\times\Chat} & {\widetilde{\widehat{\mathcal{M}}}} & {\widehat{\mathcal{M}}} \\
	{\widetilde{\mathcal{B}}} & {\mathcal{B}} & {\widetilde{\mathcal{B}}} & {\mathcal{B}}
	\arrow["{v\times\operatorname{id}}", from=1-1, to=1-2]
	\arrow["{\widehat{P}}", from=1-3, to=1-4]
	\arrow["{\widetilde{Z}_{k}}"', from=2-1, to=1-1]
	\arrow["v", from=2-1, to=2-2]
	\arrow["{Z_k}", from=2-2, to=1-2]
	\arrow["{\widetilde{Z_{k,g}}}", from=2-3, to=1-3]
	\arrow["v", from=2-3, to=2-4]
	\arrow["{Z_{k,g}}", from=2-4, to=1-4]
\end{tikzcd}\label{diagrrrrmam12}
\end{eqnarray}Since $Z_k$ can be obtained by composing $Z_{k,g}$ with $p_{\widehat{\mathcal{M}}}$, we only need to construct $Z_{k,g}$.
Suppose $[\gamma_1],\ [\gamma_2]\in\widehat{\mathcal{B}}$ such that $v([\gamma_1])=v([\gamma_2])$, we need to check that $\widehat{P}\circ \widetilde{Z_{k,g}}([\gamma_1])=\widehat{P}\circ \widetilde{Z_{k,g}}([\gamma_2])$. 

Since $v([\gamma_1])=v([\gamma_2])$, we know that there (homotopically uniquely) exists $[\theta]\in K_{\gamma_1(1)}$ such that $[\gamma_1\cdot\theta]=[\gamma_2]$. We know that $\widetilde{Z_{k,g}}([\gamma_1])=([\gamma_1], b_{k,g,[\gamma_1]})$, and $\widetilde{Z_{k,g}}([\gamma_2])=([\gamma_1\cdot\theta], b_{k,g,[\gamma_1\cdot\theta]})$ where $b_{k,g,[\gamma_1]}, b_{k,g,[\gamma_1\cdot\theta]}\in \widehat{M_{\gamma_1(1)}}$ are the end points of the paths obtained by lifting $\xi_k$ to paths in $\widehat{M_{\gamma_1(1)}}$ with starting points $\phi^{-1}_{[\gamma_1]}(g)$ and $\phi^{-1}_{[\gamma_1\cdot\theta]}(g)$, respectively. We need to prove that $\widehat{P}\circ \widetilde{Z_{k,g}}([\gamma_1])=\widehat{P}\circ \widetilde{Z_{k,g}}([\gamma_2])$, which is equivalent to $$
\left\{[\gamma_1], b_{k,[\gamma_1]}\right\}_{\mathcal{M}}=\left\{[\gamma_1\cdot\theta], b_{k,[\gamma_1\cdot\theta]}\right\}_{\mathcal{M}},
$$which is equivalent to \begin{align}
	b_{k,g,[\gamma_1\cdot\theta]}=\widehat{Q_{[\gamma_1'\cdot\theta],[\gamma_1']}}(b_{k,g,[\gamma_1]}).\label{vgh895}
\end{align}
Notice that $Q_{[\gamma_1'\cdot\theta],[\gamma_1']}$ is an isomorphism of pointed prinpcal $G$-bundles, which means on the fibers it induces isomorphisms of right $G$-sets. Therefore, by the definition of $b_{[\gamma]}$, and the uniqueness of path lifting property, we know that \eqref{vgh895} holds. Therefore, we know that $Z_{k,g}$ is set-theortically well-defined. Since $\widehat{P}$, $\widetilde{Z_{k,g}}$, and $v$ are all holomorphic, by the right diagram in \eqref{diagrrrrmam12}, we know that $Z_{k,g}$ is holomorphic.

\subsection{An explicit construction of $M_\lambda$}\label{explicitCC}

In sections 8.5, 8.6, 8.7 and 9, we assume the futher condition
\begin{align}
	&0<|\zeta_N|<\cdots<|\zeta_1|,\text{ and }\label{notesscondition1}\\
	&0<\Im(\zeta_N)<\ldots<\Im(\zeta_1).\label{notesscondition}
\end{align}For $\zeta$ that does not satisfy these conditions, one still can do the same construction as this section with some details being modified. Let\begin{align}
&l=\min\{\Im(\zeta_{1}-\zeta_2),\ldots,\Im(\zeta_{N-1}-\zeta_{N}),\Im(\zeta_{N})\}.\label{832}
\end{align} 

Now we construct this covering space $M_\zeta=\mathcal{F}_{G,\Chat\setminus X_\zeta, z_1}^{-1}(\psi_{(\zeta,z_1)})$ of $\Chat\setminus X_\zeta$ explicitly. 

	For any $g\in G$, we define a complex manifold with boundary $\Chat_{X_\zeta,g,+}$ as the following: Set-theoretically, $\Chat_{X_\zeta,g,+}=\Chat\setminus X_\zeta$. Topologically, the collection of open sets of $\Chat_{X_\zeta,g,+}$ is the minimal collection which satisfies the open sets axioms and contains\begin{itemize}
	\item open sets of $\Chat\setminus X_\zeta$ in the standard metric space topology,
	\item the set $\{z\in\C |\ \Re(z)>0,\ 0\leq\Im(z)<\frac{l}{2}\}$,
	\item the sets $\{z\in\C |\ \Re(z-\zeta_i)>0,\ 0\leq\Im(z-\zeta_i)<\frac{l}{2}\}$ for $i=1,\ldots,N$,
\end{itemize}where $l$ is defined in \eqref{832}. Similarly, we define a complex manifold with boundary $\Chat_{X_\zeta,g,-}$ as the following: Set-theoretically, $\Chat_{X_\zeta,g,-}=\Chat\setminus X_\zeta$. Topologically, the collection of open sets of $\Chat_{X_\zeta,g,-}$ is the minimal collection which satisfies the open sets axioms and contains\begin{itemize}
	\item open sets of $\Chat\setminus X_\zeta$ in the standard metric space topology,
	\item the set $\{z\in\C |\ \Re(z)>0,\ -\frac{l}{2}<\Im(z)\leq0\}$,
	\item the sets $\{z\in\C |\ \Re(z-\zeta_i)>0,\ -\frac{l}{2}<\Im(z-\zeta_i)\leq0\}$ for $i=1,\ldots,N$.
\end{itemize}

The boundary $\partial\left(\Chat_{X_\zeta,g,\pm}\right)=\{z\in\Chat_{X_\zeta,g,\pm}|z\in\R_{+}\}\cup\{z\in\Chat_{X_\zeta,g,\pm}|z-\zeta_i\in\R_{+}\text{ for some }i=1,\ldots,N\}$. Either of the topological spaces $\Chat_{X_\zeta,g,\pm}$ has a unique structure of complex manifold with boundary, such that the set-theoretic identity map \begin{align}
\iota_{X_\zeta,g,\pm}: \Chat_{X_\zeta,g,\pm}\rightarrow \Chat\setminus X_\zeta\label{iottta}
\end{align} is holomorphic (Note that $\iota_{X_\zeta,g,\pm}$ is bijective and continuous, but not homeomorphic). 

We define $\Chat_{X_\zeta,g}=\Chat_{X_\zeta,g,+}\sqcup\Chat_{X_\zeta,g,-}/\overset{_{_\sim}}{\sim}$, equipped with the quotient topology of the disjoint union topology on $\Chat_{X_\zeta,g,+}\sqcup\Chat_{X_\zeta,g,-}$, where $\overset{_{_\sim}}{\sim}$ is the equivalent relation on $\Chat_{X_\zeta,g,+}\sqcup\Chat_{X_\zeta,g,-}$ generated by\begin{align}
\iota_{X_\zeta,g,+}^{-1}(a)\overset{_{_\sim}}{\sim}\iota_{X_\zeta,g,-}^{-1}(a),\ \ \text{ for any }a\in\left(\Chat\setminus X_\zeta\right)\setminus\left(\R_+\cup\cup_{i=1}^N(\zeta_i+\R_+)\right).\nonumber
\end{align}The topological spaces $\Chat_{X_\zeta,g}$ have a unique structure of complex manifold with boundary, such that the natrual inclusion maps $\Chat_{X_\zeta,g,\pm}\hookrightarrow\Chat_{X_\zeta,g}$ (using which we view $\Chat_{X_\zeta,g,\pm}$ as subsets of $\Chat_{X_\zeta,g}$) are both holomorphic. We naturally extend the map ${\iota_{X_\zeta,g,\pm}}$ to $\iota_{X_\zeta,g}: \Chat\rightarrow\Chat\setminus X_\zeta$, such that the following diagram commutes:\[\begin{tikzcd}
	{\Chat_{X_\zeta,g,+}} & {\Chat_{X_\zeta,g}} & {\Chat_{X_\zeta,g,-}} \\
	& {\Chat\setminus X_\zeta}
	\arrow[hook, from=1-1, to=1-2]
	\arrow["{\iota_{X_\zeta,g,+}}"'{pos=0.2}, from=1-1, to=2-2]
	\arrow["{\iota_{X_\zeta,g}}"', from=1-2, to=2-2]
	\arrow[hook', from=1-3, to=1-2]
	\arrow["{\iota_{X_\zeta,g,-}}"{pos=0.4}, from=1-3, to=2-2]
\end{tikzcd}\]

Notice that $\iota_{X_\zeta,g,\pm}$ are both bijective, but the map $\iota_{X,g}$ is not injective since the boundary is `doubled'.

The next step is to glue $\Chat_{X_\zeta,g}$ together for all $g\in G$. Recall the definition \eqref{GKdef}. We define an equivalent relation $\sim$ on the disjoint union $$\bigsqcup_{g\in G}\Chat_{X_\zeta,g}$$ as the following: Let $\sim$ be the equivalent relation generated by 

\begin{itemize}
	\item $\iota_{X_\zeta,g,+}^{-1}(r)\sim\iota_{X_\zeta,(g_1\cdots g_N)\cdot g_{N+1}\cdot(g_1\cdots g_N)^{-1}g,-}^{-1}(r)$, for any $g\in G$ and $r\in\R_+$,
	\item $\iota_{X_\zeta,g,+}^{-1}(r+\zeta_i)\sim\iota_{X_\zeta,(g_1\cdots g_{i-1})\cdot g_i\cdot (g_1\cdots g_{i-1})^{-1}g,-}^{-1}(r+\zeta_i)$, for any $g\in G$, $r\in\R_+$, and $i=1,\ldots,N$. (If $i=1$, the notation $g_1\cdots g_{i-1}$ means the identity element $e\in G$.)
\end{itemize}

Let $$M_\zeta=\left(\bigsqcup_{g\in G}\Chat_{X_\zeta,g}\right)/\sim$$equipped with the quotient space topology, and $p_1:\bigsqcup_{g\in G}\Chat_{X_\zeta,g}\rightarrow M_\zeta$ be the canonical quotient map. It can be seen from the definition of $\sim$ that the map\begin{eqnarray*}
	\iota_{X_\zeta}: \bigsqcup_{g\in G}\Chat_{X_\zeta,g}&\rightarrow&\Chat\setminus X_\zeta\\
\Chat_{X_\zeta,g}\ni z&\mapsto&\iota_{X_\zeta,g}(z)
\end{eqnarray*}factors through $p_1$ in a unique way. In other words, there uniquely exists a map $p_\zeta:M_\zeta\rightarrow\Chat\setminus X_\zeta$ such that $p_\zeta\circ p_1=\iota_{X_\zeta}$. It can be shown that $p_\zeta$ is a covering map. Using the composition $\Chat_{X_\zeta,g,+}\hookrightarrow\Chat_{X_\zeta,g}\hookrightarrow\bigsqcup_{g\in G}\Chat_{X_\zeta,g}\overset{p_1}{\rightarrow}M_\zeta$, we naturally view $\Chat_{X_\zeta,g,+}$ (and similarly for $\Chat_{X_\zeta,g,-}$) as a subspace of $M_\zeta$ for any $g\in G$. We know that as a set, $M_\zeta$ can be be written as the following disjoint union:$$
M_\zeta=\bigsqcup_{g\in G}\Chat_{X_\zeta,g,+}=\bigsqcup_{g\in G}\Chat_{X_\zeta,g,-}.
$$It can be seen that $M_\zeta$ has a unique structure of complex manifold \textbf{without boundary} such that $p_\zeta$ and $p_1$ are both holomorphic maps (of complex manifolds possibly with boundary).

\begin{lemma}
	Let $g\in G$, and $z\in \Chat\setminus X_\zeta$. Let $z'=\iota_{X_\zeta,g,+}^{-1}(z)\in M_\zeta$. We know that $p(z')=z$. Let $x:[0,1]\rightarrow \Chat\setminus X_\zeta$ be a loop with $x(0)=x(1)=z$. Let $\hat{x}:[0,1]\rightarrow M$ be the unique lifting of $x$ with $\hat{x}(0)=z'$. Then, \begin{align}
	\hat{x}(1)=\iota_{X_\zeta,\psi_{z}([x])g,+}^{-1}(z),\label{lif1}
	\end{align}where $[x]$ is the element in $\pi_1\left(\Chat\setminus X_\zeta,z\right)$ represented by $x$.
\end{lemma}

We call $M_\zeta$ and $\widehat{M_\zeta}$\textit{ the covering space of $\Chat\setminus X_\zeta$ associated to $(X_\zeta,G,\psi_{z_1})$} and\textit{ the compact branched covering space of $\Chat$ associated to $(X_\zeta,G,\psi_{z_1})$}.

\subsection{Explicit charts around branched points}\label{explicitCharts}

Recall that the covering map $p_\zeta:M_\zeta\rightarrow\Chat\setminus X_\zeta$ can be extended to a branched covering map $\widehat{p_\zeta}: \widehat{M_\zeta}\rightarrow\Chat$, where $\widehat{M_\zeta}$ is a compact Riemann surface and $\widehat{p_\zeta}$ is holomorphic. The set of branched points of $\widehat{p_\zeta}$ is contained in $\widehat{p_\zeta}^{-1}\left(X_\zeta\right)$.

In this section, we explicitly construct charts at each points in $\widehat{p_\zeta}^{-1}\left(X_\zeta\right)$.

\begin{itemize}
\item Points contained in $\widehat{p_\zeta}^{-1}(0)$:
\end{itemize} 
Recall that $\Chat_{X_\zeta,g,+}$ can be viewed as a subspace of ${M_\zeta}$ by using the construction in Section 8.2. We also know that $M_\zeta\subset \widehat{M_\zeta}$ and $\widehat{M_\zeta}$ is compact. Define \begin{align}
	Z_{0,g}(\zeta)=\lim_{\Chat_{X_\zeta,g,+}\ni z\rightarrow 0}z\in\widehat{M_\zeta}.\label{def_0_g}
\end{align}By the construction in Section 8.2, we know that $$\widehat{p_\zeta}^{-1}(0)=\{Z_{0,g}(\zeta)|g\in G\}.$$
Recall the bijective maps \eqref{iottta}. We define\begin{eqnarray}
		\phi_{\zeta,0,g}:\ \big\{z\in\C\ \big|\ |z|<|\zeta_N|^{1/o(g_{N+1})}\big\}&\rightarrow& \widehat{M_\zeta}.\nonumber\\
		 z(\neq0)&\mapsto&\iota_{X_\zeta,(g_1\cdots g_N)g_{N+1}^{-j}(g_1\cdots g_N)^{-1}g,+}^{-1}\left(z^{o(g_{N+1})}\right),\nonumber\\
		 &\ &\text{where }j=0,\ldots,o(g_{N+1})-1\text{ such that }\nonumber\\
		 &\ &\operatorname{arg}(z)\in\left[\frac{j\cdot 2\pi}{o(g_{N+1})},\frac{(j+1)\cdot 2\pi}{o(g_{N+1})}\right),\nonumber\\
		0&\mapsto&Z_{0,g}(\zeta)\nonumber
	\end{eqnarray}

	We know that $Z_{0,g}(\zeta)=Z_{0,h}(\zeta)$ if and only if $gh^{-1}\in\langle(g_1\cdots g_N)g_{N+1}(g_1\cdots g_N)^{-1}\rangle$. Therefore, we know that:
	
	\begin{prop}\label{propzerofg9} The ramification index for every point in $\widehat{p_\zeta}^{-1}(0)$ is equal to $o(g_{N+1})$. Moreover, the following map $\mathscr{F}_{X_\zeta,0}$ is a well-defined bijection:\begin{eqnarray}
		\mathscr{F}_{X_\zeta,0}: \langle(g_1\cdots g_N)g_{N+1}(g_1\cdots g_N)^{-1}\rangle \backslash G&\rightarrow& \widehat{p_\zeta}^{-1}(0)\label{defF_0}\\
		\langle (g_1\cdots g_N)g_{N+1}(g_1\cdots g_N)^{-1}\rangle g&\mapsto&Z_{0,g}(\zeta).\nonumber
	\end{eqnarray} In particular, we know that
		$$\# \widehat{p_\zeta}^{-1}(0)=\frac{|G|}{o(g_{N+1})}.$$
	\end{prop}
\begin{itemize}
\item Points contained in $\widehat{p_\zeta}^{-1}(\zeta_k)$ for some $k=1,\ldots,N$:
\end{itemize} 

Define \begin{align}
	Z_{k,g}(\zeta)=\lim_{\Chat_{X_\zeta,g,+}\ni z\rightarrow \zeta_k}z\in\widehat{M_\zeta}.\label{def_Z_kg}
\end{align}By the construction in Section 8.2, we know that $$\widehat{p_\zeta}^{-1}(\zeta_k)=\{Z_{k,g}(\zeta)|g\in G\}.$$	
Recall the positive real number $l$ defined by \eqref{832}. We define\begin{eqnarray}
		\phi_{k,g}:\ \big\{z\in\C\ \big|\ |z|<l^{1/o(g_{k})}\big\}&\rightarrow& \widehat{M_\zeta}.\nonumber\\
		 z(\neq0)&\mapsto&\iota_{X_\zeta,(g_1\cdots g_{k-1})g_{k}^{-j}(g_1\cdots g_{k-1})^{-1}g,+}^{-1}\left(\zeta_k+z^{o(g_{k})}\right),\nonumber\\
		 &\ &\text{where }j=0,\ldots,o(g_{k})-1\text{ such that }\nonumber\\
		 &\ &\operatorname{arg}(z)\in\left[\frac{j\cdot 2\pi}{o(g_{k})},\frac{(j+1)\cdot 2\pi}{o(g_{k})}\right);\nonumber\\
		0&\mapsto&Z_{k,g}(\zeta)\nonumber
	\end{eqnarray}

	(Recall that $g_1\cdots g_{k-1}$ means the identity element $e\in G$ if $k=1.)$
	
	We know that $Z_{k,g}(\zeta)=Z_{k,h}(\zeta)$ if and only if $gh^{-1}\in\langle(g_1\cdots g_{k-1})g_{k}(g_1\cdots g_{k-1})^{-1}\rangle$. Therefore, we know that
	
	\begin{prop}\label{propZk} The ramification index for every point in $\widehat{p_\zeta}^{-1}(\zeta_k)$ is equal to $o(g_k)$. Moreover, the following map $\mathscr{F}_{X_\zeta,k}$ is a well-defined bijection:\begin{eqnarray}
		\mathscr{F}_{X_\zeta,k}: \langle(g_1\cdots g_{k-1})g_{k}(g_1\cdots g_{k-1})^{-1}\rangle \backslash G&\rightarrow& \widehat{p_\zeta}^{-1}(\zeta_k)\label{defF_k}\\
		\langle (g_1\cdots g_{k-1})g_{k}(g_1\cdots g_{k-1})^{-1}\rangle g&\mapsto&Z_{k,g}(\zeta).\nonumber
	\end{eqnarray} In particular, we know that
		$$\# \widehat{p_\zeta}^{-1}(\zeta_k)=\frac{|G|}{o(g_k)}.$$
	\end{prop}

\begin{itemize}
\item Points contained in $\widehat{p_\zeta}^{-1}(\infty)$:
\end{itemize} 

Let \begin{align}
&Z_{\infty,g}(\zeta)=\lim_{\subalign{&\ \ \ \ t\rightarrow+\infty\\&t\in\R_+\subset\Chat_{X_\zeta,g,-}}}t\in\widehat{M_\zeta},\label{infty(1)g}\\
&Z_{\infty,g}'(\zeta)=\lim_{\subalign{&\ \ \ \ t\rightarrow+\infty\\&t\in\R_+\subset\Chat_{X_\zeta,g,+}}}t\in\widehat{M_\zeta}.\nonumber
\end{align}
By the construction in Section 8.2, we know that for any $g\in G$,$$
Z_{\infty,g}(\zeta)=Z_{\infty,(g_1\cdots g_N)g_{N+1}^{-1}(g_1\cdots g_N)^{-1}g}'(\zeta).
$$ We also know that\begin{align}
&\widehat{p_\zeta}^{-1}(\infty)=\{Z_{\infty,g}(\zeta)|g\in G\}=\{Z_{\infty,g}(\zeta)'|g\in G\}.\nonumber
\end{align}

 For any $z\in\C^\times$, there uniquely exists $k_1(z)\in\{0,\ldots,o(g_1\cdots g_{N+1})-1\}$ such that $$o(g_1\cdots g_{N+1})\cdot\arg(z)-k_1(z)\cdot 2\pi\in[0,2\pi).$$ We define $k_2(z)\in\N$ as the following:\[
k_2(z)=
\begin{cases}
0, & \text{ if }\Im\left(z^{-o(g_1\cdots g_{N+1})}\right)\in(-\infty,0]\cup(\Im\zeta_1,+\infty),\\
1, & \text{ if }\Im\left(z^{-o(g_1\cdots g_{N+1})}\right)\in(\Im\zeta_2,\Im\zeta_1],\\
\cdots&\cdots\\
N-1, & \text{ if }\Im\left(z^{-o(g_1\cdots g_{N+1})}\right)\in(\Im\zeta_N,\Im\zeta_{N-1}],\\
N, & \text{ if }\Im\left(z^{-o(g_1\cdots g_{N+1})}\right)\in(0,\Im\zeta_N].
\end{cases}
\]
 
 We define\begin{eqnarray}
		\phi_{\infty,g}:\ \big\{z\in\C\ \big|\ |z|<|\zeta_1|^{-1/o(g_{1}\cdots g_{N+1})}\big\}&\rightarrow& \widehat{M_\zeta}\nonumber\\
		 z(\neq0)&\mapsto&\iota_{X_\zeta,(g_1\cdots g_{k_2(z)})\cdot(g_1\cdots g_{N+1})^{k_1(z)}\cdot g,-}^{-1}\left(z^{-o(g_{1}\cdots g_{N+1})}\right),\nonumber\\
		0&\mapsto&Z_{\infty,g}(\zeta).\nonumber
	\end{eqnarray}We can show that $\phi_{\infty,g}$ is a holomorphic chart of $\widehat{M_\zeta}$ whose center is $Z_{\infty,g}(\zeta)$.

Knowing $\phi_{\infty,g}$ is a holomorphic chart, we can show that for any $g,h\in G$,\begin{align}
&Z_{\infty,g}(\zeta)=Z_{\infty,h}(\zeta) \text{\ if and only if }gh^{-1}\in\langle g_1\cdots g_{N+1}\rangle,\nonumber\\
&Z_{\infty,g}'(\zeta)=Z_{\infty,h}'(\zeta) \text{\ if and only if }gh^{-1}\in\langle (g_1\cdots g_N)\cdot(g_1\cdots g_{N+1})\cdot (g_1\cdots g_N)^{-1}\rangle.\nonumber
\end{align}Therefore, we know that
\begin{prop}\label{propinfty} The ramification index for every point in $\widehat{p_\zeta}^{-1}(\infty)$ is equal to $o(g_1\cdots g_{N+1})$. Moreover, the the following map $\mathscr{F}_{X_\zeta,\infty}$ is a well-defined bijection:\begin{eqnarray}
		\mathscr{F}_{X_\zeta,\infty}: \langle g_1\cdots g_{N+1}\rangle \backslash G&\rightarrow& \widehat{p}^{-1}(\infty)\label{defF_INFTY}\\
		\langle g_1\cdots g_{N+1}\rangle g&\mapsto&Z_{\infty,g}(\zeta).\nonumber
	\end{eqnarray}In particular, we know that
		$$\#\widehat{p_\zeta}^{-1}(\infty)=\frac{|G|}{o(g_1\cdots g_{N+1})}.$$
	\end{prop}

By the construction \eqref{uni56789}, we know that the principal $G$-bundle $M_{\zeta}\cong\mathcal{F}_{G,\Chat\setminus X_{\zeta}, z_1}^{-1}(\psi_{(\zeta,z_1)})$ is connected if and only if $\psi_{(\zeta,z_1)}$ is surjective.\begin{thm}\label{genustheorem1}
	Let $\zeta\in F_N(\C^\times)$. Suppose that $\psi_{(\zeta,z_1)}$ is surjective. Then, we have the following formula:\begin{align}
		g(M_\zeta)=1+\frac{|G|}{2}\cdot\left(N-\frac{1}{o(g_1\cdots g_{N+1})}-\sum_{k=1}^{N+1}\frac{1}{o(g_k)}\right)
	\end{align}where $g(M_\zeta)$ is the genus of $M_\zeta$.
\end{thm}
\begin{proof}
	Using Propositions \ref{propzerofg9}, \ref{propZk}, and \ref{propinfty}, we know all the branched points of $p_\zeta:\ \widehat{M_\zeta}\rightarrow \Chat$ and also their ramification indices. By using Riemann–Hurwitz formula, we know that this formula holds.
\end{proof}

\begin{cor}\label{Zdenage}
Recall that we have constructed sections $Z_{k,g}: \mathcal{B}\rightarrow\widehat{\mathcal{M}}$. We know that $Z_{k,g}=Z_{j,h}$ if and only if $k=j$ and \begin{itemize}
	\item $gh^{-1}\in\langle(g_1\cdots g_N)g_{N+1}(g_1\cdots g_N)^{-1}\rangle$ if $k=0$,
	\item $gh^{-1}\in\langle(g_1\cdots g_{k-1})g_{k}(g_1\cdots g_{k-1})^{-1}\rangle$ if $k\in\{1,\ldots,N\}$ ($g_1\cdots g_{k-1}=e$ if $k=1$),
	\item $gh^{-1}\in\langle g_1\cdots g_{N+1}\rangle$ if $k=\infty$.
\end{itemize}
\end{cor}

\section{A `Jacobi identity' for twisted intertwining operators}

Recall that in Section \ref{213ffjhChapter}, $N$ denotes a fixed positive integer. Throughout this section, we study the special case where \begin{align}
N=1,\ \zeta_1\in\C^{\times},\text{ with }\Im\zeta_1>0,\ \text{and }X_{\zeta_1}=\{0,\zeta_1,\infty\}\subset\Chat.\nonumber
\end{align}Since $\Im\zeta_1>0$, we can use the explicit construction of $M_{\zeta_1}$ and certain charts on $M_{\zeta_1}$ in Sections \ref{explicitCC} and \ref{explicitCharts}.

Let $(V,Y,\omega,\mathbf{1})$ be a vertex operator algrbra. Let $g_1, g_2\in\operatorname{Aut}(V)$. Suppose that the group $\langle g_1,g_2\rangle$ generated by $g_1$ and $g_2$ be a {\bf finite} subgroup of $\operatorname{Aut}(V)$. Let $W_1$, $W_2$, $W_3$ be a $g_1$-, $g_2$-, $g_1g_2$-twisted generalized $V$-module, respectively. Let $T_1=o(g_1)$, $T_2=\operatorname{lcm}(o(g_2),o(g_1g_2))$, and $T_3=\operatorname{lcm}(o(g_1),o(g_2),o(g_1g_2))$, where $o(g)$ is the order of a group element $g$.

Let $G$ be the subgroup of $\langle g_1,g_2\rangle\times \big(\Z/T_1\Z\oplus\Z/T_2\Z\big)$ generated by $(g_1,-1,0)$ and $(g_2,0,-1)$. We let an element $(g,k,l)\in G$ act on $V$ via the natural homomorphism $G\rightarrow\operatorname{Aut}(V)$, $(g,k,l)\mapsto g$. 

Recall the element $[\gamma_k]$ defined in \eqref{GammaKdef}. Consider the following group anti-homomorphism:\begin{eqnarray}
\psi_{(\zeta_1,z_1)}:\ \ 	\pi_1\left(M\setminus X_{\zeta_1},z_1\right)&\rightarrow& G\nonumber\\
	\ [\gamma_1]&\mapsto&(g_1,-1,0)\label{5.12}\\
	\ [\gamma_2]&\mapsto&(g_2,0,-1)\label{5.13}
\end{eqnarray}
Since $\pi_1\left(M\setminus X_{\zeta_1},z_1\right)$ is freely generated by $[\gamma_1]$ and $[\gamma_2]$, we know that \eqref{5.12} and \eqref{5.13} uniquely determine the group anti-homomorphism $\psi_{(\zeta_1,z_1)}$. 


Let $\Y$ be a twisted intertwining operator of type ${W_3\choose W_1W_2}$. By the definition of twisted intertwining operator (see \cite{DH} or \cite{D}), we know that for any $u\in V$, $w_1\in W_1$, $w_2\in W_2$, and $w_3'\in W_3'$, there exists there exists a multivalued analytic function $f_{\Y,2}(z_1, z_2; u, w_{1}, w_{2}, w_{3}')$ on $F_2(\C^{\times})$ with a preferred single-valued branch $f_{\Y,2}^e(z_1,\zeta_1; u, w_{1}, w_{2}, w_{3}')$, such that \begin{align}
	\langle w'_{3}, (Y_{W_{3}}
	^{g_{3}})^{0}(u, z_{1})\mathcal{Y}^{0}(w_{1}, \zeta_1)w_{2}\rangle
	&=\sum_{n\in \C}\langle w'_{3}, (Y_{W_{3}}
	^{g_{3}})^{0}(u, z_{1})\pi_{n}
	\mathcal{Y}^{0}(w_{1}, \zeta_1)w_{2}\rangle,
	\label{int-prod}\\
	\langle w'_{3}, \mathcal{Y}^{0}(w_{1}, \zeta_1)
	(Y_{W_{2}}^{g_{2}})^{0}(u, z_{1})w_{2}\rangle
	&=\sum_{n\in \C}\langle w'_{3}, \mathcal{Y}^{0}(w_{1}, \zeta_1)
	\pi_{n}(Y_{W_{2}}^{g_{2}})^{0}(u, z_{1})w_{2}\rangle,
	\label{int-rev-prod}\\
	\langle w'_{3}, \mathcal{Y}^{0}(
	(Y_{W_{1}}^{g_{1}})^{0}(u, z_{1}-\zeta_1)w_{1}, \zeta_1)w_{2}\rangle
	&=\sum_{n\in \C}\langle w'_{3}, \mathcal{Y}^{0}(\pi_{n}
	(Y_{W_{1}}^{g_{1}})^{0}(u, z_{1}-\zeta_1)w_{1}, \zeta_1)w_{2}\rangle\label{int-iter}
\end{align}
are absolutely convergent in the regions $|z_{1}|>|\zeta_1|>0$,
$|\zeta_1|>|z_{1}|>0$, $|\zeta_1|>|z_{1}-\zeta_1|>0$, respectively. Moreover, their sums are equal to $f_{\Y,2}^e(z_1, \zeta_1; u, w_{1}, w_{2}, w_{3}')$ in the region given by $|z_{1}|>|\zeta_1|>0$ and $|\arg (z_{1}-\zeta_1)-\arg z_{1}|<\frac{\pi}{2}$,
the region given by $|\zeta_1|>|z_{1}|>0$ and $-\frac{3\pi}{2}< \arg (z_{1}-\zeta_1)-\arg \zeta_1<-\frac{\pi}{2}$, the region given by $|\zeta_1|>|z_{1}-\zeta_1|>0$ and $|\arg  z_{1}- \arg \zeta_1|<\frac{\pi}{2}$, respectively.

Let $$h_{\zeta_1}(z_1; u, w_{1}, w_{2}, w_{3}')=f_{\Y,2}(z_1, \zeta_1; u, w_{1}, w_{2}, w_{3}')$$ and $$h_{\zeta_1}^e(z_1; u, w_{1}, w_{2}, w_{3}')=f_{\Y,2}^e(z_1, \zeta_1; u, w_{1}, w_{2}, w_{3}').$$ In this way, we view $h_{\zeta_1}$ as a multivalued function on $\Chat\setminus X_{\zeta_1}$, and $h_{\zeta_1}^e$ as a single-valued branch of $h_{\zeta_1}$, which is analytic on $\Chat_{X_{\zeta_1},e,+}$. For any $x\in\pi_1\left(M\setminus X_{\zeta_1}, z\right)$, let $h_{z_2}^x(z_1;u,w_{1},w_{2},w_{3}')$ be the analytic function on $\Chat_{X_{\zeta_1},\psi_{(z,\zeta_1)}(x),+}$ obtained by doing analytic extention of $h_{z_2}^e(z_1;u,w_{1},w_{2},w_{3}')$ along $\Phi_{(z_1,\zeta_1),(z,\zeta_1)}(x)$.

Now, we define a single-valued analytic function $\widehat{h_{\zeta_1}}(\ \cdot\ ;u, w_{1}, w_{2}, w_{3}')$ on $M_{\zeta_1}$ as the following:
\begin{align}
	&\!\!\!\!\text{For any }(g,k,l)\in G,\ \text{the restriction}\ \widehat{h_{\zeta_1}}|_{\Chat_{X_{\zeta_1},(g,k,l),+}} \text{ is given by }\nonumber\\
	&\widehat{h_{\zeta_1}}\left(\iota_{\zeta_1,(g,k,l),+}^{-1}(z_1);u, w_{1}, w_{2}, w_{3}'\right)=h_{\zeta_1}^x(z_1;u,w_{1},w_{2},w_{3}')=h_{\zeta_1}^e(z_1;gu,w_{1},w_{2},w_{3}'),\label{4.14}\\
	&\text{where }x\text{ is any element in }\pi_1\left(M\setminus X, z_1\right)\text{ such that }\psi_{(z_1,\zeta_1)}(x)=(g,k,l)\nonumber.
\end{align}
The second equality in \eqref{4.14}, ensuring the well-definedness, is because of Corollary 2.22 in \cite{D}, which says that $$h_{\zeta_1}^{xy}(z_1;u,w_{1},w_{2},w_{3}')=h_{\zeta_1}^y(z_1;\psi_{(z_1,\zeta_1)}(x)u,w_{1},w_{2},w_{3}'),\ \text{for any }x,y\in\pi_1\left(\Chat\setminus X_{\zeta_1}, z_1\right).$$
\begin{lemma}
	The function $\widehat{h_{\zeta_1}}$ is continuous and therefore analytic on $M_{\zeta_1}$.
\end{lemma}
\begin{proof}
We only need to consider the continuity of $\widehat{h_{\zeta_1}}$ in $\zeta_1+\R_+\subset\Chat_{\zeta_{1},(g,k,l),+}(\subset M_{\zeta_1})$ and $\R_+\subset\Chat_{X_{\zeta_1},(g,k,l),+}(\subset M_{\zeta_1})$ for all $(g,k,l)\in G$. In $\zeta_{1}+\R_+\subset\Chat_{\zeta_{1},(g,k,l),+}$, for any $t\in\R_+$, let $p=\iota_{\zeta_{1},(g,k,l),+}^{-1}(\zeta_{1}+t)$. We have\begin{align}
	\lim_{\substack{z\rightarrow \zeta_{1}+t\\\Im(z-\zeta_{1})>0}}\iota_{\zeta_{1},(g,k,l),+}^{-1}(z)=\lim_{\substack{z\rightarrow \zeta_{1}+t\\\Im(z-\zeta_{1})<0}}\iota_{\zeta_{1},(g_1g,k-1,l),+}^{-1}(z)=\lim_{\substack{z\rightarrow \zeta_{1}+t\\\Im(z-\zeta_{1})<0}}\iota_{\zeta_{1},(g_1g,k-1,l),-}^{-1}(z).
\end{align} Then \text{by Corollary 2.22 in }\cite{D}, we have\begin{align}
	&\bullet\lim_{\substack{z\rightarrow \zeta_{1}+t\\\Im(z-\zeta_{1})>0}}\widehat{h_{\zeta_{1}}}\left(\iota_{\zeta_{1},(g,k,l),+}^{-1}(z);u, w_{1}, w_{2}, w_{3}'\right)\nonumber\\
	&\qquad\qquad=\lim_{\substack{z\rightarrow \zeta_{1}+t\\\Im(z-\zeta_{1})>0}}h_{\zeta_{1}}^e(z;gu,w_{1},w_{2},w_{3}')=h_{\zeta_{1}}^e(\zeta_{1}+t;gu,w_{1},w_{2},w_{3}')\nonumber\\
	&\bullet\widehat{h_{\zeta_{1}}}\left(p;u, w_{1}, w_{2}, w_{3}'\right)=h_{\zeta_{1}}^e(\zeta_{1}+t;gu,w_{1},w_{2},w_{3}')\nonumber\\
	&\bullet\lim_{\substack{z\rightarrow \zeta_{1}+t\\\Im(z-\zeta_{1})<0}}\widehat{h_{\zeta_{1}}}\left(\iota_{\zeta_{1},(g_1g,k-1,l),-}^{-1}(z);u, w_{1}, w_{2}, w_{3}'\right)\nonumber\\
	&\qquad\qquad=\lim_{\substack{z\rightarrow \zeta_{1}+t\\\Im(z-\zeta_{1})<0}}h_{\zeta_{1}}^e(z;g_1gu,w_{1},w_{2},w_{3}')=h_{\zeta_{1}}^{b_{12}}(\zeta_{1}+t;g_1gu,w_{1},w_{2},w_{3}')\nonumber\\
	&\qquad\qquad=h_{\zeta_{1}}^{e}(\zeta_{1}+t;g_1^{-1}g_1gu,w_{1},w_{2},w_{3}')=h_{\zeta_{1}}^{e}(\zeta_{1}+t;gu,w_{1},w_{2},w_{3}')\nonumber
\end{align}
Therefore, $\widehat{h_{\zeta_{1}}}\left(z_1;u, w_{1}, w_{2}, w_{3}'\right)$ is continuous at $z_1=p$. The continuity of $\widehat{h_{\zeta_{1}}}$ in $\R_+\subset\C^\times_{\zeta_{1},g,+}(\subset M_{X,H})$ for all $g\in G$ can be proved similarly. Indeed, for any $t\in\R_+$, we have\begin{align}
	&\lim_{\substack{z\rightarrow t\\\Im(z)>0}}\iota_{\zeta_{1},(g,k,l),+}^{-1}(z)\nonumber\\
	=&\iota_{\zeta_{1},(g,k,l),+}^{-1}(t)\nonumber\\
	=&\lim_{\substack{z\rightarrow t\\\Im(z)<0}}\iota_{\zeta_{1},(g_1g_2g_1^{-1}g,k,l-1),+}^{-1}(z)=\lim_{\substack{z\rightarrow t\\\Im(z)<0}}\iota_{\zeta_{1},(g_1g_2g_1^{-1}g,k,l-1),-}^{-1}(z).\nonumber
\end{align} Therefore,
\begin{align}
	&\bullet\lim_{\substack{z\rightarrow t\\\Im(z)>0}}\widehat{h_{\zeta_{1}}}\left(\iota_{\zeta_{1},(g,k,l),+}^{-1}(z);u, w_{1}, w_{2}, w_{3}'\right)\nonumber\\
	&\qquad\qquad=\lim_{\substack{z\rightarrow t\\\Im(z)>0}}h_{\zeta_{1}}^e(z;gu,w_{1},w_{2},w_{3}')=h_{\zeta_{1}}^e(t;gu,w_{1},w_{2},w_{3}')\nonumber\\
	&\bullet\widehat{h_{\zeta_{1}}}\left(\iota_{\zeta_{1},(g,k,l),+}^{-1}(t);u, w_{1}, w_{2}, w_{3}'\right)=h_{\zeta_{1}}^e(t;gu,w_{1},w_{2},w_{3}')\nonumber\\
	&\bullet\lim_{\substack{z\rightarrow t\\\Im(z)<0}}\widehat{h_{\zeta_{1}}}\left(\iota_{\zeta_{1},(g_1g_2g_1^{-1}g,k,l-1),-}^{-1}(z);u, w_{1}, w_{2}, w_{3}'\right)\nonumber\\
	&\qquad\qquad=\lim_{\substack{z\rightarrow t\\\Im(z)<0}}h_{\zeta_{1}}^e(z;g_1g_2g_1^{-1}gu,w_{1},w_{2},w_{3}')=h_{\zeta_{1}}^{[\gamma_1]^{-1}[\gamma_2]^{-1}[\gamma_1]}(t;g_1g_2g_1^{-1}gu,w_{1},w_{2},w_{3}')\nonumber\\
	&\qquad\qquad=h_{\zeta_{1}}^{e}(t;\psi_{(z_1,\zeta_{1})}([\gamma_1]^{-1}[\gamma_2]^{-1}[\gamma_1])g_1g_2g_1^{-1}gu,w_{1},w_{2},w_{3}')=h_{\zeta_{1}}^{e}(t;gu,w_{1},w_{2},w_{3}').\nonumber
\end{align}
\end{proof}
Fix $k\in\frac{1}{T_1}\Z$ and $l\in\frac{1}{T_2}\Z$. Consider the multivalued function $(z_1-\zeta_1)^kz_1^l$. We also view $(z_1-\zeta_1)^kz_1^l$ as the unique single valued analytic function on $M_{\zeta_1}$ whose restriction on $\Chat_{X_{\zeta_1},e,+}$ is equal to $$
e^{k\cdot l_0(z_1-\zeta_1)+l\cdot l_0(z_1)}.
$$For any $(g,p_1,p_2)\in G$, the restriction of $(z_1-\zeta_1)^kz_1^l$ on $\Chat_{X_{\zeta_1},(g,p_1,p_2),+}$ is equal to \begin{align}
e^{k\cdot l_{p_1}(z_1-\zeta_1)+l\cdot l_{p_2}(z_1)}=e^{(kp_1+lp_2)\cdot2\pi i}\cdot e^{k\cdot l_0(z_1-\zeta_1)+l\cdot l_0(z_1)}.\label{5.19}
\end{align}
\begin{rema}\label{remark5.2}
	Although $p_1\in\Z/T_1\Z$, and as a result $kp_1$ is not well-defined as a rational number, we know that $e^{kp_1\cdot 2\pi i}$ has no ambiguity, since $k\in\tfrac{1}{T_1}\Z$. Similarly, $e^{lp_2\cdot 2\pi i}$ has no ambiguity, although $lp_2$ is not well-defined as a rational number, since $l\in\tfrac{1}{T_2}\Z$ and $p_2\in\Z/T_2\Z$. As a result, in the left-hand side of \eqref{5.19}, we know that $l_{p_1}(z_1-\zeta_1)$ and $l_{p_2}(z_1)$ are not well-defined, but $e^{k\cdot l_{p_1}(z_1-\zeta_1)+l\cdot l_{p_2}(z_1)}$ is well-defined (because it is equal to the right-hand side of \eqref{5.19}, which is well-defined).
\end{rema}

Consider the 1-form $\operatorname{d}z_1$ on $\Chat\setminus X_{\zeta_1}$ (the variable in $\Chat\setminus X_{\zeta_1}\subset\C$ is denoted by $z_1$). Since $p_{\zeta_1}: M_{\zeta_1}\rightarrow \Chat\setminus X_{\zeta_1}$ is locally biholomorphic, we can pullback $\operatorname{d}z_1$ along $p_{\zeta_1}$ to obtain a holomorphic 1-form $\omega$ on $M_{\zeta_1}$. For $k\in\frac{1}{T_1}\Z$, $l\in\frac{1}{T_2}\Z$, and $n\in\N$, we consider the holomorphic 1-forms \begin{align}
	\Omega_{k,l,n}=(z_1-\zeta_1)^kz_1^l\cdot\left(\widehat{h_{\zeta_1}}(p;u, w_{1}, w_{2}, w_{3}')\right)^n\cdot\omega,\ \ \ \ p\in M_{\zeta_1}.\label{defi_Omega}
\end{align}The holomorphic 1-form $\Omega_{k,l,n}$ can be viewed as a meromorphic 1-form on $\widehat{M_{\zeta_1}}$. 

In complex analysis, we have the following theorem:
\begin{thm}[Global Residue Theorem]\label{GRT}
    Let $\widehat{M}$ be a compact Riemann surface, let $\widehat{X}\subset \widehat{M}$ be a finite set of points, and let $\Omega$ be a holomorphic 1-form on $\widehat{M}\setminus \widehat{X}$. Then\begin{align}
        	\sum_{p\in \widehat{X}}\operatorname{Res}_{p}(\Omega)=0.\label{4.7}
        \end{align}
\end{thm}   

Applying this theorem to the 1-form $\Omega_{k,l,1}$ defined in \eqref{defi_Omega}, what we obtain would be a generalization of the Jacobi identity for the (untwisted) intertwining operator to the twisted case. In this section, we shall write down the right-hand side of \eqref{4.7} explictly.

Now we compute $\res_{Z_{0,(g,p_1,p_2)}(\zeta_1)}(\Omega_{k,l,1})$ using the chart $\phi_{0,(g,p_1,p_2)}$.

Since we have $\Im(\zeta_1)>0$, on the region given by $0<|z_1|<\Im(\zeta_1)$, we have $\frac{\pi}{2}<\arg(z_1-z_2)-\arg \zeta_1<\frac{3\pi}{2}$. Therefore by Lemma 2.20 in \cite{D}, we know that the series \begin{align}
\langle w'_{3}, \mathcal{Y}^{0}(w_{1}, z_{2})
	(Y_{W_{2}}^{g_{2}})^{0}(g_1^{-1}gu, z_{1})w_{2}\rangle\nonumber
\end{align}is absolutely convergent to \begin{align}
h_{\zeta_1}^{[\gamma_1]}(z_1,g_1^{-1}gu,w_1,w_2,w_3')=h_{\zeta_1}^{e}(z_1,gu,w_1,w_2,w_3').\nonumber
\end{align}
Let $t\in\{z\in\C|0<|z|<|\Im(\zeta_1)|^{1/T_2}\}$ with $\arg(t)\in(0,2\pi i/T_2)$. We know that \begin{align}
	&\widehat{h_{\zeta_1}}(\phi_{0,(g,p_1,p_2)}(t);u,w_1,w_2,w_3')=\widehat{h_{\zeta_1}}\left(\iota^{-1}_{\zeta_1,(g,p_1,p_2),+}\left(t^{T_2}\right);u,w_1,w_2,w_3'\right)\nonumber\\
	=&h_{\zeta_1}^e\left(t^{T_2};gu,w_1,w_2,w_3'\right)\nonumber\\
	=&\langle w'_{3}, \mathcal{Y}^{0}(w_{1}, z_{2})(Y_{W_{2}}^{g_{2}})^{0}(g_1^{-1}gu, t^{T_2})w_{2}\rangle.\nonumber
\end{align}

Also, $\omega=\operatorname{d}t^{T_2}=T_2t^{T_2-1}\operatorname{d}t$. 

Also, by \eqref{5.19}\begin{align}
&\left[(z_1-\zeta_1)^kz_1^l\middle]\right|_{z_1=\phi_{0,(g,p_1,p_2)}(t)}=\left[(z_1-\zeta_1)^kz_1^l\middle]\right|_{z_1=\iota^{-1}_{\zeta_1,(g,p_1,p_2),+}\left(t^{T_2}\right)}\nonumber\\
=&e^{(kp_1+lp_2)\cdot2\pi i}\cdot e^{k\cdot l_0\left(t^{T_2}-\zeta_1\right)}t^{l\cdot T_2}\nonumber\\
=&e^{(kp_1+lp_2)\cdot2\pi i}\cdot e^{kl_0(-\zeta_1)}\sum_{n\in\N}{k\choose n}(-1)^n\zeta_1^{-n}t^{T_2(l+n)}.\nonumber
\end{align}

Therefore, we have\begin{align}
	&\res_{Z_{0,(g,p_1,p_2)}(\zeta_1)}(\Omega_{k,l,1})=\res_{t=0}\ \left(\left[(z_1-\zeta_1)^kz_1^l\middle]\right|_{z_1=\phi_{0,(g,p_1,p_2)}(t)}\cdot\right.\nn
	&\qquad\qquad\qquad\qquad\qquad\qquad\qquad\left.\widehat{h_{z_2}}(\phi_{0,(g,p_1,p_2)}(t);u,w_1,w_2,w_3')\cdot\left(T_2t^{T_2-1}\right)\right)\nonumber\\
	=&T_2e^{(kp_1+lp_2)\cdot2\pi i}e^{kl_0(-z_2)}\cdot\nonumber\\
	&\qquad\res_{t=0}\ \left(t^{-1}\sum_{n\in\N}{k\choose n}(-1)^nz_2^{-n}t^{T_2(l+n+1)}\langle w'_{3}, \mathcal{Y}^{0}(w_{1}, z_{2})(Y_{W_{2}}^{g_{2}})^{0}(g_1^{-1}gu, t^{T_2})w_{2}\rangle\right)\nonumber\\
	=&T_2e^{(kp_1+lp_2)\cdot2\pi i}e^{kl_0(-z_2)}\cdot\sum_{n\in\N}{k\choose n}(-1)^nz_2^{-n}\langle w'_{3}, \mathcal{Y}^{0}(w_{1}, z_{2})(Y_{W_{2}}^{g_{2}})_{l+n}(g_1^{-1}gu)w_{2}\rangle\nonumber
\end{align}

Then, we compute $\res_{Z_{1,(g,p_1,p_2)}(\zeta_1)}(\Omega_{k,l,1})$ using the chart $\phi_{1,(g,p_1,p_2)}$.
On the region given by $0<|z_1-\zeta_1|<\Im(\zeta_1)$, we have $|\arg z_1-\arg \zeta_1|<\frac{\pi}{2}$. Therefore by the definition of twisted intertwining operator, we know that on the region given by $0<|z_1-z|<|\Im(\zeta_1)|$, the series \begin{align}
\langle w'_{3}, \mathcal{Y}^{0}((Y_{W_{1}}^{g_{1}})^{0}(gu, z_{1}-\zeta_1)w_{1}, z_{2})w_{2}\rangle\nonumber
\end{align}is absolutely convergent to \begin{align}
h_{\zeta_1}^{e}(z_1,gu,w_1,w_2,w_3').\nonumber
\end{align}

Let $t\in\{z\in\C|0<|z|<|\Im(\zeta_1)|^{1/T_1}\}$ with $\arg(t)\in(0,2\pi /T_1)$. We know that \begin{align}
	&\widehat{h_{\zeta_1}}(\phi_{\zeta_1,(g,p_1,p_2)}(t);u,w_1,w_2,w_3')=\widehat{h_{\zeta_1}}\left(\iota^{-1}_{\zeta_1,(g,p_1,p_2),+}\left(\zeta_1+t^{T_1}\right);u,w_1,w_2,w_3'\right)\nonumber\\
	=&h_{\zeta_1}^e\left(\zeta_1+t^{T_1};gu,w_1,w_2,w_3'\right)\nonumber\\
	=&\langle w'_{3}, \mathcal{Y}^{0}((Y_{W_{1}}^{g_{1}})^{0}(gu, t^{T_1})w_{1}, \zeta_1)w_{2}\rangle.\nonumber
\end{align}

Also, $\omega=\operatorname{d}(\zeta_1+t^{T_1})=T_1t^{T_1-1}\operatorname{d}t$. 

Also, by \eqref{5.19},\begin{align}
&\left[(z_1-\zeta_1)^kz_1^l\middle]\right|_{z_1=\phi_{\zeta_1,(g,p_1,p_2)}(t)}=\left[(z_1-\zeta_1)^kz_1^l\middle]\right|_{z_1=\iota^{-1}_{\zeta_1,(g,p_1,p_2),+}\left(\zeta_1+t^{T_1}\right)}\nonumber\\
=&e^{(kp_1+lp_2)\cdot2\pi i}\cdot t^{k\cdot T_1}\cdot e^{l\cdot l_0\left(\zeta_1+t^{T_1}\right)}\nonumber\\
=&e^{(kp_1+lp_2)\cdot2\pi i}\cdot  e^{l\cdot l_0(\zeta_1)}\sum_{n\in\N}{l\choose n}\zeta_1^{-n}t^{T_1(n+k)}.\nonumber
\end{align}

Therefore, we have\begin{align}
	&\res_{Z_{1,(g,p_1,p_2)}(\zeta_1)}(\Omega_{k,l,1})=\res_{t=0}\ \left(\left[(z_1-\zeta_1)^kz_1^l\middle]\right|_{z_1=\phi_{\zeta_1,(g,p_1,p_2)}(t)}\cdot\right.\nn
	&\qquad\qquad\qquad\qquad\qquad\qquad\left.\widehat{h_{\zeta_1}}(\phi_{\zeta_1,(g,p_1,p_2)}(t);u,w_1,w_2,w_3')T_1t^{T_1-1}\right)\nonumber\\
	=&T_1e^{(kp_1+lp_2)\cdot2\pi i}e^{l\cdot l_0(\zeta_1)}\cdot\nonumber\\
	&\qquad\res_{t=0}\ \left(t^{-1}\sum_{n\in\N}{l\choose n}z_2^{-n}t^{T_1(n+k+1)}\langle w'_{3}, \mathcal{Y}^{0}((Y_{W_{1}}^{g_{1}})^{0}(gu,t^{T_1})w_{1}, z_{2})w_{2}\rangle\right)\nonumber\\
	=&T_1e^{(kp_1+lp_2)\cdot2\pi i}e^{l\cdot l_0(\zeta_1)}\cdot\sum_{n\in\N}{l\choose n}\zeta_1^{-n}\langle w'_{3}, \mathcal{Y}^{0}((Y_{W_{1}}^{g_{1}})_{n+k}(gu)w_{1}, z_{2})w_{2}\rangle\nonumber
\end{align}
Then, we compute the residue of $\Omega_{k,l,1}$ at $Z_{\infty,(g,p_1,p_2)}$. 
We define\begin{align}
&D_{\zeta_1}^{(2)}=\Big\{z\in\C\ \Big|\ |z|>|\zeta_1|,\ 0<\Im(z)\leq\Im(\zeta_1),\ \text{and }\Re(z)>0\Big\},\nonumber\\
&D_{\zeta_1}^{(1)}=\Big\{z\in\C\ \Big|\ |z|>|\zeta_1|\Big\}\setminus D_{\zeta_1}^{(2)}.
\end{align}
Then, we have\begin{align}
	\phi_{\infty,(g,p_1,p_2)}(t)=\begin{cases}
		\iota_{\zeta_1,((g_1g_2)^{j}g,p_1-j,p_2-j),-}(t^{-T_3})&\text{ if }t^{-T_3}\in D_{\zeta_1}^{(1)},\nn
		\iota_{\zeta_1,(g_1(g_1g_2)^{j}g,p_1-j-1,p_2-j),-}(t^{-T_3})&\text{ if }t^{-T_3}\in D_{\zeta_1}^{(2)},\nn
		Z_{\infty,(g,p_1,p_2)}(\zeta_1)&\text{ if }t=0.
	\end{cases}
\end{align}where $j=0,\ldots, T_3-1$ is the unique integer such that $\frac{2\pi j}{T_3}\leq \arg t<\frac{2\pi (j+1)}{T_3}$.

Let $$t\in\Big\{z\in\C\ \Big|\ |\zeta_{1}|<\Im(z^{-T_3}),\ \arg z\in\left(0,\tfrac{2\pi}{T_3}\right),\ z^{-T_3}\in D_{\zeta_{1}}^{(1)}\Big\}.$$ We know that $j=0$, and $t^{-T_3}\in D_{\zeta_1}^{(1)}$. Therefore, \begin{align}
	&\widehat{h_{\zeta_{1}}}\left(\phi_{\infty,(g,p_1,p_2)}(t);u,w_1,w_2,w_3'\right)\nonumber\\
	=&\widehat{h_{\zeta_{1}}}\left(\iota_{\zeta_{1},(g,p_1,p_2),-}^{-1}(t^{-T_3});u,w_1,w_2,w_3'\right)\nonumber\\
	=&\widehat{h_{\zeta_{1}}}\left(\iota_{\zeta_{1},(g,p_1,p_2),+}^{-1}(t^{-T_3});u,w_1,w_2,w_3'\right)\nonumber\\
	=&{h_{\zeta_{1}}^e}\left(t^{-T_3};gu,w_1,w_2,w_3'\right)\nonumber\\
	=&\left\langle w_3', (Y_{W_3}^{g_1g_2})^0(gu,t^{-T_3})\Y^0(w_1,\zeta_{1})w_2\right\rangle\nonumber\\
	=&\left\langle w_3', (Y_{W_3}^{g_1g_2})^1(gu,x^{-T_3})\Y^0(w_1,\zeta_{1})w_2\right\rangle|_{x=e^{l_0(t)}}\nonumber\\
	=&\left\langle w_3', (Y_{W_3}^{g_1g_2})^0((g_1g_2)^{-1}gu,x^{-T_3})\Y^0(w_1,\zeta_{1})w_2\right\rangle|_{x=t}\nonumber
\end{align}

Also, $\omega=\operatorname{d}t^{-T_3}=-T_3t^{-T_3-1}\operatorname{d}t$.

Also, by \eqref{5.19},\begin{align}
&\left[(z_1-\zeta_{1})^kz_1^l\middle]\right|_{z_1=\phi_{\infty,(g,p_1,p_2)}(t)}=\left[(z_1-\zeta_{1})^kz_1^l\middle]\right|_{z_1=\iota_{\zeta_{1},(g,p_1,p_2),-}^{-1}(t^{-T_3})}\nonumber\\
=&e^{(kp_1+lp_2+l)\cdot2\pi i}\cdot e^{k\cdot l_0\left(t^{-T_3}-\zeta_{1}\right)}t^{-lT_3}\nonumber\\
=&e^{(kp_1+lp_2+k+l)\cdot2\pi i}\cdot \sum_{n\in\N}{k\choose n}(-1)^n\zeta_{1}^{n}t^{T_3(n-l-k)}.\nonumber
\end{align}

Therefore, we have \begin{align}
	&\res_{Z_{\infty,g}(\zeta_1)}(\Omega_{k,l,1})=\res_{t=0}\ \left(\left[(z_1-\zeta_{1})^kz_1^l\middle]\right|_{z_1=\phi_{\infty,(g,p_1,p_2)}(t)}\cdot\right.\nn
	&\qquad\qquad\qquad\qquad\qquad\qquad\left.\widehat{h_{\zeta_{1}}}(\phi_{\infty,(g,p_1,p_2)}(t);u,w_1,w_2,w_3')(-T_3t^{-T_3-1})\right)\nonumber\\
	=&-T_3e^{(kp_1+lp_2+k+l)\cdot2\pi i}\cdot\res_{t=0}\ \left(t^{-1}\sum_{n\in\N}{k\choose n}(-1)^n\zeta_{1}^{n}t^{T_3(n-l-k-1)}\right.\nonumber\\
	&\qquad\left\langle w_3', (Y_{W_3}^{g_1g_2})^0((g_1g_2)^{-1}gu,x^{-T_3})\Y^0(w_1,\zeta_{1})w_2\right\rangle|_{x=t}\Bigg)\nonumber\\
	=&-T_3e^{(kp_1+lp_2+k+l)\cdot2\pi i}\cdot\sum_{n\in\N}{k\choose n}(-1)^n\zeta_{1}^{n}\left\langle w_3', (Y_{W_3}^{g_1g_2})_{-n+l+k}((g_1g_2)^{-1}gu)\Y^0(w_1,\zeta_{1})w_2\right\rangle\nonumber\\
	=&-T_3e^{(kp_1+lp_2)\cdot2\pi i}\cdot\sum_{n\in\N}{k\choose n}(-1)^n\zeta_{1}^{n}\left\langle w_3', (Y_{W_3}^{g_1g_2})_{-n+l+k}(gu)\Y^0(w_1,\zeta_{1})w_2\right\rangle\nonumber
\end{align} The last step is because that for any $h$-twisted module $W$ with $o(h)<\infty$, and $\alpha\in\R$, we have $(Y_W^h)_{\alpha}(u)=e^{-\alpha\cdot 2\pi i}(Y_W^h)_{\alpha}(hu)$, for all $u\in V$.

Now we are ready to prove Theorem \ref{main_result}.

\textit{Proof of Theorem \ref{main_result}}
	
Using Theorem \ref{GRT}, Propositions \ref{propzerofg9}, \ref{propZk}, and \ref{propinfty}, we have\begin{align}
	&\sum_{(g,p_1,p_2)\in G}e^{(kp_1+lp_2)\cdot2\pi i}\cdot\sum_{n\in\N}{k\choose n}(-1)^n\zeta_{1}^{n}\left\langle w_3', (Y_{W_3}^{g_1g_2})_{-n+l+k}(gu)\Y^0(w_1,\zeta_{1})w_2\right\rangle\nonumber\\
	&-\sum_{(g,p_1,p_2)\in G}e^{(kp_1+lp_2)\cdot2\pi i}e^{kl_0(-\zeta_{1})}\cdot\sum_{n\in\N}{k\choose n}(-1)^n\zeta_{1}^{-n}\langle w'_{3}, \mathcal{Y}^{0}(w_{1}, z_{2})(Y_{W_{2}}^{g_{2}})_{l+n}(g_1^{-1}gu)w_{2}\rangle\nonumber\\
	&-\sum_{(g,p_1,p_2)\in G}e^{(kp_1+lp_2)\cdot2\pi i}e^{l\cdot l_0(\zeta_{1})}\cdot\sum_{n\in\N}{l\choose n}\zeta_{1}^{-n}\langle w'_{3}, \mathcal{Y}^{0}((Y_{W_{1}}^{g_{1}})_{n+k}(gu)w_{1}, z_{2})w_{2}\rangle=0\nonumber
\end{align}

We do the following simplification. In the second term, we replace $g$, $p_1$, and $p_2$ in every summand by $g_1g$, $p_1-1$, and $p_2$. We can do this since the summation runs over $(g,p_1,p_2)\in G=(g_1^{-1},1,0)G$.

In the second term, we have $e^{kl_0(-\zeta_{1})}=e^{k\pi i}e^{kl_0(\zeta_{1})}$, since we assume that $\Im(\zeta_{1})>0$. 

Therefore we have
\begin{align}
	&\sum_{(g,p_1,p_2)\in G}e^{(kp_1+lp_2)\cdot2\pi i}\cdot\sum_{n\in\N}{k\choose n}(-1)^n\zeta_{1}^{n}\left\langle w_3', (Y_{W_3}^{g_1g_2})_{-n+l+k}(gu)\Y^0(w_1,\zeta_{1})w_2\right\rangle\nonumber\\
	&-\sum_{(g,p_1,p_2)\in G}e^{\left(kp_1+lp_2-\tfrac{k}{2}\right)\cdot2\pi i}e^{kl_0(\zeta_{1})}\cdot\sum_{n\in\N}{k\choose n}(-1)^n\zeta_{1}^{-n}\langle w'_{3}, \mathcal{Y}^{0}(w_{1}, z_{2})(Y_{W_{2}}^{g_{2}})_{l+n}(gu)w_{2}\rangle\nonumber\\
	&-\sum_{(g,p_1,p_2)\in G}e^{(kp_1+lp_2)\cdot2\pi i}e^{l\cdot l_0(\zeta_{1})}\cdot\sum_{n\in\N}{l\choose n}\zeta_{1}^{-n}\langle w'_{3}, \mathcal{Y}^{0}((Y_{W_{1}}^{g_{1}})_{n+k}(gu)w_{1}, z_{2})w_{2}\rangle=0.\label{6.25}
\end{align}

Any of the three terms in \eqref{6.25} is a $\C$-coefficient finite linear combination of $\{e^{n\cdot l_0(\zeta_{1})}|n\in\C\}$. Indeed, if we assume that $u,w_1,w_2,w_3'$ are all homogeneous, then any of the three terms in \eqref{6.25} is equal to a multiple of $e^{n\cdot l_0(\zeta_{1})}$ for some $n\in\C$. Therefore, the right-hand side of \eqref{6.25} is a single-valued analytic function on $\zeta_{1}\in\C^\times$, with cuttings along $\zeta_{1}\in\R_+$. Since \eqref{6.25} holds on the region given by $\zeta_{1}\in\C^\times$ and $\Im(\zeta_{1})>0$, we know that \eqref{6.25} holds for any $\zeta_{1}\in\C^\times$.\hfill\fbox

\begin{rema}
	The formula \eqref{6.25} can be in some sence viewed as a Jacobi identity for the twisted intertwining operator $\Y$. However, it is not equivalent to the duality axiom, because only a special family of meromorphic 1-forms is considered.
\end{rema}
\section{Covering of the sewing V.S. Sewing of the coverings}
	Throughout this section, suppose that $N>1$. Let $N_1, N_2\in\Z_+$ such that $N=N_1+N_2$. Let\begin{align}
	&\zeta^{(1)}=(\zeta_1,\ldots,\zeta_{N_1}),\nn
	&\zeta^{(2)}=(\zeta_{N_1+1},\ldots,\zeta_{N}).\nonumber
	\end{align}For simplicity, throughout Sections 9 and 10, let \begin{align}
X&=X_{\zeta}=\{0,\zeta_1,\ldots,\zeta_{N},\infty\},\nonumber\\
X_1&=X_{\zeta^{(1)}}=\{0,\zeta_1,\ldots,\zeta_{N_1},\infty\},\nonumber\\
X_2&=X_{\zeta^{(2)}}=\{0,\zeta_{N_1+1},\ldots,\zeta_{N},\infty\}.\nonumber
\end{align}
\subsection{A Cover of the sewing $S$ of $S_1$ and $S_2$}
Let $S_1,S_2$ be two Riemann spheres $\Chat=\C\cup\{\infty\}$. A Riemann sphere $S$ with $N+2$ punctures $X$ can be obtained by sewing $S_1$ with $N_1+2$ punctures $X_1$ and $S_2$ with $N_2+2$ punctures $X_2$ in a `standard' way specified as the following: Let $a,b$ be two real numbers satisfying\begin{align}
	|\zeta_{N_1+1}|<a<b<|\zeta_{N_1}|.\label{2qefjscsa}
\end{align}
Consider the following biholomorphic map $h$:
\begin{eqnarray}
	h:\left\{z\in\C\subset S_1\middle| a<|z|<b\right\}&\longrightarrow&\left\{z\in\C\subset S_2\middle| a<|z|<b\right\}\nonumber\\
	z&\mapsto&z\nonumber
\end{eqnarray}Define
\begin{align}
	&S_{1,\infty}=\left\{z\in S_1=\Chat\middle| a<|z|\right\},\ S_{2,0}=\left\{z\in S_2=\Chat\middle| |z|<b\right\},\ \text{and}\nonumber\\
	&S=S_{1,\infty}\bigcup_h S_{2,0}.\label{def_S}
\end{align}

We can see that $S$ is naturally a Riemann sphere whose complex structure is independent on the choice of $a$ and $b$. We naturally view $S_{1,\infty}$ and $S_{2,0}$ as two subsets of $S$. Let \begin{align}
	\overline{S_{1,\infty}}=\left\{z\in S_1=\Chat\middle| a\leq|z|\right\},\text{ and }\overline{S_{2,0}}=\left\{z\in S_2=\Chat\middle| |z|\leq b\right\}.\label{vdbhjoijhg}
\end{align}Note that $S_{1,\infty}$, $S_{2,0}$, $\overline{S_{1,\infty}}$ and $\overline{S_{2,0}}$ can be naturally viewed as subsets of $S$. Define $O$ to be the intersection of $S_{1,\infty}$ and $S_{2,0}$ in $S$, and $\overline{O}$ to be the intersection of $\overline{S_{1,\infty}}$ and $\overline{S_{2,0}}$ in $S$.
	
	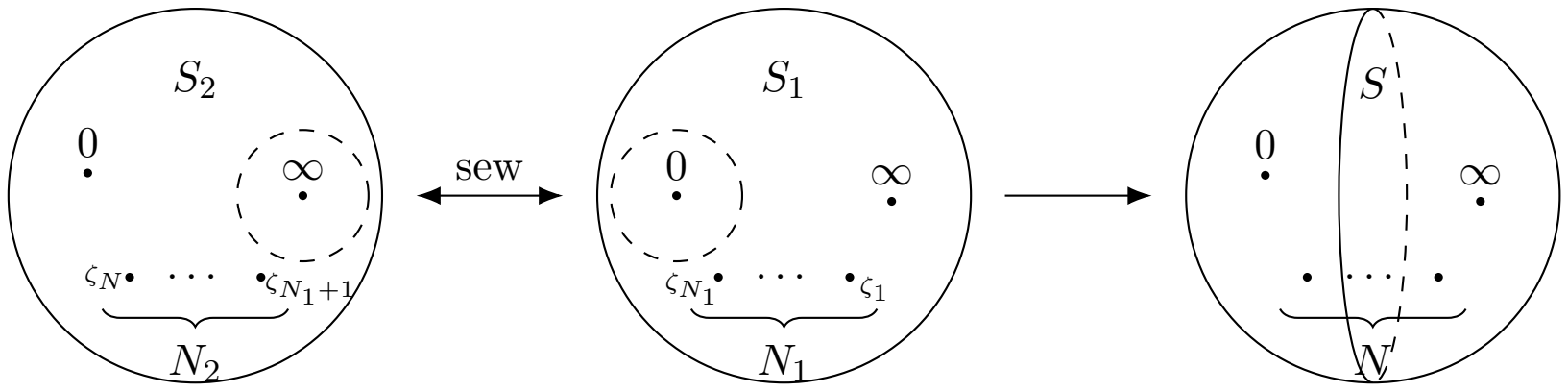
\begin{figure}[ht]
\centering
\begin{tikzpicture}[
  >=Latex,
  font=\small,
  scale=0.78,
  every node/.style={transform shape}
]

\usetikzlibrary{decorations.pathreplacing}

\def\r{1.65}

\coordinate (C1) at (0,0);
\coordinate (C2) at (5.2,0);
\coordinate (C3) at (10.4,0);

\draw (C1) circle (\r);
\draw (C2) circle (\r);
\draw (C3) circle (\r);

\node[above=0.72cm] at (C1) {$S_2$};

\node[above=0.72cm] at (C2) {$S_1$};

\node[above=0.72cm] at (C3) {$S$};

\fill ($(C1)+(-0.95,0.20)$) circle (1.1pt);
\node[above] at ($(C1)+(-0.95,0.20)$) {$0$};

\fill ($(C1)+(0.95,0.00)$) circle (1.1pt);
\node[above] at ($(C1)+(0.95,0.00)$) {$\infty$};

\draw[dashed] ($(C1)+(0.95,0.00)$) circle (0.58);

\fill ($(C1)+(-0.58,-0.72)$) circle (1.1pt);
\node at ($(C1)+(-0.72,-0.72)$) {{$_{_{\zeta_{N}}}\ $}};
\node at ($(C1)+(0,-0.72)$) {$\cdots$};
\fill ($(C1)+(0.58,-0.72)$) circle (1.1pt);
\node at ($(C1)+(1.1,-0.82)$) {{$_{_{\zeta_{N_1+1}}}\ $}};

\draw[decorate,decoration={brace,mirror,amplitude=3.5pt}]
  ($(C1)+(-0.82,-1.00)$) -- ($(C1)+(0.82,-1.00)$)
  node[midway,below=5pt] {$N_2$};

\fill ($(C2)+(-0.95,0.00)$) circle (1.1pt);
\node[above] at ($(C2)+(-0.95,0.00)$) {$0$};

\fill ($(C2)+(0.95,-0.05)$) circle (1.1pt);
\node[above] at ($(C2)+(0.95,-0.05)$) {$\infty$};

\draw[dashed] ($(C2)+(-0.95,0.00)$) circle (0.58);

\fill ($(C2)+(-0.58,-0.72)$) circle (1.1pt);
\node at ($(C2)+(-0.73,-0.82)$) {{$_{_{\zeta_{N_1}}}\ $}};
\node at ($(C2)+(0,-0.72)$) {$\cdots$};
\fill ($(C2)+(0.58,-0.72)$) circle (1.1pt);
\node at ($(C2)+(0.88,-0.82)$) {{$_{_{\zeta_1}}\ $}};

\draw[decorate,decoration={brace,mirror,amplitude=3.5pt}]
  ($(C2)+(-0.82,-1.00)$) -- ($(C2)+(0.82,-1.00)$)
  node[midway,below=5pt] {$N_1$};

\begin{scope}
  \clip (C3) circle (\r);
  \draw ($(C3)+(0,\r)$)
    arc[start angle=90,end angle=270,x radius=0.30, y radius=\r];
	
  \draw[dashed] ($(C3)+(0,\r)$)
    arc[start angle=90,end angle=-90,x radius=0.30, y radius=\r];
\end{scope}
\fill ($(C3)+(-0.95,0.18)$) circle (1.1pt);
\node[above] at ($(C3)+(-0.95,0.18)$) {$0$};

\fill ($(C3)+(0.95,-0.05)$) circle (1.1pt);
\node[above] at ($(C3)+(0.95,-0.05)$) {$\infty$};

\fill ($(C3)+(-0.58,-0.72)$) circle (1.1pt);
\node at ($(C3)+(0,-0.72)$) {$\cdots$};
\fill ($(C3)+(0.58,-0.72)$) circle (1.1pt);

\draw[decorate,decoration={brace,mirror,amplitude=3.5pt}]
  ($(C3)+(-0.82,-1.00)$) -- ($(C3)+(0.82,-1.00)$)
  node[midway,below=5pt] {$N$};

\draw[<->] ($(C1)+(1.95,0)$) -- ($(C2)+(-1.95,0)$);
\node[above] at ($(C1)!0.5!(C2)$) {sew};

\draw[->] ($(C2)+(1.95,0)$) -- ($(C3)+(-1.95,0)$);

\end{tikzpicture}
\caption{Sewing \(S_1\) and \(S_2\) to obtain \(S\).}
\end{figure}

Recall that from Section 8.2, given the group $G$ and the group anti-holomorphism $\psi_{(\zeta,z_1)}: \pi_1(S\setminus X,z_1)\rightarrow G$, there exist a Riemann surface $M_\zeta$ and a holomorphic covering map $p_\zeta:M_\zeta\rightarrow S\setminus X$ such that $\mathcal{F}_{z_1}((M_\zeta,p_\zeta))$ is equal to the right $\pi_1(S\setminus X,z_1)$-set defined by \eqref{actionoffundamentalgroup}. This covering is explicitly constructed in Section 8. Furthermore, it is extendable in the sense of \eqref{exten1}, and unique up to an isomorphism of covering maps.
\subsection{Sewing two covers $M_{\zeta^{(1)}}$ and $M_{\zeta^{(2)}}$}
For any $z_1\in\C$ with $a<|z_1|<b$, by Van Kampen's theorem, we have the following isomorphisms\begin{align}
	\pi_1\left(S\setminus X,z_1\right)\cong& \pi_1\left(S_{1,\infty}\setminus X_1,z_1\right)*_{\pi_1(S_{1,\infty}\cap S_{2,0},z_1)} \pi_1\left(S_{2,0}\setminus X_2,z_1\right)\nonumber\\
	\cong& \pi_1(S_1\setminus X_1,z_1)*\pi_1(S_2\setminus X_2,z_1)/\left(x_1x_2^{-1}\right),\label{VanKampen}
\end{align}where $x_1\in\pi_1(S_1\setminus X_1,z_1)$ is represented by the loop \begin{align}
\widetilde{x_1}:[0,1]\ni t\mapsto z_1e^{-2\pi i t}\in S_1\setminus X_1,\label{XX1}
\end{align}and $x_2\in\pi_1(S_2\setminus X_2,z_1)$ is represented by the loop \begin{align}
\widetilde{x_2}:[0,1]\ni t\mapsto z_1e^{-2\pi i t}\in S_2\setminus X_2,\label{XX2}
\end{align} and $\left(x_1x_2^{-1}\right)$ is the normal subgroup of $\pi_1(S_1\setminus X_1,z_1)*\pi_1(S_2\setminus X_2,z_1)$ generated by $x_1x_2^{-1}$. Using \eqref{VanKampen}, we define two group anti-homomorphisms as the following:\begin{align}
	&\psi_{{(\zeta^{(1)},{z_1})}}^{(1)}: \pi_1(S_1\setminus X_1,z_1)\hookrightarrow \pi_1(S_1\setminus X_1,z_1)*\pi_1(S_2\setminus X_2,z_1)\nonumber\\
	&\qquad\qquad\rightarrow \pi_1(S_1\setminus X_1,z_1)*\pi_1(S_2\setminus X_2,z_1)/\left(x_1x_2^{-1}\right)\cong\pi_1(S\setminus X,z_1)\overset{\psi_{{(\zeta^{(1)},{z_1})}}}{\longrightarrow}G,\label{defPSI1}\\
	&\psi_{(\zeta^{(2)},{z_1})}^{(2)}: \pi_1(S_2\setminus X_2,z_1)\hookrightarrow \pi_1(S_1\setminus X_1,z_1)*\pi_1(S_2\setminus X_2,z_1)\nonumber\\
	&\qquad\qquad\rightarrow \pi_1(S_1\setminus X_1,z_1)*\pi_1(S_2\setminus X_2,z_1)/\left(x_1x_2^{-1}\right)\cong\pi_1(S\setminus X,z_1)\overset{\psi_{(\zeta^{(2)},{z_1})}}{\longrightarrow}G.\label{defPSI2}
\end{align}Recall the last sentence in Section 8.2. Consider \begin{itemize}
	\item the covering space $M_{\zeta^{(1)}}$, the (holomorphic) covering map $p_{\zeta^{(1)}}:M_{\zeta^{(1)}}\rightarrow S_1\setminus X_1$, the branched covering space $\widehat{M_{\zeta^{(1)}}}$, and the branched covering map $\widehat{p_{\zeta^{(1)}}}:\widehat{M_{\zeta^{(1)}}}\rightarrow \Chat$ associated to $\left(X_1,G,\psi_{(\zeta^{(1)},{z_1})}^{(1)}\right)$;
	\item the covering space $M_{\zeta^{(2)}}$, the (holomorphic) covering map $p_{\zeta^{(2)}}:M_{\zeta^{(2)}}\rightarrow S_2\setminus X_2$, the branched covering space $\widehat{M_2}$, and the branched covering map $\widehat{p_{\zeta^{(2)}}}:\widehat{M_{\zeta^{(2)}}}\rightarrow \Chat$ associated to $\left(X_2,G,\psi_{{(\zeta^{(1)},{z_1})}}^{(2)}\right)$.
\end{itemize}  
Let $M_{\zeta^{(1)},\infty}=p_{\zeta^{(1)}}^{-1}\left(S_{1,\infty}\setminus X_1\right)$, and $p_{\zeta^{(1)},\infty}:M_{\zeta^{(1)},\infty}\rightarrow S_{1,\infty}\setminus X_1$ be the restriction of $p_{\zeta^{(1)}}$. Similarly, let $M_{\zeta^{(2)},0}=p_{\zeta^{(2)}}^{-1}\left(S_{2,0}\setminus X_2\right)$, and $p_{\zeta^{(2)},0}:M_{\zeta^{(2)},0}\rightarrow S_{2,0}\setminus X_2$ be the restriction of $p_{\zeta^{(2)}}$.

	 A trivial but illuminating statement is the following one mentioned by Tao in his blog \cite{TerryTao}:
\begin{thm}[Gluing of covers]\label{TaoTheorem}
	Let $U$ be a connected topological (resp. complex) manifold. Let $U_1$, $U_2$ be connected open subsets of $U$ such that $U_1\cap U_2$ is connected and $U=U_1\cup U_2$. Suppose that $\phi_1:V_1\rightarrow U_1$, $\phi_2:V_2\rightarrow U_2$ are covering maps (resp. holomorphic covering maps) which become isomorphic upon restricting the base to $U_1\cap U_2$. More precisely, there exists a homeomorphism (resp. biholomorphism) $g: \phi_1^{-1}(U_1\cap U_2)\rightarrow\phi_2^{-1}(U_1\cap U_2)$, such that $\phi_1=\phi_2\circ g$.

	Then, there is a covering map (resp. holomorphic covering map) $\phi: V\rightarrow U$, which becomes isomorphic to $\phi_1$ on restricting the base to $U_1$, and isomorphic to $\phi_2$ on restricting the base to $U_2$. Furthermore, the following diagram commutes:\[\begin{tikzcd}[sep=scriptsize]
	& {\phi^{-1}(U_1\cap U_2)} \\
	{\phi_1^{-1}\left(U_1\cap U_2\right)} & {\phi_2^{-1}\left(U_1\cap U_2\right)}
	\arrow["\cong"', from=1-2, to=2-1]
	\arrow["\cong", from=1-2, to=2-2]
	\arrow["g", from=2-1, to=2-2]
\end{tikzcd}\]
\end{thm}

We would argue that the covering space $M$ of $S\setminus X$ in section 9.1 can be obtained by sewing $M_{1,\infty}$ and $M_{2,0}$ together in a certain way.

Consider the following two embeddings:\begin{align}
	&I_1: S_{1,\infty}\setminus X_1 \hookrightarrow S_1\setminus X_1,\nonumber\\
	&I_2: S_{1,\infty}\setminus X_1 \hookrightarrow S\setminus X,\nonumber
\end{align}which naturally induce the following homomorphisms of fundamental groups:
\begin{align}
	&(I_1)_\#: \pi_1\left(S_{1,\infty}\setminus X_1,z_1\right) \rightarrow \pi_1\left(S_1\setminus X_1,z_1\right),\nonumber\\
	&(I_2)_\#: \pi_1\left(S_{1,\infty}\setminus X_1,z_1\right) \rightarrow \pi_1\left(S\setminus X,z_1\right),\nonumber
\end{align}respectively, where $z_1$ is any complex number satisfying $a<|z_1|<b$. By \eqref{VanKampen} and \eqref{defPSI1}, we know that \begin{align}
	\psi^{(1)}_{(\zeta^{(1)},z_1)}\circ (I_1)_\#=\psi_{(\zeta,z_1)}\circ (I_2)_\#
\end{align}
Therefore, by \eqref{sajhvbc} we have\begin{align}
	M_{\zeta^{(1)},\infty}=(I_1)^*M_{\zeta^{(1)}}&\cong (I_1)^*\mathcal{F}_{G,S_{1}\setminus X_1,z_1}^{-1}\left(\psi^{(1)}_{(\zeta^{(1)},z_1)}\right)\nonumber\\
	&\cong \mathcal{F}_{G,S_{1,\infty}\setminus X_1,z_1}^{-1}\left(\psi^{(1)}_{(\zeta^{(1)},z_1)}\circ (I_1)_\#\right)\nonumber\\
	&\cong \mathcal{F}_{G,S_{1,\infty}\setminus X_1,z_1}^{-1}\left(\psi_{(\zeta,z_1)}\circ (I_2)_\#\right)\nonumber\\
	&\cong (I_2)^*\mathcal{F}_{G,S\setminus X,z_1}^{-1}\left(\psi_{(\zeta,z_1)}\right)\nonumber\\
	&\cong (I_2)^*M_\zeta=p_\zeta^{-1}\left(S_{1,\infty}\setminus X_1\right).\label{asdhgfv1}
\end{align}
Similarly, we have\begin{align}
	M_{\zeta^{(2)},0}=(I_3)^*M_{\zeta^{(2)}}\cong(I_4)^*M_\zeta=p_\zeta^{-1}\left(S_{2,0}\setminus X_2\right),\label{asdhgfv2}
\end{align}where $I_3: S_{2,0}\setminus X_2\hookrightarrow S_2\setminus X_2$ and $I_4:S_{2,0}\setminus X_2\hookrightarrow S\setminus X$ are the natural embeddings. We define two holomorphic embeddings $j_1$ and $j_2$ as the following:\begin{align}
	j_{\zeta,1}:&\ \  M_{\zeta^{(1)},\infty}\overset{\cong}{\rightarrow} p_{\zeta^{(1)}}^{-1}\left(S_{1,\infty}\setminus X_1\right)\hookrightarrow M_\zeta,\nonumber\\
	j_{\zeta,2}:&\ \  M_{\zeta^{(2)},0}\overset{\cong}{\rightarrow} p_{\zeta^{(2)}}^{-1}\left(S_{2,0}\setminus X_2\right)\hookrightarrow M_\zeta,
\end{align}where the first composition factors of $j_{\zeta,1}$ and $j_{\zeta,2}$ are the biholomorphisms given by \eqref{asdhgfv1} and \eqref{asdhgfv2}, respectively. By choosing larger $a$ and smaller $b$, we know that $j_{\zeta,1}$ and $j_{\zeta,2}$ can be extend to \begin{align}
	\overline{j_{\zeta,1}}:&\ \  \overline{M_{\zeta^{(1)},\infty}}\overset{\cong}{\rightarrow} p_{\zeta^{(1)}}^{-1}\left(\overline{S_{1,\infty}}\setminus X_1\right)\hookrightarrow M_\zeta,\nonumber\\
	\overline{j_{\zeta,2}}:&\ \  \overline{M_{\zeta^{(2)},0}}\overset{\cong}{\rightarrow} p_{\zeta^{(2)}}^{-1}\left(\overline{S_{2,0}}\setminus X_2\right)\hookrightarrow M_\zeta,
\end{align}where $\overline{M_{\zeta,\infty}}$ and $\overline{M_{\zeta,0}}$ denote $p_{\zeta^{(1)}}^{-1}\left(\overline{S_{1,\infty}}\setminus X_1\right)$, and $p_{\zeta^{(2)}}^{-1}\left(\overline{S_{2,0}}\setminus X_2\right)$, respectively (see \eqref{vdbhjoijhg}).

Recall the notations $\gamma_k$ and $g_k$ introduced in \eqref{GammaKdef} and \eqref{GKdef}, respectively. Since we are using the construction in Section 8 \textbf{three times}, it is necessary to distinguish among the three sets of notations. We made this clarification in Table \ref{tatabbb}

	\begin{table}[!htbp]\label{tatabbb}
		\centering
		\caption{Clarification of Notations}
		\setlength{\tabcolsep}{1.mm}
		\renewcommand\arraystretch{1.3}
		\begin{tabular}{l|l|l|l}
			\diagbox{$\ \ \ \ \ \ \ \text{index}\!\!\!\!\!\!\!\!\!\!\!\!\!\!\!\!\!\!\!\!$}{$\!\!\!\!\!\!\!\!\!\text{associated data}$} & \multicolumn{1}{c|}{$\left(X,G,\psi_{(\zeta,z_1)}\right)$} &  \multicolumn{1}{c|}{$\left(X_1,G,\psi_{(\zeta^{(1)},z_1)}^{(1)}\right)$}  & \multicolumn{1}{c}{$\left(X_2,G,\psi_{(\zeta^{(2)},z_1)}^{(2)}\right)$}  \\ \hline
			\multicolumn{1}{c|}{\eqref{cfgzx0hjk}}	& \multicolumn{1}{c|}{$p_\zeta:M_\zeta\rightarrow S\setminus X$} & \multicolumn{1}{c|}{$p_{\zeta^{(1)}}:M_{\zeta^{(1)}}\rightarrow S_1\setminus X_1$	} & \multicolumn{1}{c}{$p_{\zeta^{(2)}}:M_{\zeta^{(2)}}\rightarrow S_2\setminus X_2$}  \\ \hline
			\multicolumn{1}{c|}{\eqref{exten1}}	& \multicolumn{1}{c|}{$\widehat{p_{\zeta}}:\widehat{M_\zeta}\rightarrow S$} & \multicolumn{1}{c|}{$\widehat{p_{\zeta^{(1)}}}:\widehat{M_{\zeta^{(1)}}}\rightarrow S_1$	} & \multicolumn{1}{c}{$\widehat{p_{\zeta^{(2)}}}:\widehat{M_{\zeta^{(2)}}}\rightarrow S_2$}  \\ \hline
		\multicolumn{1}{c|}{\eqref{GammaKdef}}	& \multicolumn{1}{c|}{$\gamma_k$} & \multicolumn{1}{c|}{$\gamma_k^{(1)}$	} & \multicolumn{1}{c}{$\gamma_k^{(2)}$}  \\ \hline
		\multicolumn{1}{c|}{\eqref{GKdef}} 	& \multicolumn{1}{c|}{$g_k$}& \multicolumn{1}{c|}{$g_k^{(1)}$} & \multicolumn{1}{c}{$g_k^{(2)}$}  \\ \hline
		\multicolumn{1}{c|}{\eqref{iottta}}	& \multicolumn{1}{c|}{$\begin{aligned}&\iota_{X,g,\pm}:\\&\Chat_{X,g,\pm}\rightarrow S\setminus X\end{aligned}$} & \multicolumn{1}{c|}{$\begin{aligned}&\iota_{X_1,g,\pm}:\\&\Chat_{X_1,g,\pm}\rightarrow S_1\setminus X_1\end{aligned}$} &  \multicolumn{1}{c}{$\begin{aligned}&\iota_{X_2,g,\pm}:\\&\Chat_{X_2,g,\pm}\rightarrow S_2\setminus X_2\end{aligned}$}\\ \hline
		\multicolumn{1}{c|}{\eqref{def_0_g},\eqref{def_Z_kg}}	& \multicolumn{1}{c|}{$0_g,Z_{k,g}$} & \multicolumn{1}{c|}{$0_g^{(1)},Z_{k,g}^{(1)}$} &  \multicolumn{1}{c}{$0_g^{(2)},Z_{k,g}^{(2)}$}\\ \hline
		\multicolumn{1}{c|}{\eqref{infty(1)g}}	& \multicolumn{1}{c|}{$\infty_g^1,\infty_g^2$} & \multicolumn{1}{c|}{$\infty_g^{1,(1)},\infty_g^{2,(1)}$} & \multicolumn{1}{c}{$\infty_g^{1,(2)},\infty_g^{2,(2)}$}\\ \hline
		\multicolumn{1}{c|}{Section 8.3}	& \multicolumn{1}{c|}{$\phi_{0,g},\phi_{k,g},\phi_{\infty,g}$} & \multicolumn{1}{c|}{$\phi_{0,g}^{(1)},\phi_{k,g}^{(1)},\phi_{\infty,g}^{(1)}$} & \multicolumn{1}{c}{$\phi_{0,g}^{(2)},\phi_{k,g}^{(2)},\phi_{\infty,g}^{(2)}$}
		\end{tabular}
	\end{table}
The notations in Table \ref{tatabbb} would be used in the following sections.

Recall the elements $x_1\in\pi_1(S_1\setminus X_1,z_1)$ and $x_2\in\pi_1(S_2\setminus X_2,z_1)$ defined in \eqref{XX1} and \eqref{XX2}, respectively. For any $z_1\in\C$ with $a<|z_1|<b$, by directly computing, we know that \begin{align}
	&x_1=\gamma_{N_1+1}^{(1)},\nonumber\\
	&x_2=\gamma_{N_2+1}^{(2)}\cdot \cdots\cdot \gamma_1^{(2)}.
\end{align}Therefore, by the definitions \eqref{defPSI1} and \eqref{defPSI2} of $\psi_{z_1}^{(1)}$ and $\psi_{z_1}^{(2)}$, we have\begin{align}
	g_{N_1+1}^{(1)}&=\psi_{z_1}^{(1)}\left(\gamma_{N_1+1}^{(1)}\right)=\psi_{z_1}^{(1)}(x_1)=\psi_{z_1}^{(2)}(x_2)=\nonumber\\
	&\ \ \psi_{z_1}^{(2)}\left(\gamma_{N_2+1}^{(2)}\cdot \cdots\cdot \gamma_1^{(2)}\right)=\psi_{z_1}^{(2)}\left(\gamma_1^{(2)}\right)\cdots\psi_{z_1}^{(2)}\left(\gamma_{N_2+1}^{(2)}\right)=g_1^{(2)}\cdots g_{N_2+1}^{(2)}.\label{9.6666664444}
\end{align}
It can be seen that \begin{align}
	g_k^{(2)}&=g_{k+N_1},\ \ \text{for }k=1,\ldots,N_2+1,\nonumber\\
	g_k^{(1)}&=g_k,\ \ \text{for }k=1,\ldots,N_1.\label{9.6666655}
\end{align}Therefore, by \eqref{9.6666664444} and \eqref{9.6666655}, we know that\begin{align}
	g_{N_1+1}^{(1)}=g_{N_1+1}\cdots g_{N+1}.\label{bhjk}
\end{align}
Using the explicit construction of $M_\zeta$ and $M_{\zeta^{(1)}}$, we can write down the embedding $j_{\zeta,1}$ explicitly as the following:\begin{align}
	&M_{\zeta^{(1)},\infty}=\bigcup_{g\in G}\left\{w\in\Chat_{X_\zeta,g,+}\ \middle|\ |\iota_{X_\zeta,g,+}(w)|>a\right\},\nn
	&j_{\zeta,1}(\iota^{-1}_{X_{\zeta^{(1)}},g,+}(z))=
\begin{cases}
\iota^{-1}_{X_\zeta,g,+}(z), & \text{ if }|z|>a\text{ and }z\notin W_+,\\
\iota^{-1}_{X_\zeta,g_1g_2g_1^{-1}g,+}(z), & \text{ if }|z|>a\text{ and }z\in W_+,\\
\end{cases}\label{IIIjq2e}\\
&\qquad\qquad\qquad\qquad \text{ for any }g\in G,\ z\in\Chat\setminus X_\zeta,\ |z|>a,\nonumber
\end{align}where $a\in\R_+$ is introduced in \eqref{2qefjscsa}, and \begin{align}
	W_+=\{z\in\C|\Re z>0,\ 0<\Im z<\Im\zeta_2\}.\label{WPLUvhewb}
\end{align} Similarly, we have
\begin{align}
	&M_{\zeta^{(2)},0}=\bigcup_{g\in G}\left\{w\in\Chat_{X_\zeta,g,+}\ \middle|\ |\iota_{X_\zeta,g,+}(w)|<b\right\},\nn
	&j_{\zeta,2}(\iota^{-1}_{X_{\zeta^{(2)}},g,+}(z))=
\begin{cases}
\iota^{-1}_{X_\zeta,g_1g,+}(z), & \text{ if }|z|<b\text{ and }\Im z<\Im\zeta_1,\\
\iota^{-1}_{X_\zeta,g,+}(z), & \text{ if }|z|<b\text{ and }\Im z\geq\Im\zeta_1,\\
\end{cases}\label{jq2e}\\
&\qquad\qquad\qquad\qquad \text{ for any }g\in G,\ z\in\Chat\setminus X_\zeta,\ |z|<b,\nonumber
\end{align}where $b\in\R_+$ is introduced in \eqref{2qefjscsa}.

\section{Algebraic geometry}
\subsection{Algebraic relative formal coordinate}
Let $X$ be a smooth complex algebraic variety. A finite \'etale cover of $X$ is a pair $(Y,p)$, where $Y$ is a smooth complex algebraic variety, and $p:Y\rightarrow X$ is a finite \'etale morphism. Let $X^{\operatorname{an}}$ be the topological space of the closed points $X(\C)$ of $X$ which has a structure of complex manifold due to the smoothness of $X$. Denote $\operatorname{FEt}(X)$ and $\operatorname{FCov}(X^{\operatorname{an}})$ the category of finite \'etale covers of $X$ and the category of finite-sheeted holomorphic (not-necessarily-connected) covering spaces of $X^{\operatorname{an}}$.

The following theorem is a version of Riemann's existence theorem:
\begin{thm}\label{RET}
	Let $X$ be a smooth complex algebraic variety.  Then, there exists a functor \begin{eqnarray}
		\operatorname{An}_{X}:\ \ \operatorname{FEt}(X)&\rightarrow&\operatorname{FCov}(X^{\operatorname{an}})\nonumber\\
		\operatorname{Objects:}\ \ [p:Y\rightarrow X]&\mapsto&[p^{\operatorname{an}}:Y^{\operatorname{an}}\rightarrow X^{\operatorname{an}}]\nn
		\operatorname{Morphisms:}\ \ [f:Y_1\rightarrow Y_2]&\mapsto&[f^{\operatorname{an}}:Y_1^{\operatorname{an}}\rightarrow Y_2^{\operatorname{an}}]\nonumber
	\end{eqnarray}which is an equivalence between categories. In particular, for any finite-sheeted holomorphic covering map $q:E\rightarrow X^{\operatorname{an}}$, there exists a finite \'etale cover $q^{\operatorname{alg}}:E^{\operatorname{alg}}\rightarrow X$, and also an isomorphism (as covering spaces) \begin{align}
	\theta_{E,q}:\ (E^{\operatorname{alg}})^{\operatorname{an}}\rightarrow E.\nonumber
	\end{align} Moreover, let $q_i:E_i\rightarrow X^{\operatorname{an}}$, $i=1,2$ be two finite-sheeted holomorphic covering map, and $h:E_1\rightarrow E_2$ be a fiber-preserving continuous map. Then, there uniquely exists a morphism (between varieties) $h^{\operatorname{alg}}:E_1^{\operatorname{alg}}\rightarrow E_2^{\operatorname{alg}}$ such that \begin{align}
	(h^{\operatorname{alg}})^{\operatorname{an}}=\theta_{E_2,q_2}^{-1}\circ h\circ\theta_{E_1,q_1}.\nonumber
	\end{align}
\end{thm}

For $N\in\N$, define the following $\C$-algebra: \begin{align}
R_{0,N}=\C\left[\zeta_1,\ldots,\zeta_N,\scriptstyle \left(\prod_{1\leq i\leq N}\zeta_i^{-1}\right)\cdot\left(\prod_{1\leq i<j\leq N}(\zeta_i-\zeta_j)^{-1}\right)\right].\label{R0NDEFD}
\end{align}We know that $\operatorname{Spec} R_{0,N}$ is a smooth, irreducible, affine complex variety of dimension $N$. Also, we know that \begin{align}
F_N(\C^\times)=\left(\operatorname{Spec} R_{0,N}\right)^{\operatorname{an}}.
\end{align}

Consider the finite-sheeted covering map $u:\mathcal{B}\rightarrow F_N(\C^\times)$. Applying Theorem \ref{RET}, we have the smooth variety $\mathcal{B}^{\operatorname{alg}}$ and the morphism $u^{\operatorname{alg}}:\mathcal{B}^{\operatorname{alg}}\rightarrow \operatorname{Spec} R_{0,N}$. Since $u^{\operatorname{alg}}$ is finite and $\operatorname{Spec} R_{0,N}$ is affine, we know that $\mathcal{B}^{\operatorname{alg}}$ is also affine, i.e. there exists a ring $R_N$ such that \begin{align}
\mathcal{B}^{\operatorname{alg}}=\operatorname{Spec} R_{\mathcal{B},N}.\nonumber
\end{align} Moreover, the morphism $u^{\operatorname{alg}}$ is induced by a unique ring homomorphism \begin{align}
R_{0,N}\hookrightarrow R_{\mathcal{B},N},\nonumber
\end{align} which is injective due to the fact that $R_{\mathcal{B},N}$ is a flat $R_{0,N}$-module (due to $u^{\operatorname{alg}}$ being \'etale and $R_{0,N}$ being Noetherian). We know that $R_{\mathcal{B},N}$ is also Noetherian. Also, $R_{\mathcal{B},N}$ is a finitely generated $R_{0,N}$-module.

Define the complex variety $\mathcal{S}^{\operatorname{alg}}$ and the morphism $\pi_{N,\mathcal{B}}^{\operatorname{alg}}$ using the following pull back diagram (in the category of complex varieties):\[\begin{tikzcd}
	{\mathcal{S}^{\operatorname{alg}}} & {\operatorname{Spec}R_{0,N+1}} \\
	{\mathcal{B}^{\operatorname{alg}}} & {\operatorname{Spec}R_{0,N}}
	\arrow[from=1-1, to=1-2]
	\arrow["{\pi_{N,\mathcal{B}}^{\operatorname{alg}}}"', from=1-1, to=2-1]
	\arrow[from=1-2, to=2-2]
	\arrow["{u^{\operatorname{alg}}}", from=2-1, to=2-2]
\end{tikzcd}\]Since $\mathcal{B}^{\operatorname{alg}}$, $\operatorname{Spec}R_{0,N}$, and $\operatorname{Spec}R_{0,N+1}$ are smooth and affine, and the two maps are smooth, we know that $\mathcal{S}^{\operatorname{alg}}$ is a smooth affine complex variety. Since the functor $\operatorname{An}_X$ is an equivalence which preserves pullback square, we know that $(\mathcal{S}^{\operatorname{alg}})^{\operatorname{an}}=\mathcal{S}^{\operatorname{alg}}(\C)=\mathcal{S}$ and $(\pi_{N,\mathcal{B}}^{\operatorname{alg}})^{\operatorname{an}}=\pi_{N,\mathcal{B}}$. Applying Theorem \ref{RET} to the finite-sheeted holomorphic covering map $p_\mathcal{M}: \mathcal{M}\rightarrow\mathcal{S}$, we have the morphism $p_\mathcal{M}^{\operatorname{alg}}: \mathcal{M}^{\operatorname{alg}}\rightarrow\mathcal{S}^{\operatorname{alg}}$, which satisfies $(p_\mathcal{M}^{\operatorname{alg}})^{\operatorname{an}}=p_\mathcal{M}$. Similar as the above arguement, we know that there exist rings $R_{\mathcal{S},N}$, $R_{\mathcal{M},N}$ and injective ring homomorphisms\begin{align}
	R_{\mathcal{B},N}\hookrightarrow R_{\mathcal{S},N},\ R_{\mathcal{S},N}\hookrightarrow R_{\mathcal{M},N}\nonumber
\end{align}which induces $\pi_{N,\mathcal{B}}^{\operatorname{alg}}$ and $p_\mathcal{M}^{\operatorname{alg}}$, respectively. We know that $R_{\mathcal{S},N}$ and $R_{\mathcal{M},N}$ are a Noetherian ring, and is finitely generated as a $R_{\mathcal{B},N}$-module and a $R_{\mathcal{S},N}$-module, respectively. Furthermore, we know that \begin{align}
R_{\mathcal{S},N}=R_{\mathcal{B},N}\left[x,x^{-1},\scriptstyle\prod_{i=1}^N(x-\zeta_i)^{-1}\right].
\end{align}(Recall that $\zeta_i\in R_{0,N}\subset R_{\mathcal{B},N}$). For any complex point $b\in\mathcal{B}^{\operatorname{alg}}(\C)$, write\begin{align}
	u^{\operatorname{alg}}(b)=(\zeta_1(b),\ldots,\zeta_N(b))\in \operatorname{Spec} R_{0,N}(\C)=F_N(\C^\times),\label{99dfh21cdjs}
\end{align}which is a complex point of $\operatorname{Spec} R_{0,N}$. 

Let $\mathbb{P}^k$ be the complex projective space of dimension $k$. We have $\mathbb{P}^1(\C)=\Chat$. Consider the product of varieties$$
\mathcal{B}^{\operatorname{alg}}\times_\C \mathbb{P}^1.
$$The set of complex points of $\mathcal{B}^{\operatorname{alg}}\times_\C \mathbb{P}^1$ can be viewed as the complex variety $\mathcal{B}^{\operatorname{alg}}(\C)\times\Chat$. Define \begin{eqnarray}
	Z_{0}^{\operatorname{alg}}:\ \ \mathcal{B}^{\operatorname{alg}}\rightarrow\mathcal{B}^{\operatorname{alg}}\times_\C \mathbb{P}^1
\end{eqnarray}to be the unique morphism such that for any $b\in\mathcal{B}^{\operatorname{alg}}(\C)$, $$
Z_{0}^{\operatorname{alg}}(b)=(b,0)\in \mathcal{B}^{\operatorname{alg}}(\C)\times\Chat.
$$ For any $k=1,\ldots,N$, define \begin{eqnarray}
	Z_k^{\operatorname{alg}}:\ \ \mathcal{B}^{\operatorname{alg}}\rightarrow\mathcal{B}^{\operatorname{alg}}\times_\C \mathbb{P}^1
\end{eqnarray}to be the unique morphism such that for any $b\in\mathcal{B}^{\operatorname{alg}}(\C)$, $$
Z_k^{\operatorname{alg}}(b)=(b,\zeta_k(b))\in \mathcal{B}^{\operatorname{alg}}(\C)\times\Chat.
$$Define \begin{eqnarray}
	Z_{\infty}^{\operatorname{alg}}:\ \ \mathcal{B}^{\operatorname{alg}}\rightarrow\mathcal{B}^{\operatorname{alg}}\times_\C \Chat
\end{eqnarray}to be the unique morphism such that for any $b\in\mathcal{B}^{\operatorname{alg}}(\C)$, $$
Z_{\infty}^{\operatorname{alg}}(b)=(b,\infty)\in \mathcal{B}^{\operatorname{alg}}(\C)\times\Chat.
$$We have $(Z_k^{\operatorname{alg}})^{\operatorname{an}}=Z_k$ for $k\in\{0,\ldots,N,\infty\}$.

For $k\in\{0,\ldots,N,\infty\}$, define $$\Sigma_k=Z_{k}^{\operatorname{alg}}(\mathcal{B}^{\operatorname{alg}}(\C))\subset\mathcal{B}^{\operatorname{alg}}(\C)\times\Chat.$$ It can be checked directly that $\Sigma_k$ is Zariski closed in $\mathcal{B}^{\operatorname{alg}}(\C)\times\Chat$. Also, $\Sigma_k\cap\Sigma_{k'}=\varnothing$ for any $k,k'\in\{0,\ldots,N,\infty\}$ with $k\neq k'$. Therefore, 
\begin{align}
	(\mathcal{B}^{\operatorname{alg}}(\C)\times\Chat)\setminus\cup_{k\in\{0,\ldots,N,\infty\}}\Sigma_k\label{vghui3}
\end{align}is an open subvariety of $\mathcal{B}^{\operatorname{alg}}(\C)\times\Chat$.

Next, we want to define the algebraic version of the compactifition $\mathcal{M}\hookrightarrow\widehat{\mathcal{M}}$. Consider the embedding\begin{eqnarray}
	\mathcal{S}^{\operatorname{alg}}(\C)=\mathcal{S}&\hookrightarrow& \mathcal{B}^{\operatorname{alg}}(\C)\times\Chat\nn
	(b,z),\ b\in \mathcal{B}^{\operatorname{alg}}(\C),\ z\in\Chat\setminus X_{u(b)}&\mapsto& (b,z)
\end{eqnarray}The image of this embedding, denoted by $U$, is equal to the space \eqref{vghui3}. Since the space \eqref{vghui3} is open dense in $\mathcal{B}^{\operatorname{alg}}(\C)\times\Chat$, we know that \begin{align}
	\operatorname{Frac}(R_{\mathcal{S},N})=\C(\mathcal{S}^{\operatorname{alg}})=\C(\mathcal{B}^{\operatorname{alg}}\times_\C\mathbb{P}^1)=\operatorname{Frac}(R_{\mathcal{B},N})(x).
\end{align}The ring embedding $R_{\mathcal{S},N}\hookrightarrow R_{\mathcal{M},N}$ induces a field extension\begin{align}
	\operatorname{Frac}(R_{\mathcal{S},N})=\C(\mathcal{S}^{\operatorname{alg}})\hookrightarrow\C(\mathcal{M}^{\operatorname{alg}})=\operatorname{Frac}(R_{\mathcal{M},N}).\nonumber
\end{align} Consider $Y_{\operatorname{fin}}=\mathcal{B}^{\operatorname{alg}}\times\C\subset\mathcal{B}^{\operatorname{alg}}\times\Chat$. We know that $Y_{\operatorname{fin}}=\operatorname{Spec} R_{\mathcal{B},N}[x]$. Consider the inclusion $$
R_{\mathcal{B},N}[x]\subset\operatorname{Frac}(R_{\mathcal{B},N})(x)\subset\operatorname{Frac}(R_{\mathcal{M},N}).
$$Let $$
\overline{R_{\mathcal{B},N}[x]}^{\operatorname{Frac}(R_{\mathcal{M},N})}
$$ be the integral closure of $R_{\mathcal{B},N}[x]$ in the field $\operatorname{Frac}(R_{\mathcal{M},N})$. Define \begin{align}
	\widehat{\mathcal{M}}^{\operatorname{alg}}_{\operatorname{fin}}=\operatorname{Spec}\overline{R_{\mathcal{B},N}[x]}^{\operatorname{Frac}(R_{\mathcal{M},N})}.\nonumber
\end{align}The ring embedding $R_{\mathcal{B},N}[x]\hookrightarrow\overline{R_{\mathcal{B},N}[x]}^{\operatorname{Frac}(R_{\mathcal{M},N})}$ induces the morphism
 \begin{align}
	p^{\operatorname{alg}}_{\widehat{\mathcal{M}},\operatorname{fin}}:\ \widehat{\mathcal{M}}^{\operatorname{alg}}_{\operatorname{fin}}\rightarrow Y_{\operatorname{fin}}=\mathcal{B}^{\operatorname{alg}}\times\C\label{139vdhg}
 \end{align}

Similarly, consider $Y_{\operatorname{inf}}=\mathcal{B}^{\operatorname{alg}}\times(\Chat\setminus\{0\})\subset\mathcal{B}^{\operatorname{alg}}\times\Chat$. We know that $Y_{\operatorname{inf}}=\operatorname{Spec} R_{\mathcal{B},N}[1/x]$. Consider the inclusion $$
R_{\mathcal{B},N}[1/x]\subset\operatorname{Frac}(R_{\mathcal{B},N})(x)\subset\operatorname{Frac}(R_{\mathcal{M},N}).
$$Let $$
\overline{R_{\mathcal{B},N}[1/x]}^{\operatorname{Frac}(R_{\mathcal{M},N})}
$$ be the integral closure of $R_{\mathcal{B},N}[1/x]$ in the field $\operatorname{Frac}(R_{\mathcal{M},N})$. Define \begin{align}
	\widehat{\mathcal{M}}^{\operatorname{alg}}_{\operatorname{inf}}=\operatorname{Spec}\overline{R_{\mathcal{B},N}[1/x]}^{\operatorname{Frac}(R_{\mathcal{M},N})}.\nonumber
\end{align}The ring embedding $R_{\mathcal{B},N}[1/x]\hookrightarrow\overline{R_{\mathcal{B},N}[1/x]}^{\operatorname{Frac}(R_{\mathcal{M},N})}$ induces the morphism
 \begin{align}
	p^{\operatorname{alg}}_{\widehat{\mathcal{M}},\operatorname{inf}}:\ \widehat{\mathcal{M}}^{\operatorname{alg}}_{\operatorname{inf}}\rightarrow Y_{\operatorname{inf}}=\mathcal{B}^{\operatorname{alg}}\times(\Chat\setminus\{0\}).\label{140vdhg}
 \end{align}
Note that $Y_{\operatorname{fin}}\cap Y_{\operatorname{inf}}=\operatorname{Spec}R_{\mathcal{B},N}[x^{\pm1}]$. Consider $Y_{\operatorname{fin}}\hookleftarrow Y_{\operatorname{fin}}\cap Y_{\operatorname{inf}}\hookrightarrow Y_{\operatorname{inf}}$, which induced by ring embeddings $R_{\mathcal{B},N}[x]\hookrightarrow R_{\mathcal{B},N}[x^{\pm1}]\hookleftarrow R_{\mathcal{B},N}[1/x]$. Consider the embeddings of their integral closures \begin{align}
	\overline{R_{\mathcal{B},N}[x]}^{\operatorname{Frac}(R_{\mathcal{M},N})}\hookrightarrow \overline{R_{\mathcal{B},N}[x^{\pm1}]}^{\operatorname{Frac}(R_{\mathcal{M},N})}\hookleftarrow\overline{R_{\mathcal{B},N}[1/x]}^{\operatorname{Frac}(R_{\mathcal{M},N})},
\end{align}which induces
\begin{align}
	\widehat{\mathcal{M}}^{\operatorname{alg}}_{\operatorname{fin}}\hookleftarrow \overline{R_{\mathcal{B},N}[x^{\pm1}]}^{\operatorname{Frac}(R_{\mathcal{M},N})}\hookrightarrow\widehat{\mathcal{M}}^{\operatorname{alg}}_{\operatorname{inf}},\label{nskdjvh34}
\end{align}Taking the union along the inclusions \eqref{nskdjvh34}, we can define the following complex variety:\begin{align}
	\widehat{\mathcal{M}}^{\operatorname{alg}}=\widehat{\mathcal{M}}^{\operatorname{alg}}_{\operatorname{fin}}\cup_{\eqref{nskdjvh34}} \widehat{\mathcal{M}}^{\operatorname{alg}}_{\operatorname{inf}}.
\end{align}One can check directly that the morphisms \eqref{139vdhg} and \eqref{140vdhg} glue to a morphism \begin{align}
	p_{\widehat{\mathcal{M}}}^{\operatorname{alg}}:\ \ \widehat{\mathcal{M}}^{\operatorname{alg}}\rightarrow \mathcal{B}^{\operatorname{alg}}\times\Chat.
\end{align}

We have the following facts:\begin{itemize}
	\item the field extension $\operatorname{Frac}(R_{\mathcal{B},N}[x])=\operatorname{Frac}(R_{\mathcal{B},N}[1/x])=\C(Y_{\operatorname{fin}})=\C(Y_{\operatorname{inf}})\subset\operatorname{Frac}(R_{\mathcal{M},N})$ is finite and separable,
	\item the rings $R_{\mathcal{B},N}[x]$ and $R_{\mathcal{B},N}[1/x]$ are Noetherian normal domains. This is because $Y_{\operatorname{fin}}$ and $Y_{\operatorname{inf}}$ are both smooth,
\end{itemize}which imply that the integral closures $\overline{R_{\mathcal{B},N}[x]}^{\operatorname{Frac}(R_{\mathcal{M},N})}$ and $\overline{R_{\mathcal{B},N}[1/x]}^{\operatorname{Frac}(R_{\mathcal{M},N})}$ are finitely generated as $R_{\mathcal{B},N}[x]$-module and $R_{\mathcal{B},N}[1/x]$-module, respectively. Therefore, we know that $p^{\operatorname{alg}}_{\widehat{\mathcal{M}},\operatorname{fin}}$ and $p^{\operatorname{alg}}_{\widehat{\mathcal{M}},\operatorname{inf}}$ are finite morphisms, which implies that $p^{\operatorname{alg}}_{\widehat{\mathcal{M}}}$ is a finite morphism.

We claim that \begin{align}
	R_{\mathcal{M},N}=\overline{R_{\mathcal{S},N}}^{\operatorname{Frac}(R_{\mathcal{M},N})}\label{bn10146vsrd}
\end{align}First, $R_{\mathcal{M},N}$ is finitely generated as $R_{\mathcal{S},N}$-modules, which imples that $R_{\mathcal{M},N}\subset\overline{R_{\mathcal{S},N}}^{\operatorname{Frac}(R_{\mathcal{M},N})}$. Second, since $\mathcal{M}^{\operatorname{alg}}\rightarrow\mathcal{S}^{\operatorname{alg}}$ is a finite \'etale map, we know that $R_{\mathcal{M},N}$ is also a Noetherian normal domain. For any $h\in\overline{R_{\mathcal{S},N}}^{\operatorname{Frac}(R_{\mathcal{M},N})}$, we know that $h$ also is integral over $R_{\mathcal{M},N}$, which implies $h\in R_{\mathcal{M},N}$.

Since $\left(p^{\operatorname{alg}}_{\widehat{\mathcal{M}}}\right)^{-1}(Y_{\operatorname{fin}})=\mathcal{M}^{\operatorname{alg}}_{\operatorname{fin}}=\operatorname{Spec}\overline{R_{\mathcal{B},N}[x]}^{\operatorname{Frac}(R_{\mathcal{M},N})}$, and $U\subset Y_{\operatorname{fin}}$ is the open subset defined by $x\prod_{i=1}^N(x-\zeta_i)\neq0$. Therefore, we have $$
\left(p^{\operatorname{alg}}_{\widehat{\mathcal{M}}}\right)^{-1}(U)=\overline{R_{\mathcal{B},N}[x]}^{\operatorname{Frac}(R_{\mathcal{M},N})}[\scriptstyle x^{-1}\prod_{i=1}^N(x-\zeta_i)^{-1}].
$$By Lemma 10.36.11. in The Stacks project (which says taking integral closure and localization commute in a suitable sense), we know that \begin{align}
	\left(p^{\operatorname{alg}}_{\widehat{\mathcal{M}}}\right)^{-1}(U)=&\operatorname{Spec}\overline{R_{\mathcal{B},N}[x, x^{-1}\cdot\scriptstyle\prod_{i=1}^N(x-\zeta_i)^{-1}]}^{\operatorname{Frac}(R_{\mathcal{M},N})}\nn
	\overset{\text{by }\eqref{99dfh21cdjs}}{=}&\operatorname{Spec}\overline{R_{\mathcal{S},N}}^{\operatorname{Frac}(R_{\mathcal{M},N})}\nn
	\overset{\text{by }\eqref{bn10146vsrd}}{=}&\operatorname{Spec}R_{\mathcal{M},N}=\mathcal{M}^{\operatorname{alg}}.
\end{align}%

Let $\operatorname{proj}_1:\mathcal{B}^{\operatorname{alg}}\times\Chat\rightarrow\mathcal{B}^{\operatorname{alg}}$ be the natural projection. We know that the morphism $\operatorname{proj}_1\circ p_{\widehat{\mathcal{M}}}^{\operatorname{alg}}$ is proper. This is because both composition factors are proper ($p_{\widehat{\mathcal{M}}}^{\operatorname{alg}}$ is proper since it is finite).

\begin{lemma}\label{aglemma1}
	The morphism $\operatorname{proj}_1\circ p_{\widehat{\mathcal{M}}}^{\operatorname{alg}}$ is a smooth proper morphism of relative dimension $1$. In particular, since $\mathcal{B}^{\operatorname{alg}}$ is a smooth complex variety, we know that $\widehat{\mathcal{M}}^{\operatorname{alg}}$ is a smooth complex variety. 
\end{lemma} 
\begin{proof}
	
\end{proof}

\begin{lemma}\label{aglemma2}
	For $k\in\{0,\ldots,N,\infty\}$, and $g\in G$, there exist morphisms $Z_{k,g}^{\operatorname{alg}}:\ \mathcal{B}^{\operatorname{alg}}\rightarrow\widehat{\mathcal{M}}^{\operatorname{alg}}$,such that $p_{\widehat{\mathcal{M}}}^{\operatorname{alg}}\circ Z_{k,g}^{\operatorname{alg}}=Z_k^{\operatorname{alg}}$, and also $(Z_{k,g}^{\operatorname{alg}})^{\operatorname{an}}=Z_{k,g}$.
\end{lemma} 

Let $D_{k,g}=Z_{k,g}^{\operatorname{alg}}(\mathcal{B}^{\operatorname{alg}})$. By Lemmas \ref{aglemma1} and \ref{aglemma2}, we know that $D_{k,g}$ is an effective Cartier divisor.  Denote the ideal sheaf of $D_{k,g}$ by $\mathcal{I}_{D_{k,g}}$. Namely, we have $\mathcal{I}_{D_{k,g}}=\operatorname{ker}(\mathcal{O}_{\widehat{\mathcal{M}}^{\operatorname{alg}}}\rightarrow (Z_{k,g}^{\operatorname{alg}})_*(\mathcal{O}_{\mathcal{B}^{\operatorname{alg}}}))$. Let $\mathcal{L}_k=\mathcal{I}_{D_{k,g}}/\mathcal{I}_{D_{k,g}}^2$. For any $r\in\Z_+$, we have $\mathcal{L}_{k,g}^{\otimes r}\cong \mathcal{I}_{D_{k,g}}^r/\mathcal{I}_{D_{k,g}}^{r+1}$. 
Define \begin{align}
&f_k=x-\zeta_k\in R_{\mathcal{B},N}\left[x,x^{-1}\scriptstyle\prod_{\subalign{&i=1,\ldots,N\\&i\neq k}}(x-\zeta_i)^{-1}\right],\ \ k\in\{1,\ldots,N\},\nn
&f_0=x\in R_{\mathcal{B},N}\left[x,\scriptstyle\prod_{i=1,\ldots,N}(x-\zeta_i)^{-1}\right],\nn
&f_{\infty}=1/x\in R_{\mathcal{B},N}[x^{-1},\ \scriptstyle\prod_{i=1,\ldots,N}(x^{-1}-\zeta_i^{-1})^{-1}].\nonumber
\end{align}
Let $o_k=o(g_k)\in\N$, $k\in\{1,\ldots,N\}$, $o_0=o(g_{N+1})$, and $o_{\infty}=o(g_1\cdots g_{N+1})$. They are the ramification indices at ramification points of $\widehat{M_\zeta}\rightarrow \Chat$. 

\begin{lemma}\label{aglamma3}
For any $k\in\{0,\ldots,N,\infty\}$ and $g\in G$,  $f_k\in\mathcal{I}_{D_{k,g}}^{o_k}$. We view $f_k$ as rational functions in $\widehat{\mathcal{M}}$.
\end{lemma}
Write $\bar{f_k}=f_k+\mathcal{I}_{D_{k,g}}^{o_k+1}\in\mathcal{L}_{k,g}^{\otimes o_k}$ for $k\in\{0,\ldots,N,\infty\}$.

Suppose that there exist a smooth affine complex variety $\mathcal{B}^{\circ}=\operatorname{Spec} R_{\mathcal{B}^{\circ},N}$ and a finite \'etale morphism $\rho:\ \mathcal{B}^{\circ}\rightarrow\mathcal{B}^{\operatorname{alg}}$. Then, everything defined over $\mathcal{B}^{\operatorname{alg}}$ can be pulled buck along $\rho$ to obtain something over $\mathcal{B}^{\circ}$. Therefore, we can define $\widehat{\mathcal{M}}^{\circ}$, $p_{\widehat{\mathcal{M}}^{\circ}}:\widehat{\mathcal{M}}^{\circ}\rightarrow\mathcal{B}^{\circ}\times_{\C}\mathbb{P}^1$, $\pi_{\widehat{\mathcal{M}}^{\circ}, {\mathcal{B}}^{\circ}}:\widehat{\mathcal{M}}^{\circ}\rightarrow\mathcal{B}^{\circ}$, $\mathcal{M}^{\circ}$, $\mathcal{S}^{\circ}$, $Z_{k,g}^{\circ}$, $D^\circ_{k,g}$, $\mathcal{I}_{D^\circ_{k,g}}$, $\mathcal{L}_k^{\circ}$, etc. We know that $f_k$ can be viewed as rational functions in $\widehat{\mathcal{M}}^{\circ}$, and also elements in $\mathcal{I}_{D^\circ_{k,g}}^{o_k}$, and $\bar{f_k}\in(\mathcal{L}_{k,g}^{\circ})^{\otimes o_k}$.

\begin{lemma}\label{aglamma4}
	There exist a smooth affine complex variety $\mathcal{B}^{\circ}=\operatorname{Spec} R_{\mathcal{B}^{\circ},N}$ and a finite \'etale morphism $\rho:\ \mathcal{B}^{\circ}\rightarrow\mathcal{B}^{\operatorname{alg}}$ satisfying the following condition: for any $k\in\{0,\ldots,N,\infty\}$ and $g\in G$, there exists \begin{align}
		\ell_{k,g}\in\Gamma(\mathcal{B}^{\circ},\mathcal{L}_{k,g}^{\circ}),
	\end{align}where $\mathcal{L}_{k,g}^{\circ}=\rho^*\mathcal{L}_{k,g}$, such that $\ell_{k,g}^{\otimes o_k}=\bar{f_k}.$
\end{lemma} 
\begin{rema}
	Suppose that $\ell_{k,g}\in\Gamma(\mathcal{B}^{\circ},\mathcal{L}_{k,g}^{\circ})$ is an element satisfying the condition in Lemma 10.5. Then for any $o_k$-th root of unit $\epsilon\in\C$ (i.e. $\epsilon^{o_k}=1$), $\epsilon\ell_k$ is also an element satisfying the condition in Lemma \ref{aglamma4}. Namely, we have $(\epsilon\ell_{k,g})^{\otimes o_k}=\ell_{k,g}^{\otimes o_k}=\bar{f_k}$.
\end{rema}
Define the following subgroups of $G$:\begin{align}
	G_k=&\langle(g_1\cdots g_N)g_{N+1}(g_1\cdots g_N)^{-1}\rangle\leq G, \text{ if } k=0;\nn
	   =&\langle(g_1\cdots g_{k-1})g_{k}(g_1\cdots g_{k-1})^{-1}\rangle\leq G, \text{ if } k\in\{0,\ldots,N,\infty\};\nn
	   =&\langle g_1\cdots g_{N+1}\rangle\leq G, \text{ if } k=\infty.\label{DEfgkgh}
\end{align}
\begin{lemma}\label{32fy}
	All the ring embeddings marked by $\star$ in the following right diagram \begin{itemize}
		\item are finite, i.e., make the targets a finite generated module over the sources,
		\item make the targets a flat module over the sources,
		\item make the targets a finitely presented algebra over the sources,
		\item are unramified.
	\end{itemize}  Equivalently speaking, all the morphisms of schemes in the coorresponding position in left diagram are finite \'etale morphisms.
	\[\begin{tikzcd}[sep=small]
	{\mathcal{M}^{\circ}} & {\mathcal{M}^{\operatorname{alg}}} &&& {R_{\mathcal{M}^{\circ},N}} & {R_{\mathcal{M},N}} & \\
	{\mathcal{S}^{\circ}} & {\mathcal{S}^{\operatorname{alg}}} & {F_{N+1}(\C^{\times})} & \begin{array}{c} \overset{H^0(\text{-})}{\rightsquigarrow}\\\underset{\operatorname{Spec}(\text{-})}{\leftsquigarrow}  \end{array} & {R_{\mathcal{S}^{\circ},N}} & {R_{\mathcal{S},N}} & {R_{0,N+1}} \\
	{\mathcal{B}^{\circ}} & {\mathcal{B}^{\operatorname{alg}}} & {F_{N}(\C^{\times})} && {R_{\mathcal{B}^{\circ},N}} & {R_{\mathcal{B},N}} & {R_{0,N}}
	\arrow[from=1-1, to=1-2]
	\arrow["{p_{\mathcal{M}^{\circ}}}"', from=1-1, to=2-1]
	\arrow["{p_{\mathcal{M}}^{\operatorname{alg}}}", from=1-2, to=2-2]
	\arrow["\star"', hook', from=1-6, to=1-5]
	\arrow[from=2-1, to=2-2]
	\arrow["{\pi_{N,\mathcal{B}^{\circ}}}", from=2-1, to=3-1]
	\arrow[from=2-2, to=2-3]
	\arrow["{\pi_{N,\mathcal{B}}^{\operatorname{alg}}}", from=2-2, to=3-2]
	\arrow["{\pi_N}", from=2-3, to=3-3]
	\arrow["\star", hook, from=2-5, to=1-5]
	\arrow["\star", hook, from=2-6, to=1-6]
	\arrow["\star"', hook', from=2-6, to=2-5]
	\arrow["\star"', hook', from=2-7, to=2-6]
	\arrow["\rho", from=3-1, to=3-2]
	\arrow["{u^{\operatorname{alg}}}", from=3-2, to=3-3]
	\arrow[hook, from=3-5, to=2-5]
	\arrow[hook, from=3-6, to=2-6]
	\arrow["\star"', hook', from=3-6, to=3-5]
	\arrow[hook, from=3-7, to=2-7]
	\arrow["\star"', hook', from=3-7, to=3-6]
\end{tikzcd}\]
\end{lemma}
\begin{proof}
	By Lemma \ref{aglamma4}, we know that $\rho$ is a finite \'etale morphism. Since the morphism $\mathcal{S}^{\circ}\rightarrow\mathcal{S}$ is obtained by pulling back a finite \'etale morphism $\rho$ along the morphism $\pi_{N,\mathcal{B}}^{\operatorname{alg}}:\ \mathcal{S}^{\operatorname{alg}}\rightarrow\mathcal{B}^{\operatorname{alg}}$, we know that $\mathcal{S}^{\circ}\rightarrow\mathcal{S}$ is a finite \'etale morphism. Similarly, the morphism $\mathcal{M}^{\circ}\rightarrow\mathcal{M}$ is obtained by pulling back the finite \'etale morphism $\mathcal{S}^{\circ}\rightarrow\mathcal{S}$ along $p_{\mathcal{M}}^{\operatorname{alg}}$, which implies that it is finite \'etale. Similarly, $u^{\operatorname{alg}}$ is finite \'etale, which implies that the morphism $\mathcal{S}\rightarrow F_{N+1}(\C^\times)$ is finite \'etale.

	We know that $(p_{\mathcal{M}}^{\operatorname{alg}})^{\operatorname{an}}=p_{\mathcal{M}}$. Since $p_{\mathcal{M}}$ is a holomorphic finite-sheeted covering map over $\mathcal{S}=(\mathcal{S}^{\operatorname{alg}})^{\operatorname{an}}$, by Theorem \ref{RET}, we know that $p_{\mathcal{M}}^{\operatorname{alg}}$ is a finite \'etale morphism. Finally, as the pullback of $p_{\mathcal{M}}^{\operatorname{alg}}$ along the finite \'etale morphism $\mathcal{S}^{\circ}\rightarrow\mathcal{S}$, we know that the morphism $p_{\mathcal{M}^{\circ}}$ is also finite \'etale. 
\end{proof}
By Corollary \ref{Zdenage}, we have
\begin{cor}
For $k,j\in\{0,\ldots,N,\infty\}$ and $g,h\in G$, $Z_{k,g}^{\circ}=Z_{j,h}^{\circ}$ if and only if $k=j$ and $gh^{-1}\in G_k$.
\end{cor}

We define a scheme \textit{the $n$-th infinitesimal neighborhood of $D_{k,g}^{\circ}$}, denoted by $D_{k,g;n}^{\circ}$, as the following: suppose that $V=\operatorname{Spec} A\subset\widehat{\mathcal{M}}^{\circ}$ is an affine open subset. Define\begin{align}
	D_{k,g;n}^{\circ}\cap V=\operatorname{Spec} \left(A/\mathcal{I}_{D_{k,g}^{\circ}}(V)^{n+1}\right).
\end{align}It can be checked that $D_{k,g;n}^{\circ}$ is a well-defined scheme over $\C$. For any $n,m\in\N$ with $n\geq m$, there is a natural map\begin{eqnarray}
	j_{m,n}:\Gamma(D_{k,g;n}^{\circ},\mathcal{O}_{D_{k,g;n}^{\circ}})\rightarrow\Gamma(D_{k,g;m}^{\circ},\mathcal{O}_{D_{k,g;m}^{\circ}})\nonumber
\end{eqnarray}induced by \begin{eqnarray}
	A/\mathcal{I}_{D_{k,g}^{\circ}}(V)^n&\rightarrow& A/\mathcal{I}_{D_{k,g}^{\circ}}(V)^m\label{vgsd299888}\\
	a+\mathcal{I}_{D_{k,g}^{\circ}}(V)^n&\mapsto&a+\mathcal{I}_{D_{k,g}^{\circ}}(V)^m.\nonumber
\end{eqnarray} An \textit{algebraic global relative formal coordinate on $D_{k,g}^{\circ}$} is a family of isomorphisms\begin{align}
	\Theta_{k,g;n}:\ R_{\mathcal{B}^{\circ},N}[W]/(W^{n+1})\rightarrow\Gamma(D_{k,g;n}^{\circ},\mathcal{O}_{D_{k,g;n}^{\circ}}),\ \ n\in\N,\label{hji9990}
\end{align}satisfting $j_{m,n}\circ\Theta_n=\Theta_m$ for any $n,m\in\N$ with $n\geq m$, which induces an isomorphism\begin{align}
	\Theta_{k,g}:\ R_{\mathcal{B}^{\circ},N}[[W]]\rightarrow \lim_{\overset{\longleftarrow}{n}}\Gamma(D_{k,g;n}^{\circ},\mathcal{O}_{D_{k,g;n}^{\circ}}).
\end{align}

Let $b\in D_{k,g}^{\circ}\subset \widehat{\mathcal{M}}^{\circ}$. For any $n,m\in\N$ with $n\geq m$, there is a natural map \begin{eqnarray}
	j_{m,n;b}: \mathcal{O}_{D_{k,g;n}^{\circ},b}\rightarrow\mathcal{O}_{D_{k,g;m}^{\circ},b}\nonumber
\end{eqnarray} induced by \eqref{vgsd299888}. An \textit{algebraic local formal coordinate at $b$ relative to $D_{k,g}^{\circ}$} is a family of isomorphisms\begin{align}
	\Theta_{b,n}:\ (R_{\mathcal{B}^{\circ},N})_b[W]/(W^{n+1})\rightarrow \mathcal{O}_{D_{k,g;n}^{\circ},b},\ \ n\in\N,\nonumber
\end{align}satisfting $j_{m,n;b}\circ\Theta_{b,n}=\Theta_{b,m}$ for any $n,m\in\N$ with $n\geq m$, which induces an isomorphism\begin{align}
	\Theta_{b}:\ (R_{\mathcal{B}^{\circ},N})_b[[W]]\rightarrow \lim_{\overset{\longleftarrow}{n}}\mathcal{O}_{D_{k,g;n}^{\circ},b}.
\end{align}

Clearly, if $\{\Theta_n\}_{n\in\N}$ is a global relative formal coordinate on $D_{k,g}^{\circ}$, then, for any $b\in D_{k,g}^{\circ}$, a local formal coordinate at $b$ relative to $D_{k,g}^{\circ}$ can be induced by composing \eqref{hji9990} with the restriction map $\Gamma(D_{k,g;n}^{\circ},\mathcal{O}_{D_{k,g;n}^{\circ}})\rightarrow\mathcal{O}_{D_{k,g;n}^{\circ},b}$.

\begin{lemma}\label{aglamma5}
	Given an element $\ell_{k,g}$ satisfying the condition in Lemma \ref{aglamma4}, there exists a global relative formal coordinate $\{\Theta_{k,g;n}\}_{n\in\N}$ on $D_{k,g}^{\circ}$, such that $w_1=\ell_{k,g}$, and $w_n^{o_k}=f_k|_{D_{k,g;n}^{\circ}}$ for $n\in\N$, where $w_n=\Theta_{k,g;n}(W)$.
\end{lemma}
\begin{proof}
	Suppose that $V=\operatorname{Spec} A\subset\widehat{\mathcal{M}}^{\circ}$ is an affine open subset. We have $\ell_{k,g}|_V=\mathcal{L}_{k,g}^{\circ}(V)=\mathcal{I}_{D^{\circ}_{k,g}}(V)/\mathcal{I}_{D^{\circ}_{k,g}}(V)^2$. There exists $v\in \mathcal{I}_{D^{\circ}_{k,g}}(V)$ such that $\ell_{k,g}|_V=v+\mathcal{I}_{D^{\circ}_{k,g}}(V)^2$, and $\mathcal{I}_{D^{\circ}_{k,g}}(V)=(v)$. Since $\bar{f_k}|_V=(\ell_{k,g}|_V)^{\otimes o_k}$, we know that $f_k|_V-v^{o_k}\in \mathcal{I}_{D^{\circ}_{k,g}}(V)^{o_k+1}$, i.e. there exists $h\in \mathcal{I}_{D^{\circ}_{k,g}}(V)$ such that $$f_k|_V=v^{o_k}(1+h).$$ Define\begin{eqnarray}
		\Theta_{k,g;n}|_V:\ A/(v)[W]/(W^{n+1})&\rightarrow&\Gamma(D_{k,g;n}^{\circ}\cap V,\mathcal{O}_{D_{k,g;n}^{\circ}\cap V})=A/(v)^{n+1}\nn
		W&\mapsto&v\cdot\sum_{j=0}^{n-1}{\nicefrac{1}{o_k}\choose j}h^j+(v)^{n+1}.
	\end{eqnarray}One can check that these maps are isomorphisms and form a global relative formal coordinate on $D_{k,g;n}^{\circ}\cap V$.

	We have \begin{align}
		f_k|_V&-\left(v\cdot\sum_{j=0}^{n-1}{\nicefrac{1}{o_k}\choose j}h^j\right)^{o_k}=v^{o_k}(1+h)-\left(v\cdot\sum_{j=0}^{n-1}{\nicefrac{1}{o_k}\choose j}h^j\right)^{o_k}\nn
		=&v^{o_k}\sum_{j=n}^{n\cdot o_k}a_jh^j\in\mathcal{I}_{D_{k,e}^{\circ}}(V)^{n+o_k}\ (\text{for some }a_j\in\R).
	\end{align}Therefore, we know that $w_n^{o_k}=f_k|_{D_{k,g;n}^{\circ}\cap V}$. Write $w=\Theta|_V(W)$. We know that $$w=v(1+h)^{\nicefrac{1}{o_k}}\in\lim_{\overset{\longleftarrow}{n}}\Gamma(D_{k,g;n}^{\circ}\cap V,\mathcal{O}_{D_{k,g;n}^{\circ}\cap V}).$$

	Suppose we another affine neighborhood $V'=\operatorname{Spec} A'$, where we construct $\Theta_n|_{V'}$, $\Theta|_{V'}$, $w'_n$ and $w'$. We know that $w'=v'(1+h')^{\nicefrac{1}{o_k}}$. Take an affine open subset $W=\operatorname{Spec} B$ of $V\cap V'$, such that $\mathcal{I}_{D_{k,g}^{\circ}}(W)=(b)$ for some nonzerodivisor $b\in \mathcal{I}_{D_{k,g}^{\circ}}(W)$. We know that $h,h'\in \mathcal{I}_{D_{k,g}^{\circ}}(W)$, which implies that $(1+h'|_{W})^{\nicefrac{1}{o_k}}$ and $(1+h|_{W})^{\nicefrac{1}{o_k}}$ can be viewed as invertible elements in \begin{align}
	\displaystyle\lim_{\overset{\longleftarrow}{n}}\mathcal{O}_{D_{k,g;n}^{\circ}}(D_{k,g;n}^{\circ}\cap W).\label{bvjhwe831a}
	\end{align} Also, since $\mathcal{I}_{D_{k,g}^{\circ}}(W)=(b)=(v|_W)=(v'|_W)$, we know that there exiets invertible $u,u'\in B$ such that $v|_W=b\cdot u$, and $v'|_W=b\cdot u'$. Therefore, we have $w|_W=b\cdot(u\cdot(1+h|_W)^{\nicefrac{1}{o_k}})$, and $w'|_W=b\cdot(u'\cdot(1+h'|_W)^{\nicefrac{1}{o_k}})$. Write $$
	q=\frac{u\cdot(1+h|_W)^{\nicefrac{1}{o_k}}}{u'\cdot(1+h'|_W)^{\nicefrac{1}{o_k}}}\in \displaystyle\lim_{\overset{\longleftarrow}{n}}\mathcal{O}_{D_{k,g;n}^{\circ}}(D_{k,g;n}^{\circ}\cap W).
	$$ Notice that $b$ is nonzerodivisor even in the ring \eqref{bvjhwe831a}, the fact that $w_n^{o_k}=f_k|_{D_{k,g;n}}=w_n'^{o_k}$ implies that $u'^{o_k}\cdot(1+h'|_W)=u^{o_k}\cdot(1+h|_W)$, which is equivalent to $$q^{o_k}=1.$$
	Since $v+\mathcal{I}_{D^{\circ}_{k,g}}(V)^2=\ell_k|_V$ and $\ell_k|_{V'}=v'+\mathcal{I}_{D^{\circ}_{k,g}}(V')^2$, we know that $v|_W-v'|_W\in \mathcal{I}_{D^{\circ}_{k,g}}(W)^2=(b^2)$. Also, we know that $w|_W-w'|_W=(1-q)bu'\cdot(1+h'|_W)^{\nicefrac{1}{o_k}}$. Therefore, there exists $c$ in the ring \eqref{bvjhwe831a}, such that \begin{align}
		(1-q)bu'\cdot(1+h'|_W)^{\nicefrac{1}{o_k}}=b^2c,
	\end{align}which implies that $q-1\in (b)$, where $(b)$ here means the ideal generated by $b$ in the ring \eqref{bvjhwe831a}. Therefore, we know that $$
	1+q+\cdots+q^{o_k-1}$$ is invertible in the ring \eqref{bvjhwe831a}. Therefore, by $$0=q^{o_k}-1=(q-1)(1+q+\cdots+q^{o_k-1}),$$ we know that $q=1$. Therefore, we know that $w|_W=w'|_W$, for any open affine subset in $V\cap V'$. In other words, we know that $$w|_{V\cap V'}=w'|_{V\cap V'}.$$

\end{proof}

Denote the global relative formal coordinate on $D_{k,g}^{\circ}$ obtained in Lemma \ref{aglamma5} $\{\Theta_{k,g;n}\}_{n\in\N}$, and denote the induced map between inverse limits $\Theta_{k,g}$. For any $K\in\N$, we define the following map, which should be understood as taking the Laurent expansion of functions under the given coordinate:\begin{eqnarray}
	\operatorname{Exp}^{(K)}_{D_{k,g}^{\circ},\{\Theta_{k,g;n}\}_{n\in\N}}:\ \Gamma(\widehat{\mathcal{M}}^{\circ},\mathcal{O}_{\widehat{\mathcal{M}}^{\circ}}(K\cdot D_{k,g}^{\circ}))&\rightarrow&W^{-K}R_{\mathcal{B}^{\circ},N}[[W]].\label{KKKEXP453}
\end{eqnarray}We first define \eqref{KKKEXP453} for $k=0$. Let $H$ be a regular function in an open subset $V\subset\widehat{\mathcal{M}}^{\circ}$ such that $D_{k,g}\subset V$. Consider the following restriction along the closed immersion $D_{k,g;n}^{\circ}\hookrightarrow\widehat{\mathcal{M}}^{\circ}$:\begin{align}
	H_n:=H|_{D_{k,g;n}^{\circ}}\in\Gamma(D_{k,g;n}^{\circ},\mathcal{O}_{D_{k,g;n}^{\circ}}).
\end{align}We know that \begin{align}
\hat{H}:=(H_n)_{n\in\N}\in\lim_{\overset{\longleftarrow}{n}}\Gamma(D_{k,g;n}^{\circ},\mathcal{O}_{D_{k,g;n}^{\circ}}).\label{vrw1289988}
\end{align}Define\begin{align}
	\operatorname{Exp}^{(0)}_{D_{k,g}^{\circ},\{\Theta_{k,g;n}\}_{n\in\N}}(H)=\Theta_{k,g}^{-1}(\hat{H})\in R_{\mathcal{B}^{\circ},N}[[W]].
\end{align}Therefore, by Lemma \ref{aglamma5}, we have the following lemma:\begin{lemma}\label{aglamma6}
	We have $$\operatorname{Exp}^{(0)}_{D_{k,g}^{\circ},\{\Theta_{k,g;n}\}_{n\in\N}}(f_k)=W^{o_k}\in R_{\mathcal{B}^{\circ},N}[[W]]$$
\end{lemma}

Suppose that $K\in\Z_+$. Let $H\in\mathcal{O}_{\widehat{\mathcal{M}}^{\circ}}(K\cdot D_{k,g}^{\circ})(W)$, where $W$ is an open set containing $D_{k,g}$. Take an open affine $V=\operatorname{Spec}A\subset\widehat{\mathcal{M}}^{\circ}$ such that $\mathcal{I}_{D_{k,g}^{\circ}}(V)=v\mathcal{O}_V$ for some nonzerodivisor $v\in A$. We know that there uniquely exists $h\in A$ such that $H|_{V}=\frac{h}{v^K}$. Define $h_n=h+(v^{n+1})\in A/(v^{n+1})$, we know that \begin{align}
	\hat{h}:=(h_n)_{n\in\N}\in\lim_{\overset{\longleftarrow}{n}}A/(v^{n+1}).
\end{align}The restriction of a global relative formal coordinate on $D_{k,g}^{\circ}$ on a open subset of $D_{k,g}^{\circ}$ is still a relative formal coordinate on the subset. Namely, we have the following commutative squares:\[\begin{tikzcd}
	{R_{\mathcal{B}^{\circ},N}[W]/(W)^{n+1}} & {\Gamma(D_{k,g;n}^{\circ},\mathcal{O}_{D_{k,g;n}^{\circ}})} & {R_{\mathcal{B}^{\circ},N}[[W]]} & {\displaystyle\lim_{\overset{\longleftarrow}{n}}\Gamma(D_{k,g;n}^{\circ},\mathcal{O}_{D_{k,g;n}^{\circ}})} \\
	{A/(v)[W]/(W)^{n+1}} & {A/(v)^{n+1}} & {A/(v)[[W]]} & {\displaystyle\lim_{\overset{\longleftarrow}{n}}A/(v)^{n+1}}
	\arrow["{\Theta_{k,g;n}}", from=1-1, to=1-2]
	\arrow[from=1-1, to=2-1]
	\arrow[from=1-2, to=2-2]
	\arrow["\Theta_{k,g}", from=1-3, to=1-4]
	\arrow[from=1-3, to=2-3]
	\arrow[from=1-4, to=2-4]
	\arrow["{\Theta_{k,g;n,D_{k,g;n}^{\circ}\cap V}}", from=2-1, to=2-2]
	\arrow["{\Theta_{k,g,D_{k,g;n}^{\circ}\cap V}}", from=2-3, to=2-4]
\end{tikzcd}\]where all four horizontal maps are isomorphisms. Let $\Theta_{k,g;n}(W)_V=\Theta_{k,g;n,D_{k,g;n}^{\circ}\cap V}$, and $\Theta_{k,g}(W)_V=(\Theta_{k,g;n}(W)_V)_{n\in\N}$. Since $\Theta_{k,g;0}(W)=0$, we know that $\Theta_{k,g;0}(W)_V=0$. Therefore, $$\Theta_{k,g}(W)_V\in\operatorname{ker}\left(\lim_{\overset{\longleftarrow}{n}}A/(v^{n+1})\rightarrow A/(v)\right)=v\lim_{\overset{\longleftarrow}{n}}A/(v^{n+1}).$$  Since $\Theta_{k,g;n,D_{k,g;n}^{\circ}\cap V}$ and $\Theta_{k,g,D_{k,e;n}^{\circ}\cap V}$ are isomorphisms, there exist a unit $u\in\left(\displaystyle\lim_{\overset{\longleftarrow}{n}}A/(v)^{n+1}\right)^{\times}$, such that $\Theta_{k,g}(W)_V=uv$. Consider $G_V=u^K\hat{h}\in\displaystyle\lim_{\overset{\longleftarrow}{n}}A/(v)^{n+1}$. One can check that $G_V$ is independent on the choose of $v\in A$. Therefore, suppose $V'=\operatorname{Spec}A'\subset\widehat{\mathcal{M}}^{\circ}$ is another affine open. For any affine open subset $V''\subset V\cap V'$, we know that $G_V|_{V''}=G_{V''}=G_{V'}|_{V''}$. Therefore, there is a well-defined $$
G\in\displaystyle\lim_{\overset{\longleftarrow}{n}}\Gamma(D_{k,g;n}^{\circ},\mathcal{O}_{D_{k,g;n}^{\circ}})
$$obtained by gluing these $G_V$. Define\begin{align}
	\operatorname{Exp}^{(K)}_{D_{k,g}^{\circ},\{\Theta_{k,g;n}\}_{n\in\N}}(H)=W^{-K}\Theta_{k,g}^{-1}(G)\in W^{-K}R_{\mathcal{B}^{\circ},N}[[W]].
\end{align}
Let $\iota: D_{k,g}^{\circ}\hookrightarrow \widehat{\mathcal{M}}^{\circ}$ be the inclusion morphism. Let \begin{align}
	\lambda_{K,\{\Theta_{k,g;n}\}_{n\in\N}}:\mathcal{O}_{\widehat{\mathcal{M}}^{\circ}}(K\cdot D_{k,g}^{\circ})\rightarrow\iota_*\mathcal{O}_{D_{k,g}^{\circ}}.
\end{align}be the sheaf morphism of taking the coefficient of the term $W^{-k}$ of the relative expansion of a function in $\mathcal{O}_{\widehat{\mathcal{M}}^{\circ}}(K\cdot D_{k,g}^{\circ})$. Let $V=\operatorname{Spec} A\subset\widehat{\mathcal{M}}^{\circ}$ be an affine open subset. Then, for any $f\in\mathcal{O}_{\widehat{\mathcal{M}}^{\circ}}(K\cdot D_{k,g}^{\circ})(V)$,\begin{align}
	\left(\lambda_{K,\{\Theta_{k,g;n}\}_{n\in\N}}\right)_V(f)=[W^{-K}]\operatorname{Exp}^{(K)}_{V\cap D^{\circ}_{k,g},\{\Theta_n|_V\}_{n\in\N}}(f)\in A/(v).
\end{align} For $f\in\Gamma(\widehat{\mathcal{M}}^{\circ},\mathcal{O}_{\widehat{\mathcal{M}}^{\circ}}(K\cdot D_{k,g}^{\circ}))$ we have\begin{align}
	\left(\lambda_{K,\{\Theta_{k,g;n}\}_{n\in\N}}\right)_{\widehat{\mathcal{M}}^{\circ}}(f)=[W^{-K}]\operatorname{Exp}^{(K)}_{D^{\circ}_{k,g},\{\Theta_{k,g;n}\}_{n\in\N}}(f)\in R_{\mathcal{B}^{\circ},N}.
\end{align}One can check that $\lambda_{K,\{\Theta_{k,g;n}\}_{n\in\N}}$ is a morphism of $\mathcal{O}_{\widehat{\mathcal{M}}^{\circ}}$-modules. We have the following short exact sequence:\begin{align}
	0\rightarrow\mathcal{O}_{\widehat{\mathcal{M}}^{\circ}}((K-1)\cdot D_{k,g}^{\circ})\rightarrow\mathcal{O}_{\widehat{\mathcal{M}}^{\circ}}(K\cdot D_{k,g}^{\circ})\overset{\lambda_{K,\{\Theta_{k,g;n}\}_{n\in\N}}}{\longrightarrow}\iota_*\mathcal{O}_{D_{k,g}^{\circ}}\rightarrow0.\label{sdjscew782qf}
\end{align}
\begin{thm}\label{Fkkalgexist}
	Let $k\in\{0,\ldots,N,\infty\}$, and $K\in\N$ with $$K\geq2g(\widehat{M}_\zeta)=2+|G|\cdot\left(N-\frac{1}{o(g_1\cdots g_{N+1})}-\sum_{k=1}^{N+1}\frac{1}{o(g_k)}\right).$$ There exists $F_{k,K}^{\operatorname{alg}}\in \Gamma(\widehat{\mathcal{M}}^{\circ},\mathcal{O}_{\widehat{\mathcal{M}}^{\circ}}(K\cdot D_{k,e}^{\circ}))$ such that \begin{align}
		\left(\lambda_{K,\{\Theta_{k,e;n}\}_{n\in\N}}\right)_{\widehat{\mathcal{M}}^{\circ}}(F_{k,K}^{\operatorname{alg}})=1\in R_{\mathcal{B}^{\circ},N}.
	\end{align}
\end{thm}

\begin{proof}
	For any $b\in\mathcal{B}^{\circ}(\C)$, define the geometric fiber $\widehat{\mathcal{M}}^{\circ}_b$ using the following pull back square:\[\begin{tikzcd}
	{\widehat{\mathcal{M}}^{\circ}_b} & {\widehat{\mathcal{M}}^{\circ}} \\
	{\{b\}} & {\mathcal{B}^{\circ}}
	\arrow[from=1-1, to=1-2]
	\arrow[from=1-1, to=2-1]
	\arrow["\lrcorner"{anchor=center, pos=0.125}, draw=none, from=1-1, to=2-2]
	\arrow[from=1-2, to=2-2]
	\arrow[hook, from=2-1, to=2-2]
\end{tikzcd}\]We know that $\widehat{\mathcal{M}}^{\circ,\operatorname{an}}_b$ can be viewed as $\widehat{M}_{u^{\circ}(b)}$, where $u^{\circ}=u^{\operatorname{alg}}\circ\rho:\mathcal{B}^{\circ}\rightarrow \operatorname{Spec} R_{0,N}$. Write $u^{\circ}(b)=\zeta=(\zeta_1,\ldots,\zeta_N)\in F_N(\C^\times)$. 

Since $D_{k,e}^{\circ}\cap\widehat{\mathcal{M}}^{\circ}_{b}=\{Z_{k,e}^{\circ}(b)\}$, we have \begin{align}
	\mathcal{O}_{\widehat{\mathcal{M}}^{\circ}}(m\cdot D_{k,e}^{\circ})|_{\widehat{\mathcal{M}}^{\circ}_b}\cong\mathcal{O}_{\widehat{\mathcal{M}}^{\circ}_b}(m\cdot Z_{k,e}^{\circ}(b)),\ \ m\in\N.
\end{align}Let $\omega_{\widehat{\mathcal{M}}^{\circ}_b}$ be the canonical line bundle on $\widehat{\mathcal{M}}^{\circ}_b$. By Serre duality, we have\begin{align}
	H^{1}(\widehat{\mathcal{M}}^{\circ}_b,\mathcal{O}_{\widehat{\mathcal{M}}^{\circ}_b}((K-1)\cdot Z_{k,e}^{\circ}(b)))\cong H^{0}(\widehat{\mathcal{M}}^{\circ}_b,\omega_{\widehat{\mathcal{M}}^{\circ}_b}(-(K-1)\cdot Z_{k,e}^{\circ}(b)))^*\label{xfjv1243}
\end{align}Since \begin{align}
	\operatorname{deg}\left(\omega_{\widehat{\mathcal{M}}^{\circ}_b}\big((K-1)\cdot Z_{k,e}^{\circ}(b)\big)\right)=&2g(\widehat{M}_\zeta)-2-(K-1)=2g(\widehat{M}_\zeta)-K-1\nn
	\leq&2g(\widehat{M}_\zeta)-2g(\widehat{M}_\zeta)-1=-1,\nonumber
\end{align}we know that $\Gamma(\widehat{\mathcal{M}}^{\circ}_b,\omega_{\widehat{\mathcal{M}}^{\circ}_b}\big((K-1)\cdot Z_{k,e}^{\circ}(b)\big))=0$. By \eqref{xfjv1243}, we know that $$H^{1}(\widehat{\mathcal{M}}^{\circ}_b,\mathcal{O}_{\widehat{\mathcal{M}}^{\circ}_b}((K-1)\cdot Z_{k,e}^{\circ}(b)))=0$$ for any $b\in\mathcal{B}^{\circ}(\C)$. 
So far, we know that the following statements hold:\begin{itemize}
	\item The morphism $\pi_{\widehat{\mathcal{M}}^{\circ}, {\mathcal{B}}^{\circ}}:\ \widehat{\mathcal{M}}^{\circ}\rightarrow\mathcal{B}^{\circ}$ is smooth (and therefore flat) and proper.
	\item The $\mathcal{O}_{\widehat{\mathcal{M}}^{\circ}}$-module $\mathcal{O}_{\widehat{\mathcal{M}}^{\circ}}((K-1)\cdot D_{k,e}^{\circ})$ is invertible, locally free, and coherent. Also, it is flat over $\widehat{\mathcal{M}}^{\circ}$ via $\pi_{\widehat{\mathcal{M}}^{\circ}, {\mathcal{B}}^{\circ}}$.
	\item $H^{q}(\widehat{\mathcal{M}}^{\circ}_b,\mathcal{O}_{\widehat{\mathcal{M}}^{\circ}_b}((K-1)\cdot Z_{k,e}^{\circ}(b)))=0$ for any $q\in\Z_+$, and $b\in\mathcal{B}^{\circ}(\C)$.
\end{itemize}
By base-change theorem (see for example The Stacks project Section 30.22), these facts implies that \begin{align}
	R^q(\pi_{\widehat{\mathcal{M}}^{\circ}, {\mathcal{B}}^{\circ}})_*\mathcal{O}_{\widehat{\mathcal{M}}^{\circ}}((K-1)\cdot D_{k,e}^{\circ})=0\text{ for any }q\in\Z_+,
\end{align}where $R^q(\pi_{\widehat{\mathcal{M}}^{\circ}, {\mathcal{B}}^{\circ}})_*$ is the $q$-th higher direct image of $\pi_{\widehat{\mathcal{M}}^{\circ}, {\mathcal{B}}^{\circ}}$. Therefore, the short exact sequence \eqref{sdjscew782qf} induces the following long exact sequence:\begin{align}
	0\!\rightarrow\!(\pi_{\widehat{\mathcal{M}}^{\circ}, {\mathcal{B}}^{\circ}})_*\mathcal{O}_{\widehat{\mathcal{M}}^{\circ}}((K-1)\cdot D_{k,e}^{\circ})\rightarrow(\pi_{\widehat{\mathcal{M}}^{\circ}, {\mathcal{B}}^{\circ}})_*\mathcal{O}_{\widehat{\mathcal{M}}^{\circ}}(K\cdot D_{k,e}^{\circ})\!\rightarrow\!(\pi_{\widehat{\mathcal{M}}^{\circ}, {\mathcal{B}}^{\circ}})_*\iota_*\mathcal{O}_{D_{k,e}^{\circ}}\!\rightarrow\!0\!\rightarrow\!\cdots\nonumber
\end{align}Since $\pi_{\widehat{\mathcal{M}}^{\circ}, {\mathcal{B}}^{\circ}}\circ\iota: D_{k,e}^{\circ}\rightarrow\mathcal{B}^{\circ}$ is an isomorphism, we know that $(\pi_{\widehat{\mathcal{M}}^{\circ}, {\mathcal{B}}^{\circ}})_*\iota_*\mathcal{O}_{D_{k,e}^{\circ}}=\mathcal{O}_{\mathcal{B}^{\circ}}$. Therefore, we have the following exact sequence:
\begin{align}
	0\rightarrow(\pi_{\widehat{\mathcal{M}}^{\circ}, {\mathcal{B}}^{\circ}})_*\mathcal{O}_{\widehat{\mathcal{M}}^{\circ}}((K-1)\cdot D_{k,e}^{\circ})\rightarrow(\pi_{\widehat{\mathcal{M}}^{\circ}, {\mathcal{B}}^{\circ}})_*\mathcal{O}_{\widehat{\mathcal{M}}^{\circ}}(K\cdot D_{k,e}^{\circ})\rightarrow\mathcal{O}_{\mathcal{B}^{\circ}}\rightarrow0\nonumber
\end{align}Since $\mathcal{B}^{\circ}$ is Noetherian and affine, we know that taking global section $\Gamma(\mathcal{B}^{\circ},\text{-})$ is an exact functor. Therefore, we have the following exact sequence:
\begin{align}
	&0\rightarrow\Gamma(\mathcal{B}^{\circ},(\pi_{\widehat{\mathcal{M}}^{\circ}, {\mathcal{B}}^{\circ}})_*\mathcal{O}_{\widehat{\mathcal{M}}^{\circ}}((K-1)\cdot D_{k,e}^{\circ}))\rightarrow\Gamma(\mathcal{B}^{\circ},(\pi_{\widehat{\mathcal{M}}^{\circ}, {\mathcal{B}}^{\circ}})_*\mathcal{O}_{\widehat{\mathcal{M}}^{\circ}}(K\cdot D_{k,e}^{\circ}))\nn
	&\qquad\qquad\qquad\qquad\qquad\qquad\qquad\qquad\qquad\qquad\ \ \ \qquad\qquad\qquad\rightarrow\Gamma(\mathcal{B}^{\circ},\mathcal{O}_{\mathcal{B}^{\circ}})\rightarrow0.\nonumber
\end{align}Therefore, there exists $F_{k,K}^{\operatorname{alg}}\in \Gamma(\mathcal{B}^{\circ},(\pi_{\widehat{\mathcal{M}}^{\circ}, {\mathcal{B}}^{\circ}})_*\mathcal{O}_{\widehat{\mathcal{M}}^{\circ}}(K\cdot D_{k,e}^{\circ}))=\Gamma(\widehat{\mathcal{M}}^{\circ},\mathcal{O}_{\widehat{\mathcal{M}}^{\circ}}(K\cdot D_{k,e}^{\circ}))$, such that \begin{align}
	\left(\lambda_{K,\{\Theta_{k,e;n}\}_{n\in\N}}\right)_{\widehat{\mathcal{M}}^{\circ}}\left(F_{k,K}^{\operatorname{alg}}\right)=1\in R_{\mathcal{B}^{\circ},N}.
\end{align}
\end{proof}

\subsection{Analytic relative formal coordinate}
We also have the concept of formal coordinate in the complex analytic setting. Consider the analytifications $\widehat{\mathcal{M}}^{\circ,\operatorname{an}}$ and $D_{k,g}^{\circ,\operatorname{an}}$ of the smooth complex variety $\widehat{\mathcal{M}}^{\circ}$ and its smooth subvariety $D_{k,g}^{\circ}$, respectively. We know that $\widehat{\mathcal{M}}^{\circ,\operatorname{an}}$ is a complex manifold. We have the holomorphic embedding $Z_{k,g}^{\circ,\operatorname{an}}:\ \mathcal{B}^{\circ,\operatorname{an}}\rightarrow\widehat{\mathcal{M}}^{\circ,\operatorname{an}}$, and we have $D_{k,g}^{\circ,\operatorname{an}}=Z_{k,g}^{\circ,\operatorname{an}}(\mathcal{B}^{\circ,\operatorname{an}})$. Consider the sheaves of holomorphic functions on $\widehat{\mathcal{M}}^{\circ,\operatorname{an}}$ and on $D_{k,g}^{\circ,\operatorname{an}}$ (the sheaf of holomorphic functions on a complex manifold $M$ is denoted by $\mathcal{H}_M$). Define $$\mathcal{J}_{k,g}=\operatorname{ker}\left(\mathcal{H}_{\widehat{\mathcal{M}}^{\circ,\operatorname{an}}}\rightarrow (Z_{k,g}^{\circ,\operatorname{an}})_*(\mathcal{H}_{\mathcal{B}^{\circ,\operatorname{an}}})\right).$$ For $n\in\N$, consider the following inverse image of a quotient sheaf: \begin{align}
	E_n=(\iota^{\operatorname{an}})^{-1}\left({\mathcal{H}_{\widehat{\mathcal{M}}^{\circ,\operatorname{an}}}}/{\mathcal{J}_{k,g}^{n+1}}\right)\nonumber
\end{align}on $D_{k,g}^{\circ,\operatorname{an}}$, where $\iota^{\operatorname{an}}: D_{k,g}^{\circ,\operatorname{an}}\hookrightarrow\widehat{\mathcal{M}}^{\circ,\operatorname{an}}$ is the natural embedding.


Similar as $j_{m,n}$, there are natural maps $E_n\rightarrow E_m$ for any $n\geq m$, which induced the inverse limit $\displaystyle\lim_{\overset{\longleftarrow}{n}}E_n.$ An \textit{analytic global relative formal coordinate on $D_{k,g}^{\circ,\operatorname{an}}$} is a family of ring isomorphisms\begin{align}
	\ \mathcal{H}(\mathcal{B}^{\circ,\operatorname{an}})[W]/(W^{n+1})\rightarrow E_n(D_{k,g}^{\circ,\operatorname{an}}),
\end{align}satisfies the compatibility such that it induces an isomorphism\begin{align}
	\mathcal{H}(\mathcal{B}^{\circ,\operatorname{an}})[[W]]\rightarrow \lim_{\overset{\longleftarrow}{n}} E_n(D_{k,g}^{\circ,\operatorname{an}}).
\end{align} For any $b\in D_{k,g}^{\circ,\operatorname{an}}$, an \textit{analytic local formal coordinate at $b$ relative to $D_{k,g}^{\circ,\operatorname{an}}$} is a family of ring isomorphisms\begin{align}
	(\mathcal{H}_{\mathcal{B}^{\circ,\operatorname{an}}})_{\pi_{\widehat{\mathcal{M}}^{\circ}, {\mathcal{B}}^{\circ}}^{\operatorname{an}}(b)}[W]/(W^{n+1})\rightarrow (E_n)_{b},\ n\in\N
\end{align}satisfying the compatibility which allows it to induce an isomorphism\begin{align}
	(\mathcal{H}_{\mathcal{B}^{\circ,\operatorname{an}}})_{\pi_{\widehat{\mathcal{M}}^{\circ}, {\mathcal{B}}^{\circ}}^{\operatorname{an}}(b)}[[W]]\rightarrow\lim_{\overset{\longleftarrow}{n}}(E_n)_b.
\end{align}For any open set $V\subset D_{k,g}^{\circ,\operatorname{an}}$, by taking the restriction on $V$ of an analytic global relative formal coordinate $\{\Theta_n'\}_{n\in\N}$ on $D_{k,g}^{\circ,\operatorname{an}}$ in the following sense, we obtain an analytic global relative formal coordinate $\{\Theta_n'|_V\}_{n\in\N}$ on $V$:\[\begin{tikzcd}
	{\mathcal{H}(\mathcal{B}^{\circ,\operatorname{an}})[W]/(W)^{n+1}} & {E_n(D_{k,e}^{\circ,\operatorname{an}})} \\
	{\mathcal{H}(\pi_{\widehat{\mathcal{M}}^{\circ}, {\mathcal{B}}^{\circ}}^{\operatorname{an}}(V))[W]/(W^{n+1})} & {E_n(V)}
	\arrow["{\Theta_n'}", from=1-1, to=1-2]
	\arrow["{\operatorname{restriction}}"', from=1-1, to=2-1]
	\arrow["{\operatorname{restriction}}", from=1-2, to=2-2]
	\arrow["{\Theta_n'|_V}", from=2-1, to=2-2]
\end{tikzcd}\]

Suppose that $\{\Theta_n'\}_{n\in\N}$ is an analytic global relative formal coordinate on $D_{k,g}^{\circ,\operatorname{an}}$, $U\subset \widehat{\mathcal{M}}^{\circ,\operatorname{an}}$ is an open subset such that $D_{k,g}^{\circ,\operatorname{an}}\subset U$, and $H\in\mathcal{H}_{\widehat{\mathcal{M}}^{\circ,\operatorname{an}}}(U)$. Let $H_n\in E_n(D_{k,g})$ be the element represented by $[H]\in{\mathcal{H}_{\widehat{\mathcal{M}}^{\circ,\operatorname{an}}}}/{\mathcal{J}_{k,g}^{n+1}}(U)$, and \begin{align}
\hat{H}=(H_n)_{n\in\N}\in\displaystyle\lim_{\overset{\longleftarrow}{n}} E_n(D_{k,g}^{\circ,\operatorname{an}}).\label{2fhhatust}
\end{align} Define\begin{align}
	\operatorname{Exp}^{(0)}_{D_{k,g}^{\circ,\operatorname{an}},\{\Theta_n'\}_{n\in\N}}(H)=\Theta'^{-1}(\hat{H}).
\end{align}Similar as the algebraic case, we can define $\operatorname{Exp}^{(K)}_{D_{k,g}^{\circ,\operatorname{an}},\{\Theta_n'\}_{n\in\N}}$ for $K\in\Z_+$.

We claim that any algebraic relative global formal coordinate $\{\Theta_{k,g;n}\}_{n\in\N}$ on $D_{k,g}^{\circ}$ induces an analytic global relative formal coordinate $D_{k,g}^{\circ,\operatorname{an}}$. Since Zariski-open subsets are open, and regular functions are holomorphic, for any affine open $V=\operatorname{Spec} A\subset \widehat{\mathcal{M}}^{\circ}$, we have the natural embeddings:\begin{align}
	\mathcal{O}_{\widehat{\mathcal{M}}^{\circ}}(V)\hookrightarrow \mathcal{H}_{\widehat{\mathcal{M}}^{\circ,\operatorname{an}}}(V(\C)),
\end{align}\begin{align}
	\mathcal{O}_{D^{\circ}_{k,g}}(V\cap D^{\circ}_{k,e})\hookrightarrow \mathcal{H}_{D^{\circ,\operatorname{an}}_{k,g}}(V(\C)\cap D^{\circ,\operatorname{an}}_{k,g}),
\end{align}and\begin{align}
	\mathcal{I}_{D^{\circ}_{k,g}}(V)\hookrightarrow \mathcal{J}_{k,g}(V(\C)).
\end{align}Moreover, when regarding $\mathcal{O}_{\widehat{\mathcal{M}}^{\circ}}(V)$ as a subset of $\mathcal{H}_{\widehat{\mathcal{M}}^{\circ,\operatorname{an}}}(V(\C))$, we know that $\mathcal{I}_{D^{\circ}_{k,g}}(V)=\mathcal{J}_{k,g}(V(\C))\cap \mathcal{O}_{\widehat{\mathcal{M}}^{\circ}}(V)$. Therefore, for $n\in\N$, we have the natural $\C$-algebra map\begin{align}
\alpha_{V,n}:\ A/\mathcal{I}_{D^{\circ}_{k,g}}(V)^{n+1}\rightarrow \mathcal{H}_{\widehat{\mathcal{M}}^{\circ,\operatorname{an}}}(V(\C))/\mathcal{J}_{k,g}^{n+1}, 
\end{align} which in particular induce $\C$-algebra maps\begin{align}
	\alpha_n:\ \Gamma(D_{k,g;n}^{\circ},\mathcal{O}_{D_{k,g;n}^{\circ}})\rightarrow E_n(D_{k,e}^{\circ,\operatorname{an}}),
\end{align}and \begin{align}
	\alpha:\ \lim_{\overset{\longleftarrow}{n}} \Gamma(D_{k,g;n}^{\circ},\mathcal{O}_{D_{k,g;n}^{\circ}})\rightarrow \lim_{\overset{\longleftarrow}{n}} E_n(D_{k,g}^{\circ,\operatorname{an}}).\label{akoha12fg}
\end{align} Given an algebraic relative global formal coordinate $\{\Theta_{k,g;n}\}_{n\in\N}$ (see \eqref{hji9990}) on $D_{k,g}^{\circ}$, consider the $\mathcal{H}(\mathcal{B}^{\circ,\operatorname{an}})$-algebra map\begin{align}
	\Theta_n^{\operatorname{an}}:\ \ \mathcal{H}(\mathcal{B}^{\circ,\operatorname{an}})[W]/(W^{n+1})\rightarrow E_n(D_{k,g}^{\circ,\operatorname{an}}),
\end{align}uniquely defined by $W\mapsto \alpha_n\circ\Theta_{k,g;n}(W)$. One can check that $\{\Theta_{k,g;n}^{\operatorname{an}}\}_{n\in\N}$ forms an analytic global relative formal coordinate on $D_{k,g}^{\circ,\operatorname{an}}$.

The analytic expansion map and the algebraic expansion map are the same for a algebraic function in the following sense: For $H\in\mathcal{O}_{\widehat{\mathcal{M}}^{\circ}}(K\cdot D_{k,g}^{\circ})(U)$, where $U$ is an Zariski-open subset of $\widehat{\mathcal{M}}^{\circ}$ containing $D_{k,g}$, we have\begin{align}
	\operatorname{Exp}^{(K)}_{D_{k,g}^{\circ},\{\Theta_{k,g;n}\}_{n\in\N}}(H)=\operatorname{Exp}^{(K)}_{D_{k,g}^{\circ,\operatorname{an}},\{\Theta_{k,g;n}^{\operatorname{an}}\}_{n\in\N}}(H^{\operatorname{an}}),\label{vbui137}
\end{align}where we use the natural embedding $W^{-K}R_{\mathcal{B}^{\circ}}[[W]]\hookrightarrow W^{-K}\mathcal{H}(\mathcal{B}^{\circ,\operatorname{an}})[[W]]$ (induced by the natural embedding $R_{\mathcal{B}^{\circ},N}\hookrightarrow\mathcal{H}(\mathcal{B}^{\circ,\operatorname{an}})$).

Next, we claim that the charts we construct in Section 5.8 induce an analytic global relative formal coordinate in some open subset of $D_{k,g}^{\circ,\operatorname{an}}$.
 
Let \begin{align}
U_0=\{\zeta=(\zeta_1,\ldots,\zeta_N)\in F_N(\C^\times)|\text{ Inequalities } \eqref{notesscondition1}\text{ and }\eqref{notesscondition}\text{ hold for }\zeta.\}\label{U0UUU0}
\end{align}Let \begin{align}
v^{\circ,\operatorname{an}}:\widetilde{\mathcal{B}}\rightarrow\mathcal{B}^{\circ,\operatorname{an}}\label{definevquan}
\end{align} be a holomorphic covering map satisfying $\rho^{\operatorname{an}}\circ v^{\circ,\operatorname{an}}=v$, where $v$ is the map $\widetilde{\mathcal{B}}\rightarrow\mathcal{B}$ defined in \eqref{uvde13f}. Let \begin{align}
V\label{vf2qeuVVVV}
\end{align} be the connected open subset of $\mathcal{B}^{\circ,\operatorname{an}}$ such that $v^{\circ,\operatorname{an}}([c_{t_0}])\in\overline{V}$ (where $c_{t_0}$ is the constant path at $t_0$ (see \eqref{T0TT0} for the definition of $t_0$)) and the restriction of the covering map $u^{\circ,\operatorname{an}}:\ \mathcal{B}^{\circ,\operatorname{an}}\rightarrow F_N(\C^\times)$ to $V$, i.e. $u^{\circ,\operatorname{an}}|_{V}$, gives a biholomorphism from $V$ to $U_0$.  For $k\in\{0,\ldots,N,\infty\}$, consider
	\begin{eqnarray}
		\Phi_{k,g}:\big\{(t,z)\ \big|\ t\in U_0,\ z\in\operatorname{domain}(\phi_{t,k,g}) \big\}&\rightarrow&\left\{(v,a)\middle|v\in V, a\in \widehat{M}_{u^{\circ,\operatorname{an}}(v)}\right\}\subset\widehat{\mathcal{M}}^{\circ,\operatorname{an}}\nonumber\\
		(t,z)&\mapsto&\left(\left(u^{\circ,\operatorname{an}}|_{V}\right)^{-1}(t),\phi_{t,k,g}(z)\right).\label{jirveg921}
	\end{eqnarray}
	We claim that $\Phi_{k,g}$ is a biholomorphic map to its image. We only need to show that it is holomorphic. By explicitly written down the map $L$ in \eqref{smoothLLLL98}, we can prove that $(t,z)\mapsto\varphi_{[\gamma\cdot\alpha]}\circ\phi_{t,0,g}(z)$ is smooth where $[\gamma\cdot\alpha]\in U_\zeta[\gamma]$ with $\alpha(1)=t$. Therefore, $\Phi_{k,g}$ is a holomorphic if and only if $(t,z)\mapsto p_{t,[(\gamma\cdot\alpha)']}\circ\phi_{t,k,g}(z)$ is holomorphic. Since $p_{t,[(\gamma\cdot\alpha)']}\circ\phi_{t,k,g}(z)=t_k+z^{o_k}$ if $k\in\{1,\ldots,N\}$, $z^{o_k}$ if $k=0$, and $z^{-o_k}$ if $k=\infty$, we know that it is indeed holomorphic. Therefore, we know that \eqref{jirveg921} is a biholomorphic map to its image. 

	For any $(v,a)\in\operatorname{image}(\Phi_{k,g})$, write $$\Phi_{k,g}^{-1}(v,a)=(u^{\circ,\operatorname{an}}|_V(v),\tau_{k,g}(v,a)),$$
where $(v,a)\mapsto\tau_{k,g}(v,a)$ is a holomorphic function, which induces a (compatible) family of elements $$\tau_{k,g,n}\in E_n(Z_{k,g}^{\circ,\operatorname{an}}(V))=(\iota^{\operatorname{an}})^{-1}\left({\mathcal{H}_{\widehat{\mathcal{M}}^{\circ,\operatorname{an}}}}/{\mathcal{J}_{k,e}^{n+1}}\right)(Z_{k,g}^{\circ,\operatorname{an}}(V)),$$ for $n\in\N$. Namely, $\tau_{k,g,n}$ is the element represented by $$[\tau_{k,g}]\in\mathcal{H}_{\widehat{\mathcal{M}}^{\circ,\operatorname{an}}}(\operatorname{Image}(\Phi_{k,g}))/\mathcal{J}_{k,g}^{n+1}(\operatorname{Image}(\Phi_{k,g})).$$ This family defines an element $\tilde{\tau}_{k,g}\in\lim_{\overset{\longleftarrow}{n}} \Gamma(E_n,\mathcal{O}_{E_n})$. For any $n\in\N$, consider the $\mathcal{H}(Z_{k,g}^{\circ,\operatorname{an}}(V))$-algebra homomorphism defined by \begin{eqnarray}
	\Theta_{\Phi_{k,g},n}:\ \mathcal{H}(Z_{k,g}^{\circ,\operatorname{an}}(V))[W]/(W^{n+1})&\rightarrow& E_n(Z_{k,g}^{\circ,\operatorname{an}}(V))\nn
	W&\mapsto&\tau_{k,g,n},
\end{eqnarray}which induces\begin{align}
		\Theta_{\Phi_{k,g}}:\ \mathcal{H}(Z_{k,g}^{\circ,\operatorname{an}}(V))[[W]]\rightarrow \lim_{\overset{\longleftarrow}{n}}E_n(Z_{k,g}^{\circ,\operatorname{an}}(V)).
	\end{align}Then, $\{\Theta_{\Phi_{k,g},n}\}_{n\in\N}$ is an analytic relative formal coordinate on $Z_{k,e}^{\circ,\operatorname{an}}(V)$. 

	Moreover, for any $(v,a)\in\operatorname{image}(\Phi_{k,g})$, we have\begin{align}
		\tau_{k,g}(v,a)^{o_k}=f_k^{\operatorname{an}}(v,a).\label{f2bdjdjviaqy}
	\end{align}This is because $x(\Phi_{k,g}(t,z))=t_k+z^{o_k}$ if $k\in\{1,\ldots,N\}$; $z^{o_k}$ if $k=0$; $z^{-o_k}$ if $k=\infty$ and $\zeta_j(\Phi_{k,g}(t,z))=t_j$, and $f_k=x-\zeta_k$ if $k\in\{1,\ldots,N\}$; $x$ if $k=0$; $1/x$ if $k=\infty$.
	
	One can check that we have the following property:
	\begin{prop}\label{prop10.10o}
	Let $U\subset \widehat{\mathcal{M}}^{\circ,\operatorname{an}}$ be an open subset such that $D_{k,g}^{\circ,\operatorname{an}}\subset U$, and $H\in\mathcal{H}_{\widehat{\mathcal{M}}^{\circ,\operatorname{an}}}(K\cdot D_{k,g}^{\circ,\operatorname{an}})(U)$. We have the Laurent series expansion\begin{align}
		&H\circ \Phi_{k,g}(u^{\circ,\operatorname{an}}(b),z)=\sum_{m\geq-K}c_m(b)z^m,\nn 
		&\qquad\qquad\ b\in V,\ z\in\operatorname{domain}(\phi_{t,k,g}),\ (u^{\circ,\operatorname{an}}(b),z)\in\Phi_{k,g}^{-1}(U),\nonumber
	\end{align}where $c_m\in\mathcal{H}(V)$. Let $c_m'=c_m\circ (Z_{k,g}^{\circ,\operatorname{an}})^{-1}\in\mathcal{H}(Z_{k,g}^{\circ,\operatorname{an}}(V))$. Then\begin{align}
		\operatorname{Exp}^{(K)}_{D_{k,g}^{\circ},\{\Theta_{\Phi_{k,g},n}\}_{n\in\N}}(H)=\sum_{l\geq-K}c_l' W^l\in\mathcal{H}(Z_{k,g}^{\circ,\operatorname{an}}(V))[[W]].
	\end{align}
\end{prop}

	\begin{thm}\label{thmmm10.11}
	There exists $\ell_{k,g}$ satisfying the condition in Lemma \ref{aglamma4} such that the algebraic relative formal coordinate $\{\Theta_{k,g;n}\}_{n\in\N}$ on $D_{k,g}^{\circ}$ obtained in Lemma \ref{aglamma5} by using the element $\ell_{k,g}$ satisfies\begin{align}
		\Theta_{k,g;n}^{\operatorname{an}}|_V=\Theta_{\Phi_{k,g},n},\ \text{ for any }n\in\N,\label{t46738dsbvb64t}
	\end{align}where $\{\Theta_{k,g;n}^{\operatorname{an}}\}_{n\in\N}$ is the analytic relative formal coordinate on $D_{k,g}^{\circ,\operatorname{an}}$ induced from the algebraic relative formal coordinate $\{\Theta_{k,g;n}\}_{n\in\N}$ on $D_{k,g}^{\circ}$
\end{thm}
\begin{proof}
	Since Lemma \ref{aglamma4} guarantees the existence, we can first choose a $\ell'_{k,g}$ satisfying the condition in Lemma \ref{aglamma4}.

	By the definition of inverse limit, \eqref{t46738dsbvb64t} is equivalent to $\Theta_{k,g}^{\operatorname{an}}|_V=\Theta_{\Phi_{k,g}}$

Let $w_{n}^{\operatorname{an}}=\Theta_{k,g;n}^{\operatorname{an}}|_V(W)\in E_n(Z_{k,g}^{\circ,\operatorname{an}}(V))$, and $w^{\operatorname{an}}=(w_n^{\operatorname{an}})_{n\in\Z}\in \lim_{\overset{\longleftarrow}{n}} E_n(Z_{k,g}^{\circ,\operatorname{an}}(V))$. We need to prove that $w^{\operatorname{an}}=\tilde{\tau}_{k,g}$.

Let $H(W)=\Theta_{\Phi_{k,g}}^{-1}(w^{\operatorname{an}})\in\mathcal{H}(Z_{k,g}^{\circ,\operatorname{an}}(V))[[W]]$. Since $\tau_{k,g}|_{Z_{k,g}^{\circ,\operatorname{an}}(V)}=0$, we know that the constant term of $H(W)$ is zero. Write $H(W)=WH_1(W)$, where $H_1(W)\in\mathcal{H}(Z_{k,g}^{\circ,\operatorname{an}}(V))[[W]]$. 

By \eqref{f2bdjdjviaqy}, we know that \begin{align}
	&\ \ \tilde{\tau}_{k,g}^{o_k}=\hat{f_k^{\operatorname{an}}}=\alpha(\hat{f_k})=\alpha\circ\Theta\left(\operatorname{Exp}^{(0)}_{D_{k,g}^{\circ},\{\Theta_n\}_{n\in\N}}(f_k)\right)\nonumber\\
	&\overset{\text{by Lemma }\ref{aglamma6}}{=}\alpha\circ\Theta\left(W^{o_k}\right)=\left(\alpha\circ\Theta\left(W\right)\right)^{o_k}=\left(w^{\operatorname{an}}\right)^{o_k}
\end{align}where $\hat{f_k^{\operatorname{an}}}$ is using the notation \eqref{2fhhatust}, $\hat{f_k}$ is using the notation \eqref{vrw1289988}, and $\alpha$ is defined in \eqref{akoha12fg}. Therefore, we know that \begin{align}
	W^{o_k}=W^{o_k}H_1(W)^{o_k},
\end{align}which implies that $H_1(W)^{o_k}=1$ since $\mathcal{H}(Z_{k,g}^{\circ,\operatorname{an}}(V))[[W]]$ is an integral domain. Since in the integral domain we have$$0=H_1(W)^{o_k}-1=\prod_{\epsilon\in\C,\ \epsilon^{o_k}=1}(H_1(W)-\epsilon),$$
We know that $H_1(W)^{o_k}=\epsilon$ for some $\epsilon\in\C$ with $\epsilon^{o_k}=1$. By Lemma \ref{aglamma5}, if we replace $\ell_{k,g}'$ by $a\ell_{k,g}'$ for some $a\in\C$ with $a^{o_k}=1$, then the constant term of $H_1(W)$ will be changed to its original value multiplying $a$.

Let $\ell_{k,g}=\epsilon^{-1}\ell_{k,g}'$. By obtaining $\{\Theta_{k,g;n}\}_{n\in\N}$ using $\ell_{k,g}$ instead of $\ell'_{k,g}$, we know that $H_1(W)=1$. Therefore, we have $$
\Theta_{\Phi_{k,g}}^{-1}(w^{\operatorname{an}})=H(W)=W=\Theta_{\Phi}^{-1}(\tilde{\tau}_{k,g}),
$$which implies $\tilde{\tau}_{k,g}=w^{\operatorname{an}}$.
\end{proof}

Recall Theorem \ref{Fkkalgexist}. We would finish this section by studying the series expansion of $$
F_{k,K}:=(F_{k,K}^{\operatorname{alg}})^{\operatorname{an}}\in\Gamma(\widehat{\mathcal{M}}^{\circ},\mathcal{O}_{\widehat{\mathcal{M}}^{\circ}}(K\cdot D_{k,e}^{\circ})).
$$Here, we view $\Gamma(\widehat{\mathcal{M}}^{\circ},\mathcal{O}_{\widehat{\mathcal{M}}^{\circ}}(K\cdot D_{k,e}^{\circ}))$ as a subalgebra of $\Gamma(\widehat{\mathcal{M}}^{\circ,\operatorname{an}},\mathcal{H}_{\widehat{\mathcal{M}}^{\circ,\operatorname{an}}}(K\cdot D_{k,e}^{\circ,\operatorname{an}}))$.

For $g\in G_k$ (see \eqref{DEfgkgh} for the definition of $G_k$), we have the algebraic expansion:\begin{align}
	\operatorname{Exp}^{(K)}_{D_{k,g}^{\circ},\{\Theta_{k,g;n}\}_{n\in\N}}(F_{k,K}^{\operatorname{alg}})=\sum_{l\geq-K}a_{k,K,l;k,g}W^l,
\end{align}where $a_{k,K,m;k,g}\in R_{\mathcal{B}^{\circ},N}$, and $m\geq-K$. By Proposition \eqref{prop10.10o}, Theorem \eqref{thmmm10.11}, and \eqref{vbui137}, we know that there exist an open set $U$ of $\widehat{\mathcal{M}}^{\circ,\operatorname{an}}$ containing $Z^{\circ,\operatorname{an}}_{k,g}(V)$ such that $F_{k,K}$ has the following Laurent series expansion: \begin{align}
	F_{k,K}(b,c)=\sum_{l\geq-K}a_{k,K,l;k,g}(b)\phi_{u^{\circ,\operatorname{an}}(b),k,g}^{-1}(c)^{l},
\end{align}which is absolutely convergent for $(b,c)\in U$, where $b\in V$, $c\in \widehat{M}_{u^{\circ,\operatorname{an}}(b)}$. Moveover, by Theorem \ref{Fkkalgexist}, we know that \begin{align}
	a_{k,K,-K;k,e}=1.\label{wrevuy21398v}
\end{align} For any $j\in\{0,\ldots,N,\infty\}$ and $g\in G$, with either $j\neq k$ or $g\notin G_k$, there exist $a_{k,K,m;j,g}\in R_{\mathcal{B}^{\circ},N}$ for $m\in\N$, such that \begin{align}
	\operatorname{Exp}^{(0)}_{D_{j,g}^{\circ},\{\Theta_{j,g;n}\}_{n\in\N}}(F_{k,K}^{\operatorname{alg}})=\sum_{l\geq0}a_{k,K,l;j,g}W^l.
\end{align}
Similar as above, we know that there exist an open set $U$ of $\widehat{\mathcal{M}}^{\circ,\operatorname{an}}$ containing $Z^{\circ,\operatorname{an}}_{j,g}(V)$ such that $F_{k,K}$ has the following Laurent series expansion: \begin{align}
	F_{k,K}(b,c)=\sum_{l\in\N}a_{k,K,l;j,g}(b)\phi_{u^{\circ,\operatorname{an}}(b),j,g}^{-1}(c)^{l},
\end{align}which is absolutely convergent for $(b,c)\in U$, where $b\in V$, $c\in \widehat{M}_{u^{\circ,\operatorname{an}}(b)}$.

\section{Some vanished elements}

Let $(V,Y,\omega,\mathbf{1})$ be a vertex operator algrbra. Suppose that $W_i$ are $g_i$-twisted $V$-modules for $i=1,2,3,4$, respectively, where $g_i\in\operatorname{Aut}(V)$ and $g_4=g_1g_2g_3$. Suppose that $\Y_1$, $\Y_2$, $\Y_3$, $\Y_4$ are twisted intertwining operators (see this notion in \cite{DH}) of the types ${W_4\choose W_1 U_1}$, ${U_1\choose W_2 W_3}$, ${W_4\choose U_2 W_3}$, ${U_2\choose W_1 W_2}$, respectively, where $U_1$ and $U_2$ are $g_2g_3$-twisted and $g_1g_2$-twisted modules, respectively.

Suppose that the subgroup $\left\langle g_1,g_2,g_3\right\rangle$ of $\operatorname{Aut}(V)$ generated by $g_1$, $g_2$, and $g_3$ is finite.

The goal for this section is to develop an important result which is needed to prove the convergence and extension assumption stated in \cite{D}. This is an assumption about the product and iterate of two twisted intertwining operators, that is, \begin{align}
&\left\langle w_4',\Y_1(w_1,\zeta_1)\Y_2(w_2,\zeta_2)w_3\right\rangle,\ \text{ and }\nonumber\\
&\left\langle w_4',\Y_3(\Y_4(w_1,\zeta_1-\zeta_2)w_2,\zeta_2)w_3\right\rangle,
\end{align}where $w_1\in W_1$, $w_2\in W_2$, $w_3\in W_3$, $w_4'\in W_4'$.

Because of this particular needs, throughout this section, we study the special case where \begin{align}
&N=2,\ N_1=N_2=1,\nonumber\\
&X=\{0,\zeta_1,\zeta_2,\infty\}, X_1=\{0,\zeta_1,\infty\}, \text{ and } X_2=\{0,\zeta_2,\infty\}.
\end{align}
However, the generic situation is also very important and would be useful in the future, because they correspond to the products or iterates of $N$ twisted intertwining operators.

Define $G=\left\langle g_1,g_2,g_3\right\rangle$. Now, we shall define a group anti-homomorphism $$\psi_{(\zeta,z_1)}:\pi_1(S\setminus X,z_1)\rightarrow G,$$ parametrized by $z_1\in\Chat\setminus X$. 

Recall the elements $\gamma_k\in\pi_1(S\setminus X,z_1)$, $k=1,2,3$ defined in \eqref{GammaKdef}. Notice that $S\setminus X$ is homotopically equivalent to $S^1\wedge S^1\wedge S^1$. It can be seen that $\pi_1(S\setminus X,z_1)$ is the free group which is freely generated by the elements $\gamma_1$, $\gamma_2$, and $\gamma_3$. Therefore, by the free-forgetful adjointness, there exists a unique group anti-homomorphism $\psi_{(\zeta,z_1)}:\pi_1(S\setminus X,z_1)\rightarrow G$, such that for any $k=1,2,3$,\begin{align}
\psi_{(\zeta,z_1)}(\gamma_k)=g_k.\label{DEF_PSI_z_1}
\end{align}

\begin{rema}
Here, an abuse of the notation $g_k$ is involved. 

In Sections 8 and 9, the group $G$, the group anti-homomorphism $\psi_{z_1}$ are the abstract data given in prior. All the constructions are based on these given data. The elements $g_k\in G$, $k=1,\ldots,N+1$, are defined by the equation \eqref{GKdef}. However, in this section, the elements $g_k\in G$, $k=1,\ldots,N+1$ are the data given using a VOA and its automorphisms in prior. Then, we use \eqref{DEF_PSI_z_1} to define the group anti-homomorphism $\psi_{z_1}$.

Comparing \eqref{GKdef} and \eqref{DEF_PSI_z_1}, we know that the data $\psi_{z_1}$ in \eqref{dadadadada} and the definition \eqref{GKdef} of $g_k$ in Section 8 are consistent with the definition \eqref{DEF_PSI_z_1} of $\psi_{z_1}$ and the data $g_k\in\operatorname{Aut}(V)$ in this section. Therefore, we know that this abuse of the notation works.
\end{rema}

\subsection{The series expansion of $a_{k,K,l;j,g}$ and their truncation property}\label{SEC_ghuiew}

Recall that in Section 10.2, we have constructed $a_{k,K,l;j,g}\in R_{\mathcal{B}^{\circ},N}$ for $k,j\in\{0,\ldots,N,\infty\}$, $K\in\N$ with $K\geq 2g(\widehat{M}_{\zeta})$, $g\in G$, and $l\in\Z$ with $l\geq-K$ when $j=k$ and $g\in G_k$, or with $l\in\N$ when $j\neq k$ or $g\notin G_k$.

Consider the following subspaces of $F_2(\C^\times)$:\begin{align}
	&R_{\operatorname{prod}}=\left\{(a_1,a_2)\in\C^2\ |\ 0<|a_2|<|a_1|\right\}\subset F_2(\C^\times),\nn
	&R_{\operatorname{iter}}=\left\{(a_1,a_2)\in\C^2\ |\ 0<|a_1-a_2|<|a_2|\right\}\subset F_2(\C^\times).\label{RprodRiter}
\end{align}
Define the complex manifolds $\mathcal{B}_0'$, $\mathcal{S}_0'$, $\mathcal{M}_0'$ using the pull back squares in the following commutative diagram along the natural embedding $R_{\operatorname{prod}}\hookrightarrow F_2(\C^\times)$. Recall that in \eqref{vf2qeuVVVV}, we introduce an open subset $V$ of $\mathcal{B}^{\circ,\operatorname{an}}$. It is clear that $V\subset \mathcal{B}_0'$. Let $\mathcal{B}_0$ be the connected component of $\mathcal{B}_0'$ containing $V$. We know that \begin{align}
\mathcal{B}_0=\{v^{\circ,\operatorname{an}}([\gamma])\ |\ \gamma:[0,1]\rightarrow R_{\operatorname{prod}},\ \gamma(0)=t_0\}.\label{v2ebuyV_0BBB}
\end{align} Let $\mathcal{S}_0=\pi_{2,\mathcal{B}_0'}^{-1}(\mathcal{B}_0)$, and $\mathcal{M}_0=p_{\mathcal{M}_0'}^{-1}(\mathcal{S}_0)$. Their definitions, notations, and relations can be understood in the following commutative diagram:
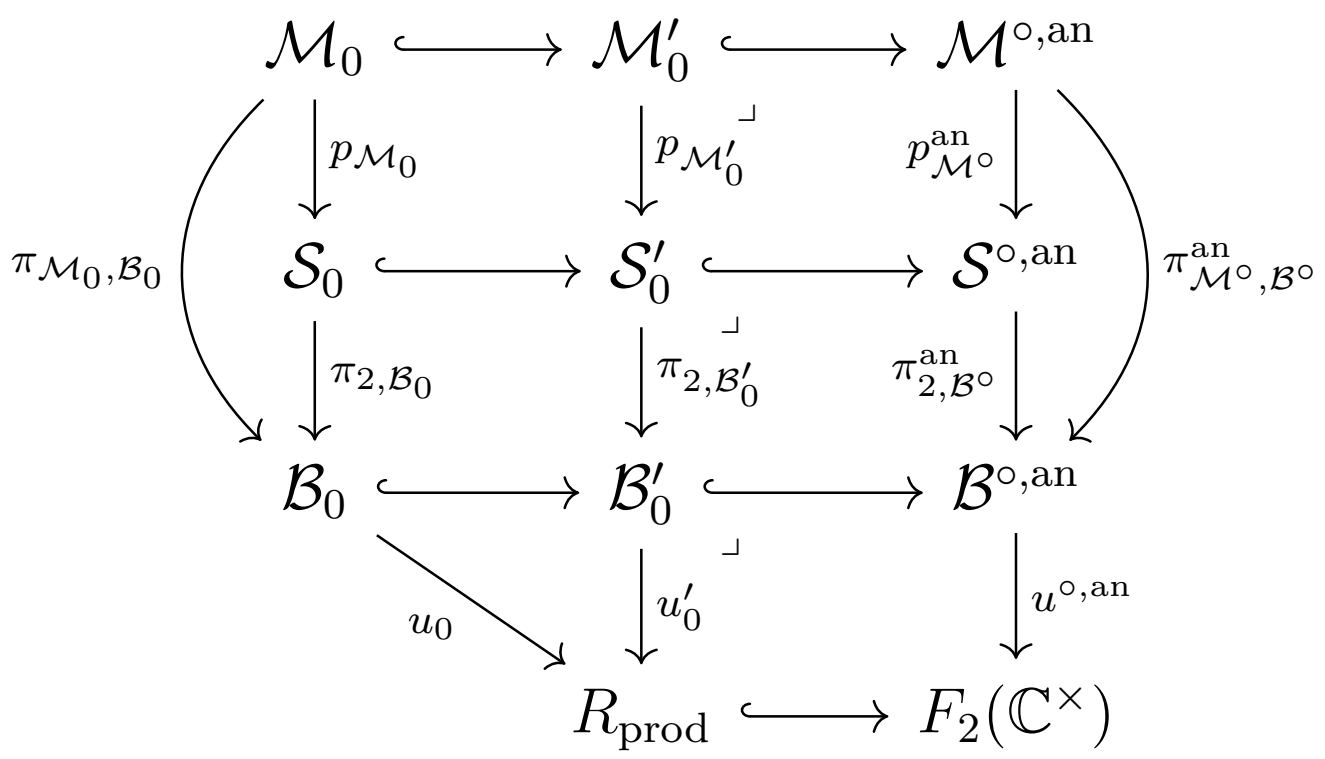
\[\begin{tikzcd}
	{\mathcal{M}_0} & {\mathcal{M}'_0} & {\mathcal{M}^{\circ,\operatorname{an}}} \\
	{\mathcal{S}_0} & {\mathcal{S}_0'} & {\mathcal{S}^{\circ,\operatorname{an}}} \\
	{\mathcal{B}_0} & {\mathcal{B}_0'} & {\mathcal{B}^{\circ,\operatorname{an}}} \\
	& {R_{\operatorname{prod}}} & {F_2(\C^\times)}
	\arrow[hook, from=1-1, to=1-2]
	\arrow["{p_{\mathcal{M}_0}}", from=1-1, to=2-1]
	\arrow["{\pi_{\mathcal{M}_0,\mathcal{B}_0}}"', curve={height=30pt}, from=1-1, to=3-1]
	\arrow[hook, from=1-2, to=1-3]
	\arrow["{p_{\mathcal{M}_0'}}", from=1-2, to=2-2]
	\arrow["\lrcorner"{anchor=center, pos=0.125}, draw=none, from=1-2, to=2-3]
	\arrow["{p_{\mathcal{M}^{\circ}}^{\operatorname{an}}}"', from=1-3, to=2-3]
	\arrow["{\pi^{\operatorname{an}}_{\mathcal{M}^{\circ},\mathcal{B}^{\circ}}}", curve={height=-30pt}, from=1-3, to=3-3]
	\arrow[hook, from=2-1, to=2-2]
	\arrow["{\pi_{2,\mathcal{B}_0}}", from=2-1, to=3-1]
	\arrow[hook, from=2-2, to=2-3]
	\arrow["{\pi_{2,\mathcal{B}_0'}}", from=2-2, to=3-2]
	\arrow["\lrcorner"{anchor=center, pos=0.125}, draw=none, from=2-2, to=3-3]
	\arrow["{\pi_{2,\mathcal{B^{\circ}}}^{\operatorname{an}}}"', from=2-3, to=3-3]
	\arrow[hook, from=3-1, to=3-2]
	\arrow["{u_0}"', from=3-1, to=4-2]
	\arrow[hook,from=3-2, to=3-3]
	\arrow["{u_0'}", from=3-2, to=4-2]
	\arrow["\lrcorner"{anchor=center, pos=0.125}, draw=none, from=3-2, to=4-3]
	\arrow["{u^{\circ,\operatorname{an}}}", from=3-3, to=4-3]
	\arrow[hook, from=4-2, to=4-3]
\end{tikzcd}\]
We know that $u_0:\mathcal{B}_0\rightarrow R_{\operatorname{prod}}$ is a finite-sheeted covering map. These map can be holomorphically extended as the following diagram:
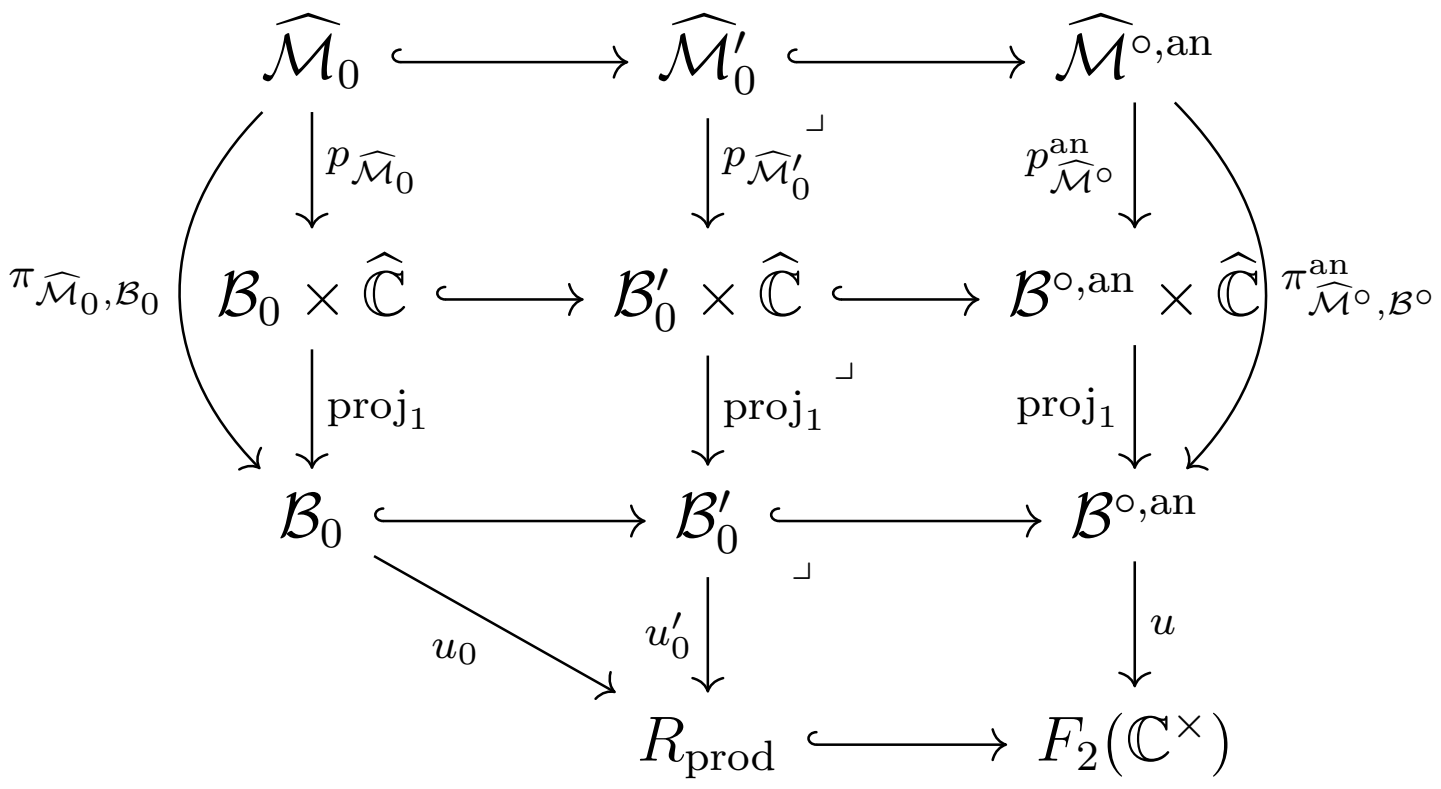
\[\begin{tikzcd}
	{\widehat{\mathcal{M}}_0} & {\widehat{\mathcal{M}}_0'} & {\widehat{\mathcal{M}}^{\circ,\operatorname{an}}} \\
	{\mathcal{B}_0\times\Chat} & {\mathcal{B}_0'\times\Chat} & {\mathcal{B}^{\circ,\operatorname{an}}\times\Chat} \\
	{\mathcal{B}_0} & {\mathcal{B}_0'} & {\mathcal{B}^{\circ,\operatorname{an}}} \\
	& {R_{\operatorname{prod}}} & {F_2(\C^\times)}
	\arrow[hook, from=1-1, to=1-2]
	\arrow["{p_{\widehat{\mathcal{M}}_0}}", from=1-1, to=2-1]
	\arrow["{\pi_{\widehat{\mathcal{M}}_0,\mathcal{B}_0}}"', curve={height=30pt}, from=1-1, to=3-1]
	\arrow[hook, from=1-2, to=1-3]
	\arrow["{p_{\widehat{\mathcal{M}}_0'}}", from=1-2, to=2-2]
	\arrow["\lrcorner"{anchor=center, pos=0.125}, draw=none, from=1-2, to=2-3]
	\arrow["{p_{\widehat{\mathcal{M}}^{\circ}}^{\operatorname{an}}}"', from=1-3, to=2-3]
	\arrow["{\pi_{\widehat{\mathcal{M}}^{\circ},\mathcal{B}^{\circ}}^{\operatorname{an}}}", curve={height=-30pt}, from=1-3, to=3-3]
	\arrow[hook, from=2-1, to=2-2]
	\arrow["{\operatorname{proj}_1}", from=2-1, to=3-1]
	\arrow[hook, from=2-2, to=2-3]
	\arrow["{\operatorname{proj}_1}", from=2-2, to=3-2]
	\arrow["\lrcorner"{anchor=center, pos=0.125}, draw=none, from=2-2, to=3-3]
	\arrow["{\operatorname{proj}_1}"', from=2-3, to=3-3]
	\arrow[hook, from=3-1, to=3-2]
	\arrow["{u_0}"', from=3-1, to=4-2]
	\arrow[hook, from=3-2, to=3-3]
	\arrow["{u_0'}"', from=3-2, to=4-2]
	\arrow["\lrcorner"{anchor=center, pos=0.125}, draw=none, from=3-2, to=4-3]
	\arrow["u", from=3-3, to=4-3]
	\arrow[hook, from=4-2, to=4-3]
\end{tikzcd}\]

Since the fundamental group of $R_{\operatorname{prod}}$ is isomorphic to $\Z\oplus\Z$, whose subgroups of rank $1$ are easy to classify, the holomorphic finite-sheeted covering maps over $R_{\operatorname{prod}}$ are rather easy to classify. The map $u_0:\mathcal{B}_0\rightarrow R_{\operatorname{prod}}$, as a holomorphic finite-sheeted covering map over $R_{\operatorname{prod}}$, is equivalent to the following covering map:
\begin{eqnarray}
	u_{m,n,r}:\ \ \{(u,v)\in\C^2|u\neq0,\ 0<|v|<1\}&\rightarrow& R_{\operatorname{prod}}\nn
	(u,v)&\mapsto&(u^mv^r,u^mv^{r+n}),
\end{eqnarray}where $m,n\in\Z_+$, $r\in\N$ with $0\leq r<m$. Write \begin{align}
	D:=\{(u,v)\in\C^2|u\neq0,\ 0<|v|<1\}.\label{vgwef3defD}
\end{align}From now on, we identify $\mathcal{B}_0$ with $D$, and identify $u_0$ with $u_{m,n,r}$. Also, we view $a_{k,K,m}|_{\mathcal{B}_0}$ as a holomorphic function on $D$. Therefore, we have the Laurent series expansion:\begin{align}
	(a_{k,K,l;j,g}|_{\mathcal{B}_0})(u,v)=\sum_{p,q\in\Z}c_{k,K,l;j,g;p,q}u^pv^q,\ \ c_{k,K,l;j,g;p,q}\in\C,
\end{align}which is absolutely convergent on the open region $D$.
\begin{thm}\label{truncation_thm}
	For any $f\in R_{\mathcal{B}^{\circ},2}$, we know that $f|_{\mathcal{B}_0}$ can be view as a holomorphic function on $D$, which has a Laurent expansion\begin{align}
		(f|_{\mathcal{B}_0})(u,v)=\sum_{p,q\in\Z}c_{p,q}u^pv^q,
	\end{align}which is absolutely convergent on $D$. Then, there exists $A,B\in\N$ such that $$c_{p,q}=0$$ unless $-A\leq p\leq A$ and $q\geq-B$.
\end{thm}
\begin{proof}
	Recall the algebraic setting. We know that $F_2(\C)$ is the analytification of the smooth complex variety $\operatorname{Spec}\C[\zeta_1^{\pm1},\zeta_2^{\pm1},(\zeta_1-\zeta_2)^{-1}]$. The map $$
	\mathcal{B}^{\circ}=\operatorname{Spec}R_{\mathcal{B}^{\circ},N}\rightarrow\operatorname{Spec}\C[\zeta_1^{\pm1},\zeta_2^{\pm1},(\zeta_1-\zeta_2)^{-1}]
	$$is induced by a finite ring extension (in particular, the extention is integral)\begin{align}
		\C[\zeta_1^{\pm1},\zeta_2^{\pm1},(\zeta_1-\zeta_2)^{-1}]\hookrightarrow R_{\mathcal{B}^{\circ},N}.
	\end{align}Therefore, there exists $d\in\N$ and $b_0,\ldots,b_{d-1}\in \C[\zeta_1^{\pm1},\zeta_2^{\pm1},(\zeta_1-\zeta_2)^{-1}]$ such that \begin{align}
		f^d+b_{d-1}f^{d-1}+\cdots+b_0=0\label{qewvuvf211988}.
	\end{align}By the definition of $u_{m,n,r}$, we know that \begin{align}
		b_j':=b_{j}\circ u_{m,n,r}\in\C[u^{\pm1},v^{\pm1},(1-v^n)^{-1}],\ \ j=0,\ldots,d-1.\label{bijeipiedefine}
	\end{align}
	Write $F=f|_{\mathcal{B}_0}.$ From \eqref{qewvuvf211988}, we know that \begin{align}
		F^d+b_{d-1}'F^{d-1}+\cdots+b_0'=0.\label{2ndqewvuvf211988}
	\end{align}
	By the fact \eqref{bijeipiedefine}, we know that every $b_j'$ is a finite sum of terms of the form $$
	cu^{\alpha}v^{\beta}(1-v^n)^{-\gamma},\ \ c\in\C,\ \alpha,\beta\in\Z,\ \gamma\in\N.
	$$Therefore, there exist $A,B,L\in\N$, and $C>1$, such that \begin{align}
		|b_{j}'(u,v)|\leq C\max\{|u|^A,|u|^{-A}\}|v|^{-B}(1-|v|^n)^{-L},
	\end{align}for all $j=0,\ldots,d-1$, and $(u,v)\in D$.
	On the other hand, using the Cauchy bound for complex polynomials, by \eqref{2ndqewvuvf211988}, we know that \begin{align}
		|F(u,v)|\leq&1+\max_{0\leq j<d}|b_j'(u,v)|\nn
		\leq&1+C\max\{|u|^A,|u|^{-A}\}|v|^{-B}(1-|v|^n)^{-L}\nn
		<&2C\max\{|u|^A,|u|^{-A}\}|v|^{-B}(1-|v|^n)^{-L}.
	\end{align}

	For any $v\in\C$ with $0<|v|<1$, consider the function $u\mapsto F(u,v)$. Write $F(u,v)=\sum_{p\in\Z}c_p(v)u^p$. We know that \begin{align}
		|c_p(v)|=& \frac{1}{2\pi}\left|\int_{|u|=\varepsilon}\frac{F(u,v)}{u^{p+1}}\operatorname{d}u\right|\nn
		<&2C|v|^{-B}(1-|v|^n)^{-L}\cdot\frac{\max\{\varepsilon^A,\varepsilon^{-A}\}}{\varepsilon^{p}},\text{ for any }\varepsilon>0.\label{136t7ewbhj}
	\end{align}
	If $p>A$, taking the limit of $\varepsilon\rightarrow\infty$ on the both sides of \eqref{136t7ewbhj}, we get \begin{align}
		|c_p(v)|=0 \text{ for any }v\in\C,\ 0<|v|<1.\nonumber
	\end{align}If $p<-A$, taking the limit of $\varepsilon\rightarrow0$ on the both sides of \eqref{136t7ewbhj}, we also get \begin{align}
		|c_p(v)|=0 \text{ for any }v\in\C,\ 0<|v|<1.\nonumber
	\end{align}
	If $-A\leq p\leq A$, let $\varepsilon=1$ in \eqref{136t7ewbhj}. We know that \begin{align}
		|c_p(v)|\leq 2C|v|^{-B}(1-|v|^n)^{-L}.
	\end{align} Therefore, we know that $v^Bc_p(v)$ is bounded when $v$ approaches $0$. Namely, $v=0$ is a removable singularity for the function $v^Bc_p(v)$. Now we have finished the proof.
\end{proof}

Recall that in \eqref{vf2qeuVVVV}, we define the subset $V$ of $\mathcal{B}^{\circ,\operatorname{an}}$, and we know that $V\subset\mathcal{B}_0$, and $v^{\circ,\operatorname{an}}([c_{t_0}])\in\overline{V}$ (where $c_{t_0}$ is the constant path at $t_0=(-5,-3)$ (see \eqref{T0TT0}), and $v^{\circ,\operatorname{an}}$ is introduced in \eqref{definevquan}). Notice that the map $v^{\circ,\operatorname{an}}$ is not uniquely defined. Now, we choose $v^{\circ,\operatorname{an}}$ such that under the identification between $\mathcal{B}_0$ and the region $D$ defined in \eqref{vgwef3defD}, the point $v^{\circ,\operatorname{an}}([c_{t_0}])$ in $\mathcal{B}_0$ is identified with $\left(e^{\tfrac{1}{m}\left(l_0(-5)-\tfrac{r}{n}l_0\left(\tfrac{3}{5}\right)\right)},e^{\tfrac{1}{n}l_0\left(\tfrac{3}{5}\right)}\right)\in D$, where $l_0(\cdot)$ is the single-valued branch of the multivalued logarithm function $\operatorname{Log}(\cdot)$ such that $\Im(l_0(z))\in[0,2\pi)$ for any $z\in\C^\times$. Therefore, the region $V$ defined in \eqref{vf2qeuVVVV} is identified with\begin{align}
	&\left.\Bigg\{\left(\operatorname{exp}\left(\frac{(n+r)l_0(a_1)-rl_0(a_2)}{mn}\right),\operatorname{exp}\left(\frac{l_0(a_2)-l_0(a_1)}{n}\right)\right)\ \middle|\right.\nn
	&\qquad\qquad (a_1,a_2)\in R_{\operatorname{prod}},\ 0<\Im(a_2)<\Im(a_1)\Bigg\}\subset D.
\end{align} Also, the inverse of $u_{m,n,r}|_{V}:V\rightarrow U_0$ is written by \begin{eqnarray}
	s_{m,n,r}:\ \ U_0&\rightarrow&V\nn
	(a_1,a_2)&\mapsto&\left(\operatorname{exp}\left(\frac{(n+r)l_0(a_1)-rl_0(a_2)}{mn}\right),\operatorname{exp}\left(\frac{l_0(a_2)-l_0(a_1)}{n}\right)\right).\label{SMNRw2veiuh}
\end{eqnarray} Therefore, for any $(\zeta_1,\zeta_2)\in U_0\subset R_{\operatorname{prod}}$, we have\begin{align}
	&(a_{k,K,l;j,g}|_{\mathcal{B}_0})\circ s_{m,n,r}(\zeta_1,\zeta_2)\nn
	=&\sum_{-A\leq p\leq A}\sum_{p\geq-B}c_{k,K,l;j,g;p,q}e^{\tfrac{(n+r)p-mq}{mn}l_0(\zeta_1)}e^{\tfrac{-rp+mq}{mn}l_0(\zeta_2)}\nn
	=&\sum_{\subalign{\alpha,\beta\in\tfrac{1}{mn}\Z,\\\beta\geq-\tfrac{B+rA}{n},\\-\tfrac{A}{m}\leq\alpha+\beta\leq\tfrac{A}{m}}}c_{k,K,l;j,g;m(\alpha+\beta),r\alpha+(n+r)\beta}\cdot e^{\alpha l_0(\zeta_1)}e^{\beta l_0(\zeta_2)}\label{evwb1w2}
\end{align} We define the following rings:\begin{align}
&\C\left[X_1^{\nicefrac{\pm1}{mn}}\right]\left(\left(X_2^{\nicefrac{1}{mn}}\right)\right)=
\left\{\sum_{\alpha,\beta\in\tfrac{1}{mn}\Z}C_{\alpha,\beta}X_1^{\alpha}X_2^{\beta}\in\C\left[\left[X_1^{\nicefrac{1}{mn}},X_2^{\nicefrac{1}{mn}}\right]\right]\middle|\right.\nn
&\qquad\qquad\ \left.\begin{aligned}
&\text{ (1) There exists }B\in\Z, \text{ such that }C_{\alpha,\beta}=0\text{ for any }\beta<B, \text{ and }\alpha\in\tfrac{1}{mn}\Z.\\
&\text{ (2) For any }\beta\in\tfrac{1}{mn}\Z, C_{\alpha,\beta}=0\text{ for all but finitely many }\alpha\in\tfrac{1}{mn}\Z.
\end{aligned}\right\}\nonumber
\end{align}and \begin{align}
&\C\left(\left(X_1^{-\nicefrac{1}{mn}},X_2^{\nicefrac{1}{mn}}\right)\right)=
\left\{\sum_{\alpha,\beta\in\tfrac{1}{mn}\Z}C_{\alpha,\beta}X_1^{\alpha}X_2^{\beta}\in\C\left[\left[X_1^{\nicefrac{1}{mn}},X_2^{\nicefrac{1}{mn}}\right]\right]\middle|\right.\nn
&\qquad\qquad\ \left.\begin{aligned}
&\text{ (1) There exists }B\in\Z, \text{ such that }C_{\alpha,\beta}=0\text{ for any }\beta<B, \text{ and }\alpha\in\tfrac{1}{mn}\Z.\\
&\text{ (2) There exists }A\in\Z, \text{ such that }C_{\alpha,\beta}=0\text{ for any }\alpha>A, \text{ and }\beta\in\tfrac{1}{mn}\Z.
\end{aligned}\right\}\nonumber
\end{align}By Theorem \ref{truncation_thm}, the above expansion \eqref{evwb1w2} exists not only for $a_{k,K,m;j,g}$, but for any function in $R_{\mathcal{B}^{\circ},2}$ (the integer $A$, $B$ implicitly depends on the function). In other words, there is an injective $\C$-algebra homomorphism:\begin{align}
	\iota_{1,2}:\ \ R_{\mathcal{B}^{\circ},2}\rightarrow \C\left[X_1^{\nicefrac{\pm1}{mn}}\right]\left(\left(X_2^{\nicefrac{1}{mn}}\right)\right)\cap \C\left(\left(X_1^{-\nicefrac{1}{mn}},X_2^{\nicefrac{1}{mn}}\right)\right)\label{werhbd134224}
\end{align}such that for any $f\in R_{\mathcal{B}^{\circ},2}$, $$\iota_{1,2}(f)|_{X_1^a=e^{al_0(\zeta_1)},\ X_2^b=e^{bl_0(\zeta_2)},\ a,b\in\frac{1}{mn}\Z}$$is absolutely convergent for any $(\zeta_1,\zeta_2)\in U_0$, and is equal to $f(s_{m,n,r}(\zeta_1,\zeta_2))$.

By \eqref{evwb1w2}, we know that \begin{align}
	\iota_{1,2}(a_{k,K,l;j,g})=\sum_{\subalign{\alpha,\beta\in\tfrac{1}{mn}\Z,\\\beta\geq-\tfrac{B+rA}{n},\\-\tfrac{A}{m}\leq\alpha+\beta\leq\tfrac{A}{m}}}c_{k,K,l;j,g;m(\alpha+\beta),r\alpha+(n+r)\beta}\cdot X_1^{\alpha}X_2^{\beta},\label{8231ferbsa}
\end{align}where $A,B$ are two natural numbers depends on $k,K,l,j$, and $g$.

\subsection{The integration on the boundaries of $\overline{M_{\zeta^{(1)},\infty}}$ and $\overline{M_{\zeta^{(2)},0}}$}
Recall that we have constructed the function \begin{align}
	F_{k,K}\in\Gamma(\widehat{\mathcal{M}}^{\circ},\mathcal{O}_{\widehat{\mathcal{M}}^{\circ}}(K\cdot D_{k,e}^{\circ})).\nonumber
\end{align}
View $$\widehat{\mathcal{M}}_0=\bigcup_{b\in \mathcal{B}_0}\widehat{M}_{u_0(b)},$$ and denote $e_b$ the natural embedding map $\widehat{M}_{u_0(b)}\hookrightarrow \widehat{\mathcal{M}}_0$.

 Let $b\in V\subset\mathcal{B}_0$ with $u_0(b)=\zeta$. Define \begin{align}
F_{k,K,b}^{(1)}&=F_{k,K}\circ e_b\circ \overline{j_{\zeta,1}}:\overline{M_{\zeta^{(1)},\infty}}\overset{\overline{j_{\zeta,1}}}{\hookrightarrow} M_\zeta\overset{e_b}{\hookrightarrow}\widehat{\mathcal{M}}_0\overset{F_{k,K}}{\rightarrow}\C,\nonumber\\
F_{k,K,b}^{(2)}&=F_{k,K}\circ e_b\circ \overline{j_{\zeta,2}}:\overline{M_{\zeta^{(2)},0}}\overset{\overline{j_{\zeta,2}}}{\hookrightarrow}  M_\zeta\overset{e_b}{\hookrightarrow}\widehat{\mathcal{M}}_0\overset{F_{k,K}}{\rightarrow}\C\nonumber.
\end{align}

Recall that in Section 5, we constructed a single-valued holomorphic function $$\widehat{h}^{(1)}_{\zeta_1}\left(\ \cdot\ ;u,w_1,w_2,w_3'\right): M_1\rightarrow\C,$$
such that for any $g\in G$, $z_1\in\Chat\setminus X_1$, $x\in\pi_1\left(S_1\setminus X_1,z_1\right)$ with $\psi^{(1)}_{z_1}(x)=g$, $u\in V$, $w_1\in W_1$, $m_1\in U_1$, and $w_4'\in W_4'$ \begin{align}
	\widehat{h}^{(1)}_{\zeta_1}\left(\iota_{X_1,g,+}^{-1}(z_1);u,w_1,m_1,w_4'\right)&=f_{\Y_1,2}^{x}\left(z_1,\zeta_1;u,w_1,m_1,w_4'\right)\nonumber\\
	&=f_{\Y_1,2}^{e}\left(z_1,\zeta_1;gu,w_1,m_1,w_4'\right).\nonumber
\end{align}

Let $\Omega^{(1)}$ be the holomorphic $1$-form on $M_1$ obtained by taking the pullback of $\operatorname{d}z$ along $p_1:M_1\rightarrow S_1\setminus X_1$, where $z$ is the standard coordinate in $S_1\setminus X_1=\C\setminus\{0,\zeta_1\}$. Now, we consider$$
\widehat{h}^{(1)}_{\zeta_1}\left(\ \cdot\ ;u,w_1,m_1,w_4'\right)\cdot F_{1,K,b}^{(1)}\cdot \Omega^{(1)},
$$which is a holomorphic $1$-form on $\overline{M_{1,\infty}}$, a Riemann surface with boundary. We have \begin{align}
	\partial\left(\overline{M_{1,\infty}}\right)=p_1^{-1}\left(\big\{z\in\C\big|\ |z|=a\big\}\right).
\end{align}

By Cauchy integration,\begin{align}
	&2\pi i\int_{\partial\left(\overline{M_{1,\infty}}\right)}\widehat{h}^{(1)}_{\zeta_1}\left(\ \cdot\ ;u,w_1,m_1,w_4'\right)\cdot F_{1,K,b}^{(1)}\cdot \Omega^{(1)}\nonumber\\
	=&\sum_{x\in \widehat{p_1}^{-1}(\zeta_1)}\operatorname{Res}_x\left(\widehat{h}^{(1)}_{\zeta_1}\left(\ \cdot\ ;u,w_1,m_1,w_4'\right)\cdot F_{1,K,b}^{(1)}\cdot \Omega^{(1)}\right)\nonumber\\
	&\ \ +\sum_{x\in \widehat{p_1}^{-1}(\infty)}\operatorname{Res}_x\left(\widehat{h}^{(1)}_{\zeta_1}\left(\ \cdot\ ;u,w_1,m_1,w_4'\right)\cdot F_{1,K,b}^{(1)}\cdot \Omega^{(1)}\right)\nonumber\\
	=&\frac{1}{o(g_1^{(1)})}\sum_{g\in G}\operatorname{Res}_{Z_{1,g}^{(1)}(\zeta_1)}\left(\widehat{h}^{(1)}_{\zeta_1}\left(\ \cdot\ ;u,w_1,m_1,w_4'\right)\cdot F_{1,K,b}^{(1)}\cdot \Omega^{(1)}\right)\nonumber\\
	&\ \ +\frac{1}{o(g_1^{(1)}g_2^{(1)})}\sum_{g\in G}\operatorname{Res}_{Z_{\infty,g}^{(1)}(\zeta_1)}\left(\widehat{h}^{(1)}_{\zeta_1}\left(\ \cdot\ ;u,w_1,m_1,w_4'\right)\cdot F_{k,K,b}^{(1)}\cdot \Omega^{(1)}\right)\nonumber\\
	=&\frac{1}{o(g_1)}\sum_{g\in G}\operatorname{Res}_{Z_{1,g}^{(1)}(\zeta_1)}\left(\widehat{h}^{(1)}_{\zeta_1}\left(\ \cdot\ ;u,w_1,m_1,w_4'\right)\cdot F_{1,K,b}^{(1)}\cdot \Omega^{(1)}\right)\nonumber\\
	&\ \ +\frac{1}{o(g_1g_2g_3)}\sum_{g\in G}\operatorname{Res}_{Z_{\infty,g}^{(1)}(\zeta_1)}\left(\widehat{h}^{(1)}_{\zeta_1}\left(\ \cdot\ ;u,w_1,m_1,w_4'\right)\cdot F_{1,K,b}^{(1)}\cdot \Omega^{(1)}\right)\label{commmmput1}
\end{align}
 Under the charts $\phi_{1,g}^{(1)}$, near the point $Z_{1,g}^{(1)}$, we have \begin{align}
	\left(\phi_{1,g}^{(1)}\right)^*\left(\Omega^{(1)}\right)(z)=o(g_1^{(1)})z^{o(g_1^{(1)})-1}\operatorname{d}z=o(g_1)z^{o(g_1)-1}\operatorname{d}z,\ \ \text{ for any }g\in G.
\end{align}Under the charts $\phi_{\infty,g}^{(1)}$, near the point $\infty_g^{1,(1)}$, using \eqref{bhjk}, we have \begin{align}
	\left(\phi_{\infty,g}^{(1)}\right)^*\left(\Omega^{(1)}\right)(z)=&-o\left(g_1^{(1)}g_2^{(1)}\right)z^{-o\left(g_1^{(1)}g_2^{(1)}\right)-1}\operatorname{d}z\nonumber\\
	=&-o(g_1g_2g_3)z^{-o(g_1g_2g_3)-1}\operatorname{d}z,\ \ \text{ for any }g\in G.
\end{align}

We first study the residue at the point $Z_{1,e}^{(1)}(\zeta_1)$. For $z\in\C$ with \begin{align}
&0<|z|<l^{1/o(g_1)},\ \arg(z)\in\left[0,\frac{2\pi}{o(g_1)}\right),\text{ and }\nonumber\\
&|\arg(z^{o(g_1)})-\arg(\zeta_1)|<\frac{\pi}{2},
\end{align}we have $\phi_{1,e}^{(1)}(z)=\iota_{X_1,e,+}^{-1}(\zeta_1+z^{o(g_1)})$. Also, by \eqref{jq2e}, for any $g\in G$, and $z\in\C$ with $0<|z-\zeta_1|<\tfrac{1}{2}\min\{|\zeta_1|-a,\Im\zeta_1-\Im\zeta_2\}$, we have\begin{align}
	j_{\zeta_1,1}(\iota_{X_1,g,+}^{-1}(z))=\iota_{X_\zeta,g,+}^{-1}(z).
\end{align} Therefore, for any $t\in\C$ with $0<|t|<(\tfrac{1}{2}\min\{|\zeta_1|-a,\Im\zeta_1-\Im\zeta_2\})^{\tfrac{1}{o(g_1)}}$, let $j\in\{0,\ldots,o(g_1)-1\}$ be the integer with $\frac{2\pi j}{o(g_1)}\leq\arg t<\frac{2\pi (j+1)}{o(g_1)}$. We know that for any $g\in G$\begin{align}
	&\phi_{1,g}^{(1)}(t)=\iota_{X_1,g_1^{-j}g,+}(\zeta_1+t^{o(g_1)}),\nn
	&\phi_{1,g}(t)=\iota_{X_\zeta,g_1^{-j}g,+}(\zeta_1+t^{o(g_1)}),\nonumber
\end{align}which implies that \begin{align}
	j_{\zeta_1,1}(\phi_{1,g}^{(1)}(t))=&j_{\zeta_1,1}(\iota_{X_1,g_1^{-j}g,+}(\zeta_1+t^{o(g_1)}))=\iota_{X_\zeta,g_1^{-j}g,+}^{-1}(z)=\phi_{1,g}(t).
\end{align}Therefore, we have\begin{align}
	F^{(1)}_{k,K,b}\circ\phi_{1,g}^{(1)}(t)=&F_{k,K,b}\circ j_{\zeta,1}\circ\phi_{1,g}^{(1)}(z)\nn
	=&F_{k,K,b}\circ\phi_{1,g}(t)=\sum_{l\geq -K}a_{1,K,l;1,g}(b)t^l.
\end{align}
We also have
\begin{align}
	\widehat{h}^{(1)}_{\zeta_1}\left(\phi_{1,e}^{(1)}(z);u,w_1,m_1,w_4'\right)&=\widehat{h}^{(1)}_{\zeta_1}\left(\iota_{X_1,e,+}^{-1}(\zeta_1+z^{o(g_1)});u,w_1,m_1,w_4'\right)\nonumber\\
	=&f_{\Y_1,2}^{e}\left(\zeta_1+z^{o(g_1)},\zeta_1;u,w_1,m_1,w_4'\right)\nonumber\\
	=&\left\langle w_4',\Y_1(Y(u,z^{o(g_1)})w_1,\zeta_1)m_1\right\rangle\nonumber\\
	=&\sum_{n\in\frac{1}{o(g_1)}\Z}\left\langle w_4',\Y_1(Y_{n,0}(u)w_1,\zeta_1)m_1\right\rangle z^{o(g_1)(-n-1)}
\end{align} 

Therefore, we have \begin{align}
	&\operatorname{Res}_{Z_{1,e}^{(1)}(\zeta_1)}\left(\widehat{h}^{(1)}_{\zeta_1}\left(\ \cdot\ ;u,w_1,m_1,w_4'\right)\cdot F_{1,K,b}^{(1)}\cdot \Omega^{(1)}\right)\nonumber\\
	=&\operatorname{Res}_{z=0}\left(\sum_{n\in\frac{1}{o(g_1)}\Z}\left\langle w_4',\Y_1(Y_{n,0}(u)w_1,\zeta_1)m_1\right\rangle z^{o(g_1)(-n-1)}\right)\left(F^{(1)}_{k,K,b}\circ\phi_{1,e}^{(1)}(z)\right)\left(o(g_1)z^{o(g_1)-1}\right)\nonumber\\
	=&\operatorname{Res}_{z=0}\left(\sum_{n\in\frac{1}{o(g_1)}\Z}\left\langle w_4',\Y_1(Y_{n,0}(u)w_1,\zeta_1)m_1\right\rangle z^{o(g_1)(-n-1)}\right)\left(\sum_{l\geq -K}a_{1,K,l;1,e}(b)z^l\right)\left(o(g_1)z^{o(g_1)-1}\right)\nonumber\\
	=&o(g_1)\cdot\sum_{l\geq -K}a_{1,K,l;1,e}(b)\left\langle w_4',\Y_1(Y_{\frac{l}{o(g_1)},0}(u)w_1,\zeta_1)m_1\right\rangle
\end{align}

Then, we study the residue at the point $Z_{1,g}^{(1)}(\zeta_1)$ with $g\notin G_1=\langle g_1\rangle$. For $z\in\C$ with \begin{align}
&0<|z|<l^{1/o(g_1)},\ \arg(z)\in\left[0,\frac{2\pi}{o(g_1)}\right),\text{ and }\nonumber\\
&|\arg(z^{o(g_1)})-\arg(\zeta_1)|<\frac{\pi}{2},
\end{align}we have $\phi_{1,g}^{(1)}(z)=\iota_{X_1,g,+}^{-1}(\zeta_1+z^{o(g_1)})$, and 
\begin{align}
	\widehat{h}^{(1)}_{\zeta_1}\left(\phi_{1,g}^{(1)}(z);u,w_1,m_1,w_4'\right)&=\widehat{h}^{(1)}_{\zeta_1}\left(\iota_{X_1,g,+}^{-1}(\zeta_1+z^{o(g_1)});u,w_1,m_1,w_4'\right)\nonumber\\
	=&f_{\Y_1,2}^{e}\left(\zeta_1+z^{o(g_1)},\zeta_1;gu,w_1,m_1,w_4'\right)\nonumber\\
	=&\left\langle w_4',\Y_1(Y(gu,z^{o(g_1)})w_1,\zeta_1)m_1\right\rangle\nonumber\\
	=&\sum_{n\in\frac{1}{o(g_1)}\Z}\left\langle w_4',\Y_1(Y_{n,0}(gu)w_1,\zeta_1)m_1\right\rangle z^{o(g_1)(-n-1)}
\end{align}
Therefore, we have \begin{align}
	&\operatorname{Res}_{Z_{1,g}^{(1)}(\zeta_1)}\left(\widehat{h}^{(1)}_{\zeta_1}\left(\ \cdot\ ;u,w_1,m_1,w_4'\right)\cdot F_{1,K,b}^{(1)}\cdot \Omega^{(1)}\right)\nonumber\\
	=&\operatorname{Res}_{z=0}\!\left(\!\!\sum_{n\in\frac{1}{o(g_1)}\Z}\left\langle w_4',\Y_1(Y_{n,0}(gu)w_1,\zeta_1)m_1\right\rangle z^{o(g_1)(-n-1)}\!\right)\!\left(F_{1,K,b}\!\circ\! j_{\zeta,1}\!\circ\!\phi_{1,g}^{(1)}(z)\right)\!\left(o(g_1)z^{o(g_1)-1}\right)\nonumber\\
	=&\operatorname{Res}_{z=0}\!\left(\!\sum_{n\in\frac{1}{o(g_1)}\Z}\left\langle w_4',\Y_1(Y_{n,0}(gu)w_1,\zeta_1)m_1\right\rangle z^{o(g_1)(-n-1)}\right)\!\!\left(\sum_{l\geq 0}a_{1,K,l;1,g}(b)z^l\right)\!\left(o(g_1)z^{o(g_1)-1}\right)\nonumber\\
	=&o(g_1)\cdot\sum_{l\geq 0}a_{1,K,l;1,g}(b)\left\langle w_4',\Y_1(Y_{\frac{l}{o(g_1)},0}(gu)w_1,\zeta_1)m_1\right\rangle
\end{align}

Then, we study the residue at the point $Z_{\infty,g}^{(1)}(\zeta_1)$. For $z\in\C$ with \begin{align}
&0<|z|<\frac{1}{2}l^{1/o(g_1g_2g_3)},\ \arg(z)\in\left[\frac{\pi}{3o(g_1g_2g_3)},\frac{2\pi}{3o(g_1g_2g_3)}\right),\nonumber\\
&\Im(z^{-o(g_1g_2g_3)})\in(-\infty,0]\cup[\Im\zeta_1,+\infty),\text{ and }\nonumber\\
&|\arg(z^{-o(g_1g_2g_3)}-\zeta_1)-\arg(z^{-o(g_1g_2g_3)})|<\frac{\pi}{2},\label{2gcsvs}
\end{align}we have \begin{align}
\phi_{\infty,g}^{(1)}(z)=\iota_{X_1,g,+}^{-1}(z^{-o(g_1g_2g_3)})=\iota_{X_1,g,-}^{-1}(z^{-o(g_1g_2g_3)}).
\end{align} We also have $\tfrac{4\pi}{3}<\arg (z^{-o(g_1g_2g_3)})<\frac{5\pi}{3}$, $|z^{-o(g_1g_2g_3)}|>|\zeta_1|$, and $|\arg(z^{-o(g_1g_2g_3)}-\zeta_1)-\arg(z^{-o(g_1g_2g_3)})|<\frac{\pi}{2}$, which implies\begin{align}
	\phi_{\infty,g}(z)=\iota_{X_\zeta,g,+}^{-1}(z^{-o(g_1g_2g_3)})=\iota_{X_\zeta,g,-}^{-1}(z^{-o(g_1g_2g_3)}).
\end{align}Since $z^{-o(g_1g_2g_3)}\notin W_+$ (see the definition of $W_+$ in \eqref{WPLUvhewb}), we know that for any $g\in G$,\begin{align}
	j_{\zeta_1,1}(\phi_{\infty,g}^{(1)}(z))=j_{\zeta_1,1}(\iota_{X_1,g,+}^{-1}(z^{-o(g_1g_2g_3)}))=\iota_{X_\zeta,g,+}^{-1}(z^{-o(g_1g_2g_3)})=\phi_{\infty,g}(t).
\end{align} Therefore, we know that\begin{align}
	(F_{1,K,b}^{(1)}\circ\phi_{\infty,g}^{(1)})(z)=F_{1,K,b}\circ j_{\zeta,1}\circ\phi_{\infty,g}^{(1)}(z)=F_{1,K,b}\circ \phi_{\infty,g}(z).\label{2g3asvcvef}
\end{align}Also, noticing that since $z$ satisfies \eqref{2gcsvs}, we have\begin{align}
	&l_0(z^{-o(g_1g_2g_3)})=-o(g_1g_2g_3)l_0(z)+2\pi i,\ \text{ and therefore}\nn
	&e^{nl_0(z^{-o(g_1g_2g_3)})}=e^{2n\pi i}z^{-no(g_1g_2g_3)}\ \text{for any }n\in\tfrac{1}{o(g_1g_2g_3)}\Z.
\end{align}Therefore we have:
\begin{align}
	\widehat{h}^{(1)}_{\zeta_1}\left(\phi_{\infty,g}^{(1)}(z);u,w_1,m_1,w_4'\right)&=\widehat{h}^{(1)}_{\zeta_1}\left(\iota_{X_1,g,+}^{-1}(z^{-o(g_1g_2g_3)});u,w_1,m_1,w_4'\right)\nonumber\\
	=&f_{\Y_1,2}^{e}\left(z^{-o(g_1g_2g_3)},\zeta_1;gu,w_1,m_1,w_4'\right)\nonumber\\
	=&\left\langle w_4',Y(gu,z^{-o(g_1g_2g_3)})\Y_1(w_1,\zeta_1)m_1\right\rangle\nonumber\\
	=&\sum_{n\in\frac{1}{o(g_1g_2g_3)}\Z}e^{-2n\pi i}\left\langle w_4',Y_{n,0}(gu)\Y_1(w_1,\zeta_1)m_1\right\rangle z^{-o(g_1g_2g_3)(-n-1)}\nn
	=&\sum_{n\in\frac{1}{o(g_1g_2g_3)}\Z}\left\langle w_4',Y_{n,0}((g_1g_2g_3)^{-1}gu)\Y_1(w_1,\zeta_1)m_1\right\rangle z^{-o(g_1g_2g_3)(-n-1)},\nonumber
\end{align}where the last step is using $e^{-2n\pi i}Y_{n,0}(u)=Y_{n,0}((g_1g_2g_3)^{-1}u)$ for any $u\in V$ and $n\in\C$.
Therefore, we have \begin{align}
	&\operatorname{Res}_{Z_{\infty,g}^{(1)}(\zeta_1)}\left(\widehat{h}^{(1)}_{\zeta_1}\left(\ \cdot\ ;u,w_1,m_1,w_4'\right)\cdot F_{1,K,b}^{(1)}\cdot \Omega^{(1)}\right)\nonumber\\
	=&\operatorname{Res}_{z=0}\left(\sum_{n\in\frac{1}{o(g_1g_2g_3)}\Z}\left\langle w_4',Y_{n,0}((g_1g_2g_3)^{-1}gu)\Y_1(w_1,\zeta_1)m_1\right\rangle z^{-o(g_1g_2g_3)(-n-1)}\right)\cdot\nonumber\\
	&\qquad\qquad\qquad\qquad\qquad\qquad\left((F_{1,K,b}^{(1)}\circ\phi_{\infty,g}^{(1)})(z)\right)\left(-o(g_1g_2g_3)z^{-o(g_1g_2g_3)-1}\right)\nonumber\\
	\overset{\text{by }\eqref{2g3asvcvef}}{=}&\operatorname{Res}_{z=0}\left(\sum_{n\in\frac{1}{o(g_1g_2g_3)}\Z}\left\langle w_4',Y_{n,0}((g_1g_2g_3)^{-1}gu)\Y_1(w_1,\zeta_1)m_1\right\rangle z^{-o(g_1g_2g_3)(-n-1)}\right)\cdot\nonumber\\
	&\qquad\qquad\qquad\qquad\qquad\qquad\left(\sum_{l\geq 0}a_{1,K,l;\infty,g}(b)z^l\right)\left(-o(g_1g_2g_3)z^{-o(g_1g_2g_3)-1}\right)\nonumber\\
	=&-o(g_1g_2g_3)\cdot\sum_{l\geq 0}a_{1,K,l;\infty,g}(b)\left\langle w_4',Y_{-\frac{l}{o(g_1g_2g_3)},0}((g_1g_2g_3)^{-1}gu)\Y_1(w_1,\zeta_1)m_1\right\rangle
\end{align}

Therefore, by \eqref{commmmput1}, \eqref{evwb1w2}, and \eqref{8231ferbsa}, we have\begin{align}
	&2\pi i\int_{\partial\left(\overline{M_{1,\infty}}\right)}\widehat{h}^{(1)}_{\zeta_1}\left(\ \cdot\ ;u,w_1,m_1,w_4'\right)\cdot F_{1,K,b}^{(1)}\cdot \Omega^{(1)}\nonumber\\
	=&\operatorname{Res}_{Z_{1,e}^{(1)}(\zeta_1)}\left(\widehat{h}^{(1)}_{\zeta_1}\left(\ \cdot\ ;u,w_1,m_1,w_4'\right)\cdot F_{1,K,b}^{(1)}\cdot \Omega^{(1)}\right)\nonumber\\
	&\ \ +\frac{1}{o(g_1)}\sum_{g\notin\langle g_1\rangle}\operatorname{Res}_{Z_{1,g}^{(1)}(\zeta_1)}\left(\widehat{h}^{(1)}_{\zeta_1}\left(\ \cdot\ ;u,w_1,m_1,w_4'\right)\cdot F_{1,K,b}^{(1)}\cdot \Omega^{(1)}\right)\nonumber\\
	&\ \ +\frac{1}{o(g_1g_2g_3)}\sum_{g\in G}\operatorname{Res}_{Z_{\infty,g}^{(1)}(\zeta_1)}\left(\widehat{h}^{(1)}_{\zeta_1}\left(\ \cdot\ ;u,w_1,m_1,w_4'\right)\cdot F_{1,K,b}^{(1)}\cdot \Omega^{(1)}\right)\nonumber\\
	=&o(g_1)\cdot\sum_{l\geq -K}a_{1,K,l;1,e}(b)\left\langle w_4',\Y_1(Y_{\frac{l}{o(g_1)},0}(u)w_1,\zeta_1)m_1\right\rangle\nonumber\\
	&\ \ +\sum_{g\notin\langle g_1\rangle}\sum_{l\geq 0}a_{1,K,l;1,g}(b)\left\langle w_4',\Y_1(Y_{\frac{l}{o(g_1)},0}(gu)w_1,\zeta_1)m_1\right\rangle\nonumber\\
	&\ \ -\sum_{g\in G}\sum_{l\geq 0}a_{1,K,l;\infty,g}(b)\left\langle w_4',Y_{-\frac{l}{o(g_1g_2g_3)},0}((g_1g_2g_3)^{-1}gu)\Y_1(w_1,\zeta_1)m_1\right\rangle\nn
	=&o(g_1)\cdot\sum_{l\geq -K}\left[\iota_{1,2}\left(a_{1,K,l;1,e}\right)\left\langle w_4',\Y_1(Y_{\frac{l}{o(g_1)},0}(u)w_1,X_1)m_1\right\rangle\right]\Big|_{X_1^a=e^{al_0(\zeta_1)},\ X_2^b=e^{bl_0(\zeta_2)},\ a,b\in\C}\nonumber\\
	&\ \ +\sum_{g\notin\langle g_1\rangle}\sum_{l\geq 0}\left[\iota_{1,2}\left(a_{1,K,l;1,g}\right)\left\langle w_4',\Y_1(Y_{\frac{l}{o(g_1)},0}(gu)w_1,X_1)m_1\right\rangle\right]\Big|_{X_1^a=e^{al_0(\zeta_1)},\ X_2^b=e^{bl_0(\zeta_2)},\ a,b\in\C}\nonumber\\
	&\ \ -\sum_{g\in G}\sum_{l\geq 0}\left[\iota_{1,2}\left(a_{1,K,l;\infty,g}\right)\left\langle w_4',Y_{-\frac{l}{o(g_1g_2g_3)},0}((g_1g_2g_3)^{-1}gu)\Y_1(w_1,X_1)m_1\right\rangle\right]\Big|_{X_1^a=e^{al_0(\zeta_1)},\ X_2^b=e^{bl_0(\zeta_2)},\ a,b\in\C}
	\label{commmmput2}
\end{align}

We are going to do the similar computation for a similar integration on $\overline{M_{2,0}}$.
Recall that in Section 5, we constructed a single-valued holomorphic function $$\widehat{h}^{(2)}_{\zeta_2}\left(\ \cdot\ ;u,w_2,w_3,m_1'\right): M_2\rightarrow\C,$$
such that for any $g\in G$, $z_1\in\Chat\setminus X_2$, $x\in\pi_1\left(S_2\setminus X_2,z_1\right)$ with $\psi^{(2)}_{z_1}(x)=g$, $u\in V$, $w_2\in W_2$, $w_3\in W_3$, and $m_1'\in U_1'$, \begin{align}
	\widehat{h}^{(2)}_{\zeta_2}\left(\iota_{X_1,g,+}^{-1}(z_1);u,w_2,w_3,m_1'\right)&=f_{\Y_2,2}^{x}\left(z_1,\zeta_1;u,w_2,w_3,m_1'\right)\nonumber\\
	&=f_{\Y_2,2}^{e}\left(z_1,\zeta_1;gu,w_2,w_3,m_1'\right).\nonumber
\end{align}

Let $\Omega^{(2)}$ be the holomorphic $1$-form on $M_2$ obtained by taking the pullback of $\operatorname{d}z$ along $p_2:M_2\rightarrow S_2\setminus X_2$, where $z$ is the standard coordinate in $S_2\setminus X_2=\C\setminus\{0,\zeta_2\}$. Now, we consider$$
\widehat{h}^{(2)}_{\zeta_2}\left(\ \cdot\ ;u,w_2,w_3,m_1'\right)\cdot F_{1,K,b}^{(2)}\cdot \Omega^{(2)},
$$which is a holomorphic $1$-form on $\overline{M_{1,\infty}}$, a Riemann surface with boundary. We have \begin{align}
	\partial\left(\overline{M_{2,0}}\right)=p_2^{-1}\left(\big\{z\in\C\big|\ |z|=b\big\}\right).
\end{align}

By Cauchy integration,\begin{align}
	&2\pi i\int_{\partial\left(\overline{M_{2,0}}\right)}\widehat{h}^{(2)}_{\zeta_2}\left(\ \cdot\ ;u,w_2,w_3,m_1'\right)\cdot F_{1,K,b}^{(2)}\cdot \Omega^{(2)}\nonumber\\
	=&\sum_{x\in \widehat{p_2}^{-1}(0)}\operatorname{Res}_x\left(\widehat{h}^{(2)}_{\zeta_2}\left(\ \cdot\ ;u,w_2,w_3,m_1'\right)\cdot F_{1,K,b}^{(2)}\cdot \Omega^{(2)}\right)\nonumber\\
	&\ \ +\sum_{x\in \widehat{p_2}^{-1}(\zeta_2)}\operatorname{Res}_x\left(\widehat{h}^{(2)}_{\zeta_2}\left(\ \cdot\ ;u,w_2,w_3,m_1'\right)\cdot F_{1,K,b}^{(2)}\cdot \Omega^{(2)}\right)\nonumber\\
	=&\frac{1}{o(g_2^{(2)})}\sum_{g\in G}\operatorname{Res}_{Z_{0,g}^{(2)}(\zeta_2)}\left(\widehat{h}^{(2)}_{\zeta_2}\left(\ \cdot\ ;u,w_2,w_3,m_1'\right)\cdot F_{1,K,b}^{(2)}\cdot \Omega^{(2)}\right)\nonumber\\
	&\ \ +\frac{1}{o(g_1^{(2)})}\sum_{g\in G}\operatorname{Res}_{Z_{1,g}^{(2)}(\zeta_2)}\left(\widehat{h}^{(2)}_{\zeta_2}\left(\ \cdot\ ;u,w_2,w_3,m_1'\right)\cdot F_{1,K,b}^{(2)}\cdot \Omega^{(2)}\right)\nonumber\\
	=&\frac{1}{o(g_3)}\sum_{g\in G}\operatorname{Res}_{Z_{0,g}^{(2)}(\zeta_2)}\left(\widehat{h}^{(2)}_{\zeta_2}\left(\ \cdot\ ;u,w_2,w_3,m_1'\right)\cdot F_{1,K,b}^{(2)}\cdot \Omega^{(2)}\right)\nonumber\\
	&\ \ +\frac{1}{o(g_2)}\sum_{g\in G}\operatorname{Res}_{Z_{1,g}^{(2)}(\zeta_2)}\left(\widehat{h}^{(2)}_{\zeta_2}\left(\ \cdot\ ;u,w_2,w_3,m_1'\right)\cdot F_{1,K,b}^{(2)}\cdot \Omega^{(2)}\right)\label{commmmput3}
\end{align}

 Under the charts $\phi_{1,g}^{(2)}$, near the point $Z_{1,g}^{(2)}(\zeta_2)$, we have \begin{align}
	\left(\phi_{1,g}^{(2)}\right)^*\left(\Omega^{(2)}\right)(z)=o(g_1^{(2)})z^{o(g_1^{(2)})-1}\operatorname{d}z=o(g_2)z^{o(g_2)-1}\operatorname{d}z,\ \ \text{ for any }g\in G.
\end{align}Under the charts $\phi_{0,g}^{(2)}$, near the point $Z_{0,g}^{(2)}(\zeta_2)$, using \eqref{9.6666655}, we have \begin{align}
	\left(\phi_{0,g}^{(2)}\right)^*\left(\Omega^{(2)}\right)(z)=&o(g_2^{(2)})z^{o(g_2^{(2)})-1}\operatorname{d}z=o(g_3)z^{o(g_3)-1}\operatorname{d}z,\ \ \text{ for any }g\in G.
\end{align}

We first study the residue at the point $Z_{1,g}^{(2)}(\zeta_2)$. For $z\in\C$ with \begin{align}
&0<|z|<l^{1/o(g_2)},\ \arg(z)\in\left[0,\frac{2\pi}{o(g_2)}\right),\text{ and }\nonumber\\
&|\arg(\zeta_2+z^{o(g_2)})-\arg(\zeta_2)|<\frac{\pi}{2},
\end{align}we have\begin{align}
&\phi_{1,g}^{(2)}(z)=\iota_{X_2,g,+}^{-1}(\zeta_2+z^{o(g_2)}),\nn
&\phi_{1,g}(z)=\iota_{X_\zeta,g,+}^{-1}(\zeta_2+z^{o(g_2)}).
\end{align} Therefore, by \eqref{2qefjscsa}, for any $g\in G$, we have\begin{align}
	j_{\zeta,2}(\phi_{1,g}^{(2)}(z))=&j_{\zeta,2}(\iota_{X_2,g,+}^{-1}(\zeta_2+z^{o(g_2)}))\nn
	=&\iota_{X_\zeta,g_1g,+}^{-1}(\zeta_2+z^{o(g_2)})=\phi_{2,g_1g}(z).\label{2gewacs}
\end{align}Therefore, we have\begin{align}
	F_{1,K,b}^{(2)}\circ\phi_{1,g}^{(2)}(z)=&F_{1,K,b}\circ j_{\zeta,2}\circ\phi_{1,g}^{(2)}(z)\nn
	=&F_{1,K,b}\circ\phi_{2,g_1g}(z)=\sum_{l\in\N}a_{1,K,l;2,g_1g}(b)z
\end{align}The relation \eqref{2gewacs} also implies that for any $g\in G$, \begin{align}
	\widehat{j}_{\zeta,2}\left(Z_{1,g}^{(2)}(\zeta_2)\right)=Z_{2,g_1g}(\zeta).\nonumber
\end{align}
We also have
\begin{align}
	\widehat{h}^{(2)}_{\zeta_2}\left(\phi_{1,g}^{(2)}(z);u,w_2,w_3,m_1'\right)&=\widehat{h}^{(2)}_{\zeta_2}\left(\iota_{X_1,g,+}^{-1}(\zeta_2+z^{o(g_2)});u,w_2,w_3,m_1'\right)\nonumber\\
	=&f_{\Y_2,2}^{e}\left(\zeta_2+z^{o(g_2)},\zeta_2;gu,w_2,w_3,m_1'\right)\nonumber\\
	=&\left\langle m_1',\Y_2(Y(gu,z^{o(g_2)})w_2,\zeta_2)w_3\right\rangle\nonumber\\
	=&\sum_{n\in\frac{1}{o(g_2)}\Z}\left\langle m_1',\Y_2(Y_{n,0}(gu)w_2,\zeta_2)w_3\right\rangle z^{o(g_2)(-n-1)}
\end{align}

Therefore, we have \begin{align}
	&\operatorname{Res}_{Z_{1,g}^{(2)}(\zeta_2)}\left(\widehat{h}^{(2)}_{\zeta_2}\left(\ \cdot\ ;u,w_2,w_3,m_1'\right)\cdot F_{1,K,b}^{(2)}\cdot \Omega^{(2)}\right)\nonumber\\
	=&\operatorname{Res}_{z=0}\left(\sum_{n\in\frac{1}{o(g_2)}\Z}\left\langle m_1',\Y_2(Y_{n,0}(gu)w_2,\zeta_2)w_3\right\rangle z^{o(g_2)(-n-1)}\right)\cdot\nonumber\\
	&\qquad\qquad\qquad\qquad\qquad\qquad\left(\sum_{l\geq 0}a_{1,K,l;2,g_1g}(b)z^l\right)\left(o(g_2)z^{o(g_2)-1}\right)\nonumber\\
	=&o(g_2)\cdot\sum_{l\geq 0}a_{1,K,l;2,g_1g}(b)\left\langle m_1',\Y_1\left(Y_{\frac{l}{o(g_2)},0}(gu)w_2,\zeta_2\right)w_3\right\rangle
\end{align}

Then, we study the residue at the point $Z_{0,g}^{(2)}$. For $z\in\C$ with \begin{align}
&0<|z|<l^{1/o(g_3)},\ \arg(z)\in\left[0,\frac{2\pi}{o(g_3)}\right),\text{ and }\nonumber\\
&\frac{\pi}{2}<\arg(z^{o(g_3)}-\zeta_2)-\arg(\zeta_2)<\frac{3\pi}{2},
\end{align}and $g\in G$, we have $\phi_{0,g}^{(2)}(z)=\iota_{X_2,g,+}^{-1}(z^{o(g_3)})$, and $\phi_{0,g}(z)=\iota_{X_\zeta,g,+}(z^{o(g_3)})$. Therefore, we have\begin{align}
	j_{\zeta,2}(\phi_{0,g}^{(2)}(z))=&j_{\zeta,2}(\iota_{X_2,g,+}^{-1}(z^{o(g_3)}))\nn
	=&\iota_{X_\zeta,g_1g,+}^{-1}(z^{o(g_3)})=\phi_{0,g_1g}(z),\label{2gewacfws}.
\end{align}which implies that\begin{align}
	\widehat{j}_{\zeta,2}\left(Z_{0,g}^{(2)}(\zeta_2)\right)=Z_{0,g_1g}(\zeta).
\end{align}Therefore, we have\begin{align}
	F_{1,K,b}^{(2)}(\phi_{0,g}^{(2)}(z))=F_{1,K,b}\circ j_{\zeta,2}\circ\phi_{0,g}^{(2)}(z)=F_{1,K,b}\circ \phi_{0,g_1g}(z).\label{2v3wjehfgw}
\end{align}We also have
\begin{align}
	\widehat{h}^{(2)}_{\zeta_2}\left(\phi_{0,g}^{(2)}(z);u,w_2,w_3,m_1'\right)&=\widehat{h}^{(2)}_{\zeta_2}\left(\iota_{X_2,g,+}^{-1}(z^{o(g_3)});u,w_2,w_3,m_1'\right)\nonumber\\
	=&f_{\Y_2,2}^{e}\left(z^{o(g_3)},\zeta_2;gu,w_2,w_3,m_1'\right)\nonumber\\
	=&f_{\Y_2,2}^{[\gamma_1^{(2)}]^{-1}\cdot[\gamma_1^{(2)}]}\left(z^{o(g_3)},\zeta_2;gu,w_2,w_3,m_1'\right)\nonumber\\
	=&f_{\Y_2,2}^{[\gamma_1^{(2)}]}\left(z^{o(g_3)},\zeta_2;g_2^{-1}gu,w_2,w_3,m_1'\right)\nonumber\\
	=&\left\langle m_1',\Y_2(w_2,\zeta_2)Y(g_2^{-1}gu,z^{o(g_3)})w_3\right\rangle\nonumber\\
	=&\sum_{n\in\frac{1}{o(g_3)}\Z}\left\langle m_1',\Y_2(w_2,\zeta_2)Y_{n,0}(g_2^{-1}gu)w_3\right\rangle z^{o(g_3)(-n-1)}.
\end{align}
Therefore, we have \begin{align}
	&\operatorname{Res}_{Z_{0,g}^{(2)}(\zeta_2)}\left(\widehat{h}^{(2)}_{\zeta_2}\left(\ \cdot\ ;u,w_2,w_3,m_1'\right)\cdot F_{1,K,b}^{(2)}\cdot \Omega^{(2)}\right)\nonumber\\
	=&\operatorname{Res}_{z=0}\left(\sum_{n\in\frac{1}{o(g_3)}\Z}\left\langle m_1',\Y_2(w_2,\zeta_2)Y_{n,0}(g_2^{-1}gu)w_3\right\rangle z^{o(g_3)(-n-1)}\right)\cdot\nonumber\\
	&\qquad\qquad\qquad\qquad\qquad\qquad\left(F_{1,K,b}^{(2)}\circ\phi_{0,g}^{(2)}(z)\right)\left(o(g_3)z^{o(g_3)-1}\right)\nonumber\\
	\overset{\text{by }\eqref{2v3wjehfgw}}{=}&\operatorname{Res}_{z=0}\left(\sum_{n\in\frac{1}{o(g_3)}\Z}\left\langle m_1',\Y_2(w_2,\zeta_2)Y_{n,0}(g_2^{-1}gu)w_3\right\rangle z^{o(g_3)(-n-1)}\right)\cdot\nonumber\\
	&\qquad\qquad\qquad\qquad\qquad\qquad\left(\sum_{l\geq 0}a_{1,K,l;0,g_1g}(b)z^l\right)\left(o(g_3)z^{o(g_3)-1}\right)\nonumber\\
	=&o(g_3)\cdot\sum_{l\geq 0}a_{1,K,l;0,g_1g}(b)\left\langle m_1',\Y_2(w_2,\zeta_2)Y_{\frac{l}{o(g_3)},0}(g_2^{-1}gu)w_3\right\rangle
\end{align}

Therefore, by \eqref{commmmput3}, we have\begin{align}
	&2\pi i\int_{\partial\left(\overline{M_{2,0}}\right)}\widehat{h}^{(2)}_{\zeta_2}\left(\ \cdot\ ;u,w_2,w_3,m_1'\right)\cdot F_{1,K,b}^{(2)}\cdot \Omega^{(2)}\nonumber\\
	=&\sum_{g\in G}\sum_{l\geq 0}a_{1,K,l;0,g_1g}(b)\left\langle m_1',\Y_2(w_2,\zeta_2)Y_{\frac{l}{o(g_3)},0}(g_2^{-1}gu)w_3\right\rangle\nonumber\\
	&+\sum_{g\in G}\sum_{l\geq 0}a_{1,K,l;2,g_1g}(b)\left\langle m_1',\Y_2\left(Y_{\frac{l}{o(g_2)},0}(gu)w_2,\zeta_2\right)w_3\right\rangle\nn
	=&\sum_{g\in G}\sum_{l\geq 0}\left[\iota_{1,2}(a_{1,K,l;0,g})\left\langle m_1',\Y_2(w_2,X_2)Y_{\frac{l}{o(g_3)},0}(g_2^{-1}g_1^{-1}gu)w_3\right\rangle\right]\Big|_{X_1^a=e^{al_0(\zeta_1)},\ X_2^b=e^{bl_0(\zeta_2)},\ a,b\in\C}\nonumber\\
	&+\sum_{g\in G}\sum_{l\geq 0}\left[\iota_{1,2}(a_{1,K,l;2,g})\left\langle m_1',\Y_2\left(Y_{\frac{l}{o(g_2)},0}(g_1^{-1}gu)w_2,X_2\right)w_3\right\rangle\right]\Big|_{X_1^a=e^{al_0(\zeta_1)},\ X_2^b=e^{bl_0(\zeta_2)},\ a,b\in\C}\label{commmmput4}
\end{align}

\subsection{The annular area: $\overline{j_{\zeta,1}}\left(\overline{M_{\zeta^{(1)},\infty}}\right)\cap \overline{j_{\zeta,2}}\left(\overline{M_{\zeta^{(2)},0}}\right)$.}

Recall that $\zeta=(\zeta_1,\zeta_2)\in R_{\operatorname{prod}}$.Define the following region $C_{\mathcal{B}_{0}}$, $C_{\widehat{\mathcal{M}}_0}$, and consider the restriction of the map $p_{\widehat{\mathcal{M}}_0}:\widehat{\mathcal{M}}_0\rightarrow\mathcal{B}_0\times\C$ on $U_1$: \begin{align}
	&C_{\mathcal{B}_{0}}:=\big\{(t,z)\in \mathcal{B}_{0}\times\C\ \big|\ \ |\zeta_2|<|z|<|\zeta_1|\big\}\subset \mathcal{B}_0\times\Chat,\nn
	&C_{\widehat{\mathcal{M}}_0}:=p_{\widehat{\mathcal{M}}_0}^{-1}(C_{\mathcal{B}_{0}})\subset\widehat{\mathcal{M}}_0,\nn
	&p_{C_{\widehat{\mathcal{M}}_0}}:=p_{\widehat{\mathcal{M}}_0}|_{C_{\widehat{\mathcal{M}}_0}}:\ \ C_{\widehat{\mathcal{M}}_0}\rightarrow C_{\mathcal{B}_{0}}.\nonumber
\end{align}We know that $p_{C_{\widehat{\mathcal{M}}_0}}$ is a covering map. Namely, $C_{\widehat{\mathcal{M}}_0}$ is a not-necessarily-connected covering space of $C_{\mathcal{B}_{0}}$. On the fiber over $b=v^{\circ,\operatorname{an}}([\gamma])\in u_0^{-1}(\zeta)\subset\mathcal{B}_0$ (see \eqref{v2ebuyV_0BBB}), we have\begin{align}
	p_{\zeta,[\gamma']}:\ \ p_{\zeta,[\gamma']}^{-1}(C_{\zeta})\rightarrow C_{\zeta},\nonumber
\end{align}where$$C_{\zeta}=\big\{z\in\C\ \big|\ \ |\zeta_2|<|z|<|\zeta_1|\big\}\subset\C\setminus X_\zeta.$$
 Suppose that $b\in V\subset \mathcal{B}_0$ (which uniquely determines $b$). In this case, we have $p_{\zeta,[\gamma']}=p_{\zeta}: M_\zeta\rightarrow\C\setminus X_\zeta$. In this case, we can use the explicit construction in Sections 8.5 and 8.6. In this way, we have\begin{align}
	p_{\zeta}^{-1}(C_{\zeta})=\bigcup_{g\in G}\iota_{X_{\zeta},g,+}^{-1}(C_\zeta).
 \end{align}For each $g\in G$, there uniquely exists a map\begin{align}
	j_g:\ \big\{z\in\C\ \big|\ |\zeta_2|<|z|^{o(g_2g_3)}<|\zeta_1|\big\}\rightarrow G
 \end{align}such that $j_g(\R_+\cap\operatorname{domain}(j_g))\equiv g$, and\begin{eqnarray}
	\phi_{b,1,2,g}:\ \big\{z\in\C\ \big|\ |\zeta_2|<|z|^{o(g_2g_3)}<|\zeta_1|\big\}&\rightarrow&M_{u_0(b)}\nn
	z&\mapsto&\iota_{X_\zeta,j_g(z),+}^{-1}(z^{^{o(g_2g_3)}})
 \end{eqnarray}is continuous. We know that $\phi_{b,1,2,g}$ is a biholomorphism to its image. We know that \begin{align}
 \bigcup_{g\in G}\operatorname{image}(\phi_{b,1,2,g})=p_{C_{\widehat{\mathcal{M}}_0}}^{-1}\big(\left\{(t,z)\in C_{\mathcal{B}_0}\middle|\ t=b\right\}\big)\label{rbeiy234}
 \end{align} Moreover, we also know that $\operatorname{image}(\phi_{b,1,2,g})=\operatorname{image}(\phi_{b,1,2,h})$ if $gh^{-1}\in\langle g_1g_2\cdot(g_2g_3)\cdot g_2^{-1}g_1^{-1}\rangle\leq G$, $\operatorname{image}(\phi_{b,1,2,g})\cap\operatorname{image}(\phi_{b,1,2,h})=\varnothing$ if $gh^{-1}\notin\langle g_1g_2\cdot(g_2g_3)\cdot g_2^{-1}g_1^{-1}\rangle$.

 In general for any $b\in\mathcal{B}_0$ (still write $u_0(b)=(\zeta_1,\zeta_2)$), we can still construct the injective holomorphic map $\phi_{b,1,2,g}:\{z\in\C\ |\ |\zeta_2|<|z|^{o(g_2g_3)}<|\zeta_1|\}\rightarrow M_{u_0(b)}$ such that \eqref{rbeiy234} holds, and the map:\begin{eqnarray}
	\Phi_{1,2,g}:\ \{(b,z)\in\mathcal{B}_0\times\C| a(u_0(b))<|z|<b(u_0(b))\}&\rightarrow&\widehat{\mathcal{M}}_0\nn
	(b,z)&\mapsto&(b,\phi_{b,1,2,g}(b,z))
 \end{eqnarray} is biholomorphic to its image. We know that $\operatorname{image}(\Phi_{1,2,g})\subset C_{\widehat{\mathcal{M}}_0}$, and that $$
 \bigcup_{g\in G}\operatorname{image}(\Phi_{1,2,g})=C_{\widehat{\mathcal{M}}_0},
 $$and that $\operatorname{image}(\Phi_{1,2,g})=\operatorname{image}(\Phi_{1,2,g})$ if $gh^{-1}\in\langle g_1g_2\cdot(g_2g_3)\cdot g_2^{-1}g_1^{-1}\rangle\leq G$, $\operatorname{image}(\Phi_{1,2,g})\cap\operatorname{image}(\Phi_{1,2,h})=\varnothing$ if $gh^{-1}\notin\langle g_1g_2\cdot(g_2g_3)\cdot g_2^{-1}g_1^{-1}\rangle$. 

 Recall the holomorphic function $F_{k,K}|_{C_{\widehat{\mathcal{M}}_0}}$. We have the Larent series expansion:\begin{align}
	F_{k,K}\circ\Phi_{1,2,g}(b,z)=\sum_{l\in\Z}a_{k,K,l;1,2,g}(b)z^l,
 \end{align}which is absolutely convergent on the region $(b,z)\in\operatorname{domain}(\Phi_{1,2,g})$, where $a_{k,K,l;1,2,g}\in\mathcal{H}(\mathcal{B}_0)$.
\subsubsection{The truncation property of the expansion of $a_{k,K,l;1,2,g}$}
In this section, we would prove that although the functions $a_{k,K,l;1,2,g}$ are not contained in the ring $R_{\mathcal{B}^{\circ},N}$, their expansions still have the same truncation property as $a_{k,K,l;j,g}$ satisfies in Section \ref{SEC_ghuiew}.

We use the identification between $\mathcal{B}_0$ and $D$, and the identification between $u_0:\ \mathcal{B}_0\rightarrow F_2(\C^\times)$ and $u_{m,n,r}: D\rightarrow F_2(\C^\times)$ introduced in Section \ref{SEC_ghuiew}. Since $a_{k,K,l;1,2,g}$ can be regarded as a function on $D$, we have the following Laurent series expansion:\begin{align}
	a_{k,K,l;1,2,g}(u,v)=\sum_{p,q\in\Z}c_{k,K,l;1,2,g;p,q}u^{p}v^{q},
\end{align}which is absolutely convergent on the region $(u,v)\in D$.\begin{thm}\label{igq2euh}
	There exist constants $L,C_1,C_2\in\N$, which only depend on $k,K$, such that for any $g\in G$ and $l,p,q\in\Z$,
	\begin{align}
		c_{k,K,l;1,2,g;p,q}=0\nonumber
	\end{align}unless\begin{align}
		&-L\leq p+\frac{ml}{o(g_2g_3)}\leq L,\label{DJEWB1}\\
		&(n+r)p-mq\leq mn C_1,\label{DJEWB2}\\
		&rp-mq\leq mnC_2.\label{DJEWB3}
	\end{align}

	In particular, there exist constants $A,B\in\N$, which only depend on $k,K$, and $l$, such that for any $g\in G$, and $p,q\in\Z$,\begin{align}
		c_{k,K,l;1,2,g;p,q}=0\nonumber
	\end{align}unless $-A\leq p\leq A$ and $q\geq-B$.
\end{thm}\begin{proof}
	Since $F_{k,K}^{\operatorname{alg}}\in \Gamma(\widehat{\mathcal{M}}^{\circ},\mathcal{O}_{\widehat{\mathcal{M}}^{\circ}}(K\cdot D^{\circ}_{k,e}))$, considering the embedding $\mathcal{M}^{\circ}\hookrightarrow \widehat{\mathcal{M}}^{\circ}$, we know that\begin{align}
		F_{k,K}^{\operatorname{alg}}|_{\mathcal{M}^{\circ}}\in \Gamma(\mathcal{M}^{\circ},\mathcal{O}_{\mathcal{M}^{\circ}})=R_{\mathcal{M}^{\circ},2}.
	\end{align}By Lemma \ref{32fy}, the ring $R_{\mathcal{M}^{\circ},2}$ is a finite, and therefore integral, extension of the ring \begin{align}
	R_{0,3}=&R_{0,2}[x^{\pm1},(x-\zeta_1)^{-1},(x-\zeta_2)^{-1}]\ (\text{see \eqref{R0NDEFD} for the notation }R_{0,N})\nn
	=&\C[\zeta_1^{\pm1},\zeta_2^{\pm1},(\zeta_1-\zeta_2)^{-1},x^{\pm1},(x-\zeta_1)^{-1},(x-\zeta_2)^{-1}].\nonumber
	\end{align} Therefore, there exists $d\in\Z_+$, and $b_0,\ldots,b_{d-1}\in R_{0,3}$, such that \begin{align}
		\left(F_{k,K}^{\operatorname{alg}}|_{\mathcal{M}^{\circ}}\right)^d+b_{d-1}\left(F_{k,K}^{\operatorname{alg}}|_{\mathcal{M}^{\circ}}\right)^{d-1}+\cdots+b_0=0\in\Gamma(\mathcal{M}^{\circ},\mathcal{O}_{\mathcal{M}^{\circ}}).
	\end{align}Therefore, for any $(t,a)\in \mathcal{M}^{\circ,\operatorname{an}}$, where $t\in \mathcal{B}^{\circ,\operatorname{an}}$ and $a\in M_{\zeta}$, with $u^{\circ,\operatorname{an}}(t)=\zeta=(\zeta_1,\zeta_2)$, and $p_{\mathcal{M}^{\circ}}(t,a)=(t,z_1)\in\mathcal{S}^{\circ}$, $z_1\in\C\setminus X_{\zeta}$, we have \begin{align}
	F_{k,K}(t,a)^{d}+b_{d-1}(\zeta_1,\zeta_2,z_1)F_{k,K}(t,a)^{d-1}+\cdots+b_0(\zeta_1,\zeta_2,z_1)=0\in\C.\label{2ddjjsseqej}
	\end{align} The equation \eqref{2ddjjsseqej} implies that\begin{align}
		\left|F_{k,K}(t,a)\right|\leq1+\operatorname{max}_{0\leq j<d}|b_j(\zeta,z_1)|.\label{iuyegbj2}
	\end{align}

	Consider the set $$
	Z=\Big\{(\zeta_1,\zeta_2,z_1)\in F_3(\C^\times)\ \Big|\ |\zeta_1|>2,\ |\zeta_2|<\tfrac{1}{2},\ |z_1|=1\Big\}.
	$$For any $(\zeta_1,\zeta_2,z_1)\in Z$, we have$$
	|z_1-\zeta_1|\geq \frac{1}{2}|\zeta_1|,\ |z_1-\zeta_2|\geq\frac{1}{2},\ |\zeta_1-\zeta_2|\geq \frac{3}{4}|\zeta_1|.
	$$Therefore, for any $(\zeta_1,\zeta_2,z_1)\in Z$, $a_1,a_2,a_3\in\Z$ and $a_4,a_5,a_6\in\N$, we have the folloing inequality:\begin{align}
	&|\zeta_1^{a_1}\zeta_2^{a_2}z_1^{a_3}(z_1-\zeta_1)^{-a_4}(z_1-\zeta_2)^{-a_5}(\zeta_1-\zeta_2)^{-a_6}|\nn
	\leq&|\zeta_1^{a_1}\zeta_2^{a_2}|\cdot1\cdot2^{a_4}|\zeta_1|^{-a_4}\cdot2^{a_5}\cdot(\tfrac{4}{3})^{a_6}|\zeta_1|^{-a_6}\nn
	=&\frac{2^{a_4+a_5+2a_6}}{3^{a_6}}\cdot|\zeta_1^{a_1-a_4-a_6}\zeta_1^{a_2}|.\label{fg23j}
	\end{align}
	Therefore, there exist constants $C>0$, $C_1,C_2\in\N$ such that for any $(t,a)\in \mathcal{M}^{\circ,\operatorname{an}}$ such that $(\zeta_1,\zeta_2,z_1)\in Z$, where $t\in \mathcal{B}^{\circ,\operatorname{an}}$ and $a\in M_{\zeta}$, with $u^{\circ,\operatorname{an}}(t)=\zeta=(\zeta_1,\zeta_2)$, and $p_{\mathcal{M}^{\circ}}^{\operatorname{an}}(t,a)=(t,z_1)\in\mathcal{S}^{\circ,\operatorname{an}}$, $z_1\in\C\setminus X_{\zeta}$, we have \begin{align}
		|F(t,a)|\leq1+\operatorname{max}_{0\leq j<d}|b_j(\zeta_1,\zeta_2,z_1)|\leq C|\zeta_1|^{C_1}\cdot|\zeta_2|^{-C_2}.\label{q2w3jf}
	\end{align}Using Cauchy integral, for any $(u,v)\in D$ such that $|\zeta_1|>2$, $|\zeta_2|<\frac{1}{2}$, where $(\zeta_1,\zeta_2)=u_{m,n,r}(u,v)$, we have \begin{align}
		|a_{k,K,l;1,2,g}(u,v)|=&\left|\frac{1}{2\pi i}\int_{|z|=1}F_{k,K}\circ\Phi_{1,2,g}(u,v,z)\cdot z^{-l-1}\operatorname{d}z\right|\nn
		\leq&\frac{1}{2\pi}\int_{|z|=1}\left|F_{k,K}\circ\Phi_{1,2,g}(u,v,z)\cdot z^{-l-1}\right|\operatorname{d}z\leq C|u^mv^r|^{C_1}\cdot|u^mv^{n+r}|^{-C_2}.
	\end{align}For $s>0$, $0<t<1$, write$$
	R_1=s^mt^r,\ \ R_2=s^mt^{r+n}.
	$$

	For $R_1>2$ and $R_2<\frac{1}{2}$, we have\begin{align}
		|c_{k,K,l;1,2,g;p,q}|=&\left|\frac{1}{(2\pi i)^2}\int_{|u|=s}\int_{|v|=t}a_{k,K,l;1,2,g}(u,v)u^{-p-1}v^{-q-1}\operatorname{d}u\operatorname{d}v\right|\nn
		\leq&CR_1^{C_1}R_2^{-C_2}s^{-p}t^{-q}=CR_1^{C_1-\alpha}R_2^{-C_2-\beta},\label{1q3fi}
	\end{align}where\begin{align}
		\alpha=\frac{(r+n)p-mq}{mn},\ \ \beta=\frac{-rp+mq}{mn}.\nonumber
	\end{align}
	If $\alpha>C_1$, which is precisely the opposite of \eqref{DJEWB2}, by fixing $R_2$ and taking the limit of $R_1\rightarrow+\infty$ on the both sides of \eqref{1q3fi}, we know that\begin{align}
		c_{k,K,l;1,2,g;p,q}=0.\nonumber
	\end{align}
	If $\beta<-C_2$, which is precisely the opposite of \eqref{DJEWB3}, by fixing $R_1$ and taking the limit of $R_2\rightarrow0$ on the both sides of \eqref{1q3fi}, we know that\begin{align}
		c_{k,K,l;1,2,g;p,q}=0.\nonumber
	\end{align} Therefore, we know that $c_{k,K,l;1,2,g;p,q}=0$ unless both \eqref{DJEWB2} and \eqref{DJEWB3} are satisfied.
	Next, we study \eqref{DJEWB1}. Take $0<\epsilon<\frac{1}{2^n}$. Consider the condition \begin{align}
		|v|=\epsilon, |z_1|=\frac{1}{2}|\zeta_1|=\frac{1}{2}|u^mv^r|.\label{2qefbhi}
	\end{align}Write $t=\frac{z_1}{\zeta_1}$. We have $|t|=\frac{1}{2}$.
	For any $(u,v)\in D$ and $z_1$ satisfy the above condition, $a_1,a_2,a_3\in\Z$ and $a_4,a_5,a_6\in\N$, we have the folloing inequality:\begin{align}
	&|\zeta_1^{a_1}\zeta_2^{a_2}z_1^{a_3}(z_1-\zeta_1)^{-a_4}(z_1-\zeta_2)^{-a_5}(\zeta_1-\zeta_2)^{-a_6}|\nn
	=&|u^{a_1m}v^{a_1r}\cdot u^{a_2m}v^{a_2(n+r)}\cdot u^{a_3m}v^{a_3r}t^{a_3}\cdot u^{-a_4m}v^{-a_4r}(t-1)^{-a_4}\cdot\nn
	&\qquad\qquad\qquad\qquad\qquad u^{-a_5m}v^{-a_5r}(t-v^n)^{-a_5}\cdot u^{-a_6m}v^{-a_6r}(1-v^n)^{-a_6}|\nn
	=&\left|u^{(a_1+a_2+a_3-a_4-a_5-a_6)m}v^{(a_1+a_2+a_3-a_4-a_5-a_6)r+a_2n}t^{a_3}(t-1)^{-a_4}(t-v^n)^{-a_5}(1-v^n)^{-a_6}\right|\nn
	\leq&\left(\epsilon^{(a_1+a_2+a_3-a_4-a_5-a_6)r+a_2n}\cdot 2^{a_4-a_3}\cdot (\tfrac{1}{2}-\epsilon^n)^{-a_5}\cdot (1-\epsilon^n)^{-a_6}\right)\cdot \left|u^{(a_1+a_2+a_3-a_4-a_5-a_6)m}\right|\nonumber
	\end{align} Similar as \eqref{q2w3jf}, for any $(u,v,a)\in\mathcal{M}^{\circ,\operatorname{an}}$, where $(u,v)\in D$, $a\in M(\zeta)$, with $\zeta=u_{m,n,r}(u,v)$, satisfying \eqref{2qefbhi}, there exists $C>0$ and $L\in\N$ such that we have\begin{align}
		|F\circ\Phi_{1,2,g}(u,v,z)|\leq 1+\max_{0\leq j<d}|b_j(\zeta,z_1)|<C\max\{|u|^L,|u|^{-L}\},\label{1q3nj}
	\end{align}where $z\in\operatorname{domain}(\phi_{(u,v),1,2,g})$, and $\phi_{(u,v),1,2,g}(z)=a$, and $p_{\mathcal{M}^{\circ}}^{\operatorname{an}}(a)=z^{o(g_2g_3)}=z_1$.

	Notice that since $z^{o(g_2g_3)}=z_1$, on the region mentioned above where \eqref{1q3nj} holds, we have $$
	|z|=\left(\frac{\epsilon^r}{2}|u|^m\right)^{\frac{1}{o(g_2g_3)}}.
	$$ Therefore, for any $(u,v)\in D$, with $|v|=\epsilon$ (we automatically have $|\zeta_2|=|u^mv^{n+r}|<\epsilon^r|u^mv^{n}|<\frac{1}{2}|u^mv^{n}|=\frac{1}{2}|\zeta_1|$) we have\begin{align}
		|a_{k,K,l;1,2,g}(u,v)|=&\left|\frac{1}{2\pi i}\int_{|z|=\left(\frac{\epsilon^r}{2}|u|^m\right)^{\frac{1}{o(g_2g_3)}}}F\circ\Phi_{1,2,g}(u,v,z)z^{-l-1}\operatorname{d}z\right|\nn
		\leq&C\left(\frac{\epsilon^r}{2}|u|^m\right)^{\frac{-l}{o(g_2g_3)}}\cdot\max\{|u|^L,|u|^{-L}\}\nn
		=&\frac{C\cdot2^{\frac{l}{o(g_2g_3)}}}{\epsilon^{\frac{lr}{o(g_2g_3)}}}\cdot \max\left\{|u|^{L-\frac{ml}{o(g_2g_3)}},|u|^{-L-\frac{ml}{o(g_2g_3)}}\right\}.\label{jfq2e}
	\end{align}Therefore, for any $s>0$, using \eqref{jfq2e}, we have\begin{align}
		|c_{k,K,l;1,2,g;p,q}|=&\left|\frac{1}{(2\pi i)^2}\int_{|u|=s}\int_{|v|=\epsilon}a_{k,K,l;1,2,g}(u,v)u^{-p-1}v^{-q-1}\operatorname{d}u\operatorname{d}v\right|\nn
		\leq&\frac{C\cdot2^{\frac{l}{o(g_2g_3)}}\cdot\epsilon^{-q}}{\epsilon^{\frac{lr}{o(g_2g_3)}}}\cdot \max\left\{s^{L-\frac{ml}{o(g_2g_3)}-p},s^{-L-\frac{ml}{o(g_2g_3)}-p}\right\}.\label{f2qe4jnk}
	\end{align}If $p>L-\frac{ml}{o(g_2g_3)}$, taking the limit of $s\rightarrow+\infty$ on the both side of \eqref{f2qe4jnk}, we know that $|c_{k,K,l;1,2,g;p,q}|=0$. If $p<-L-\frac{ml}{o(g_2g_3)}$, taking the limit of $s\rightarrow0$ on the both side of \eqref{f2qe4jnk}, we know that $|c_{k,K,l;1,2,g;p,q}|=0$. Therefore, we know that $c_{k,K,l;1,2,g;p,q}=0$ unless \eqref{DJEWB1} holds.
\end{proof}

	Recall the map $s_{m,n,r}$ defined in \eqref{SMNRw2veiuh}. For any $(\zeta_1,\zeta_2)\in U_0\subset R_{\operatorname{prod}}$, we have\begin{align}
	&(a_{k,K,l;1,2,g}|_{\mathcal{B}_0})\circ s_{m,n,r}(\zeta_1,\zeta_2)\nn
	=&\sum_{-A\leq p\leq A}\sum_{p\geq-B}c_{k,K,l;1,2,g;p,q}e^{\tfrac{(n+r)p-mq}{mn}l_0(\zeta_1)}e^{\tfrac{-rp+mq}{mn}l_0(\zeta_2)}\nn
	=&\sum_{\subalign{\alpha,\beta\in\tfrac{1}{mn}\Z,\\\beta\geq-\tfrac{B+rA}{n},\\-\tfrac{A}{m}\leq\alpha+\beta\leq\tfrac{A}{m}}}c_{k,K,l;1,2,g;m(\alpha+\beta),r\alpha+(n+r)\beta}\cdot e^{\alpha l_0(\zeta_1)}e^{\beta l_0(\zeta_2)},\label{eSv2e3eaw2}
\end{align}where $A$ and $B$ are the constants mensioned in Theorem \ref{igq2euh}. 

Define\begin{align}
	\iota_{1,2}\left(a_{k,K,l;1,2,g}\right)&=\sum_{\subalign{\alpha,\beta\in\tfrac{1}{mn}\Z,\\\beta\geq-\tfrac{B+rA}{n},\\-\tfrac{A}{m}\leq\alpha+\beta\leq\tfrac{A}{m}}}c_{k,K,l;1,2,g;m(\alpha+\beta),r\alpha+(n+r)\beta}\cdot X_1^{\alpha}X_2^{\beta}\nn
	&\in \C\left[X_1^{\nicefrac{\pm1}{mn}}\right]\left(\left(X_2^{\nicefrac{1}{mn}}\right)\right)\cap \C\left(\left(X_1^{-\nicefrac{1}{mn}},X_2^{\nicefrac{1}{mn}}\right)\right).\label{bv2qejh4}
\end{align}Then, we know that on the region $(\zeta_1,\zeta_2)\in U_0$,\begin{align}
	\iota_{1,2}\left(a_{k,K,l;1,2,g}\right)|_{X_1^a=e^{al_0(\zeta_1)},\ X_2^b=e^{bl_0(\zeta_2)},\ a,b\in\C}
\end{align}  is an absolutely convergent series which converges to $a_{k,K,l;1,2,g}\circ s_{m,n,r}(\zeta_1,\zeta_2)$.

\subsubsection{The integration on the boundaries of the annulars}\label{SEC_iq2dj3b}
 Let $b\in V$ and $u_0(b)=\zeta$. Recall that we have the embeddings:\begin{align}
	&\overline{j_{\zeta,1}}: \overline{M_{\zeta^{(1)},\infty}}\hookrightarrow M_{\zeta},\nn
	&\overline{j_{\zeta,2}}: \overline{M_{\zeta^{(2)},0}}\hookrightarrow M_{\zeta}.\nonumber
\end{align}  For any $z\in\C$ with\begin{align}
	&|\zeta_2|<|z|^{o(g_2g_3)}<|\zeta_1|,\ 0\leq \Im(z^{o(g_2g_3)})<\Im(\zeta_2),\nn
	&\arg(z^{o(g_2g_3)})<\frac{2\pi}{o(g_2g_3)},\nn
	&\frac{\pi}{2}<\arg (z^{o(g_2g_3)}-\zeta_1)-\arg\zeta_1<\frac{3\pi}{2}<\arg (z^{o(g_2g_3)}-\zeta_2)-\arg\zeta_2<2\pi,\nonumber
\end{align}we have $\phi_{b,1,2,g}(z)=\iota^{-1}_{X_{\zeta},g,+}(z^{o(g_2g_3)})$. Therefore, by \eqref{jq2e}, we have\begin{align}
	\phi_{b,1,2,g}(z)=\iota^{-1}_{X_{\zeta},g,+}(z^{o(g_2g_3)})=j_{\zeta,2}(\iota^{-1}_{X_{\zeta^{(2)}},g_1^{-1}g,+}(z^{o(g_2g_3)}))
\end{align} and 
\begin{align}
	&\widehat{h}^{(2)}_{\zeta_2}\left(j_{\zeta,2}^{-1}(\phi_{b,1,2,g}(z));u,w_2,w_3,m_1'\right)=\widehat{h}^{(2)}_{\zeta_2}\left(\iota^{-1}_{X_{\zeta},g_1^{-1}g,+}(z^{o(g_2g_3)});u,w_2,w_3,m_1'\right)\nn
	=&f_{\Y_2,2}^{e}\left(z^{o(g_2g_3)},\zeta_2;g_1^{-1}gu,w_2,w_3,m_1'\right)=f_{\Y_2,2}^{[\gamma_1^{(2)}]^{-1}\cdot[\gamma_1^{(2)}]}\left(z^{o(g_2g_3)},\zeta_2; g_1^{-1}gu,w_2,w_3,m_1'\right)\nn
	=&f_{\Y_2,2}^{[\gamma_1^{(2)}]}\left(z^{o(g_2g_3)},\zeta_2;g_2^{-1} g_1^{-1}gu,w_2,w_3,m_1'\right)\nn
	=&\left\langle m_1',Y(g_2^{-1} g_1^{-1}gu,z^{o(g_2g_3)})\Y_2(w_2,\zeta_2)w_3\right\rangle\nonumber\\
	=&\sum_{n\in\frac{1}{o(g_2g_3)}\Z}\left\langle m_1',Y_{n,0}(g_2^{-1} g_1^{-1}gu)\Y_2(w_2,\zeta_2)w_3\right\rangle z^{o(g_2g_3)(-n-1)}.\nonumber
\end{align}
Similarly, by \eqref{IIIjq2e}, we have\begin{align}
	\phi_{b,1,2,g}(z)=\iota^{-1}_{X_{\zeta},g,+}(z^{o(g_2g_3)})=j_{\zeta,1}(\iota^{-1}_{X_{\zeta^{(1)}},g_1g_2^{-1}g_1^{-1}g,+}(z^{o(g_2g_3)}))
\end{align} and 
\begin{align}
	&\widehat{h}^{(1)}_{\zeta_1}\left(j_{\zeta,1}^{-1}(\phi_{b,1,2,g}(z));u,w_1,m_1,w_4'\right)=\widehat{h}^{(1)}_{\zeta_1}\left(\iota^{-1}_{X_{\zeta^{(1)}},g_1g_2^{-1}g_1^{-1}g,+}(z);u,w_1,m_1,w_4'\right)\nn
	=&f_{\Y_1,2}^{e}\left(z^{o(g_2g_3)},\zeta_1;g_1g_2^{-1}g_1^{-1}gu,w_1,m_1,w_4'\right)=f_{\Y_1,2}^{[\gamma_1^{(1)}]^{-1}\cdot[\gamma_1^{(1)}]}\left(z^{o(g_2g_3)},\zeta_1; g_1g_2^{-1}g_1^{-1}gu,w_1,m_1,w_4'\right)\nn
	=&f_{\Y_1,2}^{[\gamma_1^{(1)}]}\left(z^{o(g_2g_3)},\zeta_1;g_1^{-1}\cdot g_1 g_2^{-1}g_1^{-1}gu,w_1,m_1,w_4'\right)\nn
	=&\left\langle w_4',\Y_1(w_1,\zeta_1)Y(g_2^{-1}g_1^{-1}gu,z^{o(g_2g_3)})m_1\right\rangle\nonumber\\
	=&\sum_{n\in\frac{1}{o(g_2g_3)}\Z}\left\langle w_4',\Y_1(w_1,\zeta_1)Y_{n,0}(g_2^{-1}g_1^{-1}gu)m_1\right\rangle z^{o(g_2g_3)(-n-1)}.\nonumber
\end{align} Also,\begin{align}
	&(\phi_{b,1,2,g})^{*}\circ(j_{\zeta,1}^{-1})^{*}(\Omega^{(1)})=(j_{\zeta,1}^{-1}\circ\phi_{b,1,2,g})^{*}(\Omega^{(1)})=o(g_2g_3)z^{o(g_2g_3)-1}\operatorname{d}z,\ \text{for }g\in G,
\end{align}and 
\begin{align}
	&(\phi_{b,1,2,g})^{*}\circ(j_{\zeta,2}^{-1})^{*}(\Omega^{(1)})=(j_{\zeta,2}^{-1}\circ\phi_{b,1,2,g})^{*}(\Omega^{(2)})=o(g_2g_3)z^{o(g_2g_3)-1}\operatorname{d}z,\ \text{for }g\in G.
\end{align}

Therefore, we know that \begin{align}
	&2\pi i\int_{\partial\left(\overline{M_{1,\infty}}\right)}\widehat{h}^{(1)}_{\zeta_1}\left(\ \cdot\ ;u,w_1,m_1,w_4'\right)\cdot F_{k,K,b}^{(1)}\cdot \Omega^{(1)}\nn
	=&\frac{1}{o(g_2g_3)}\sum_{g\in G}\int_{|z|=b^{\nicefrac{1}{o(g_2g_3)}},\text{ counterclockwise}} \left(\sum_{n\in\frac{1}{o(g_2g_3)}\Z}\right.\nn
	&\qquad\left\langle w_4',\Y_1(w_1,\zeta_1)Y_{n,0}(g_2^{-1}g_1^{-1}gu)m_1\right\rangle z^{o(g_2g_3)(-n-1)}\Bigg)\cdot \left(o(g_2g_3)z^{o(g_2g_3)-1}\right)\cdot\nn
	&\qquad\left(\sum_{l\in\Z}a_{k,K,l;1,2,g}(b)z^l\right)\operatorname{d}z\nn
	=&\frac{1}{o(g_2g_3)}\sum_{g\in G}\int_{|z|=b^{\nicefrac{1}{o(g_2g_3)}},\text{ counterclockwise}} \left(\sum_{n\in\frac{1}{o(g_2g_3)}\Z}\right.\nn
	&\qquad\left\langle w_4',\Y_1(w_1,\zeta_1)Y_{n,0}(g_2^{-1}g_1^{-1}gu)m_1\right\rangle z^{o(g_2g_3)(-n-1)}\Bigg)\cdot\left(o(g_2g_3)z^{o(g_2g_3)-1}\right)\nn
	&\qquad\cdot\left(\sum_{l\in\Z}a_{k,K,l;1,2,g}(b)z^l\right)\operatorname{d}z\nn
	=&\sum_{g\in G}\sum_{l\in\Z}a_{k,K,l;1,2,g}(b)\left\langle w_4',\Y_1(w_1,\zeta_1)Y_{\tfrac{l}{o(g_2g_3)},0}(g_2^{-1}g_1^{-1}gu)m_1\right\rangle\nn
	=&\sum_{g\in G}\sum_{l\in\Z}\!\left[\iota_{1,2}(a_{k,K,l;1,2,g})\!\left\langle w_4',\Y_1(w_1,X_1)Y_{\tfrac{l}{o(g_2g_3)},0}(g_2^{-1}g_1^{-1}gu)m_1\right\rangle\right]\!\Big|_{X_1^a=e^{al_0(\zeta_1)},X_2^b=e^{bl_0(\zeta_2)},a,b\in\C}\label{1wderiuh23}
\end{align}
Also,
\begin{align}
	&2\pi i\int_{\partial\left(\overline{M_{2,0}}\right)}\widehat{h}^{(2)}_{\zeta_2}\left(\ \cdot\ ;u,w_1,w_2,m_1'\right)\cdot F_{k,K,b}^{(2)}\cdot \Omega^{(2)}\nn
	=&\frac{1}{o(g_2g_3)}\sum_{g\in G}\int_{|z|=a^{\nicefrac{1}{o(g_2g_3)}},\text{ clockwise}} \left(\sum_{n\in\frac{1}{o(g_2g_3)}\Z}\left\langle m_1',Y_{n,0}(g_2^{-1} g_1^{-1}gu)\Y_2(w_2,\zeta_2)w_3\right\rangle z^{o(g_2g_3)(-n-1)}\right)\nn
	&\qquad\qquad\qquad \cdot\left(o(g_2g_3)z^{o(g_2g_3)-1}\right)\cdot\left(\sum_{l\in\Z}a_{k,K,l;1,2,g}(b)z^l\right)\operatorname{d}z\nn
	=&\frac{1}{o(g_2g_3)}\sum_{g\in G}\int_{|z|=a^{\nicefrac{1}{o(g_2g_3)}},\text{ clockwise}} \left(\sum_{n\in\frac{1}{o(g_2g_3)}\Z}\left\langle m_1',Y_{n,0}(g_2^{-1} g_1^{-1}gu)\Y_2(w_2,\zeta_2)w_3\right\rangle z^{o(g_2g_3)(-n-1)}\right)\nn
	&\qquad\qquad\qquad \cdot\left(o(g_2g_3)z^{o(g_2g_3)-1}\right)\cdot\left(\sum_{l\in\Z}a_{k,K,l;1,2,g}(b)z^l\right)\operatorname{d}z\nn
	=&\!-\!\sum_{g\in G}\sum_{l\in\Z}\!\left[\iota_{1,2}(a_{k,K,l;1,2,g})\!\left\langle m_1',Y_{\tfrac{l}{o(g_2g_3)},0}(g_2^{-1}g_1^{-1}gu)\Y_2(w_2,X_2)w_3\right\rangle\!\right]\!\Big|_{X_1^a=e^{al_0(\zeta_1)},X_2^b=e^{bl_0(\zeta_2)},a,b\in\C}
\end{align}
\subsection{The final computation}

Let $Y_2$ be a formal variable. By \eqref{commmmput2} and \eqref{1wderiuh23}, we have\begin{align}
	&o(g_1)\!\!\sum_{l\geq -K}\left[\iota_{1,2}\left(a_{1,K,l;1,e}\right)\left\langle w_4',\Y_1(Y_{\frac{l}{o(g_1)},0}(u)w_1,X_1)\Y_2(w_2,Y_2)w_3\right\rangle\right]\Big|_{X_1^a=e^{al_0(\zeta_1)},\ X_2^b=e^{bl_0(\zeta_2)},\ a,b\in\C}\nonumber\\
	&+\sum_{g\notin\langle g_1\rangle}\sum_{l\geq 0}\left[\iota_{1,2}\left(a_{1,K,l;1,g}\right)\left\langle w_4',\Y_1(Y_{\frac{l}{o(g_1)},0}(gu)w_1,X_1)\Y_2(w_2,Y_2)w_3\right\rangle\right]\Big|_{X_1^a=e^{al_0(\zeta_1)},\ X_2^b=e^{bl_0(\zeta_2)},\ a,b\in\C}\nonumber\\
	&-\sum_{g\in G}\sum_{l\geq 0}\left[\iota_{1,2}\left(a_{1,K,l;\infty,g}\right)\left\langle w_4',Y_{-\frac{l}{o(g_1g_2g_3)},0}((g_1g_2g_3)^{-1}gu)\Y_1(w_1,X_1)\Y_2(w_2,Y_2)w_3\right\rangle\right]\Big|_{X_1^a=e^{al_0(\zeta_1)},\ X_2^b=e^{bl_0(\zeta_2)},\ a,b\in\C}\nonumber\\
	=&2\pi i\int_{\partial\left(\overline{M_{1,\infty}}\right)}\widehat{h}^{(1)}_{\zeta_1}\left(\ \cdot\ ;u,w_1,\Y_2(w_2,Y_2)w_3,w_4'\right)\cdot F_{1,K,b}^{(1)}\cdot \Omega^{(1)}\nn
	=&\sum_{g\in G}\sum_{l\in\Z}\!\left[\iota_{1,2}(a_{1,K,l;1,2,g})\!\left\langle w_4',\Y_1(w_1,X_1)Y_{\tfrac{l}{o(g_2g_3)},0}(g_2^{-1}g_1^{-1}gu)\Y_2(w_2,Y_2)w_3\right\rangle\right]\!\Big|_{X_1^a=e^{al_0(\zeta_1)},X_2^b=e^{bl_0(\zeta_2)},a,b\in\C}\label{321giuf}
\end{align}Since \eqref{321giuf} holds on the open region $(\zeta_1,\zeta_2)\in U_0$, by the uniqueness of expansion of holomorphic functions (rigiously speaking, a certain set here is a \textit{unique expansion set}. See this notion on \cite{HLZ5}), we know that \begin{align}
	&o(g_1)\!\!\sum_{l\geq -K}\iota_{1,2}\left(a_{1,K,l;1,e}\right)\left\langle w_4',\Y_1(Y_{\frac{l}{o(g_1)},0}(u)w_1,X_1)\Y_2(w_2,Y_2)w_3\right\rangle\nonumber\\
	&+\sum_{g\notin\langle g_1\rangle}\sum_{l\geq 0}\iota_{1,2}\left(a_{1,K,l;1,g}\right)\left\langle w_4',\Y_1(Y_{\frac{l}{o(g_1)},0}(gu)w_1,X_1)\Y_2(w_2,Y_2)w_3\right\rangle\nonumber\\
	&-\sum_{g\in G}\sum_{l\geq 0}\iota_{1,2}\left(a_{1,K,l;\infty,g}\right)\left\langle w_4',Y_{-\frac{l}{o(g_1g_2g_3)},0}((g_1g_2g_3)^{-1}gu)\Y_1(w_1,X_1)\Y_2(w_2,Y_2)w_3\right\rangle\nonumber\\
	=&\sum_{g\in G}\sum_{l\in\Z}\iota_{1,2}(a_{1,K,l;1,2,g})\!\left\langle w_4',\Y_1(w_1,X_1)Y_{\tfrac{l}{o(g_2g_3)},0}(g_2^{-1}g_1^{-1}gu)\Y_2(w_2,Y_2)w_3\right\rangle\label{f312bx}
\end{align}Recall \eqref{werhbd134224} and \eqref{bv2qejh4}, we know that for all $k,K,l,j,g$, \begin{align}
	&\iota_{1,2}\left(a_{k,K,l;j,g}\right)\in \C\left[X_1^{\nicefrac{\pm1}{mn}}\right]\left(\left(X_2^{\nicefrac{1}{mn}}\right)\right)\cap \C\left(\left(X_1^{-\nicefrac{1}{mn}},X_2^{\nicefrac{1}{mn}}\right)\right),\text{ and }\nn
	&\iota_{1,2}\left(a_{k,K,l;1,2,g}\right)\in \C\left[X_1^{\nicefrac{\pm1}{mn}}\right]\left(\left(X_2^{\nicefrac{1}{mn}}\right)\right)\cap \C\left(\left(X_1^{-\nicefrac{1}{mn}},X_2^{\nicefrac{1}{mn}}\right)\right).
\end{align}Therefore, we know that applying $(-)|_{Y_2=X_2}$ (or $\lim_{Y_2\rightarrow X_2}$ in \cite{FLM}'s notation) to the left-hand side of \eqref{f312bx}, the result,\begin{align}
	&o(g_1)\sum_{l\geq -K}\iota_{1,2}\left(a_{1,K,l;1,e}\right)\left\langle w_4',\Y_1(Y_{\frac{l}{o(g_1)},0}(u)w_1,X_1)\Y_2(w_2,X_2)w_3\right\rangle\nonumber\\
	&+\sum_{g\notin\langle g_1\rangle}\sum_{l\geq 0}\iota_{1,2}\left(a_{1,K,l;1,g}\right)\left\langle w_4',\Y_1(Y_{\frac{l}{o(g_1)},0}(gu)w_1,X_1)\Y_2(w_2,X_2)w_3\right\rangle\nonumber\\
	&-\sum_{g\in G}\sum_{l\geq 0}\iota_{1,2}\left(a_{1,K,l;1,g}\right)\left\langle w_4',Y_{-\frac{l}{o(g_1g_2g_3)},0}((g_1g_2g_3)^{-1}gu)\Y_1(w_1,X_1)\Y_2(w_2,X_2)w_3\right\rangle\nonumber
\end{align}is well-defined (The well-definedness of these formal series is a crucial part of the proof). Similarly, by the truncation result obtained in Section 11.3.1, we know that for any $g\in G$, $l\in\Z$, \begin{align}
	&\lim_{Y_2\rightarrow X_2}\iota_{1,2}(a_{1,K,l;1,2,g})\!\left\langle w_4',\Y_1(w_1,X_1)Y_{\tfrac{l}{o(g_2g_3)},0}(g_2^{-1}g_1^{-1}gu)\Y_2(w_2,Y_2)w_3\right\rangle\nonumber\\
	=&\iota_{1,2}(a_{1,K,l;1,2,g})\!\left\langle w_4',\Y_1(w_1,X_1)Y_{\tfrac{l}{o(g_2g_3)},0}(g_2^{-1}g_1^{-1}gu)\Y_2(w_2,X_2)w_3\right\rangle
\end{align}is well-defined. Therefore, we have\begin{align}
	&o(g_1)\sum_{l\geq -K}\iota_{1,2}\left(a_{1,K,l;1,e}\right)\left\langle w_4',\Y_1(Y_{\frac{m}{o(g_1)},0}(u)w_1,X_1)\Y_2(w_2,X_2)w_3\right\rangle\nn
	&+\sum_{g\notin\langle g_1\rangle}\sum_{l\geq 0}\iota_{1,2}\left(a_{1,K,l;1,g}\right)\left\langle w_4',\Y_1(Y_{\frac{l}{o(g_1)},0}(gu)w_1,X_1)\Y_2(w_2,X_2)w_3\right\rangle\nn
	&-\sum_{g\in G}\sum_{l\geq 0}\iota_{1,2}\left(a_{1,K,l;\infty,g}\right)\left\langle w_4',Y_{-\frac{l}{o(g_1g_2g_3)},0}((g_1g_2g_3)^{-1}gu)\Y_1(w_1,X_1)\Y_2(w_2,X_2)w_3\right\rangle\nn
	=&\lim_{Y_2\rightarrow X_2}\Bigg(o(g_1)\sum_{l\geq -K}\iota_{1,2}\left(a_{1,K,l;1,e}\right)\left\langle w_4',\Y_1(Y_{\frac{m}{o(g_1)},0}(u)w_1,X_1)\Y_2(w_2,Y_2)w_3\right\rangle\nn
	&+\sum_{g\notin\langle g_1\rangle}\sum_{l\geq 0}\iota_{1,2}\left(a_{1,K,l;1,g}\right)\left\langle w_4',\Y_1(Y_{\frac{l}{o(g_1)},0}(gu)w_1,X_1)\Y_2(w_2,Y_2)w_3\right\rangle\nn
	&-\sum_{g\in G}\sum_{l\geq 0}\iota_{1,2}\left(a_{1,K,l;\infty,g}\right)\left\langle w_4',Y_{-\frac{l}{o(g_1g_2g_3)},0}((g_1g_2g_3)^{-1}gu)\Y_1(w_1,X_1)\Y_2(w_2,Y_2)w_3\right\rangle\Bigg)\nn
	=&\lim_{Y_2\rightarrow X_2}\sum_{g\in G}\sum_{l\in\Z}\iota_{1,2}(a_{1,K,l;1,2,g})\!\left\langle w_4',\Y_1(w_1,X_1)Y_{\tfrac{l}{o(g_2g_3)},0}(g_2^{-1}g_1^{-1}gu)\Y_2(w_2,Y_2)w_3\right\rangle\nn
	=&\sum_{g\in G}\sum_{l\in\Z}\lim_{Y_2\rightarrow X_2}\iota_{1,2}(a_{1,K,l;1,2,g})\!\left\langle w_4',\Y_1(w_1,X_1)Y_{\tfrac{l}{o(g_2g_3)},0}(g_2^{-1}g_1^{-1}gu)\Y_2(w_2,Y_2)w_3\right\rangle\nn
	=&\sum_{g\in G}\sum_{l\in\Z}\iota_{1,2}(a_{1,K,l;1,2,g})\!\left\langle w_4',\Y_1(w_1,X_1)Y_{\tfrac{l}{o(g_2g_3)},0}(g_2^{-1}g_1^{-1}gu)\Y_2(w_2,X_2)w_3\right\rangle\label{2veqbjkvercas}
\end{align}
Similarly, we have\begin{align}
	&\sum_{g\in G}\sum_{l\geq 0}\iota_{1,2}(a_{1,K,l;0,g})\left\langle w_4',\Y_1(w_1,X_1)\Y_2(w_2,X_2)Y_{\frac{l}{o(g_3)},0}((g_1g_2)^{-1}gu)w_3\right\rangle\nonumber\\
	&+\sum_{g\in G}\sum_{l\geq 0}\iota_{1,2}(a_{1,K,l;2,g})\left\langle w_4',\Y_1(w_1,X_1)\Y_2\left(Y_{\frac{l}{o(g_2)},0}(g_1^{-1}gu)w_2,X_2\right)w_3\right\rangle\nn
	=&\lim_{Y_1\rightarrow X_1}\Bigg(\sum_{g\in G}\sum_{l\geq 0}\iota_{1,2}(a_{1,K,l;0,g})\left\langle w_4',\Y_1(w_1,Y_1)\Y_2(w_2,X_2)Y_{\frac{l}{o(g_3)},0}((g_1g_2)^{-1}gu)w_3\right\rangle\nonumber\\
	&+\sum_{g\in G}\sum_{l\geq 0}\iota_{1,2}(a_{1,K,l;2,g})\left\langle w_4',\Y_1(w_1,Y_1)\Y_2\left(Y_{\frac{l}{o(g_2)},0}(g_1^{-1}gu)w_2,X_2\right)w_3\right\rangle\Bigg)\nn
	=&\lim_{Y_1\rightarrow X_1}-\sum_{g\in G}\sum_{l\in\Z}\iota_{1,2}(a_{1,K,l;1,2,g})\!\left\langle w_4', \Y_1(w_1,Y_1)Y_{\tfrac{l}{o(g_2g_3)},0}(g_2^{-1}g_1^{-1}gu)\Y_2(w_2,X_2)w_3\right\rangle\nn
	=&-\sum_{g\in G}\sum_{l\in\Z}\lim_{Y_1\rightarrow X_1}\iota_{1,2}(a_{1,K,l;1,2,g})\!\left\langle w_4', \Y_1(w_1,Y_1)Y_{\tfrac{l}{o(g_2g_3)},0}(g_2^{-1}g_1^{-1}gu)\Y_2(w_2,X_2)w_3\right\rangle\nn
	=&-\sum_{g\in G}\sum_{l\in\Z}\iota_{1,2}(a_{1,K,l;1,2,g})\!\left\langle w_4', \Y_1(w_1,X_1)Y_{\tfrac{l}{o(g_2g_3)},0}(g_2^{-1}g_1^{-1}gu)\Y_2(w_2,X_2)w_3\right\rangle\label{f23iuw}
\end{align}Since the right-hand sides of \eqref{2veqbjkvercas} and \eqref{f23iuw} are percisely the opposite to each other, we know that \begin{align}
	&-\sum_{g\in G}\sum_{l\geq 0}\iota_{1,2}(a_{1,K,l;0,g})\left\langle w_4',\Y_1(w_1,X_1)\Y_2(w_2,X_2)Y_{\frac{l}{o(g_3)},0}((g_1g_2)^{-1}gu)w_3\right\rangle\nonumber\\
	&-\sum_{g\in G}\sum_{l\geq 0}\iota_{1,2}(a_{1,K,l;2,g})\left\langle w_4',\Y_1(w_1,X_1)\Y_2\left(Y_{\frac{l}{o(g_2)},0}(g_1^{-1}gu)w_2,X_2\right)w_3\right\rangle\nn
	=&o(g_1)\sum_{l\geq -K}\iota_{1,2}\left(a_{1,K,l;1,e}\right)\left\langle w_4',\Y_1(Y_{\frac{l}{o(g_1)},0}(u)w_1,X_1)\Y_2(w_2,X_2)w_3\right\rangle\nn
	&+\sum_{g\notin\langle g_1\rangle}\sum_{l\geq 0}\iota_{1,2}\left(a_{1,K,l;1,g}\right)\left\langle w_4',\Y_1(Y_{\frac{l}{o(g_1)},0}(gu)w_1,X_1)\Y_2(w_2,X_2)w_3\right\rangle\nn
	&-\sum_{g\in G}\sum_{l\geq 0}\iota_{1,2}\left(a_{1,K,l;\infty,g}\right)\left\langle w_4',Y_{-\frac{l}{o(g_1g_2g_3)},0}((g_1g_2g_3)^{-1}gu)\Y_1(w_1,X_1)\Y_2(w_2,X_2)w_3\right\rangle\nonumber,
\end{align}which is equivalent to \begin{align}
	&o(g_1)\sum_{l\geq -K}\iota_{1,2}\left(a_{1,K,l;1,e}\right)\left\langle w_4',\Y_1(Y_{\frac{l}{o(g_1)},0}(u)w_1,X_1)\Y_2(w_2,X_2)w_3\right\rangle\nn
	&+\sum_{g\notin\langle g_1\rangle}\sum_{l\geq 0}\iota_{1,2}\left(a_{1,K,l;1,g}\right)\left\langle w_4',\Y_1(Y_{\frac{l}{o(g_1)},0}(gu)w_1,X_1)\Y_2(w_2,X_2)w_3\right\rangle\nn
	&+\sum_{g\in G}\sum_{l\geq 0}\iota_{1,2}(a_{1,K,l;2,g})\left\langle w_4',\Y_1(w_1,X_1)\Y_2\left(Y_{\frac{l}{o(g_2)},0}(g_1^{-1}gu)w_2,X_2\right)w_3\right\rangle\nn
	&+\sum_{g\in G}\sum_{l\geq 0}\iota_{1,2}(a_{1,K,l;0,g})\left\langle w_4',\Y_1(w_1,X_1)\Y_2(w_2,X_2)Y_{\frac{l}{o(g_3)},0}((g_1g_2)^{-1}gu)w_3\right\rangle\nonumber\\
	&-\sum_{g\in G}\sum_{l\geq 0}\iota_{1,2}\left(a_{1,K,l;\infty,g}\right)\left\langle w_4',Y_{-\frac{l}{o(g_1g_2g_3)},0}((g_1g_2g_3)^{-1}gu)\Y_1(w_1,X_1)\Y_2(w_2,X_2)w_3\right\rangle\nn
	=&0.\label{FFwvekdhefdchbv}
\end{align}
The above arguement prove the $k=1$ cases for the following theorem. Do the same arguement for the $k=0,2,\infty$ cases, we have the following theorem.\begin{thm}\label{FINALTHM}
	Let $(V,Y,\omega,\mathbf{1})$ be a vertex operator algrbra. Suppose that $W_i$ are $g_i$-twisted $V$-modules for $i=1,2,3,4$, respectively, where $g_i\in\operatorname{Aut}(V)$ and $g_4=g_1g_2g_3$. Suppose that $\Y_1$, $\Y_2$ are twisted intertwining operators (see this notion in \cite{DH}) of the types ${W_4\choose W_1 U_1}$, ${U_1\choose W_2 W_3}$, respectively, where $U_1$ is a $g_2g_3$-twisted $V$-module. Let $G=\langle g_1,g_2,g_3\rangle\leq\operatorname{Aut}(V)$. Suppose that \begin{align}
		|G|<\infty.\nonumber
	\end{align} 

	Then, there exist \begin{enumerate}
		\item a commutative $\C$-algebra $R_{\mathcal{B}^{\circ},2}$, and a finite ring extension $$R_{0,2}:=\C[\zeta_1^{\pm1},\zeta_2^{\pm1},(\zeta_1-\zeta_2)^{-1}]\subset R_{\mathcal{B}^{\circ},2},$$ (i.e., $R_{\mathcal{B}^{\circ},2}$ is finitely generated as $R_{0,2}$-module),
		\item a positive integer $N$, and an injective $\C$-algebra homomorphism\begin{align}
			\iota_{1,2}:\ \ R_{\mathcal{B}^{\circ},2}\rightarrow \C\left[X_1^{\nicefrac{\pm1}{N}}\right]\left(\left(X_2^{\nicefrac{1}{N}}\right)\right)\cap \C\left(\left(X_1^{-\nicefrac{1}{N}},X_2^{\nicefrac{1}{N}}\right)\right),\nonumber
		\end{align}satisfying (a) $\iota_{1,2}(\zeta_1^{\pm1})=X_1^{\pm1}$, $\iota_{1,2}(\zeta_2^{\pm1})=X_2^{\pm1}$, and $\iota_{1,2}((\zeta_1-\zeta_2)^{-1})=\sum_{n\in\N}X_1^{-n-1}X_2^n$, (b) for any $f\in R_{\mathcal{B}^{\circ},2}$, the series $\iota_{1,2}(f)|_{X_1^a=e^{al_0(z_1)},\ X_2^b=e^{bl_0(z_2)},\ a,b\in\tfrac{1}{N}\Z}$ is absolutely convergent in the region given by $|z_1|>|z_2|>0$,
	\end{enumerate} such that for any $K\in\N$ with\begin{align}
		K\geq2+2|G|-|G|\cdot\sum_{n=1}^4\frac{1}{o(g_n)},\nonumber
	\end{align} there exists $a_{k,K,l;j,g}\in R_{\mathcal{B}^{\circ},2}$, for $k,j\in\{0,1,2,\infty\}$, $l\in\Z$, and $g\in G$, satisfying\begin{enumerate}[(1)]
		\item if $k\neq j$, then $a_{k,K,l;j,g}=0$ for any $g\in G$, and $l<0$;\\
		 if $k=j$ and $g\notin G_k$, then $a_{k,K,l;j,g}=0$ for $l<0$;\\
		  if $k=j$ and $g\in G_k$, then $a_{k,K,l;j,g}=0$ for $l<-K$, where $G_k$ are cyclic subgroup of $G$ defined in \eqref{DEfgkgh} and copied here:\begin{align}
			G_0=\langle g_1g_2g_3(g_1g_2)^{-1}\rangle,\ G_1=\langle g_1\rangle,\ G_2=\langle g_1g_2g_1^{-1}\rangle,\ G_{\infty}=\langle g_4\rangle, \nonumber
		\end{align}
		\item $a_{k,K,-K;k,e}=1$,
		\item for any $w_1\in W_1$, $w_2\in W_2$, $w_3\in W_3$, and $w_4\in W_4'$, the following equations hold:\begin{align}
			&o(g_1)\sum_{l\geq -K}\iota_{1,2}\left(a_{1,K,l;1,e}\right)\left\langle w_4',\Y_1(Y_{\frac{l}{o(g_1)},0}(u)w_1,X_1)\Y_2(w_2,X_2)w_3\right\rangle\nn
			&+\sum_{g\notin\langle g_1\rangle}\sum_{l\geq 0}\iota_{1,2}\left(a_{1,K,l;1,g}\right)\left\langle w_4',\Y_1(Y_{\frac{l}{o(g_1)},0}(gu)w_1,X_1)\Y_2(w_2,X_2)w_3\right\rangle\nn
			&+\sum_{g\in G}\sum_{l\geq 0}\iota_{1,2}(a_{1,K,l;2,g})\left\langle w_4',\Y_1(w_1,X_1)\Y_2\left(Y_{\frac{l}{o(g_2)},0}(g_1^{-1}gu)w_2,X_2\right)w_3\right\rangle\nn
			&+\sum_{g\in G}\sum_{l\geq 0}\iota_{1,2}(a_{1,K,l;0,g})\left\langle w_4',\Y_1(w_1,X_1)\Y_2(w_2,X_2)Y_{\frac{l}{o(g_3)},0}((g_1g_2)^{-1}gu)w_3\right\rangle\nonumber\\
			&-\sum_{g\in G}\sum_{l\geq 0}\iota_{1,2}\left(a_{1,K,l;\infty,g}\right)\left\langle w_4',Y_{-\frac{l}{o(g_4)},0}(g_4^{-1}gu)\Y_1(w_1,X_1)\Y_2(w_2,X_2)w_3\right\rangle\nn
			=&0,\label{Iv2qe}\\
			&o(g_2)\sum_{l\geq -K}\iota_{1,2}\left(a_{2,K,l;2,e}\right)\left\langle w_4',\Y_1(w_1,X_1)\Y_2(Y_{\frac{l}{o(g_2)},0}(u)w_2,X_2)w_3\right\rangle\nn
			&+\sum_{g\notin\langle g_1g_2g_1^{-1}\rangle}\sum_{l\geq 0}\iota_{1,2}\left(a_{2,K,l;2,g}\right)\left\langle w_4',\Y_1(w_1,X_1)\Y_2(Y_{\frac{l}{o(g_2)},0}(g_1^{-1}gg_1u)w_2,X_2)w_3\right\rangle\nn
			&+\sum_{g\in G}\sum_{l\geq 0}\iota_{1,2}(a_{2,K,l;1,g})\left\langle w_4',\Y_1(Y_{\frac{l}{o(g_1)},0}(gg_1u)w_1,X_1)\Y_2\left(w_2,X_2\right)w_3\right\rangle\nn
			&+\sum_{g\in G}\sum_{l\geq 0}\iota_{1,2}(a_{2,K,l;0,g})\left\langle w_4',\Y_1(w_1,X_1)\Y_2(w_2,X_2)Y_{\frac{l}{o(g_3)},0}((g_1g_2)^{-1}gg_1u)w_3\right\rangle\nonumber\\
			&-\sum_{g\in G}\sum_{l\geq 0}\iota_{1,2}\left(a_{2,K,l;\infty,g}\right)\left\langle w_4',Y_{-\frac{l}{o(g_4)},0}(g_4^{-1}gg_1u)\Y_1(w_1,X_1)\Y_2(w_2,X_2)w_3\right\rangle\nn
			=&0,\label{IIv2qe}\\
			&o(g_3)\sum_{l\geq -K}\iota_{1,2}\left(a_{0,K,l;0,e}\right)\left\langle w_4',\Y_1(w_1,X_1)\Y_2(w_2,X_2)Y_{\frac{l}{o(g_3)},0}(u)w_3\right\rangle\nn
			&+\sum_{g\notin\langle g_1g_2g_3(g_1g_2)^{-1}\rangle}\sum_{l\geq 0}\iota_{1,2}\left(a_{0,K,l;0,g}\right)\left\langle w_4',\Y_1(w_1,X_1)\Y_2(w_2,X_2)Y_{\frac{l}{o(g_3)},0}((g_1g_2)^{-1}gg_1g_2u)w_3\right\rangle\nn
			&+\sum_{g\in G}\sum_{l\geq 0}\iota_{1,2}(a_{0,K,l;1,g})\left\langle w_4',\Y_1(Y_{\frac{l}{o(g_1)},0}(gg_1g_2u)w_1,X_1)\Y_2(w_2,X_2)w_3\right\rangle\nonumber\\
			&+\sum_{g\in G}\sum_{l\geq 0}\iota_{1,2}(a_{0,K,l;2,g})\left\langle w_4',\Y_1(w_1,X_1)\Y_2\left(Y_{\frac{l}{o(g_2)},0}(g_1^{-1}gg_1g_2u)w_2,X_2\right)w_3\right\rangle\nn
			&-\sum_{g\in G}\sum_{l\geq 0}\iota_{1,2}\left(a_{0,K,l;\infty,g}\right)\left\langle w_4',Y_{-\frac{l}{o(g_4)},0}(g_4^{-1}gg_1g_2u)\Y_1(w_1,X_1)\Y_2(w_2,X_2)w_3\right\rangle\nn
			=&0,\label{IIIv2qe}\\
			&-o(g_4)\sum_{l\geq -K}\iota_{1,2}\left(a_{\infty,K,l;\infty,e}\right)\left\langle w_4',Y_{-\frac{l}{o(g_4)},0}(u)\Y_1(w_1,X_1)\Y_2(w_2,X_2)w_3\right\rangle\nn
			&-\sum_{g\notin\langle g_4\rangle}\sum_{l\geq 0}\iota_{1,2}\left(a_{\infty,K,l;\infty,g}\right)\left\langle w_4',Y_{-\frac{l}{o(g_4)},0}(g_4^{-1}gg_4u)\Y_1(w_1,X_1)\Y_2(w_2,X_2)w_3\right\rangle\nn
			&+\sum_{g\in G}\sum_{l\geq 0}\iota_{1,2}\left(a_{\infty,K,l;1,g}\right)\left\langle w_4',\Y_1(Y_{\frac{l}{o(g_1)},0}(gg_4u)w_1,X_1)\Y_2(w_2,X_2)w_3\right\rangle\nn
			&+\sum_{g\in G}\sum_{l\geq 0}\iota_{1,2}(a_{\infty,K,l;2,g})\left\langle w_4',\Y_1(w_1,X_1)\Y_2\left(Y_{\frac{l}{o(g_2)},0}(g_1^{-1}gg_4u)w_2,X_2\right)w_3\right\rangle\nn
			&+\sum_{g\in G}\sum_{l\geq 0}\iota_{1,2}(a_{\infty,K,l;0,g})\left\langle w_4',\Y_1(w_1,X_1)\Y_2(w_2,X_2)Y_{\frac{l}{o(g_3)},0}((g_1g_2)^{-1}gg_4u)w_3\right\rangle\nonumber\\
			=&0.\label{IVv2qe}
		\end{align}
	\end{enumerate}
\end{thm}

\begin{rema}
	We can formally simplify \eqref{Iv2qe}-\eqref{IVv2qe} by writing \begin{align}
	&a_{1,K,l;1,g}'=a_{1,K,l;1,g},\ a_{1,K,l;2,g}'=a_{1,K,l;2,g_1g},\nn &a_{1,K,l;0,g}'=a_{1,K,l;0,g_1g_2g},\ a_{1,K,l;\infty,g}'=a_{1,K,l;\infty,g_4g},\nn
	&a_{2,K,l;2,g}'=a_{2,K,l;2,g_1gg_1^{-1}},\ a_{2,K,l;1,g}'=a_{2,K,l;1,gg_1^{-1}},\nn &a_{2,K,l;0,g}'=a_{2,K,l;0,g_1g_2gg_1^{-1}},\ a_{2,K,l;\infty,g}'=a_{2,K,l;\infty,g_4gg_1^{-1}},\nn
	&a_{0,K,l;0,g}'=a_{0,K,l;0,g_1g_2g(g_1g_2)^{-1}},\ a_{0,K,l;1,g}'=a_{0,K,l;1,g(g_1g_2)^{-1}},\nn &a_{0,K,l;2,g}'=a_{0,K,l;2,g_1g(g_1g_2)^{-1}},\ a_{0,K,l;\infty,g}'=a_{0,K,l;\infty,g_4g(g_1g_2)^{-1}},\nn
	&a_{\infty,K,l;\infty,g}'=a_{\infty,K,l;\infty,g_4gg_4^{-1}},\ a_{\infty,K,l;0,g}'=a_{\infty,K,l;0,g_1g_2gg_4^{-1}},\nn &a_{\infty,K,l;1,g}'=a_{\infty,K,l;1,gg_4^{-1}},\ a_{\infty,K,l;2,g}'=a_{\infty,K,l;2,g_1gg_4^{-1}}.\nonumber
	\end{align}Then, \eqref{Iv2qe}-\eqref{IVv2qe} can be written as the following:
	\begin{align}
			&o(g_1)\sum_{l\geq -K}\iota_{1,2}\left(a_{1,K,l;1,e}'\right)\left\langle w_4',\Y_1(Y_{\frac{l}{o(g_1)},0}(u)w_1,X_1)\Y_2(w_2,X_2)w_3\right\rangle\nn
			&+\sum_{g\notin\langle g_1\rangle}\sum_{l\geq 0}\iota_{1,2}\left(a_{1,K,l;1,g}'\right)\left\langle w_4',\Y_1(Y_{\frac{l}{o(g_1)},0}(gu)w_1,X_1)\Y_2(w_2,X_2)w_3\right\rangle\nn
			&+\sum_{g\in G}\sum_{l\geq 0}\iota_{1,2}(a_{1,K,l;2,g}')\left\langle w_4',\Y_1(w_1,X_1)\Y_2\left(Y_{\frac{l}{o(g_2)},0}(gu)w_2,X_2\right)w_3\right\rangle\nn
			&+\sum_{g\in G}\sum_{l\geq 0}\iota_{1,2}(a_{1,K,l;0,g}')\left\langle w_4',\Y_1(w_1,X_1)\Y_2(w_2,X_2)Y_{\frac{l}{o(g_3)},0}(gu)w_3\right\rangle\nonumber\\
			&-\sum_{g\in G}\sum_{l\geq 0}\iota_{1,2}\left(a_{1,K,l;\infty,g}'\right)\left\langle w_4',Y_{-\frac{l}{o(g_4)},0}(gu)\Y_1(w_1,X_1)\Y_2(w_2,X_2)w_3\right\rangle\nn
			=&0,\label{Iv2qeX}\\
			&o(g_2)\sum_{l\geq -K}\iota_{1,2}\left(a_{2,K,l;2,e}'\right)\left\langle w_4',\Y_1(w_1,X_1)\Y_2(Y_{\frac{l}{o(g_2)},0}(u)w_2,X_2)w_3\right\rangle\nn
			&+\sum_{g\notin\langle g_1g_2g_1^{-1}\rangle}\sum_{l\geq 0}\iota_{1,2}\left(a_{2,K,l;2,g}'\right)\left\langle w_4',\Y_1(w_1,X_1)\Y_2(Y_{\frac{l}{o(g_2)},0}(u)w_2,X_2)w_3\right\rangle\nn
			&+\sum_{g\in G}\sum_{l\geq 0}\iota_{1,2}(a_{2,K,l;1,g}')\left\langle w_4',\Y_1(Y_{\frac{l}{o(g_1)},0}(gu)w_1,X_1)\Y_2\left(w_2,X_2\right)w_3\right\rangle\nn
			&+\sum_{g\in G}\sum_{l\geq 0}\iota_{1,2}(a_{2,K,l;0,g}')\left\langle w_4',\Y_1(w_1,X_1)\Y_2(w_2,X_2)Y_{\frac{l}{o(g_3)},0}(gu)w_3\right\rangle\nonumber\\
			&-\sum_{g\in G}\sum_{l\geq 0}\iota_{1,2}\left(a_{2,K,l;\infty,g}'\right)\left\langle w_4',Y_{-\frac{l}{o(g_4)},0}(gu)\Y_1(w_1,X_1)\Y_2(w_2,X_2)w_3\right\rangle\nn
			=&0,\label{IIv2qeX}\\
			&o(g_3)\sum_{l\geq -K}\iota_{1,2}\left(a_{0,K,l;0,e}'\right)\left\langle w_4',\Y_1(w_1,X_1)\Y_2(w_2,X_2)Y_{\frac{l}{o(g_3)},0}(u)w_3\right\rangle\nn
			&+\sum_{g\notin\langle g_1g_2g_3(g_1g_2)^{-1}\rangle}\sum_{l\geq 0}\iota_{1,2}\left(a_{0,K,l;0,g}'\right)\left\langle w_4',\Y_1(w_1,X_1)\Y_2(w_2,X_2)Y_{\frac{l}{o(g_3)},0}(gu)w_3\right\rangle\nn
			&+\sum_{g\in G}\sum_{l\geq 0}\iota_{1,2}(a_{0,K,l;1,g}')\left\langle w_4',\Y_1(Y_{\frac{l}{o(g_1)},0}(gu)w_1,X_1)\Y_2(w_2,X_2)w_3\right\rangle\nonumber\\
			&+\sum_{g\in G}\sum_{l\geq 0}\iota_{1,2}(a_{0,K,l;2,g}')\left\langle w_4',\Y_1(w_1,X_1)\Y_2\left(Y_{\frac{l}{o(g_2)},0}(gu)w_2,X_2\right)w_3\right\rangle\nn
			&-\sum_{g\in G}\sum_{l\geq 0}\iota_{1,2}\left(a_{0,K,l;\infty,g}'\right)\left\langle w_4',Y_{-\frac{l}{o(g_4)},0}(gu)\Y_1(w_1,X_1)\Y_2(w_2,X_2)w_3\right\rangle\nn
			=&0,\label{IIIv2qeX}\\
			&-o(g_4)\sum_{l\geq -K}\iota_{1,2}\left(a_{\infty,K,l;\infty,e}'\right)\left\langle w_4',Y_{-\frac{l}{o(g_4)},0}(u)\Y_1(w_1,X_1)\Y_2(w_2,X_2)w_3\right\rangle\nn
			&-\sum_{g\notin\langle g_4\rangle}\sum_{l\geq 0}\iota_{1,2}\left(a_{\infty,K,l;\infty,g}'\right)\left\langle w_4',Y_{-\frac{l}{o(g_4)},0}(gu)\Y_1(w_1,X_1)\Y_2(w_2,X_2)w_3\right\rangle\nn
			&+\sum_{g\in G}\sum_{l\geq 0}\iota_{1,2}\left(a_{\infty,K,l;1,g}'\right)\left\langle w_4',\Y_1(Y_{\frac{l}{o(g_1)},0}(gu)w_1,X_1)\Y_2(w_2,X_2)w_3\right\rangle\nn
			&+\sum_{g\in G}\sum_{l\geq 0}\iota_{1,2}(a_{\infty,K,l;2,g}')\left\langle w_4',\Y_1(w_1,X_1)\Y_2\left(Y_{\frac{l}{o(g_2)},0}(gu)w_2,X_2\right)w_3\right\rangle\nn
			&+\sum_{g\in G}\sum_{l\geq 0}\iota_{1,2}(a_{\infty,K,l;0,g}')\left\langle w_4',\Y_1(w_1,X_1)\Y_2(w_2,X_2)Y_{\frac{l}{o(g_3)},0}(gu)w_3\right\rangle\nonumber\\
			=&0.\label{IVv2qeX}
		\end{align}The reason that we choose not to write a simplified statement in Theorem \ref{FINALTHM} by using \eqref{Iv2qeX}-\eqref{IVv2qeX} is that first they are equivalent statements. Second, in the proof of Theorem \ref{FINALTHM}, the functions $a_{k,K,l;j,g}$ have their geometric meaning. Namely, they are the expansion coefficients of a particular function $F_{k,K}$ at some particular singularities under some particular charts.
\end{rema}

\noindent {\em E-mail address}: jd1422@scarletmail.rutgers.edu

\end{document}